\documentclass[11pt,reqno]{amsart}
\usepackage[letterpaper, margin=1in]{geometry}
\usepackage{amsfonts}
\usepackage{amssymb}
\usepackage{amsmath}
\usepackage{esint} 
\usepackage{mathrsfs}
\usepackage{mathtools}
\usepackage{enumitem}
\usepackage{xcolor}
\usepackage{graphicx}
\usepackage{tikz}
\usetikzlibrary{arrows.meta}
\usepackage[colorlinks=true,linkcolor=blue!45!black,citecolor=blue!45!black,urlcolor=blue!45!black]{hyperref}
\hypersetup{bookmarksdepth=3}

\allowdisplaybreaks[2]
\numberwithin{equation}{section}

\newtheorem{theorem}{Theorem}[section]
\newtheorem{corollary}[theorem]{Corollary}
\newtheorem{lemma}[theorem]{Lemma}
\newtheorem{proposition}[theorem]{Proposition}
\theoremstyle{definition}

\theoremstyle{remark}
\newtheorem{remark}[theorem]{Remark}

\newcommand{\bbR}{\mathbb R}
\newcommand{\bbC}{\mathbb C}
\newcommand{\bbN}{\mathbb N}
\newcommand{\bbZ}{\mathbb Z}

\newcommand{\calB}{\mathcal B}
\newcommand{\calC}{\mathcal C}

\newcommand{\calF}{\mathcal F}
\newcommand{\calG}{\mathcal G}

\newcommand{\calK}{\mathcal K}

\newcommand{\calN}{\mathcal N}
\newcommand{\calO}{\mathcal O}
\newcommand{\calR}{\mathcal R}

\newcommand{\calT}{\mathcal T}
\newcommand{\calW}{\mathcal W}
\newcommand{\calZ}{\mathcal Z}
\newcommand{\Qloc}{\mathcal Q_{\mathrm{loc}}}

\newcommand{\ud}{\,\mathrm{d}}
\newcommand{\ii}{\mathrm{i}}
\newcommand{\pt}{\partial_t}
\newcommand{\px}{\partial_x}
\newcommand{\py}{\partial_y}
\newcommand{\jap}[1]{\langle #1\rangle}
\newcommand{\eps}{\varepsilon}
\newcommand{\Pc}{P_{\mathrm c}}
\newcommand{\nf}{\mathrm{nf}}
\newcommand{\sech}{\operatorname{sech}}
\newcommand{\sgn}{\operatorname{sgn}}
\newcommand{\supp}{\operatorname{supp}}
\newcommand{\Ran}{\operatorname{Ran}}
\newcommand{\pv}{\operatorname{p.v.}}
\newcommand{\wtilG}{\widetilde G}
\newcommand{\Mb}{M_{\mathrm b}}
\newcommand{\jDy}{\jap{D_y}}
\newcommand{\jDx}{\jap{D_x}}

\newsavebox{\draftlabelbox}

\title[Asymptotic stability of the planar $\phi^4$ kink]{Asymptotic stability of the planar kink\\ for the two-dimensional $\phi^4$ equation}


\hypersetup{pdftitle={Asymptotic stability of the planar kink for the two-dimensional phi4 equation}}

\definecolor{inputblue}{RGB}{24,111,184}
\definecolor{inputorange}{RGB}{211,105,32}
\definecolor{structuregray}{RGB}{174,181,189}
\definecolor{inputgreen}{RGB}{41,132,101}
\tikzset{axis/.style={draw=structuregray,line width=.35pt},
  firstinput/.style={draw=inputblue,line width=.9pt,-{Stealth[length=4pt]}},
  secondinput/.style={draw=inputorange,line width=.9pt,-{Stealth[length=4pt]}},
  sectorgrid/.style={draw=structuregray!75,line width=.2pt},
  dim/.style={draw=black!55,line width=.35pt,|-|}}

\newcommand{\RelativeAngleFigure}{%
\begin{tikzpicture}[font=\small]
  \foreach \shift/\jj/\smin/\smax/\sexample in
      {{-3.45}/{3}/{0.0625}/{0.25}/{0.14375},
        {3.45}/{4}/{0}/{0.125}/{0.04375}}{
    \begin{scope}[xshift=\shift cm]
      \pgfmathsetmacro{\amin}{2*asin(divide(\smin,2))}
      \pgfmathsetmacro{\amax}{2*asin(divide(\smax,2))}
      \pgfmathsetmacro{\example}{2*asin(divide(\sexample,2))}
      \draw[axis] (-2.05,0)--(2.1,0);
      \draw[axis] (0,-2.03)--(0,2.03);
      \draw[axis] (0,0) circle (1.8);
      \fill[inputorange!24]
        (\amin:1.3)--(\amin:1.8)
        arc[start angle=\amin,end angle=\amax,radius=1.8]
        --(\amax:1.3)
        arc[start angle=\amax,end angle=\amin,radius=1.3]--cycle;
      \fill[inputorange!24]
        (-\amax:1.3)--(-\amax:1.8)
        arc[start angle=-\amax,end angle=-\amin,radius=1.8]
        --(-\amin:1.3)
        arc[start angle=-\amin,end angle=-\amax,radius=1.3]--cycle;
      \draw[firstinput] (0,0)--(1.93,0);
      \draw[secondinput] (0,0)--(\example:1.65);
      \draw[black!65,line width=.6pt] (0:1.25)--(\example:1.25);
      \fill (0,0) circle (.025);
      \node[anchor=east] at (1.21,.18) {$s$};
      \node[anchor=west] at (1.78,-.25) {$\zeta_1$};
      \ifnum\jj=3
        \node at (0,2.4) {Angular scale $j=3$};
        \node at (0,-2.4) {$\frac{1}{16}\le\,s\le\frac{1}{4}$};
      \else
        \node at (0,2.4) {Smallest angles ($j=4$)};
        \node at (0,-2.4) {$0\le\,s\le\frac{1}{8}$};
      \fi
    \end{scope}
  }
  \draw[firstinput] (-2.7,-3.04)--(-2.1,-3.04);
  \node[anchor=west] at (-2,-3.04) {direction of $\zeta_1$};
  \draw[secondinput] (.55,-3.04)--(1.15,-3.04);
  \node[anchor=west] at (1.25,-3.04) {direction of $\tau\kappa\zeta_2$};
\end{tikzpicture}}

\newcommand{\SectorPairFigure}{%
\begin{tikzpicture}[font=\small]
  \foreach \shift/\turn/\sgn in {{-3.45}/{0}/{1},{3.45}/{180}/{-1}}{
    \begin{scope}[xshift=\shift cm]
      \fill[black!3,even odd rule] (0,0) circle (2.05) (0,0) circle (1.7);
      \fill[black!3,even odd rule] (0,0) circle (1.15) (0,0) circle (.8);
      \foreach \rad in {2.05,1.7,1.15,.8} \draw[axis] (0,0) circle (\rad);
      \foreach \kk in {0,...,63}{
        \pgfmathsetmacro{\aa}{(\kk+.5)*(divide(360,64))}
        \draw[sectorgrid] (\aa:1.7)--(\aa:2.05);
        \draw[sectorgrid] (\aa:.8)--(\aa:1.15);
      }
      \pgfmathsetmacro{\firstedge}{2*asin(divide(1,8))}
      \fill[inputblue!24]
        (-\firstedge:1.7)--(-\firstedge:2.05)
        arc[start angle=-\firstedge,end angle=\firstedge,radius=2.05]
        --(\firstedge:1.7)
        arc[start angle=\firstedge,end angle=-\firstedge,radius=1.7]--cycle;
      \pgfmathsetmacro{\partneredge}{2*asin(divide(3,8))}
      \pgfmathsetmacro{\lo}{\turn-\partneredge}
      \pgfmathsetmacro{\hi}{\turn+\partneredge}
      \fill[inputorange!16]
        (\lo:.8)--(\lo:1.15)
        arc[start angle=\lo,end angle=\hi,radius=1.15]
        --(\hi:.8)
        arc[start angle=\hi,end angle=\lo,radius=.8]--cycle;
      \foreach \kk in {0,...,63}{
        \pgfmathsetmacro{\aa}{\kk*(divide(360,64))}
        \fill[structuregray] (\aa:.975) circle (.015);
      }
      \foreach \kk in {-7,...,7}{
        \pgfmathsetmacro{\aa}{\turn+\kk*(divide(360,64))}
        \fill[inputorange] (\aa:.975) circle (.035);
      }
      \draw[firstinput] (0,0)--(1.98,0);
      \pgfmathsetmacro{\ray}{\turn+8.236269}
      \draw[secondinput] (0,0)--(\ray:1.02);
      \node at (0,2.5) {$\tau\kappa=\sgn$};
      \node at (0,-2.45) {15 candidate centers among 64};
    \end{scope}
  }
  \draw[firstinput] (-4.7,-3.08)--(-4.1,-3.08);
  \node[anchor=west] at (-4,-3.08) {first input, scale $2^n$};
  \draw[secondinput] (.4,-3.08)--(1,-3.08);
  \node[anchor=west] at (1.1,-3.08) {second input, scale $2^m$};
\end{tikzpicture}}

\newcommand{\RescalingFigure}{%
\begin{tikzpicture}[font=\small]
  \begin{scope}[xshift=-5.3cm]
    \node at (1.4,2.05) {Original frequency coordinates};
    \draw[axis] (0,-1.1)--(0,1.1);
    \draw[axis] (0,0)--(2.8,0);
    \node[anchor=west] at (2.86,-.22) {$\zeta_i\cdot\theta_{jk_i}$};
    \node[anchor=south west] at (0,1.1) {$\zeta_i\cdot\theta_{jk_i}^{\perp}$};
    \filldraw[fill=inputblue!18,draw=inputblue,line width=.5pt]
      (-9.167325:.8)--(-9.167325:2.08)
      arc[start angle=-9.167325,end angle=9.167325,radius=2.08]
      --(9.167325:.8)
      arc[start angle=9.167325,end angle=-9.167325,radius=.8]--cycle;
    \draw[axis] (.7898,-.3314) rectangle (2.08,.3314);
    \draw[dim] (.7898,-.76)--(2.08,-.76);
    \node at (1.43,-1.02) {$\sim 2^{n_i}$};
    \draw[dim] (2.27,-.3314)--(2.27,.3314);
    \node[anchor=west] at (2.32,.55) {$\sim 2^{n_i-j}$};
    \draw[black!65,line width=.4pt] (-9.167325:.48)
      arc[start angle=-9.167325,end angle=9.167325,radius=.48];
    \node[anchor=west] at (.15,.5) {angle $O(2^{-j})$};
  \end{scope}
  \draw[-{Stealth[length=5pt]},line width=.65pt] (-.4,-.05)--(.5,-.05);
  \begin{scope}[xshift=1.4cm]
    \node at (1.35,2.05) {Rescaled coordinates};
    \draw[axis] (0,-1.25)--(0,1.25);
    \draw[axis] (0,0)--(2.8,0);
    \node[anchor=west] at (2.86,-.22) {$2^{-n_i}\zeta_i\cdot\theta_{jk_i}$};
    \node[anchor=south west] at (0,1.25) {$2^{j-n_i}\zeta_i\cdot\theta_{jk_i}^{\perp}$};
    \begin{scope}[yscale=2.734375]
      \filldraw[fill=inputblue!18,draw=inputblue,line width=.5pt]
        (-9.167325:.8)--(-9.167325:2.08)
        arc[start angle=-9.167325,end angle=9.167325,radius=2.08]
        --(9.167325:.8)
        arc[start angle=9.167325,end angle=-9.167325,radius=.8]--cycle;
    \end{scope}
    \draw[axis] (.7898,-.9062) rectangle (2.08,.9062);
    \draw[dim] (.7898,-1.15)--(2.08,-1.15);
    \node at (1.43,-1.4) {$\sim1$};
    \draw[dim] (2.27,-.9062)--(2.27,.9062);
    \node[anchor=west] at (2.34,.5) {$\sim1$};
  \end{scope}
\end{tikzpicture}}

\begin{document}
\author[G. Chen]{Gong Chen}
\address{School of Mathematics, Georgia Institute of Technology, Atlanta, GA 30332, USA}
\email{gc@math.gatech.edu}

\author[Z. Yang]{Zhaojie Yang}
\address{School of Mathematics, Georgia Institute of Technology, Atlanta, GA 30332, USA}
\email{zyang768@gatech.edu}

\thanks{G.C. was partially supported by NSF Grants DMS-2350301 and CAREER-DMS-2540992, by the Simons Foundation MP-TSM-00002258, and by the AMS Stefan Bergman Fellowship.}

\begin{abstract}
We study the long-time dynamics of small perturbations of the planar kink, a domain wall connecting the two vacua of the two-dimensional $\phi^4$ equation. The kink admits an internal mode describing oscillations of the wall's width that propagate along the wall as one-dimensional Klein--Gordon waves. While the linearized flow conserves the energy of this mode, we prove that for every sufficiently small {\it finite-energy} perturbation odd across the wall, the total internal-mode energy tends to zero and the full perturbation scatters in the energy space to a solution of the linearized equation in the continuous spectral subspace of the normal operator.

A major difficulty is that the internal mode disperses only along the wall. Even for smooth localized data, a free one-dimensional Klein--Gordon wave need not belong to $L^4_{t,y}$. For the nonlinear evolution, we prove that the internal-mode amplitude $a(t,y)$ satisfies $a^2\in L^2_t H^{1/2}_y$. We decompose the quadratic interaction in tangential frequency. When these frequencies coincide, the free bilinear estimate degenerates, but the interaction of two internal half Klein--Gordon waves of the same sign is resonant at a fixed energy in the continuous spectrum of the normal operator, independently of their common tangential frequency. Positivity of the Fermi golden rule coefficient at this energy allows us to control near-diagonal interactions through the radiation they generate. Away from the diagonal, we establish a bilinear estimate for forced Klein--Gordon waves. To treat the quadratic self-interaction of the radiation at energy regularity, we develop a variable-coefficient normal form and combine it with local smoothing and Strichartz estimates.

We expect that our approach to the dynamics of infinite-dimensional internal modes, together with the local smoothing estimates and the normal form analysis developed here, will extend to planar kinks in more general scalar field theories.
\end{abstract}

\maketitle
\vspace{-2em}

\setcounter{tocdepth}{1}
\begingroup
\hypersetup{allcolors=black}
\tableofcontents
\endgroup

\section{Introduction}\label{sec:intro}

Consider a straight domain wall in the plane, across which a scalar field passes from one vacuum
state to another. A disturbance localized along a finite segment of the wall can cause the transition
layer to widen and narrow while its center remains fixed. Under the linearized evolution, these
oscillations propagate along the wall without losing their total energy. Thus, while their energy
in any bounded region tends to zero, it remains localized in the normal direction. Can nonlinear
interactions transfer this energy away from the wall? 

We answer this question for the planar kink of the two-dimensional $\phi^4$ equation. We prove that, for every sufficiently small \emph{finite-energy perturbation} odd across the wall, the total energy carried by the width oscillation tends to zero, and the full perturbation scatters to the linear Klein--Gordon flow in the energy space. 

The main difficulty arises from the slow dispersion of the one-dimensional oscillation along the wall. 
Even for smooth localized initial data, a free
internal wave need not belong to $L^4_{t,y}$. Thus, free dispersion
alone is insufficient to control the quadratic self-interaction
of the internal mode. At the same time, this quadratic interaction
drives the radiation equation, and we use this coupling to obtain
the missing spacetime estimate. The crucial observation is that
two positive internal half Klein--Gordon waves with the same tangential frequency excite radiation at the resonant normal frequency $\xi=2$.
 Positivity of the Fermi golden rule coefficient at this
energy allows us to control interactions near the frequency
diagonal, where the free bilinear estimate degenerates.
This use of the Fermi golden rule differs substantially
from the one-dimensional setting, in which the internal-mode
amplitude depends only on time.
The formal analysis in Appendix~\ref{app:profile} further
suggests that the Fermi golden rule leads to enhanced decay
of the internal mode only in space dimensions one and two.
In two space dimensions, this mechanism yields only an
additional logarithmic decay factor of $(1+\varepsilon^2\log t)^{-\frac{1}{2}}$.
In three and higher space dimensions, the effective damping
coefficient is integrable in time, and hence this mechanism
\emph{does not} improve the linear decay rate.

\subsection{The planar kink and its internal mode}
\label{subsec:intro_model}\label{subsec:intro_internal_mode}

We consider the real scalar field equation
\begin{equation}\label{equ:intro_phi4}
 \pt^2\phi-\px^2\phi-\py^2\phi-\phi+\phi^3=0,
 \qquad (t,x,y)\in[1,\infty)\times\bbR^2 .
\end{equation}
The potential $\frac{1}{4}(1-\phi^2)^2$ has two minima at $\phi=\pm1$.
The stationary solution joining these states,
\begin{equation}\label{equ:intro_kink}
 H(x)=\tanh\left(\frac{x}{\sqrt{2}}\right),\qquad -H''-H+H^3=0,\qquad
 \lim_{x\to\pm\infty}H(x)=\pm1 ,
\end{equation}
is called the planar kink or domain wall. Its energy density decays
exponentially in the normal variable $x$ and is constant in the tangential
variable $y$. Thus the energy of the wall is finite per unit length
and infinite on the plane. For the description of domain walls and width oscillations
in field theory, see \cite[Chapter~13]{vilenkin_shellard} and
\cite[Section~3.2]{vachaspati_book}.

Substituting $\phi=H+u$ into \eqref{equ:intro_phi4}, we obtain
\begin{align}
 \pt^2u-\py^2u+Lu&=-3Hu^2-u^3,\qquad
 L:=-\px^2+2-3\sech^2\left(\frac{x}{\sqrt{2}}\right).\label{equ:intro_u}
\end{align}
Throughout this paper, we will call $L$ the \emph{normal operator}.
We consider perturbations that are odd in $x$. This symmetry
is preserved by the evolution, fixes the center of the wall
at $x=0$, and excludes the translation mode $H'$.
On $L^2_{\mathrm{odd}}(\bbR_x)$, the normal operator $L$ has
a single simple eigenvalue $\mu^2=\frac{3}{2}$ and absolutely continuous
spectrum $[2,\infty)$; see Subsection~\ref{subsec:prelim_spectral}.
Let $Y$ be the corresponding real eigenfunction, normalized
in $L^2_x$ and chosen positive for $x>0$, and let $\Pc$ be the
orthogonal projection onto the continuous spectral subspace
of $L$ in the odd sector. We decompose the perturbation as
\begin{equation}\label{equ:intro_decomposition}
    u(t,x,y)=a(t,y)Y(x)+v(t,x,y),\qquad
    a(t,y)=\int_\bbR Y(x)u(t,x,y)\ud x,\qquad
    v=\Pc u.
\end{equation}
We refer to $a$ as the amplitude of the internal mode and
to $v$ as the radiation.
For smooth
perturbations, the internal component $aY$ changes the slope of the field at the center of the wall
by  $a(t,y)Y'(0)$ without displacing its center. This explains the interpretation of the internal mode
as an oscillation in the width of the transition layer.

Under the linearized evolution, the internal mode and the
radiation evolve independently. 
For initial data of
the form $(Yg,Yh)$, we have $v=0$, and the internal-mode
amplitude evolves according to the one-dimensional
Klein--Gordon equation
\begin{equation}\label{equ:introa}
    (\pt^2-\py^2+\mu^2)a=0.
\end{equation}
After Fourier transformation in $y$, the operator $L+p^2$
has the eigenvalue $\mu^2+p^2$, lying strictly below its
continuous spectrum $[2+p^2,\infty)$. As $p$ varies over
$\bbR$, the discrete eigenvalue of $L$ thus gives rise to
an absolutely continuous spectral branch of $L-\py^2$.
The associated waves disperse along the wall while retaining
the same localized profile $Y$ in the normal direction.

The energy of the internal mode is given by
\begin{equation}\label{equ:intro_branch_energy}
    E_a(t)=\frac{1}{2}\int_\bbR
    \bigl(|\pt a|^2+|\py a|^2+\mu^2|a|^2\bigr)(t,y)\ud y.
\end{equation}
For solutions of the linear equation \eqref{equ:introa}
with initial data in $H^1_y\times L^2_y$, this energy
is conserved. Thus, although the internal wave disperses
along the wall, its total energy does not decay.
The situation is different under the nonlinear evolution.
We prove that, for every sufficiently small perturbation
in the energy space that is odd in $x$, the coupling
to radiation leads to the decay of the internal energy:
$E_a(t)\to0$ as $t\to\infty$.

\subsection{Main result}\label{subsec:intro_main_result}

For $(w,\pi)\in H^1(\bbR^2)\times L^2(\bbR^2)$, set
\begin{equation}\label{equ:intro_energy_norm}
 E_0(w,\pi)=\|w\|_{H^1_{x,y}}+\|\pi\|_{L^2_{x,y}},\qquad
 \eps_0=E_0(u(1),\pt u(1)).
\end{equation}

\begin{theorem}\label{thm:main}
There exists $\delta_0>0$ with the following property. Let
$(u(1),\pt u(1))\in H^1(\bbR^2)\times L^2(\bbR^2)$ be real-valued
and odd in $x$, and suppose $\eps_0\le\delta_0$. Then
\eqref{equ:intro_u} has a unique global energy solution $(u,\pt u)\in C(\bbR_+;H^1_{x,y}\times L^2_{x,y})$ and
\begin{equation}\label{equ:intro_theorem_bounds}
 \sup_{t\ge1} E_0(u(t),\pt u(t))\lesssim \eps_0 .
\end{equation}
There exists a real solution $v_+$, $(v_+,\pt v_+)\in C(\bbR_+;H^1_{x,y}\times L^2_{x,y})$,  to
\[
  \pt^2v_+-\py^2v_++Lv_+=0,\qquad \Pc v_+=v_+,
\]
and the full perturbation scatters to $v_+$ in the sense that
\begin{equation}\label{equ:intro_main_scattering}
 \lim_{t\to\infty} E_0(u(t)-v_+(t),\pt u(t)-\pt v_+(t))=0 .
\end{equation}
In particular, the internal component satisfies
\begin{equation}\label{equ:intro_main_internal}
 \lim_{t\to\infty}\bigl(\|a(t)\|_{H^1_y}+\|\pt a(t)\|_{L^2_y}\bigr)=0 .
\end{equation}
More precise spacetime estimates are given in Proposition~\ref{prop:global_spacetime}. In particular, $$\|a^2\|_{L^2_t([1,\infty);H^{\frac{1}{2}}_y)}
\lesssim\eps_0.$$
\end{theorem}
\begin{remark}
    The convergence in \eqref{equ:intro_main_internal} concerns the integral
over all values of the
tangential variable $y$. In particular, it detects the loss of energy from a wave
traveling along the wall. 
 In fact, the full perturbation satisfies
\begin{equation}\label{equ:intro_strip}
      \lim_{t\to\infty}
    \left(
        \|u(t)\|_{H^1(S_R)}
        +\|\pt u(t)\|_{L^2(S_R)}
    \right)=0,
    \qquad S_R=(-R,R)\times\bbR,
\end{equation}
for every $R>0$.
This is stronger than local energy decay on bounded subsets
of $\bbR^2$. On the other hand, for a nonzero \emph{free} internal wave $aY$,
\[
    \|a(t)Y\|_{H^1(S_R)}^2
    +\|\pt a(t)Y\|_{L^2(S_R)}^2
    \sim_R E_a(t)=E_a(1)>0.
\]
Thus, although the free internal wave disperses along the wall,
its energy remains localized in the normal direction.
The nonlinear evolution, in contrast, disperses the perturbation
out of every strip of fixed width around the wall.
\end{remark}
\begin{remark}
The energy carried by $v_+$ can be identified exactly. For real data
$(w,\pi)\in H^1_{x,y}\times L^2_{x,y}$, denote the quadratic energy
and the relative energy by
\begin{equation}\label{equ:intro_energies}
 \begin{aligned}
 Q(w,\pi)&:=\frac{1}{2}\int_{\bbR^2}
   \bigl(\pi^2+|\nabla w|^2+(3H^2-1)w^2\bigr)\ud x\ud y,\\
 \mathscr E(w,\pi)&:=Q(w,\pi)
   +\int_{\bbR^2}\bigl(Hw^3+\frac{1}{4} w^4\bigr)\ud x\ud y .
 \end{aligned}
\end{equation}
Scattering and conservation
of the respective energies now give
\begin{equation}\label{equ:intro_radiated_energy}
 Q(v_+(t),\pt v_+(t))=\mathscr E(u(1),\pt u(1)),\qquad t\geq1 .
\end{equation}

For example, prescribe a pure internal velocity
$(u(1),\pt u(1))=(0,\delta Yh)$, where $h\in L_y^2$ is real,
$\|h\|_{L_y^2}=1$, and $0<\delta\leq\delta_0$. The initial radiation
vanishes and the initial relative energy is $\frac{\delta^2}{2}$.
Proposition~\ref{prop:asymptotic_scattering} and
\eqref{equ:intro_radiated_energy} give
\begin{equation}\label{equ:intro_transfer_scales}
 \lim_{t\to\infty} Q(v(t),\pt v(t))=\frac{\delta^2}{2}.
\end{equation}
Although the coupling between the two components is nonlinear, the resulting radiation is of the same order in the energy norm as the initial perturbation.
\end{remark}

\begin{remark}\label{rem:intro_no_rate}
Fix $r\in(0,\delta_0]$ and a nonzero real
$g\in C_c^\infty(\bbR_y)$. By time reversibility and
Proposition~\ref{prop:prelim_energy}, for every $T\geq1$
there exists a solution $u$ with data $(\delta gY,0)$ at
time $T$ such that
\[
    E_0(u(1),\pt u(1))\leq C_g\delta\leq r,
\]
provided $\delta>0$ is chosen sufficiently small
independently of $T$. Since
\[
    \|a(T)\|_{H^1_y}=\delta\|g\|_{H^1_y}>0,
\]
the convergence in \eqref{equ:intro_main_internal}
is not uniform on the ball of radius $r$ in the energy space.
\end{remark}
\begin{remark}
    The oddness assumption excludes traveling displacements of the wall.
    For $d\in C_c^\infty(\bbR)$,
    \[
        \phi_d(t,x,y)=H\bigl(x-d(y-t)\bigr)
    \]
    is an exact traveling  wave~\cite{vachaspati_waves}:
    $(\pt^2-\py^2)\phi_d=0$, and the remaining terms vanish by
    \eqref{equ:intro_kink}.
The motion of the wall and the excitation of its shape
oscillations are studied in
\cite{kevrekidis_planar,blanco_action,braden_wall}. Computations of the
radiation produced by changes of the thickness of the wall can be found
in \cite{pelka,slusarczyk} and, for a prescribed standing wave, in
\cite[Appendix~C.2]{blanco_strings}. For a related scattering process
in the quantized theory we refer to \cite{guo_stokes}.   

In our forthcoming work~\cite{CY_moving}, we will study the motion of the wall under the perturbation and the displacement memory.
\end{remark}
\begin{remark}
Our result establishes asymptotic stability and scattering
in the global energy topology without any spatial localization
assumption on the initial perturbation.

By extending the bilinear estimates into higher Sobolev
spaces, one can show that the scattering result extends to higher Sobolev
spaces for more regular initial data.
Under additional spatial localization assumptions, one also
expects to obtain pointwise asymptotics for the radiation
governed by the linearized Klein--Gordon evolution, in contrast
to the modified scattering behavior arising in one space dimension.
\end{remark}
\begin{remark}
Although dispersion is generally stronger in two dimensions,
the internal mode remains localized in the normal direction
and disperses only along the wall. More precisely, its normal
profile $Y(x)$ is localized in $x$ and independent of $y$,
while its amplitude $a(t,y)$ satisfies a one-dimensional nonlinear
Klein--Gordon equation. This introduces an additional difficulty
compared with the one-dimensional setting, where the internal-mode
amplitude depends only on time and the decay of both amplitude
factors can be used directly to estimate their quadratic interaction.

The damping induced by the Fermi golden rule is nevertheless
very weak: the formal computations predict only an additional
logarithmic decay factor of order
$(1+\varepsilon^2\log t)^{-\frac{1}{2}}$ in the internal-mode amplitude,
relative to the free evolution. Remarkably, this logarithmic
improvement provides precisely the additional integrability
needed to overcome the borderline divergence of the quadratic
interaction and close the nonlinear estimates.
\end{remark}
\begin{remark}
The mechanism by which we control the interactions of internal waves near the frequency diagonal is not specific to the $\phi^4$ model. Indeed, the resonance identity holds for any internal wave with Klein–Gordon dispersion relation and the observation estimate relies on the positivity of the Fermi golden rule coefficient. We expect that the local smoothing estimates, which involve localization only in the normal variable, and the normal form analysis of the radiation can also be adapted to other planar kinks under suitable spectral assumptions. We also expect that ideas to study  these estimates can be useful in studying other asymptotic stability problems in two dimensions in the energy space.
\end{remark}
\subsection{Internal modes and the Fermi golden rule}\label{subsec:intro_difficulties}
In the usual setting of the Fermi golden rule, the internal-mode
amplitude depends only on time; see, for instance,
\cite{cdkp,cly,km,kmm,leger_pusateri,lppss_vortex,sw}.
In our problem, although the normal operator is one-dimensional,
the internal-mode amplitude is itself a dispersive wave along
the wall. We discuss below the difficulties arising from this
additional spatial dependence and the role of the Fermi golden
rule in overcoming them.

For the quadratic energy in \eqref{equ:intro_energies}, orthogonality
of the projections in \eqref{equ:intro_decomposition} and their
commutation with $L$, $\pt$, and $\py$ give
\[
    Q(u,\pt u)=E_a(t)+Q(v,\pt v).
\]
On the odd subspace, $Q$ is coercive, and the Sobolev
embeddings imply
\[
    |\mathscr E-Q|\lesssim Q^{\frac{3}{2}}+Q^2.
\]
For sufficiently small initial data, conservation of
$\mathscr E$ and a continuity argument therefore give
\[
    E_a(t)+Q(v,\pt v)\lesssim\eps_0^2,
    \qquad t\geq1;
\]
see Proposition~\ref{prop:prelim_energy}. To establish
the decay of $E_a(t)$ in \eqref{equ:intro_main_internal},
however, we need to understand the transfer of energy
between the internal mode and the radiation.

To this end, set
\[
    G=-3\Pc(HY^2).
\]
Projecting \eqref{equ:intro_u} onto the internal mode and
the continuous spectral subspace, we obtain
\begin{equation}\label{equ:intro_branch_sources}
    \begin{aligned}
        (\pt^2-\py^2+\mu^2)a
        &=\alpha a^2+\beta a^3+2a\jap{G,v}_x+\cdots,\\
        (\pt^2-\py^2+L)v
        &=Ga^2-3\Pc(Hv^2)+\cdots,
    \end{aligned}
\end{equation}
where
\[
    \alpha=-3\int_\bbR HY^3\ud x,
    \qquad
    \beta=-\int_\bbR Y^4\ud x.
\]
The full equations are given in
\eqref{equ:prelim_a}--\eqref{equ:prelim_T}.
In particular, the quadratic source $Ga^2$ in the radiation
equation arises from the interaction of the internal
mode. The radiation in turn enters the equation for $a$
through the coupling term $2a\jap{G,v}_x$.

The contributions of these two coupling terms to the
derivative of $Q(u,\pt u)$ satisfy
\[
    \begin{aligned}
    &\int_\bbR
    \bigl(2a\,\pt a\jap{G,v}_x
          +a^2\jap{G,\pt v}_x\bigr)\ud y=\frac{\ud}{\ud t}
    \int_\bbR a^2\jap{G,v}_x\ud y
    =-\frac{\ud}{\ud t}
    \left(3\int_{\bbR^2}Ha^2Y^2v\ud x\ud y\right).
    \end{aligned}
\]
Thus these contributions cancel with the derivative of
the mixed cubic term in $\mathscr E$.
The conservation law gives no information on the direction
of energy transfer between the internal mode and the radiation.
To establish the decay of $E_a(t)$, we instead exploit
the Fermi golden rule.

Before discussing this coupling, we first explain why
the terms involving $a$ alone cannot account for the
decay of the internal energy. If we keep only $\alpha a^2+\beta a^3$ on the right of the
internal equation, testing against $\pt a$ gives the conserved quantity
\[
 E_a(t)-\int_\bbR
       \bigl(\frac{\alpha}{3}a^3+\frac{\beta}{4}a^4\bigr)(t,y)\ud y .
\]
For small solutions, $H^1_y\hookrightarrow L^\infty_y$ bounds the
absolute value of the integral by
$C(\|a\|_{H^1_y}+\|a\|_{H^1_y}^2)E_a(t)$. Hence nonzero small data for
the scalar equation retain positive internal energy.

In the coupled problem, the pure quadratic term $\alpha a^2$ in the internal-mode equation can be removed by a normal form transformation. The reason is that quadratic interactions among internal waves are \emph{nonresonant}. To see this, consider two positive internal half Klein--Gordon waves with the same tangential frequency $p$. Their product has tangential frequency $2p$ and temporal frequency $2\omega(p)$, where $\omega(p)=(\mu^2+p^2)^{\frac{1}{2}}$. By contrast, a free half Klein--Gordon wave at the output frequency $2p$ oscillates at the temporal frequency $\omega(2p)$. The corresponding phase difference is
\[
2\omega(p)-\omega(2p)
=\frac{3\mu^2}{2\omega(p)+\omega(2p)}>0.
\]
Although this phase difference approaches zero as $|p|\to\infty$, the factor $\omega(2p)^{-1}$ arising from the half-wave formulation compensates for the small denominator. Indeed,
\[
\frac{1}{\omega(2p)[2\omega(p)-\omega(2p)]}
=\frac{2\omega(p)+\omega(2p)}
{3\mu^2\omega(2p)}
\lesssim_\mu 1.
\]
This calculation illustrates the absence of derivative loss in the quadratic normal form. The transformation and the multiplier estimates for arbitrary input frequencies and half-wave signs are established in Subsection~\ref{subsec:internal_nf}. The coupling term $2a\jap{G,v}_x$, however, is not eliminated by this transformation and remains responsible for the resonant interaction with the radiation.

\smallskip\noindent{\bf\emph{The failure of a free spacetime estimate.}}
 In the second equation of \eqref{equ:intro_branch_sources}, the internal
mode forces the radiation through $G(x)a(t,y)^2$. Due to the slow decay of $a$, we apply the local smoothing
estimate \eqref{equ:prelim_dual} to $(W^*G)a^2$. Schematically, we need to estimate $\|\langle x\rangle^4Ga^2\|_{L^2_{t,x,y}}=\|\langle x\rangle^4 G\|_{L^2_x}\|a\|_{L^4_{t,y}}^2$. For a wave packet propagating in one tangential dimension, the amplitude
on an interior ray is of order $t^{-\frac{1}{2}}$ and the region
swept out by the wave packet has length 
$O(t)$. 
The fourth power is therefore at the borderline for integration
in space and time. 

More precisely, take a nonzero $g$ with
$\widehat g\in C_c^\infty(\bbR)$. The free half-wave
$\calW=e^{\ii t\omega(D_y)}g$ on the ray $y=ts$ has phase $sp+\omega(p)$.
At $s=-\omega'(p)$ the leading amplitude has modulus
$\frac{|\widehat g(p)|}{\sqrt{t\omega''(p)}}$, where
$\omega''(p)=\frac{\mu^2}{\omega(p)^3}$.  
Fix a compact interval $J\subset(-1,1)$ containing
$-\omega'(\supp\widehat g)$ in its interior.
The stationary phase expansion holds uniformly for $s\in J$,
whereas for $s\notin J$, nonstationary phase results in rapid decay. Changing variables first by $y=ts$ and
then by $s=-\omega'(p)$, we obtain
\begin{equation}\label{equ:overview_free_divergence}
    \lim_{t\to\infty}
    t\|e^{\ii t\omega(D_y)}g\|_{L^4_y}^4
    =\int_\bbR\frac{|\widehat g(p)|^4}{\omega''(p)}
       \ud p>0
\end{equation}
for $g\neq0$. In particular,
\[
    \int_1^T\|\calW(t)\|_{L^4_y}^4\ud t
    \sim
    \left(\int_\bbR\frac{|\widehat g(p)|^4}{\omega''(p)}
    \ud p\right)\log T
    \qquad (T\to\infty).
\]

\smallskip
\noindent{\bf\emph{Cubic interactions and energy regularity.}}
The cubic self-interaction $\beta a^3$ in
\eqref{equ:intro_branch_sources} gives rise to a long-range
interaction for the internal wave. The corresponding cubic phase
\[
    \Phi(k,\ell;p)=\omega(k)+\omega(\ell)
    -\omega(k+\ell-p)-\omega(p)
\]
vanishes at the stationary point $k=\ell=p$, where its Hessian
in $(k,\ell)$ has determinant $-\omega''(p)^2$.
Stationary phase therefore yields a term of order $t^{-1}$
in the formal profile equation \eqref{equ:overview_profile_ode},
with a purely imaginary coefficient multiplying $|A|^2A$;
see Appendix~\ref{app:profile}.
For one-dimensional Klein--Gordon equations with small localized
data, such terms lead to logarithmic phase corrections, both
for cubic nonlinearities~\cite{lindblad_soffer} and for the
cubic interactions arising from a quadratic normal form
\cite{hayashi_naumkin}.
If the internal wave retained a nonzero limiting amplitude,
a nontrivial logarithmic phase correction would prevent linear
scattering of the full perturbation. 
A variable quadratic coefficient
can affect the asymptotics on particular rays \cite{lls,llss}. Such
profile estimates typically use weighted estimates, whereas
our data need only belong to the energy space. For nonlocalized data,
Ifrim and Tataru~\cite{ifrim_tataru_I,ifrim_tataru_IV} proved global
spacetime estimates for conservative defocusing cubic flows, first for
NLS-type equations and then for more general one-dimensional dispersion
relations. These include $L^6_{t,y}$ Strichartz and bilinear $L^2_{t,y}$
estimates with frequency weights adapted to the dispersion. The equation for $a$ contains quadratic self-interactions, quadratic terms coupling $a$ to $v$, and cubic terms that complicate the estimates for the quadratic interactions.

Consider the cubic radiation source $-a^3\Pc(Y^3)$ in
\eqref{equ:prelim_T}. Even with the linear decay rate
$\|a(t)\|_{L^\infty_y}\lesssim t^{-\frac{1}{2}}$ expected for
localized data, the uniform $L^2_y$ bound on $a$ would
only give
\[
    \begin{aligned}
    \|a(t)^3\Pc(Y^3)\|_{L^2_{x,y}}
    &=\|\Pc(Y^3)\|_{L^2_x}\|a(t)^3\|_{L^2_y}\lesssim\|a(t)\|_{L^\infty_y}^2
             \|a(t)\|_{L^2_y}
    \lesssim t^{-1}.
    \end{aligned}
\]
This bound is not integrable in time. We instead exploit
the localization of $\Pc(Y^3)$ in $x$ and smoothing estimates.

For the quadratic source $Ga^2$, the weighted source norm
requires control of $a^2$ in $L^2_tH^{\frac{1}{2}}_y$.
The difficulty is that the free bilinear estimate degenerates
when the two tangential frequencies coincide.
However, it is precisely at equal frequencies that the
quadratic interaction of two positive internal half Klein--Gordon waves 
is resonant with the radiation at $\xi=2$, by
\eqref{equ:overview_shell}.
The nonvanishing coupling coefficient in
\eqref{equ:prelim_Gcoupling} allows us to control the
near-diagonal interactions through the radiation they generate.

To explain this mechanism, we first recall the case of the
kink on the line. The linear internal-mode amplitude satisfies
$\pt^2 b+\mu^2 b=0$. For the solution $b(t)=\cos(\mu t)$,
the quadratic radiation source is
\[
    Gb^2=\frac{1}{2}G(1+\cos(2\mu t)).
\]
The oscillatory part is resonant with the radiation at the
spectral energy $4\mu^2=6$, which lies in the interior of the
continuous spectrum $[2,\infty)$ and corresponds to $\xi=2$.
In the normalization of Lemma~\ref{lem:prelim_distorted},
the Fermi golden rule condition, see also
\cite[Remark~3.2]{kmm}, reads
\[
    \jap{G,\delta(L-6)G}_x
    =\frac{1}{4}|\widetilde G(2)|^2>0.
\]
A similar finite-dimensional structure arises in the
equivariant vortex problem studied in~\cite{lppss_vortex},
where the linear dynamics on the internal eigenspace
consists of two scalar oscillators with a common frequency.
We discuss the damping estimates in these two settings
in Subsection~\ref{subsec:intro_references}.

The planar kink differs from these examples in that its
internal dynamics is \emph{infinite-dimensional}. Indeed, a
nonzero internal oscillation independent of $y$ would have
infinite energy. Projection onto $Y$ instead yields the
one-dimensional Klein--Gordon wave $a(t,y)$.
To identify the normal spectral energy excited by $Ga^2$,
consider an oscillation with temporal frequency $\tau$ and tangential
frequency $q$. Since $L$ acts only on the normal variable $x$, we have
\[
 (\pt^2-\py^2+L)\bigl(e^{\ii(qy+\tau t)}V(x)\bigr)
 =e^{\ii(qy+\tau t)}\bigl(L-(\tau^2-q^2)\bigr)V(x).
\]
Thus, a forcing term with these spacetime frequencies acts on $L$
at the normal spectral energy $\tau^2-q^2$.
 If two positive internal half Klein--Gordon waves have the same tangential frequency
$p$, their product in the radiation source $Ga^2$ has
$(\tau,q)=(2\omega(p),2p)$, where $\omega(p)=(\mu^2+p^2)^{\frac{1}{2}}$.
Consequently,
\begin{equation}\label{equ:overview_shell}
 (2\omega(p))^2-(2p)^2=4\mu^2=6,\qquad
 2\omega(p)=\Omega(2,2p),
\end{equation}
where $\Omega(\xi,q)=\sqrt{2+\xi^2+q^2}$. Thus every such
interaction corresponds to the same normal spectral energy $6$,
independently of $p$. This energy lies strictly inside the continuous
spectrum $[2,\infty)$ of $L$ and corresponds to the resonant normal frequency $\xi=2$ in the parametrization $2+\xi^2$.
The radiation generated by the quadratic source $Ga^2$ feeds back
into the internal-mode equation through $2a\jap{G,v}_x$,
producing an effective cubic interaction.  The sign of its dissipative part is determined by
$\Im\jap{G,(L-6+\ii0)^{-1}G}_x=-\pi\jap{G,\delta(L-6)G}_x$.

In the energy-space argument, we exploit the Fermi golden rule
through a spacetime \emph{observation inequality} rather than a
monotonicity formula for the internal-mode energy.
The positivity of the Fermi golden rule coefficient implies
that $|\widetilde G(\xi)|$ is bounded away from zero
in a fixed neighborhood of $\xi=2$.
By \eqref{equ:overview_shell}, the quadratic interaction
of two positive internal waves with the same tangential
frequency corresponds to $\xi=2$, independently of that
frequency. Consequently, interactions near the tangential
frequency diagonal can be controlled by the radiation
they generate in this fixed normal spectral band.
This leads to the observation inequality of
Lemma~\ref{lem:internal_observability}, which controls
the near-diagonal quadratic interactions up to endpoint
and forcing terms. The reduced equations below describe
the corresponding formal damping mechanism.

\smallskip\phantomsection\label{subsec:intro_damping}
\noindent{\bf\emph{The reduced damping equations.}}
The effect of tangential dispersion on the nonlinear damping
is seen by comparing the reduced equations for the kink on
the line and the planar kink. Let $c(t)$ denote the reduced
oscillator profile, corresponding to the leading internal mode oscillation
$c(t)e^{\ii\mu t}+\overline{c(t)}e^{-\ii\mu t}$.
For the planar kink, let $A_{\mathrm{red}}(t,p)$ denote
the reduced Fourier profile of the internal wave after the
quadratic normal form transformation.

To see the effect of the damping term, first set $\gamma=0$
in the reduced planar equation associated with
\eqref{equ:overview_profile_ode}. Since $\nu(p)$ is real, we have
\[
    \pt A_{\mathrm{red}}
    =-\frac{\ii\nu(p)}{t}|A_{\mathrm{red}}|^2A_{\mathrm{red}},
    \qquad
    \pt|A_{\mathrm{red}}|^2=0.
\]
Consequently,
\[
    A_{\mathrm{red}}(t,p)
    =A_{\mathrm{red}}(1,p)
    \exp\!\bigl(-\ii\nu(p)|A_{\mathrm{red}}(1,p)|^2\log t\bigr).
\]
Thus the amplitude remains constant, while the phase acquires
a logarithmic correction wherever
$\nu(p)|A_{\mathrm{red}}(1,p)|^2\neq0$.
In particular, for the scalar equation obtained by retaining
only $\alpha a^2+\beta a^3$ in the internal equation,
the resonant cubic coefficient computed in
Appendix~\ref{app:profile} is nonzero.
The reduced dynamics of the scalar equation exhibit
modified scattering rather than amplitude decay.

In the present problem, the coupling to radiation gives rise
to a positive damping coefficient. Taking twice the real part
of the reduced equations multiplied by the conjugate profiles,
we obtain
\[
    \begin{aligned}
        \frac{\ud}{\ud t}|c|^2
        &=-2\gamma_{\mathrm{osc}}|c|^4,
        &\gamma_{\mathrm{osc}}
        &=\frac{\pi}{\mu}\jap{G,\delta(L-6)G}_x,\\
        \pt|A_{\mathrm{red}}|^2
        &=-\frac{2\gamma(p)}{t}|A_{\mathrm{red}}|^4,
        &\gamma(p)
        &=\frac{\pi}{\omega(p)\omega''(p)}
          \jap{G,\delta(L-6)G}_x.
    \end{aligned}
\]
Both coefficients are positive by the Fermi golden rule.
The additional factor $t^{-1}$ in the planar case arises
from stationary phase in the tangential frequencies.
We refer to Appendix~\ref{app:profile} for the derivation
of the reduced equations.

Integrating these equations, we obtain
\[
    \begin{aligned}
        |c(t)|^2
        &=\frac{|c(1)|^2}
        {1+2\gamma_{\mathrm{osc}}|c(1)|^2(t-1)},\qquad
        |A_{\mathrm{red}}(t,p)|^2
        =\frac{|A_{\mathrm{in}}(p)|^2}
        {1+2\gamma(p)|A_{\mathrm{in}}(p)|^2\log t},
    \end{aligned}
\]
where $A_{\mathrm{in}}=A_{\mathrm{red}}(1)$.
Thus, for an oscillator with initial amplitude of order
$\varepsilon$, the time required for its energy to decrease
by half is of order $\varepsilon^{-2}$, and its energy
decays like $t^{-1}$ as $t\to\infty$
\cite{manton_merabet,barashenkov_oxtoby}.
For further results on the nonlinear damping of discrete
modes, we refer to \cite{sigal,sw,leger_pusateri,cdkp}.

For the planar kink, however, the reduced equation predicts
that an internal wave with initial amplitude of order
$\varepsilon$ at a fixed tangential frequency loses half
of its energy at that frequency only on the time scale
$\log t\sim\varepsilon^{-2}$.  
Combining the reduced damping law with stationary phase,
we expect the internal Klein--Gordon wave arising from localized
data to decay at the rate
\begin{equation}\label{equ:intro_log_envelope}
    \frac{\varepsilon}{\sqrt t\,\sqrt{1+\varepsilon^2\log t}};
\end{equation}
see Appendix~\ref{app:profile}.
Although the improvement over the linear decay rate is only
logarithmic, it is sufficient to overcome the failure of
$L^4_{t,y}$ integrability in \eqref{equ:overview_free_divergence}.
Indeed,
\[
    \int_1^\infty
    \frac{\varepsilon^4}{t(1+\varepsilon^2\log t)^2}
    \ud t=\varepsilon^2.
\]
The reduced equation also predicts energy decay of order
$(\log t)^{-1}$ on bounded frequency intervals on which
the initial profile is nontrivial. We refer to
Appendix~\ref{app:profile} for a more precise description
of the reduced energy decay. The analysis also explains why the
Fermi golden rule leads to enhanced decay only in space
dimensions one and two. In dimensions three and higher,
the effective damping term is integrable in time and does
not improve the decay rate of the internal wave.

\subsection{Overview of the proof}\label{subsec:intro_overview}

Local well-posedness and conservation of the relative energy
give global existence for small odd perturbations.
To establish decay of the internal energy, we first derive
a global spacetime estimate for the internal wave and use it
to prove decay in $L^2_y$. We then show that the energy at
high tangential frequencies can be made arbitrarily small
uniformly at large times, thereby obtaining decay in the
energy norm.

We use the internal half Klein--Gordon wave 
$f=\frac{1}{2}(a-\ii\omega(D_y)^{-1}\pt a)$ and the transformed  half Klein--Gordon wave
$z=f-Q_2(f)$. Here $Q_2$ is the quadratic normal form from
Subsection~\ref{subsec:internal_nf}; it removes the pure internal
term $\alpha a^2$ and is small in the energy norm.

Our main
spacetime estimate is
\begin{equation}\label{equ:overview_main_square_bound}
 A_T:=\|a^2\|_{L^2_t(I;H^{\frac{1}{2}}_y)}
       +\|f^2\|_{L^2_t(I;H^{\frac{1}{2}}_y)}\lesssim\eps_0,
 \qquad I=[1,T],
\end{equation}
with a constant independent of $T$. In particular, it gives
$a,f\in L^4_{t,y}$, despite the failure of the corresponding free
estimate in \eqref{equ:overview_free_divergence}.

To identify the obstruction to a free estimate for the square,
consider a positive internal half Klein--Gordon wave, 
$w=e^{\ii t\omega(D_y)}g$, with $g\in\mathcal S(\bbR)$, and set
$b=w^2$. Then
\[
 b(t,y)=\frac{1}{2\pi}\iint_{\bbR^2}
 e^{\ii[(k+\ell)y+(\omega(k)+\omega(\ell))t]}
 \widehat g(k)\widehat g(\ell)\ud k\ud\ell.
\]
To see what an $L_t^2H_y^{\frac{1}{2}}$ estimate for $b$ would require,
we take the Fourier transform in both time and space. We pass
from the input frequencies $(k,\ell)$ to the output frequencies
\[
 q=k+\ell,\qquad h=\omega(k)+\omega(\ell),\qquad
 J(k,\ell):=\left|\det\frac{\partial(q,h)}{\partial(k,\ell)}\right|
          =|\omega'(k)-\omega'(\ell)|.
\]
On each of the regions $k>\ell$ and $k<\ell$, this change of
variables is one-to-one and allows us to write the product as a Fourier
integral in $(t,y)$. Its amplitude contains the factor $J^{-1}$.
If $b_\chi$ denotes the same quadratic integral with a smooth
symmetric cutoff $\chi(k,\ell)$ supported away from $k=\ell$,
Plancherel in $(t,y)$ and the change back to $(k,\ell)$ give
\begin{equation}\label{equ:overview_free_square_jacobian}
 \|b_\chi\|_{L_t^2(\bbR;H_y^{\frac{1}{2}})}^2
 \sim\iint_{\bbR^2}
 \frac{\langle k+\ell\rangle|\chi(k,\ell)|^2}{J(k,\ell)}
 |\widehat g(k)|^2|\widehat g(\ell)|^2\ud k\ud\ell.
\end{equation}
The inverse of the Jacobian appears in the demominator in the integral.
Since $\omega''>0$, the Jacobian vanishes precisely on the
frequency diagonal $k=\ell$, where the two waves have the same
group velocity. Near a fixed point $(p,p)$,
$J(k,\ell)\sim\omega''(p)|k-\ell|$, so the reciprocal weight is not locally
integrable at the diagonal. This explains the failure of the
free estimate in \eqref{equ:overview_free_divergence}.

We separate interactions near the frequency diagonal $k=\ell$ 
from those away from it. 
Step~1 estimates the near-diagonal part
through its coupling to radiation. Step~2 uses
\eqref{equ:overview_free_square_jacobian} for the off-diagonal
part and extends the resulting bound to forced waves. Step~3
closes these estimates together with the radiation bounds;
Steps~4--5  establish scattering and decay in the energy space.

\medskip\noindent\textbf{Step 1.} \emph{Control of near-diagonal interactions by radiation.}
To locate these interactions in the radiation spectrum, recall
the dispersion relation $\tau^2=2+\xi^2+q^2$, where $\xi$ is
the normal spectral frequency. A product with spacetime
frequencies $(h,q)$ therefore corresponds to the normal
spectral energy $h^2-q^2$, as in the calculation leading to \eqref{equ:overview_shell}.
For two positive internal waves,
\[
 h^2-q^2-6
 =\frac{2\mu^2(k-\ell)^2}
 {\omega(k)\omega(\ell)+k\ell+\mu^2},
 \qquad \mu^2=\frac{3}{2}.
\]
In particular, $k=\ell$ gives $h^2-q^2=6$, independently
of the common input frequency, as in \eqref{equ:overview_shell}.
A sufficiently narrow fixed band about this normal energy
selects pairs with $|k-\ell|\lesssim\delta\langle q\rangle$,
where $\delta>0$ is fixed and small. Using a smooth cutoff to
this band, we decompose the square of the transformed half Klein--Gordon  wave as
\[
 z^2=b_d(z)+b_o(z).
\]
Here $b_d$ contains the near-diagonal pairs, and the complementary
term $b_o$ is supported where
$|k-\ell|\gtrsim\delta\langle k+\ell\rangle$; see
\eqref{equ:internal_filter}--\eqref{equ:internal_bo}.
All constants below may depend on this fixed cutoff, but are
independent of $I=[1,T]$.

To estimate $b_d(z)$, we first describe what can be recovered
from the radiation produced by a general scalar source $b(t,y)$.
Let $B=(L-\py^2)^{\frac{1}{2}}$ on $\Ran\Pc$, and let $v_b$ solve
$(\pt^2+B^2)v_b=G(x)b(t,y)$ with zero data at $t=1$.
Its final profile satisfies
\[
 e^{-\ii TB}(\pt v_b+\ii Bv_b)(T)
       =\int_Ie^{-\ii tB}G(x)b(t,y)\ud t.
\]
In the distorted Fourier variable $\xi>0$ associated with $L$
and the tangential Fourier variable $q$, the component near
$\xi=2$ is
\[
 (\calO_Ib)(\xi,q)
 :=\chi_0(\xi)\widetilde G(\xi)
   \int_Ie^{-\ii t\Omega(\xi,q)}\widehat b(t,q)\ud t,
 \qquad \Omega(\xi,q)=\sqrt{2+\xi^2+q^2}.
\]
Here $\widehat b$ denotes the Fourier transform in $y$, and
$\chi_0$ is supported near $\xi=2$ and equals one on a smaller
neighborhood. The Fermi golden rule condition
$\widetilde G(2)\ne0$ ensures that $|\widetilde G|$ is bounded
below on this normal band. For fixed $q$, the change of variables
$\tau=\Omega(\xi,q)$ gives
\[
 \frac{\ud\xi}{\ud\tau}=\frac{\tau}{\xi}
       \sim\langle q\rangle\qquad(\xi\text{ near }2).
\]
Consequently, for a sufficiently small fixed $c>0$,
\begin{equation}\label{equ:intro_measure_smoothing}
 \begin{aligned}
 &\iint_{\substack{\tau>0\\|\tau^2-q^2-6|<c}}
   \langle q\rangle
   |\mathcal F_{t,y}(\mathbf1_Ib)(\tau,q)|^2\ud\tau\ud q
\lesssim\|\calO_Ib\|_{L^2_{\xi,q}}^2
       \lesssim\|b\|_{L_t^2(I;H_y^{\frac{1}{2}})}^2.
 \end{aligned}
\end{equation}
The first inequality uses the lower bound for $|\widetilde G|$;
the second follows from the same change of variables and Plancherel.
The factor $\langle q\rangle$ supplies exactly the squared
$H_y^{\frac{1}{2}}$ weight. This estimate measures the source through
the normal frequencies of the radiation, rather than through
the singular change of internal input frequencies.

For a free half-wave on the whole time axis, a smooth restriction
to the positive band in \eqref{equ:intro_measure_smoothing}
retains $b_d(w)$ from $(w+\bar w)^2$: the mixed-sign products
satisfy $|\tau|\le|q|$, and the product of two negative half Klein--Gordon waves
has negative temporal frequency. For the nonlinear half-wave
$z$ on $I$, the comparison also produces forcing and endpoint
terms. With
\[
 F_z=(\pt-\ii\omega(D_y))z,\qquad
 M=\sup_{t\in I}\|z(t)\|_{H_y^1}\lesssim\eps_0,
\]
Lemma~\ref{lem:internal_observability} gives
\[
 \|b_d(z)\|_{L_t^2(I;H_y^{\frac{1}{2}})}
 \lesssim\|\calO_I[(z+\bar z)^2]\|_{L^2_{\xi,q}}
            +M^2+M\|F_z\|_{L_t^2(I;H_y^1)}.
\]
The term $M^2$ accounts for the endpoints of $I$, and the last
term measures the departure from free evolution. This forcing
contribution contains the small factor $M\lesssim\eps_0$;
the remaining norm is estimated in \eqref{equ:internal_Fz}.

We finally use the coupled equation to bound the observation.
Since $a=f+\bar f$ and $z=f-Q_2(f)$, the reconstruction estimate
\eqref{equ:internal_reconstruction} and the upper bound in
\eqref{equ:intro_measure_smoothing} allow us to replace
$(z+\bar z)^2$ by $a^2$, with an error bounded by
$C\eps_0\|f\|_{L^4_{t,y}(I\times\bbR)}^2$.
Writing $\calT=\Pc(-3Hu^2-u^3)$ for the full radiation source,
we obtain
\begin{equation}\label{equ:intro_reverse_radiation}
 \begin{aligned}
 \int_Ie^{-\ii tB}Ga^2\ud t
 &=\bigl[e^{-\ii tB}(\pt v+\ii Bv)\bigr]_{t=1}^{t=T}\quad-\int_Ie^{-\ii tB}(\calT-Ga^2)\ud t.
 \end{aligned}
\end{equation}
After restriction to the fixed normal band, the left-hand side
has norm $\|\calO_I(a^2)\|_{L^2_{\xi,q}}$.
Conservation of relative energy bounds the endpoint term by
$C\eps_0$. Step~3 estimates the remaining radiation sources.

\medskip\noindent\textbf{Step 2.} \emph{The forced bilinear estimate away from the diagonal.}
On the support of $b_o$, the separation
$|k-\ell|\gtrsim\delta\langle k+\ell\rangle$ allows us to
bound the weight in \eqref{equ:overview_free_square_jacobian} by
the energy weights of the inputs:
\[
 \frac{\langle k+\ell\rangle}{J(k,\ell)}
 \lesssim\omega(k)^2\omega(\ell)^2.
\]
The Jacobian can still be small at high frequencies, but this
inequality accounts for the loss using one derivative on each
input. Substituting it into
\eqref{equ:overview_free_square_jacobian} gives
\[
 \|b_o(e^{\ii t\omega(D_y)}g)\|_{L_t^2(\bbR;H_y^{\frac{1}{2}})}^2
 \lesssim\iint\omega(k)^2\omega(\ell)^2
       |\widehat g(k)|^2|\widehat g(\ell)|^2\ud k\ud\ell
 \lesssim\|g\|_{H_y^1}^4.
\]
For general $g\in H_y^1$, the estimate follows by density.

The equation for $z$ takes the form
\[
    (\pt-\ii\omega(D_y))z=\omega(D_y)^{-1}N_z+H_z;
\]
see \eqref{equ:internal_z_forcing}.
Applying the free bilinear estimate via Duhamel's formula
would lead to the norm $\|N_z\|_{L^1_tL^2_y}$.
This is not suitable for the cubic term, since the
$L^4_{t,y}$ bound we seek for $a$  does not give a bound for $\|a^3\|_{L^1_tL^2_y}$
uniformly in $I$.

We instead write $\|b_o(z)\|_{L^2_t(I;H^{\frac{1}{2}}_y)}^2$
in Fourier variables and integrate by parts in time.
When the time derivative acts on a profile, one of the
four factors is replaced by the forcing.
For the terms involving $N_z$, we use
\eqref{equ:internal_offdiag_force} to estimate $N_z$
in $L^{\frac{4}{3}}_y$, one factor of $z$ in $L^4_y$,
and the other two in $H^1_y$.
The boundary terms and the terms involving $H_z$
are estimated using $H^1_y$ norms.
In this way, Proposition~\ref{prop:internal_offdiag} gives
\[
    \begin{aligned}
    \|b_o(z)\|_{L^2_t(I;H^{\frac{1}{2}}_y)}^2
    &\lesssim M^4
    +M^2\int_I\|N_z(t)\|_{L^{\frac{4}{3}}_y}
               \|z(t)\|_{L^4_y}\ud t+M^3\|H_z\|_{L^1_t(I;H^1_y)}.
    \end{aligned}
\]
By \eqref{equ:internal_Hz}--\eqref{equ:internal_Nz}
and \eqref{equ:internal_L4_comparison}, the second term
on the right is bounded by
\[
    CM^2\left(
        \|f\|_{L^4_{t,y}}^4
        +\|f\|_{L^4_{t,y}}^2
         \|\rho v\|_{L^2_t(I;L^2_xH^{\frac{1}{2}}_y)}
    \right),
\]
where the spacetime norms are taken over $I\times\bbR$.
Since $M\lesssim\eps_0$, these terms can be controlled
in terms of the square norms and the radiation norms.

It remains to pass from $z$ to $f$ and $a$.
By \eqref{equ:internal_reconstruction},
\[
    \begin{aligned}
    \|f^2-z^2\|_{L^2_t(I;H^{\frac{1}{2}}_y)}
    &\leq C\eps_0\|f\|_{L^4_{t,y}}^2\leq C\eps_0\|f^2\|_{L^2_t(I;H^{\frac{1}{2}}_y)}.
    \end{aligned}
\]
For sufficiently small $\eps_0$, the triangle inequality
then gives
\[
    \|f^2\|_{L^2_t(I;H^{\frac{1}{2}}_y)}
    \leq 2\|z^2\|_{L^2_t(I;H^{\frac{1}{2}}_y)}.
\]
Since $a=f+\bar f$, 
the same estimate, up to a constant, holds for $a^2$.
Combining the near- and off-diagonal estimates proves
Proposition~\ref{prop:internal_square}.
We close the coupled estimates for the internal wave
and the radiation in the next step.

\medskip
\noindent\textbf{Step 3.} \emph{Radiation estimates and closure of the coupled bounds.}
We next estimate the radiation in terms of $A_T$ and bound the
remaining source in \eqref{equ:intro_reverse_radiation}. Two
quadratic terms require different arguments. The source $Ga^2$
is localized in $x$, and the square estimate supplies exactly the
norm required by dual and retarded local smoothing. With
$\rho(x)=\langle x\rangle^{-4}$  and
$J_y=(1-\py^2)^{\frac{1}{2}}$,
\[
 \|\rho^{-1}J_y^{\frac{1}{2}}(Ga^2)\|_{L^2_{t,x,y}}
 =\|\rho^{-1}G\|_{L_x^2}\|a^2\|_{L^2_tH_y^{\frac{1}{2}}}
 \lesssim A_T.
\]
Since the threshold resonance is even, it is absent
from the odd sector, and the smoothing estimates
remain valid uniformly up to the normal spectral
threshold $2$; see
Lemmas~\ref{lem:prelim_homogeneous}
and~\ref{lem:prelim_retarded}.

The other quadratic term is $-3\Pc(Hv^2)$. Since $H$ does not
decay as $|x|\to\infty$, it cannot be treated as a localized
source. We remove it by a quadratic normal form in the radiation
equation. To state the estimates, let
$\Lambda=(2-\Delta)^{\frac{1}{2}}$ and let $W$ be the unitary
intertwining map (wave operator) from the free odd subspace to the odd continuous
spectral subspace, so that $BW=W\Lambda$. With
$U=(U_+,U_-)$, the radiation half Klein--Gordon waves and their corrections are
\[
 U_\sigma=\frac{1}{2}W^*(v-\ii\sigma B^{-1}\pt v),\qquad
 U_\sigma^\nf=U_\sigma+\calB_\sigma(U,U),
 \qquad \sigma\in\{\pm1\}.
\]
The bilinear estimates of Section~\ref{sec:radiation} give
$\|\calB(U,U)\|_{H^1_{x,y}}\lesssim\|U\|_{H^1_{x,y}}^2$.
Their proof uses a dyadic decomposition in the input frequencies
and in the angle between their  directions.

The remaining quadratic terms arise from commutators
with the spatial coefficients $b(x)$ of the normal form:
\[
 [2-\Delta,b(x)]w=-2b'(x)\px w-b''(x)w.
\]
Since $b'$ and $b''$ decay exponentially, local smoothing gives
the commutator estimate \eqref{equ:radiation_Q_Y}. For the cubic and
quartic terms, we also use the $L^4_tW^{\frac{1}{2},4}_{x,y}$ Strichartz norm,
as in Subsection~\ref{subsec:radiation_sources}.

Let $Z_T=\|U\|_{\calZ(I)}$, where \eqref{equ:bootstrap_Z}
combines the energy, Strichartz, and local smoothing norms just
described. Besides controlling $Z_T$, the radiation normal form
estimates the contribution of $Hv^2$ to the observation in Step~1:
\[
 \begin{aligned}
 \Gamma_T
 &:=\left\|\chi_0(D_x)\int_Ie^{-\ii t\Lambda}
          W^*\Pc(Hv^2)\ud t\right\|_{L^2_{x,y}}\lesssim Z_T^2+A_TZ_T+Z_T^3.
 \end{aligned}
\]
Here $\chi_0$ is extended evenly to negative normal frequencies.
The bound follows by writing the quadratic source as the time
derivative of the normal form plus its controlled remainders:
the boundary terms are quadratic in the energy norm, and the
remainders are bounded by the source estimates above. This is
\eqref{equ:bootstrap_GammaT_bound}.

We can now combine the two components. The forward radiation
estimate contains a term linear in $A_T$, coming from $Ga^2$.
In the internal estimate, however, the radiation endpoints have
already been bounded by $C\eps_0$ in Step~1. Thus no term linear
in $Z_T$ without a small factor appears in that estimate.
Propositions~\ref{prop:internal_square} and~\ref{prop:radiation}
give, for $A_T+Z_T\le1$,
\begin{equation}\label{equ:overview_coupled}
 \begin{aligned}
 A_T&\le C(\eps_0+\eps_0Z_T+Z_T^2+A_TZ_T+Z_T^3),\\
 Z_T&\le C(\eps_0+A_T+\eps_0Z_T+Z_T^2+A_TZ_T+Z_T^3).
 \end{aligned}
\end{equation}
For $Z_T$ sufficiently small, we absorb $CA_TZ_T$ in the first
inequality and substitute the resulting bound into the second.
With $X(T)=A_T+Z_T$, this yields
\[
 X(T)\le C_1\bigl(\eps_0+X(T)^2\bigr)
 \qquad\text{whenever }X(T)\le\delta_*,
\]
where $C_1$ and $\delta_*\in(0,1]$ are fixed independently of $T$ and
$\eps_0$. Choose $M\ge4C_1$ large enough that
$X(1)\le \frac{M\eps_0}{2}$, and then choose $\eps_0$ so small that
$M\eps_0\le\delta_*$ and $C_1M\eps_0\le\frac{1}{4}$.
The assumption $X(T)\le M\eps_0$ then improves to
$X(T)\le \frac{M\eps_0}{2}$. Continuity, together with the global energy
bound, proves the uniform spacetime estimates of
Proposition~\ref{prop:global_spacetime}.

\medskip\noindent\textbf{Step 4.} \emph{Radiation scattering and internal decay in $L_y^2$.}
The global bounds have two consequences: the radiation scatters
in the energy space, and the internal half Klein--Gordon wave tends to zero in
$L_y^2$. The second conclusion still leaves the derivative part
of the internal energy to be treated in Step~5.

For the radiation, write the transformed equation in the form
$(\pt-\ii\sigma\Lambda)U_\sigma^\nf
=\Lambda^{-1}(F_{\sigma,1}+F_{\sigma,2}+F_{\sigma,3})$.
The source estimates of Step~3 give finite norms
\[
 \|F_{\sigma,1}\|_{L^1_tL^2_{x,y}},\qquad
 \|\rho^{-1}J_y^{\frac{1}{2}}F_{\sigma,2}\|_{L^2_{t,x,y}},\qquad
 \|J^{\frac{1}{2}}F_{\sigma,3}\|_{L^{\frac{4}{3}}_{t,x,y}},
 \qquad J=(1-\Delta)^{\frac{1}{2}}.
\]
Each norm restricted to $[T,\infty)$ tends to zero. Duhamel's
formula and the dual linear estimates therefore make
$e^{-\ii\sigma t\Lambda}U_\sigma^\nf(t)$ Cauchy in $H^1_{x,y}$.
Let $U_{\sigma,+}$ denote the limit and set
$\ell_\sigma(t)=e^{\ii\sigma t\Lambda}U_{\sigma,+}$.
These are the free half Klein--Gordon waves determined by the limiting radiation
profiles.

To recover scattering for $U$, we must also remove the quadratic
correction. The free Strichartz estimate and uniform continuity
give $\|\ell(t)\|_{W^{\frac{1}{2},4}_{x,y}}\to0$, where
$\ell=(\ell_+,\ell_-)$. Hence the balanced normal form estimate
implies
\[
 \|\calB(\ell(t),\ell(t))\|_{H^1_{x,y}}
 \lesssim\|\ell(t)\|_{W^{\frac{1}{2},4}_{x,y}}^2\longrightarrow0.
\]
The remaining difference
$\calB(U,U)-\calB(\ell,\ell)$ is bounded in $H^1$ by
$C\eps_0\|U-\ell\|_{H^1}$ and can be absorbed. Thus $U-\ell\to0$
in $H^1$, which gives energy scattering of $v$ to
$v_+=W(\ell_++\ell_-)$; see
Proposition~\ref{prop:asymptotic_scattering}.

For the internal wave, we first prove that its $L_y^2$ norm has
a limit. Pairing the equation from Step~2 with $z$ gives
\[
 \left|\frac{\ud}{\ud t}\|z(t)\|_{L_y^2}^2\right|
 \lesssim\|N_z(t)\|_{L_y^{\frac{4}{3}}}\|z(t)\|_{L_y^4}
       +\|z(t)\|_{L_y^2}\|H_z(t)\|_{L_y^2}.
\]
The right-hand side is integrable by the global spacetime bounds. The uniform bounds for $f$ in $H_y^1$ and for $\pt f$
in $L_y^2$ make $\|f(t)\|_{L_y^4}^4$ uniformly continuous.
Since its time integral is finite, $\|f(t)\|_{L_y^4}\to0$.
The estimate $\|f-z\|_{L_y^2}\lesssim\|f\|_{L_y^4}^2$ then
shows that $\|f(t)\|_{L_y^2}$ has the same limit as
$\|z(t)\|_{L_y^2}$.

Finite propagation speed forces this limit to vanish. For arbitrary
finite-energy data, the exterior-cone estimate and the exponential
decay of the kernel of $\omega(D_y)^{-1}$ give
\[
 \lim_{R\to\infty}\sup_{t\ge1}
 \|\mathbf1_{|y|>R+t-1}f(t)\|_{L_y^2}=0;
\]
see Proposition~\ref{prop:asymptotic_mass}. If the limiting
$L_y^2$ norm were positive, some fixed $R$ would therefore satisfy
$\int_{|y|\le R+t-1}|f(t,y)|^2\ud y\ge c>0$ for all large $t$.
H\"older's inequality would imply
\[
 \|f(t)\|_{L_y^4}^4
 \ge\frac{1}{2(R+t-1)}
       \left(\int_{|y|\le R+t-1}|f(t,y)|^2\ud y\right)^2
 \gtrsim\frac{1}{R+t}.
\]
This contradicts $f\in L^4_{t,y}$. Consequently,
$\|f(t)\|_{L_y^2}+\|z(t)\|_{L_y^2}\to0$.

\medskip\noindent\textbf{Step 5.}
\emph{Decay of the full internal-mode energy.}
Step~4 establishes $\|z(t)\|_{L_y^2}\to0$, but this
does not yet imply decay in the energy space, since energy
could accumulate at increasingly high tangential frequencies.
To exclude this possibility, we show that the high-frequency
energy has uniformly small variation at late times.

For $K\ge2\mu$, define
\[
 w_K(p)=\frac{p^2}{K^2+p^2},
 \qquad
 E_K^z(t)=2\int_\bbR w_K(p)\omega(p)^2
                    |\widehat z(t,p)|^2\ud p.
\]
The weight $w_K$ suppresses frequencies much smaller than
$K$ while remaining comparable to one above $K$.
Since $z(T)\in H_y^1$, dominated convergence gives
$E_K^z(T)\to0$ as $K\to\infty$ for every fixed $T$.
The main point is to propagate this smallness to all later
times, uniformly in the frequency scale $K$. We prove
\begin{equation}\label{equ:intro_high_frequency_variation}
 \mathcal V(T):=
 \sup_{K\ge2\mu}\int_T^\infty
             |(E_K^z)'(t)|\ud t
 \longrightarrow0
 \qquad(T\to\infty).
\end{equation}
To establish this estimate, we differentiate $E_K^z$
using the equation for the transformed half Klein--Gordon wave $z$.
The resulting energy identity contains quadratic expressions
in $z$ paired with $a^2$ or $\langle G,v\rangle_x$,
as well as terms involving the integrable remainder $R_z$.
Unlike the estimate for $z^2$ in Steps~1--2, these
quadratic expressions contain different Fourier multipliers
acting on the two factors. We therefore need bilinear
estimates that remain uniform under such multipliers.

The required extension is developed in
Section~\ref{sec:filtered}. In particular,
Proposition~\ref{prop:besov} gives
\[
 \|z\|_{L_t^4B^{\frac{1}{4}}_{4,4}}^2\lesssim\eps_0,
\]
which provides a quarter derivative on each factor.
The algebraic identity \eqref{eq:rational} allows us to
express the frequency weights arising from the energy
identity in terms of products with uniformly bounded
Fourier multipliers. Proposition~\ref{prop:current}
and Lemma~\ref{lem:Qspace} then control the resulting
quadratic expressions in $L_t^2H_y^{-\frac{1}{2}}$,
independently of $K$. Pairing them with the source
terms in $L_t^2H_y^{\frac{1}{2}}$, we obtain
\[
\begin{aligned}
 \mathcal V(T)\lesssim{}&
 \eps_0\Bigl(
   \|a^2\|_{L_t^2([T,\infty);H_y^{\frac{1}{2}})}
   +\|\langle G,v\rangle_x\|_{L_t^2([T,\infty);H_y^{\frac{1}{2}})}
       \Bigr)+\|z\|_{L_t^\infty H_y^1}
   \|R_z\|_{L_t^1([T,\infty);H_y^1)}.
\end{aligned}
\]
The first two norms tend to zero as $T\to\infty$
by the global square estimate and local smoothing,
respectively. The last tends to zero by
Lemma~\ref{lem:zequation}, since $R_z$ is integrable
in $H_y^1$. This proves
\eqref{equ:intro_high_frequency_variation};
see Proposition~\ref{prop:energy_uniform_tails}.

We now combine this estimate with the $L_y^2$ decay
from Step~4. Set
\[
 \pi_K(p)=1-w_K(p)=\frac{K^2}{K^2+p^2}.
\]
Since $\omega(p)^2\pi_K(p)\le K^2$, for every $t\ge T$
we have
\[
\begin{aligned}
 2\|\omega(D_y)z(t)\|_{L_y^2}^2
 &=E_K^z(t)
   +2\int_\bbR\omega(p)^2\pi_K(p)
                   |\widehat z(t,p)|^2\ud p\\
 &\le E_K^z(T)+\mathcal V(T)
                   +2K^2\|z(t)\|_{L_y^2}^2.
\end{aligned}
\]
Given $\eta>0$, we first choose $T$ sufficiently large
that $\mathcal V(T)\le\eta$. For this fixed $T$,
we then choose $K$ sufficiently large that
$E_K^z(T)\le\eta$. Finally, by Step~4, we take
$t$ sufficiently large that
$2K^2\|z(t)\|_{L_y^2}^2\le\eta$.
It follows that
\[
 \lim_{t\to\infty}\|z(t)\|_{H_y^1}=0.
\]

To return to the original internal-mode amplitude,
recall that $f=z+Q_2(f)$. The quadratic normal-form
estimate and the uniform small-energy bound give
\[
 \|Q_2(f(t))\|_{H_y^1}
 \lesssim\eps_0\|f(t)\|_{H_y^1}.
\]
Choosing $\eps_0$ sufficiently small, we absorb
this term and obtain $\|f(t)\|_{H_y^1}\to0$.
Finally, the definition of the internal half Klein--Gordon wave yields
the exact identity
\[
 E_a(t)
 =\frac{1}{2}\left(
     \|\omega(D_y)a(t)\|_{L_y^2}^2
     +\|\pt a(t)\|_{L_y^2}^2\right)
 =2\|\omega(D_y)f(t)\|_{L_y^2}^2
 \longrightarrow0.
\]
Together with the radiation scattering established
in Step~4, this completes the proof of asymptotic
stability in the energy space.

\subsection{Related work}\label{subsec:intro_references}

\smallskip

The study of the asymptotic stability of solitons is a rich and vast subject that we
do not attempt to comprehensively review here. 
For further references and background on
asymptotic stability, we refer to the surveys
\cite{germain2024review,kowalczyk2017asymptotic,
martel2024asymptotic,tao2009solitons}
and the monograph by Tao~\cite{tao2006nonlinear}.

\noindent{\bf \emph{Asymptotic stability in the energy space.}}
Orbital stability of the one-dimensional $\phi^4$ kink was
established in~\cite{hpw}, and small shape oscillations were
studied in~\cite{segur_wobbling}. Kowalczyk, Martel, and
Mu\~noz~\cite{kmm} proved local asymptotic stability under small
odd perturbations in the energy space. Their virial argument
exploits the coupling to radiation at the resonant normal frequency $\xi=2$  to
establish quartic time integrability and decay of the internal
oscillation. Snelson~\cite{snelson} extended this result to small,
even, localized perturbations of the propagation speed.
Kowalczyk and Martel~\cite{km} developed a criterion for
asymptotic stability under odd energy perturbations in the
presence of a single internal mode, based on Darboux
transformations, a repulsivity condition on the transformed
potential, and the Fermi golden rule. Their criterion applies
to the $\phi^4$ model and suitable perturbations thereof.
Cuccagna and Maeda~\cite{cuccagna_maeda} treated the case of
several internal modes under odd symmetry and suitable spectral,
repulsivity, and Fermi golden rule assumptions.

Related results for one-dimensional Klein--Gordon equations
with a potential were obtained in~\cite{cuccagna_maeda_scrobogna},
where the authors established decay of the discrete modes and
time-integrated local bounds on the radiation under analogous
assumptions. For small standing waves of the focusing--focusing
cubic--quintic Schr\"odinger equation, Martel~\cite{martel_cubic_quintic}
established local asymptotic stability under small even $H^1$
perturbations, including convergence of the frequency parameter.

Without imposing parity restrictions, Kowalczyk, Martel,
Mu\~noz, and Van Den Bosch~\cite{kmmvdb} established local
asymptotic stability of moving kinks in the energy space under
a repulsivity condition on the transformed linearized potential
that excludes internal modes. The case of a single internal
mode was treated by Chen, Li, and Yang~\cite{cly} under a
repulsivity condition on the twice-transformed potential and
a Fermi golden rule assumption. Their result
yields local energy convergence in a moving frame and
convergence of the velocity for general small energy
perturbations of a kink moving at any fixed subluminal velocity. In forthcoming work, Kowalczyk and Martel~\cite{kowalczyk-martel26}
consider the asymptotic stability of moving kinks with multiple
internal modes.

  \noindent{\bf \emph{Scattering and radiation asymptotics.}}
Kopylova and Komech established an asymptotic decomposition
into a kink and a free Klein--Gordon wave, allowing for an internal mode under odd
symmetry~\cite{kopylova_komech}, and treating moving kinks in
the absence of internal modes without parity
restrictions~\cite{kopylova_komech_moving}. These results require
small weighted energy data with additional $L^1$ Sobolev
regularity, spectral assumptions excluding threshold resonances,
and a Fermi golden rule assumption when an internal mode is
present. Moreover, the potential is assumed to be sufficiently
flat near its minima so that the low-order terms in the expansion
of the nonlinearity around the kink are spatially localized.
This assumption is not satisfied by the $\phi^4$ potential.

For the $\phi^4$ kink, Delort and Masmoudi~\cite{dm}
established dispersive estimates for smooth localized odd
perturbations of size $\varepsilon$ on the time interval
$|t|\leq\varepsilon^{-4+c}$, for fixed small $c>0$.
Germain and Pusateri~\cite{germain_pusateri} obtained global
dispersive bounds and modified scattering for the odd radiation
equation projected onto the continuous spectral subspace of
the linearized operator, thus discarding the coupling to the
internal mode. Chen, Diebou, Kairzhan, and
Pusateri~\cite{cdkp} studied this coupling for a Klein--Gordon
equation with a localized quadratic nonlinearity and a
nonlocalized quartic nonlinearity. Under suitable spectral
and Fermi golden rule assumptions, they derived the asymptotics
of the internal mode and proved scattering of the radiation
for small data in weighted Sobolev spaces.

For the sine-Gordon kink, the linearized operator has no
internal mode but exhibits an odd threshold resonance.
In this case, arbitrarily small perturbations in the energy
space can give rise to exact wobbling kinks.
Alejo, Mu\~noz, and Palacios~\cite{amp} established asymptotic
stability for a manifold of perturbations in the energy space
by means of B\"acklund transformations and virial estimates.
For localized perturbations, Chen, Liu, and Lu~\cite{cll}
derived soliton resolution by inverse scattering. 
L\"uhrmann and Schlag~\cite{ls} established modified asymptotics
for odd perturbations by exploiting a  cancellation
in the quadratic nonlinearity revealed by Darboux factorization.
Without parity restrictions, Koch and Yu~\cite{koch_yu}
established asymptotic stability of moving kinks for small
perturbations in weighted Sobolev spaces by means of a
B\"acklund transformation, and derived pointwise modified
asymptotics for small data. Chen and L\"uhrmann~\cite{cl} established decay
and modified asymptotics by combining a modulation analysis
with distorted Fourier transforms adapted to matrix linear operators.

\noindent{\bf \emph{Internal-mode damping and planar kinks.}}
The mechanism of energy transfer from discrete modes to
radiation through nonlinear resonances goes back to the
works of Sigal~\cite{sigal} and Soffer and Weinstein~\cite{sw}.
We also refer to L\'eger and Pusateri~\cite{leger_pusateri}
for a detailed study of the decay of an internal mode and
the asymptotics of the radiation term for a quadratic
Klein--Gordon equation in three space dimensions.
For the degree-one vortex of the self-dual abelian
Yang--Mills--Higgs model in two space dimensions,
L\"uhrmann, Palacios, Pusateri, Schlag, and
Shahshahani~\cite{lppss_vortex} established asymptotic stability,
with $O(t^{-\frac{1}{2}})$ decay of the internal-mode amplitude,
for small equivariant perturbations in weighted Sobolev spaces
satisfying the gauge constraint. We refer
to~\cite{lppss_spectral,lppss_linear} for the accompanying
spectral and Fermi golden rule analysis, as well as the
development of the distorted Fourier theory and linear
dispersive estimates.

A distinct feature of planar kinks is that the internal-mode
dynamics are no longer finite-dimensional.
For the $\phi^4$ kink in three space dimensions,
Cuccagna~\cite{cuccagna} established global existence and
pointwise decay for general perturbations supported initially
in a fixed ball and small in $H^{24}\times H^{23}$.
The equations governing the displacement of the kink and the
internal-mode amplitude form a coupled system of wave and
Klein--Gordon equations in two tangential variables.
The proof combines the vector field method~\cite{klainerman}
in the tangential variables with quadratic normal
forms~\cite{shatah} and dispersive estimates in the normal
variable.

In our setting the internal-mode amplitude evolves according
to a Klein--Gordon equation in only one tangential variable.
A central issue in establishing asymptotic stability in the
global energy topology is that local decay of the internal-mode
amplitude does not imply decay of its total energy along the
kink. In Theorem~\ref{thm:main} we establish the latter and
prove scattering in the energy space to a solution of the
linearized equation lying in the continuous spectral subspace
of the normal operator. Our result requires neither additional
spatial localization of the initial perturbations nor any
assumption on the relative sizes of their internal-mode and
radiation components beyond smallness in the odd energy space.

\subsection{Notation and conventions}\label{subsec:intro_notation}

We write $\langle s\rangle=(1+|s|^2)^{\frac{1}{2}}$ and use $\lesssim$ and
$\sim$ for inequalities up to an absolute  constant.  In a smallness condition
$X\ll Y$, the ratio $\frac{X}{Y}$ is sufficiently small.

We set $D_x=-\ii\px$, $D_y=-\ii\py$, $D=-\ii\nabla_{x,y}$ and
$\Delta=\px^2+\py^2$. The multipliers used throughout are
\[
 \begin{gathered}
 J_x=\jDx,\qquad J_y=\jDy,\qquad
 J=\jap{D},\\
 \Lambda=\lambda(D),\qquad \lambda(\zeta)=(2+|\zeta|^2)^{\frac{1}{2}},\qquad
 \omega(D_y)=(\mu^2-\py^2)^{\frac{1}{2}}.
 \end{gathered}
\]
Here $\zeta=(\xi,p)$ and $\omega(p)=(\mu^2+p^2)^{\frac{1}{2}}$. The Fourier
transform is unitary, with the negative sign in the exponential. Our
convention for a bilinear multiplier in dimension $d=1,2$ is
\begin{equation}\label{equ:prelim_bilinear_convention}
 \widehat{T_b(g,h)}(\zeta)=(2\pi)^{-\frac{d}{2}}\int_{\bbR^d}
     b(\zeta-\eta,\eta)\,\widehat g(\zeta-\eta)\,\widehat h(\eta)\ud\eta ,
\end{equation}
so that $T_1(g,h)=gh$. Dyadic scales are inhomogeneous, with
$N=2^j$, $j\ge0$, and the block $N=1$ contains the low frequencies.

 We use the Bessel potential norm
$\|w\|_{W^{s,p}_{x,y}}=\|J^s w\|_{L^p_{x,y}}$ and, in one variable,
$\|g\|_{H^s_y}=\|J_y^s g\|_{L^2_y}$.  We write $B^s_{p,q}(\bbR_y)$ for
the inhomogeneous tangential Besov space. On a fixed time interval
$I$ we write $L^q_t X$ for $L^q_t(I;X)$. When the exponents agree,
we write $L^p_{t,y}$ or $L^p_{t,x,y}$. In the introduction the time
interval is $[1,\infty)$ unless otherwise specified.

For a pair $U=(U_+,U_-)$ we set
$\|U\|_X=\|U_+\|_X+\|U_-\|_X$, with the sum outside any mixed
norm. Scalar multipliers and weights act componentwise. We use the
complex inner product $\jap{f,g}=\int\overline f g$, with the
integration restricted to $x$ in $\jap{f,g}_x$. For $w\in H^1_x$,
$\jap{w,Lw}_x$ denotes the quadratic form
$\|\px w\|_{L^2_x}^2+\int_\bbR(3H^2-1)|w|^2\ud x$.

\subsection{Organization of the paper}\label{subsec:intro_organization}

Section~\ref{sec:prelim} gives the spectral decomposition, energy
theory, and linear estimates. Section~\ref{sec:bootstrap} deduces
global spacetime bounds from the internal Klein--Gordon wave and radiation
estimates proved in Sections~\ref{sec:internal}
and~\ref{sec:radiation}, respectively. In Section~\ref{sec:asymptotic}
we prove scattering for the radiation and $L^2_y$ decay of the internal
amplitude. Section~\ref{sec:filtered} supplies the product estimates
needed in Section~\ref{sec:energy_decay} to control the high-frequency
energy uniformly on late time intervals. Section~\ref{sec:completion}
then proves Theorem~\ref{thm:main} and the energy balance. Appendix~\ref{app:profile}
computes the formal damping law for a localized internal wave.

\textbf{AI statement:} We used ChatGPT (6.0 Astra and 6.1 Sol) to assist with
mathematical computations and refine the exposition.
All mathematical content has been reviewed by the authors.
\section{Preliminaries} \label{sec:prelim}

We begin with the spectral analysis of $L$ on odd functions.
The Darboux factorization reduces the continuous part of $L$
to the free operator $-\px^2+2$. We use this representation
to compute the Fermi golden rule coefficient explicitly and
to establish Strichartz and local smoothing estimates for
the radiation. In the proof of the inhomogeneous smoothing
estimate, we use the Dirichlet resolvent on the half-line
to obtain weighted resolvent bounds uniform in the
tangential frequency, including at the normal spectral
threshold. Here it is important that the threshold
resonance is even and hence absent from the odd sector.

\subsection{Spectral theory on odd functions} \label{subsec:prelim_spectral}

Recall that the normalized internal eigenfunction introduced in
Subsection~\ref{subsec:intro_internal_mode} is given by
\begin{equation} \label{equ:intro_Y}
    \begin{gathered}
        Y(x) = c_Y \sech\Bigl( \frac{x}{\sqrt2} \Bigr) \tanh\Bigl( \frac{x}{\sqrt2} \Bigr), \qquad c_Y := \Bigl( \frac{3}{2\sqrt2} \Bigr)^{\frac{1}{2}},  \\
        LY = \mu^2 Y, \qquad \|Y\|_{L^2_x} = 1.
    \end{gathered}
\end{equation}

In order to conjugate the continuous part of \eqref{equ:intro_u} on odd
functions to the free operator $-\px^2+2$, we introduce the first-order
operators
\begin{equation} \label{equ:prelim_A1A2}
    A_1 := \px + \frac{1}{\sqrt2} H, \qquad A_2 := \px + \sqrt2 H,
\end{equation}
and the operators
\begin{equation} \label{equ:prelim_W}
    D_2 := A_1 A_2, \qquad W := D_2^* \Bigl[ \bigl( -\px^2 + \frac{1}{2} \bigr) \bigl( -\px^2 + 2 \bigr) \Bigr]^{-\frac{1}{2}}.
\end{equation}
The operator $L$ from \eqref{equ:intro_u} has domain $H^2(\bbR_x)$ and form domain
$H^1(\bbR_x)$, and both $A_1$ and $A_2$ have domain
$H^1(\bbR_x)$. The iterated Darboux transformation $D_2$
intertwines $L$ with the free operator $-\px^2+2$.
Its normalized adjoint $W$ provides a unitary equivalence
between the continuous spectral subspace of $L$ in the odd
sector and the free odd space. For related factorizations
in the study of one-dimensional kinks and solitons, see
\cite{ls} and
\cite{ls_cubic}.

\begin{lemma} \label{lem:prelim_spectral}
    The following statements hold.
    \begin{enumerate}[leftmargin=1.8em,label=(\roman*)]
        \item The first-order operators satisfy
        \begin{equation} \label{equ:prelim_factorization}
            A_2^* A_2 = L, \qquad A_2 A_2^* = A_1^* A_1 + \frac{3}{2}, \qquad A_1 A_1^* = -\px^2 + \frac{1}{2}.
        \end{equation}
        \item On odd functions $L \geq \frac{3}{2}$, and every odd $g \in H^1_x$ satisfies
        \begin{equation} \label{equ:prelim_coercivity}
            \|g'\|_{L^2_x}^2 \leq \jap{g, Lg} + \|g\|_{L^2_x}^2 \leq \frac{5}{3} \jap{g, Lg}.
        \end{equation}
        \item The function $Y$ in \eqref{equ:intro_Y} satisfies $LY = \frac{3}{2} Y$ and $\|Y\|_{L^2_x} = 1$. The bounded even function
        \begin{equation} \label{equ:prelim_threshold_resonance}
            \psi_0(x) := 3 H(x)^2 - 1
        \end{equation}
        spans the bounded solutions of $(L-2)\psi=0$. In particular, there
        is no threshold resonance in the odd subspace.
        \item The operator $W$ preserves parity. On odd functions it satisfies
        \begin{equation} \label{equ:prelim_W_properties}
            W^* W = I, \qquad W W^* = \Pc, \qquad L W = W \bigl( -\px^2 + 2 \bigr).
        \end{equation}
        Consequently, the restriction of $L$ to $\Ran\Pc \cap L^2_{\mathrm{odd}}(\bbR_x)$ is unitarily equivalent to the restriction of $-\px^2 + 2$ to $L^2_{\mathrm{odd}}(\bbR_x)$, and its spectrum is $[2,\infty)$. Acting in the normal variable on functions of $(x,y)$, we have $BW = W\Lambda$, where $B := (L - \py^2)^{\frac{1}{2}}|_{\Ran \Pc}$.
        \item The operator $W$ has the explicit form
        \begin{equation} \label{equ:prelim_W_expansion}
    \begin{gathered}
        W = \sum_{j=0}^2 c_j(x) M_j(D_x), \qquad
        (c_0, c_1, c_2) = \Bigl( \frac{3H^2-1}{2}, \, -\frac{3H}{\sqrt2}, \, 1 \Bigr),  \\
        M_j(\xi) = \frac{(\ii\xi)^j}{\sqrt{(\xi^2+\frac{1}{2})(\xi^2+2)}}.
    \end{gathered}
\end{equation}
        The coefficients $c_j$ are bounded and their derivatives of positive order are Schwartz functions. After removal of the constant part of $M_2$, the convolution kernels of the multipliers $M_j(D_x)$ belong to $L^1_x$ together with all polynomial moments.
    \end{enumerate}
\end{lemma}
\begin{proof}
    \noindent \emph{Proof of (i).}
    For a smooth real-valued function $w$ and every smooth $g$ we have the identities
    \begin{equation} \label{equ:prelim_riccati}
        (-\px + w)(\px + w) g = -g'' + (w^2 - w') g, \qquad (\px + w)(-\px + w) g = -g'' + (w^2 + w') g.
    \end{equation}
    For $w = \sqrt2 H$ we compute, using $H' = \frac{1}{\sqrt2}(1-H^2)$,
    \begin{equation*}
        w^2 - w' = 2H^2 - (1-H^2) = 3H^2 - 1 = 2 - 3\sech^2\Bigl( \frac{x}{\sqrt2} \Bigr), \qquad w^2 + w' = 1 + H^2,
    \end{equation*}
    while for $w = \frac{H}{\sqrt{2}}$ we compute
    \begin{equation*}
        w^2 - w' = \frac{1}{2} H^2 - \frac{1}{2}(1-H^2) = H^2 - \frac{1}{2}, \qquad w^2 + w' = \frac{1}{2}.
    \end{equation*}
    Inserting these expressions into \eqref{equ:prelim_riccati} yields the
    three identities in \eqref{equ:prelim_factorization}.

    \medskip
    \noindent \emph{Proof of (ii).}
    By (i) we have $A_2A_2^*=A_1^*A_1+\frac{3}{2}\geq\frac{3}{2}$. Since the polar
    decomposition identifies the restrictions of $A_2^*A_2$ and $A_2A_2^*$
    to the orthogonal complements of their respective kernels, the only
    possible spectrum of $L$ below $\frac{3}{2}$ lies on $\ker A_2$. Solving the
    first-order equation $A_2g=0$, we find
    \begin{equation*}
        \ker A_2
          =\operatorname{span}\left\{\exp\left(-\int_0^x\sqrt2 H(s)\ud s\right)\right\}
          =\operatorname{span}\{\sech^2\left(\frac{x}{\sqrt{2}}\right)\}.
    \end{equation*}
    Since the spanning function is even, the odd subspace is contained
    in $(\ker A_2)^\perp$, which proves the first assertion of (ii). In
    particular, we have
    $\|g\|_{L^2_x}^2\leq\frac{2}{3}\jap{g,Lg}_x$ for odd $g$.
    On the other hand, the quadratic form of $L$ satisfies
    \begin{equation*}
        \jap{g,Lg} = \|g'\|_{L^2_x}^2 + \int_\bbR \Bigl( 2 - 3\sech^2\Bigl( \frac{x}{\sqrt2} \Bigr) \Bigr)|g|^2 \ud x \geq \|g'\|_{L^2_x}^2 - \|g\|_{L^2_x}^2.
    \end{equation*}
    Combining the last two bounds yields \eqref{equ:prelim_coercivity}.

    \medskip
    \noindent \emph{Proof of (iii).}
    We set $s := \frac{x}{\sqrt{2}}$. A direct computation gives
    \begin{equation*}
        \px \bigl( \sech s \tanh s \bigr) = \frac{1}{\sqrt2} \sech s \bigl( 1 - 2\tanh^2 s \bigr), \qquad \sqrt2 H \sech s \tanh s = \sqrt2 \sech s \tanh^2 s,
    \end{equation*}
    so that
    \begin{equation} \label{equ:prelim_proof_A2Y}
        A_2 \bigl( \sech s \tanh s \bigr) = \frac{1}{\sqrt2}\sech s, \qquad A_1 \sech s = -\frac{1}{\sqrt2}\sech s\tanh s + \frac{1}{\sqrt2}\tanh s \sech s = 0.
    \end{equation}
    Using (i) and \eqref{equ:prelim_proof_A2Y}, we find
    \begin{equation*}
        A_2 \Bigl( L - \frac{3}{2} \Bigr) Y = \Bigl( A_2 A_2^* - \frac{3}{2} \Bigr) A_2 Y = A_1^* A_1 A_2 Y = 0.
    \end{equation*}
    Thus $(L - \frac{3}{2}) Y$ belongs to $\ker A_2$, which consists of even functions. Since $(L-\frac{3}{2})Y$ is odd, we conclude that $LY = \frac{3}{2} Y$. For the normalization we use that the substitution $T = \tanh s$ gives, for integers $\alpha_1 \geq 1$ and $\beta_1 \geq 0$,
    \begin{equation} \label{equ:prelim_beta_integrals}
        \int_\bbR \sech^{\alpha_1} s \, \tanh^{2\beta_1} s \ud s = \int_{-1}^1 (1-T^2)^{\frac{\alpha_1}{2}-1} T^{2\beta_1} \ud T = \mathrm{B}\Bigl( \frac{\alpha_1}{2}, \beta_1 + \frac{1}{2} \Bigr),
    \end{equation}
    where $\mathrm B$ denotes the Beta function. In particular, $\int \sech^2 s\tanh^2 s \ud s = \mathrm B(1,\frac{3}{2}) = \frac{2}{3}$, and therefore
    \begin{equation*}
        \|Y\|_{L^2_x}^2 = \sqrt2 \, c_Y^2 \int_\bbR \sech^2 s \tanh^2 s \ud s = \sqrt2 \cdot \frac{3}{2\sqrt2} \cdot \frac{2}{3} = 1.
    \end{equation*}
    At the threshold, differentiation gives
    \begin{equation*}
        \psi_0' = 6 H H' = 3\sqrt2 \bigl( H - H^3 \bigr), \qquad \psi_0'' = 3\sqrt2 \bigl( 1 - 3H^2 \bigr) H' = 3 \bigl( 1 - 3H^2 \bigr) \bigl( 1 - H^2 \bigr),
    \end{equation*}
    and since $L - 2 = -\px^2 - 3(1-H^2)$, we obtain
    \begin{equation*}
        (L-2)\psi_0 = -3\bigl( 1-3H^2 \bigr)\bigl( 1-H^2 \bigr) - 3\bigl( 1-H^2 \bigr)\bigl( 3H^2-1 \bigr) = 0.
    \end{equation*}
    It remains to prove uniqueness among bounded threshold solutions.
    Let $g$ be any such solution. Then $g''=-3(1-H^2)g\in L^1_x$, so that
    $g'$ has a limit at $+\infty$, which is necessarily zero since $g$ is
    bounded. Consequently, the Wronskian $g\psi_0'-g'\psi_0$, which is
    constant, tends to zero at $+\infty$. Hence $g$ is a multiple of
    $\psi_0$, which is even and tends to $2$ at both ends.

    \medskip
    \noindent \emph{Proof of (iv).}
    Using (i) twice, we compute
    \begin{equation} \label{equ:prelim_proof_DDstar}
        D_2 D_2^* = A_1 \Bigl( A_1^*A_1 + \frac{3}{2} \Bigr) A_1^* = A_1A_1^* \Bigl( A_1A_1^* + \frac{3}{2} \Bigr) = \Bigl( -\px^2 + \frac{1}{2} \Bigr)\bigl( -\px^2 + 2 \bigr)
    \end{equation}
    and
    \begin{equation} \label{equ:prelim_proof_intertwining}
        D_2 L = A_1 \bigl( A_2 A_2^* \bigr) A_2 = A_1 \Bigl( A_1^*A_1 + \frac{3}{2} \Bigr) A_2 = \Bigl( A_1A_1^* + \frac{3}{2} \Bigr) A_1 A_2 = \bigl( -\px^2 + 2 \bigr) D_2.
    \end{equation}
    By \eqref{equ:prelim_proof_DDstar} the operator $D_2D_2^*$ is bounded from below by $1$. Hence $W = D_2^*(D_2D_2^*)^{-\frac{1}{2}}$ is bounded, and
    \begin{equation*}
        W^*W = (D_2D_2^*)^{-\frac{1}{2}} D_2D_2^* (D_2D_2^*)^{-\frac{1}{2}} = I, \qquad WW^* = D_2^* (D_2D_2^*)^{-1} D_2.
    \end{equation*}
    The latter operator is the orthogonal projection onto $\overline{\Ran D_2^*} = (\ker D_2)^\perp$.

    To determine $\ker D_2$, we observe that a function $g$ belongs to $\ker D_2$ if and only if $A_2 g \in \ker A_1 = \mathrm{span}\{\sech s\}$, and by \eqref{equ:prelim_proof_A2Y} we conclude
    \begin{equation*}
        \ker D_2 = \mathrm{span}\bigl\{ \sech^2 s, \, Y \bigr\},
    \end{equation*}
    which consists of the even translation mode and the odd internal mode. Since $A_1$ and $A_2$ are of the form $\px + (\text{odd function})$, each of them maps even functions to odd functions and vice versa. Therefore $D_2$, $D_2^*$, and $W$ preserve parity, and on odd functions we obtain $WW^* = I - \jap{Y,\cdot\,}Y = \Pc$. Taking adjoints in \eqref{equ:prelim_proof_intertwining} gives $L D_2^* = D_2^*(-\px^2+2)$, and since $-\px^2 + 2$ commutes with $(D_2D_2^*)^{-\frac{1}{2}}$, it follows that
    \begin{equation*}
        LW = L D_2^* (D_2D_2^*)^{-\frac{1}{2}} = D_2^* \bigl( -\px^2+2 \bigr)(D_2D_2^*)^{-\frac{1}{2}} = W \bigl( -\px^2+2 \bigr).
    \end{equation*}
    Therefore, $W$ is a unitary map from $L^2_{\mathrm{odd}}(\bbR_x)$ onto $\Ran\Pc \cap L^2_{\mathrm{odd}}(\bbR_x)$ that intertwines $-\px^2+2$ and $L$, which proves the assertion on the spectrum. Finally, $W$ acts only in $x$ and therefore commutes with $\py$, whence $(L - \py^2) W = W \Lambda^2$ and $BW = W\Lambda$.

    \medskip
    \noindent \emph{Proof of (v).}
    Expanding $D_2^* = (-\px + \sqrt2 H)(-\px + \frac{H}{\sqrt{2}})$, we obtain
    \begin{equation*}
        D_2^* g = g'' - \frac{3H}{\sqrt2} g' + \Bigl( H^2 - \frac{1}{\sqrt2} H' \Bigr) g = g'' - \frac{3H}{\sqrt2} g' + \frac{3H^2-1}{2} g.
    \end{equation*}
    Composing with $(D_2D_2^*)^{-\frac{1}{2}}$, whose symbol is $((\xi^2+\frac{1}{2})(\xi^2+2))^{-\frac{1}{2}}$ by \eqref{equ:prelim_proof_DDstar}, yields \eqref{equ:prelim_W_expansion}. The coefficients $c_j$ are bounded and their derivatives of positive order are Schwartz functions since $H' = \frac{1}{\sqrt2}\sech^2\left(\frac{x}{\sqrt{2}}\right)$. The symbols $M_0$, $M_1$, and $M_2 + 1$ are smooth, and their derivatives satisfy
$|\partial_\xi^kM_0(\xi)|+|\partial_\xi^kM_1(\xi)|
+|\partial_\xi^k(M_2(\xi)+1)|\lesssim_k\jap{\xi}^{-1-k}$. Let $K$ denote the convolution kernel of any one of these three
symbols. For $j\ge1$ localize to $|\xi|\sim 2^j$. The rescaled
symbol and its derivatives on $|\eta|\sim1$ are bounded by $C_N2^{-j}$
through order $N$. Writing the kernel on this block in the variable
$\eta=2^{-j}\xi$, the Jacobian $2^j$ cancels this factor. Integrating
by parts $N$ times when $2^j|x|\ge1$ gives
$|K_j(x)|\lesssim_N(1+2^j|x|)^{-N}$.
The low-frequency symbol is smooth and compactly supported and
satisfies the same kernel bound with $j=0$. Summation gives
\begin{equation*}
    |K(x)|\lesssim\sum_{j\geq0}(1+2^j|x|)^{-2}
    \lesssim1+|\log|x||,\qquad 0<|x|\leq1.
\end{equation*}
For $|x|\geq1$ we integrate by parts $N$ times on each dyadic block
and sum over the blocks to obtain
\[
   |K(x)|\lesssim_N\sum_{j\geq0}(2^j|x|)^{-N}
                  \lesssim_N |x|^{-N},\qquad N\geq1.
\]
Hence
$\jap{x}^m K\in L^1_x$ for all $m\geq0$, which finishes the proof of the
lemma.
\end{proof}

\subsection{The odd distorted Fourier transform and the coupling coefficient} \label{subsec:prelim_distorted}

For $\xi > 0$ we define the odd generalized eigenfunctions
\begin{equation} \label{equ:prelim_eo}
    e_o(x,\xi) := \frac{\bigl( \frac{3H(x)^2-1}{2} - \xi^2 \bigr) \sin(x\xi) - \frac{3H(x)\xi}{\sqrt2} \cos(x\xi)}{\sqrt\pi \, \sqrt{(\xi^2+\frac{1}{2})(\xi^2+2)}}.
\end{equation}
For odd $g\in L^1_x\cap L^2_x$ we write
$$\breve g(\xi)=\pi^{-\frac{1}{2}}\int_\bbR \sin(x\xi)g(x)\ud x=:(\mathcal F_{\sin}g)(\xi)$$ for
its sine transform on $\xi>0$, and we define its distorted Fourier
transform by
\begin{equation} \label{equ:prelim_distorted_transform}
    \widetilde g(\xi) := \int_\bbR e_o(x,\xi) \, g(x) \ud x, \qquad \xi > 0.
\end{equation}
To verify the Fermi golden rule, we compute the distorted Fourier
transform of the quadratic source $G=-3\Pc(HY^2)$ at
the resonant normal frequency $\xi=2$, corresponding to the spectral energy
$4\mu^2=6$. To this end, we first express the distorted Fourier
transform of an odd function $g$ as the sine transform of $W^*g$.

\begin{lemma} \label{lem:prelim_distorted}
    The following statements hold.
    \begin{enumerate}[leftmargin=1.8em,label=(\roman*)]
        \item The sine transform $g \mapsto \breve g$ is unitary from $L^2_{\mathrm{odd}}(\bbR_x)$ onto $L^2_\xi(0,\infty)$. We have $e_o(\cdot,\xi) = W\bigl( \pi^{-\frac{1}{2}}\sin(\cdot\,\xi) \bigr)$, and consequently $\widetilde g = \mathcal F_{\sin}(W^*g)$.
The transform $g\mapsto\widetilde g$ extends continuously to
$L^2_{\mathrm{odd}}(\bbR_x)$ and satisfies $\widetilde Y=0$.
Its restriction to $\Ran\Pc\cap L^2_{\mathrm{odd}}(\bbR_x)$
is unitary onto $L^2_\xi(0,\infty)$. For every odd $g\in H^2_x$,
we have
\[
    \widetilde{Lg}(\xi)=(2+\xi^2)\widetilde g(\xi).
\]

\item For $G=-3\Pc(HY^2)$, the distorted Fourier transform
\[
    \wtilG(\xi)=-3\int_\bbR e_o(x,\xi)HY^2\ud x
\]
is smooth on $(0,\infty)$ and satisfies
\begin{equation}\label{equ:prelim_Gcoupling}
    \wtilG(2)=-\frac{3\sqrt{3\pi}}{\sinh(\pi\sqrt2)}\neq0.
\end{equation}
\end{enumerate}
\end{lemma}

\begin{proof}
\noindent\emph{Proof of (i).}
Since $g$ is odd, we can write
\[
    \breve g(\xi)=\frac{2}{\sqrt\pi}
        \int_0^\infty\sin(x\xi)g(x)\ud x,
\]
which is the Fourier sine transform of
$\sqrt2\,g|_{(0,\infty)}$ with the unitary normalization.
Hence
\[
    \int_0^\infty|\breve g(\xi)|^2\ud\xi
    =2\int_0^\infty|g(x)|^2\ud x
    =\|g\|_{L^2_x}^2,
\]
and $\mathcal F_{\sin}:g\mapsto\breve g$ is unitary from
$L^2_{\mathrm{odd}}(\bbR_x)$ onto $L^2_\xi(0,\infty)$.

By \eqref{equ:prelim_proof_DDstar} and the explicit formula
for $D_2^*$ in the proof of Lemma~\ref{lem:prelim_spectral}(v),
we have
\[
    W\bigl(\pi^{-\frac{1}{2}}\sin(\cdot\,\xi)\bigr)
    =\frac{D_2^*\sin(\cdot\,\xi)}
    {\sqrt{\pi(\xi^2+\frac{1}{2})(\xi^2+2)}}
    =e_o(\cdot,\xi).
\]
Consequently, for odd Schwartz functions $g$,
\[
    \widetilde g(\xi)
    =\pi^{-\frac{1}{2}}\int_\bbR
        \sin(x\xi)(W^*g)(x)\ud x
    =\mathcal F_{\sin}(W^*g)(\xi).
\]
By \eqref{equ:prelim_W_properties}, $W^*W=I$ and
$WW^*=\Pc$. Thus $W^*$ maps
$\Ran\Pc\cap L^2_{\mathrm{odd}}(\bbR_x)$ unitarily onto
$L^2_{\mathrm{odd}}(\bbR_x)$ and satisfies $W^*Y=0$.
The corresponding properties of the distorted Fourier
transform follow from
$\widetilde g=\mathcal F_{\sin}(W^*g)$.

Finally, the intertwining identity in
\eqref{equ:prelim_W_properties} gives
\[
    W^*Lg=(-\px^2+2)W^*g
\]
for odd $g\in H^2_x$. Applying $\mathcal F_{\sin}$, we obtain
\[
    \widetilde{Lg}(\xi)
    =\mathcal F_{\sin}\bigl((-\px^2+2)W^*g\bigr)(\xi)
    =(2+\xi^2)\widetilde g(\xi).
\]
The identities extend by density to odd functions in
$L^2_x$ and, for the last identity, to odd functions in $H^2_x$.

    \medskip
\noindent\emph{Proof of (ii).}
Since $\widetilde Y=0$ by (i), we have
\[
 \widetilde G(\xi)
 =-3\int_\bbR e_o(x,\xi)HY^2\ud x.
\]
The smoothness of $\widetilde G$ on $(0,\infty)$ follows
from the explicit expression for $e_o$ and the exponential
decay of $HY^2$.

The Fermi golden rule for the $\phi^4$ kink was verified
numerically in \cite[Remark~3.2]{kmm} and analytically in
\cite[Appendix~G]{dm}; see also \cite[Example~1]{km}.
To obtain the explicit value of $\widetilde G(2)$ in our
normalization, we use the computations in
\cite[Section~11.3 and Appendix~B]{cly}.

Set $s=\frac{x}{\sqrt{2}}$. Rescaling the identity
\cite[(11.39)]{cly} and recalling that
$c_Y^2=\frac{3}{2\sqrt{2}}$, we obtain
\[
 D_2(HY^2)(x)
 =\frac{9}{4\sqrt2}\tanh(s)\sech^4(s)
       \bigl(5\sech^2(s)-3\bigr).
\]
By (i) and the fact that $D_2Y=0$, we have
\[
 \widetilde G
 =-3\mathcal F_{\sin}
       \bigl((D_2D_2^*)^{-\frac{1}{2}}D_2(HY^2)\bigr).
\]
Since the symbol of $(D_2D_2^*)^{-\frac{1}{2}}$ at $\xi=2$
equals $\frac{1}{3\sqrt{3}}$, it follows that
\[
 \widetilde G(2)
 =-\frac{9}{4\sqrt{3\pi}}
 \int_\bbR \tanh(s)\sech^4(s)
       \bigl(5\sech^2(s)-3\bigr)
       \sin(2\sqrt2 s)\ud s.
\]
The integral was evaluated in
\cite[Lemma~B.2, (B.6)]{cly}. In our variables, its value is
\[
 \int_\bbR \tanh(s)\sech^4(s)
       \bigl(5\sech^2(s)-3\bigr)
       \sin(2\sqrt2 s)\ud s
 =\frac{4\pi}{\sinh(\pi\sqrt2)}.
\]
Consequently,
\[
 \widetilde G(2)
 =-\frac{3\sqrt{3\pi}}{\sinh(\pi\sqrt2)}\neq0,
\]
as desired.
\end{proof}

In particular, the spectral measure of $G$ in the energy variable is
determined by the change of variables $\lambda=2+\xi^2$. For
$\lambda>2$ we obtain
\[
 \jap{G,\delta(L-\lambda)G}_x
  =\frac{|\widetilde G(\sqrt{\lambda-2})|^2}{2\sqrt{\lambda-2}},
 \qquad
 \jap{G,\delta(L-6)G}_x=\frac{1}{4}|\wtilG(2)|^2>0 .
\]
By continuity of $\wtilG$ there exists $\delta_G > 0$ such that $|\wtilG(\xi)| \geq \frac{1}{2}|\wtilG(2)|$ for $|\xi - 2| \leq 2\delta_G$. In what follows, $\chi_0$ denotes a fixed smooth even function of $\xi \in \bbR$ with $0 \leq \chi_0 \leq 1$, supported in $\{||\xi|-2| < 2\delta_G\}$ and equal to one on $\{||\xi|-2| \leq \delta_G\}$.

\subsection{Equations for the internal mode and the radiation} \label{subsec:prelim_equations}

Projecting the perturbation equation \eqref{equ:intro_u} onto $Y$ and its orthogonal
complement separates the internal wave from the radiation. In the
internal equation we use the coefficients and remainder
\begin{equation} \label{equ:prelim_coefficients}
    \begin{aligned}
        G &:= -3\Pc\bigl( HY^2 \bigr), \qquad \alpha := -3\int_\bbR HY^3 \ud x, \qquad \beta := -\int_\bbR Y^4\ud x, \\
        R_a &:= -3\jap{HY, v^2}_x - 3a\jap{Y^2, v^2}_x - \jap{Y, v^3}_x - 3a^2\jap{Y^3,v}_x.
    \end{aligned}
\end{equation}
For the internal half Klein--Gordon waves,  we set
\begin{equation} \label{equ:prelim_f}
    f := \frac{1}{2} \bigl( a - \ii\omega(D_y)^{-1}\pt a \bigr), \qquad f_+ := f, \qquad f_- := \bar f,
\end{equation}
so that $a = f_+ + f_-$ and $\pt a = \ii\omega(D_y)(f_+ - f_-)$. For the radiation  $v$, we set
\begin{equation} \label{equ:prelim_U}
    U_\sigma := \frac{1}{2} W^*\bigl( v - \ii\sigma B^{-1}\pt v \bigr), \qquad \sigma \in \{\pm 1\}.
\end{equation}
Since $a$ and $v$ are real-valued, we have $f_- = \overline{f_+}$ and $U_- = \overline{U_+}$.

\begin{lemma} \label{lem:prelim_equations}
    The constants in \eqref{equ:prelim_coefficients} are given by
    \begin{equation} \label{equ:prelim_alpha_beta}
        \alpha = -\frac{3\pi\sqrt2}{16}c_Y^3, \qquad \beta = -\frac{9\sqrt2}{70}.
    \end{equation}
    The internal mode coefficient and the radiation satisfy the exact system
    \begin{align}
        \pt^2 a - \py^2 a + \mu^2 a &= N_a := \alpha a^2 + \beta a^3 + 2a\jap{G,v}_x + R_a, \label{equ:prelim_a} \\
        \pt^2 v + B^2 v &= \calT, \label{equ:prelim_v} \\
        \calT &:= G a^2 - 6a\Pc\bigl( HYv \bigr) - 3\Pc\bigl( Hv^2 \bigr) - \Pc\bigl( (aY+v)^3 \bigr). \label{equ:prelim_T}
    \end{align}
    The internal half Klein--Gordon waves satisfy
    \begin{equation} \label{equ:prelim_f_equation}
        (\pt - \ii\sigma\omega(D_y))f_\sigma = \Theta_\sigma, \qquad \Theta_\sigma := \frac{\sigma}{2\ii}\omega(D_y)^{-1}N_a, \qquad \sigma \in \{\pm1\}.
    \end{equation}
    Moreover, $v = W(U_+ + U_-)$, and the radiation half Klein--Gordon waves satisfy
    \begin{equation} \label{equ:prelim_half_wave}
        (\pt - \ii\sigma\Lambda) U_\sigma = -\frac{\ii\sigma}{2\Lambda} W^*\calT =: \calN_\sigma, \qquad \sigma \in \{\pm1\}.
    \end{equation}
\end{lemma}
\begin{proof}
    Since $LY=\mu^2Y$ and $\jap{Y,v}_x=0$, projecting
    \eqref{equ:intro_u} onto $Y$ gives
    \[
        (\pt^2-\py^2+\mu^2)a=\jap{Y,-3H(aY+v)^2-(aY+v)^3}_x .
    \]
    Expanding the two powers before projecting gives
    \[
    \begin{aligned}
    (\pt^2-\py^2+\mu^2)a
       ={}&-3a^2\jap{Y,HY^2}_x-a^3\jap{Y,Y^3}_x-6a\jap{HY^2,v}_x\\
       &-3\jap{HY,v^2}_x-3a^2\jap{Y^3,v}_x
            -3a\jap{Y^2,v^2}_x-\jap{Y,v^3}_x .
    \end{aligned}
    \]
    The first two terms are $\alpha a^2+\beta a^3$. In the cross term
    $\Pc v=v$ gives $-6a\jap{HY^2,v}_x=2a\jap{G,v}_x$, and the
    four terms on the second line are precisely $R_a$ in
    \eqref{equ:prelim_coefficients}. Projecting instead by $\Pc$ gives
    \[
      \Pc[-3H(aY+v)^2]
       =Ga^2-6a\Pc(HYv)-3\Pc(Hv^2).
    \]
    Since $\Pc$ commutes with $L-\py^2$ and annihilates $Y$, adding
    $-\Pc((aY+v)^3)$ yields
    \eqref{equ:prelim_v}--\eqref{equ:prelim_T}.

    To compute $\alpha$ and $\beta$, we set $s=\frac{x}{\sqrt{2}}$ in the two integrals in
    \eqref{equ:prelim_coefficients}. By \eqref{equ:prelim_beta_integrals}, we find
    \begin{equation*}
        \begin{aligned}
            \int_\bbR HY^3\ud x &= \sqrt2 c_Y^3 \int_\bbR \sech^3 s\tanh^4 s \ud s = \sqrt2 c_Y^3 \, \mathrm B\Bigl( \frac{3}{2}, \frac{5}{2} \Bigr) = \frac{\pi\sqrt2}{16} c_Y^3, \\
            \int_\bbR Y^4 \ud x &= \sqrt2 c_Y^4 \, \mathrm B\Bigl( 2, \frac{5}{2} \Bigr) = \sqrt2 c_Y^4 \cdot \frac{4}{35} = \sqrt2\cdot\frac{9}{8}\cdot\frac{4}{35} = \frac{9\sqrt2}{70}.
        \end{aligned}
    \end{equation*}
    Multiplying the first integral by $-3$ and the second by $-1$ gives \eqref{equ:prelim_alpha_beta}.

    Both half-wave equations follow from the same identity. For a
    time-independent positive operator $A$ with bounded inverse and
    a smooth function $q$, we have, for $\sigma\in\{\pm1\}$,
    \begin{equation*}
        \begin{aligned}
        (\pt-\ii\sigma A)\frac{1}{2}(q-\ii\sigma A^{-1}\pt q)
        &=\frac{1}{2}\pt q-\frac{\ii\sigma}{2}A^{-1}\pt^2q
          -\frac{\ii\sigma}{2}Aq-\frac{1}{2}\pt q\\
        &=\frac{\sigma}{2\ii}A^{-1}(\pt^2q+A^2q).
        \end{aligned}
    \end{equation*}
    Taking $(q,A)=(a,\omega(D_y))$ and using
    \eqref{equ:prelim_a}, we obtain \eqref{equ:prelim_f_equation}.
    Taking $(q,A)=(v,B)$ on $\Ran\Pc$, applying $W^*$, and using
    \eqref{equ:prelim_v} together with
    $W^*B=\Lambda W^*$ and $W^*B^{-1}=\Lambda^{-1}W^*$, we arrive at
    \begin{equation*}
        (\pt-\ii\sigma\Lambda)U_\sigma
        =\frac{\sigma}{2\ii}W^*B^{-1}\calT
        =-\frac{\ii\sigma}{2\Lambda}W^*\calT.
    \end{equation*}
    The two intertwining identities used here follow from
    Lemma~\ref{lem:prelim_spectral}(iv), which also yields
    $W(U_++U_-)=WW^*v=\Pc v=v$.
\end{proof}

In the source of \eqref{equ:prelim_half_wave} we separate the contribution of
$Hv^2$ by writing
\begin{equation} \label{equ:prelim_F_Gamma}
    F := W^*\Bigl[ Ga^2 - 6a\Pc\bigl( HYv \bigr) - \Pc\bigl( (aY+v)^3 \bigr) \Bigr], \quad \Gamma(U,U) := W^*\Pc\bigl( Hv^2 \bigr), \quad W^*\calT = F - 3\Gamma.
\end{equation}
For the internal wave and the radiation we shall work with the  variables after normal form transformations
\begin{equation*}
    z := f - Q_2(f), \qquad U_\sigma^\nf := U_\sigma + \calB_\sigma(U,U)
\end{equation*}
defined in Subsections~\ref{subsec:internal_nf} and~\ref{subsec:radiation_nf}, respectively.

\subsection{Global existence in the energy space} \label{subsec:prelim_energy}

We now define the relative energy of a perturbation of the kink and
construct the global energy solution for small odd data.
The formal energy for the full field $\phi$ is
\[
    \int_{\bbR^2}\left(\frac{1}{2}(\pt\phi)^2
       +\frac{1}{2}|\nabla_{x,y}\phi|^2
       +\frac{1}{4}(1-\phi^2)^2\right)\ud x\ud y.
\]
For the planar kink, its value on a strip $0<y<\ell$ is
$\sigma\ell$, where the wall tension $\sigma$ is the energy per unit
length~\cite[Section~2]{blanco_strings}. Since
$H'=\frac{1-H^2}{\sqrt{2}}$, the substitution $s=H(x)$ gives
\[
    \sigma=\int_\bbR\left(\frac{1}{2}(H')^2+\frac{1}{4}(1-H^2)^2\right)\ud x
       =\int_{-1}^1\frac{1-s^2}{\sqrt2}\ud s
       =\frac{2\sqrt2}{3}.
\]
In particular, the kink has infinite total energy. Subtracting its
energy density and using $-H''-H+H^3=0$ leads to the finite relative
energy of the perturbation. More specifically, we have
\[
 \begin{aligned}
 &\frac{1}{2}|\nabla(H+u)|^2-\frac{1}{2}(H')^2
 +\frac{1}{4}\bigl(1-(H+u)^2\bigr)^2-\frac{1}{4}(1-H^2)^2\\
 &\quad=H'\px u+(H^3-H)u+\frac{1}{2}|\nabla u|^2
   +\frac{1}{2}(3H^2-1)u^2+Hu^3+\frac{1}{4}u^4.
 \end{aligned}
\]
For $u\in C_c^\infty(\bbR^2)$ the integral of the two linear terms
vanishes by the kink equation. The terms of degree at least two
extend continuously to $H^1_{x,y}$ by the Sobolev embedding, which
defines the relative energy for arbitrary energy perturbations.

The relative energy
\begin{equation} \label{equ:prelim_conserved}
    \mathscr E := \frac{1}{2}\|\pt u\|_{L^2_{x,y}}^2 + \frac{1}{2}\|\py u\|_{L^2_{x,y}}^2 + \frac{1}{2}\jap{u, Lu} + \int_{\bbR^2}\Bigl( Hu^3 + \frac{1}{4} u^4 \Bigr)\ud x\ud y
\end{equation}
is conserved. For smooth solutions this follows by multiplying the equation by $\pt u$, which gives
\begin{equation*}
    \frac{\ud}{\ud t}\mathscr E = \int_{\bbR^2} \pt u \bigl( \pt^2 u - \py^2 u + Lu + 3Hu^2 + u^3 \bigr)\ud x\ud y = 0.
\end{equation*}
The following proposition provides the global energy solution for small
odd data together with the uniform bound \eqref{equ:prelim_low_energy},
which enters the bootstrap argument in Section~\ref{sec:bootstrap}.

\begin{proposition} \label{prop:prelim_energy}
    There exists $\delta_0 > 0$ such that the following holds. For real initial data that are odd in $x$ with $\eps_0 \leq \delta_0$, equation \eqref{equ:intro_u} has a unique global energy solution, which is odd in $x$ and satisfies
    \begin{equation} \label{equ:prelim_low_energy}
        \sup_{t\geq1} \Bigl( E_0\bigl( u, \pt u \bigr) + \|a\|_{H^1_y} + \|\pt a\|_{L^2_y} + E_0\bigl( v, \pt v \bigr) + \|f\|_{H^1_y} \Bigr) \lesssim \eps_0.
    \end{equation}
    For each finite $T$, the solution map is continuous from the energy
    data space to $C([1,T];H^1_{x,y}\times L^2_{x,y})$.
\end{proposition}
\begin{proof}
    \noindent \emph{Step 1. Coercivity of the relative energy.}
    Write $Q(t)=Q(u(t),\pt u(t))$ for the quadratic part of \eqref{equ:prelim_conserved}. Applying \eqref{equ:prelim_coercivity} for almost every $y$ and using the elementary upper bound $\jap{g,Lg} \leq \|g'\|^2_{L^2_x} + 2\|g\|_{L^2_x}^2$, we obtain for odd $u$ that
    \begin{equation} \label{equ:prelim_proof_E2_equivalence}
        Q \sim E_0(u,\pt u)^2.
    \end{equation}
    By the Sobolev embedding $H^1_{x,y} \hookrightarrow L^3_{x,y} \cap L^4_{x,y}$ and $|H| \leq 1$, the cubic and quartic parts of $\mathscr E$ satisfy
    \begin{equation*}
        \bigl| \mathscr E - Q \bigr| \leq \|u\|_{L^3_{x,y}}^3 + \frac{1}{4}\|u\|_{L^4_{x,y}}^4 \leq C\bigl( Q^{\frac{3}{2}} + Q^2 \bigr).
    \end{equation*}
    Choose $\delta>0$ so that $C(\delta+\delta^2)\le\frac{1}{2}$.
    When $Q(t)\le\delta^2$ we have
    $\frac{1}{2} Q(t)\le\mathscr E(t)\le\frac{3}{2} Q(t)$.
    Consequently, once conservation has been justified in Step~4,
    an initial bound $Q(1)<\frac{\delta^2}{4}$ implies
    $Q(t)\le 3Q(1)<\frac{3\delta^2}{4}$ for as long as $Q(t)\le\delta^2$.

    \medskip
    \noindent \emph{Step 2. Local existence.}
By \eqref{equ:prelim_proof_E2_equivalence}, the linear
propagator associated with $L-\py^2$ is uniformly bounded
on the odd energy space. For $I=[1,1+h]$, we set
\[
 X(I)=C(I;H^1_{\mathrm{odd}})\cap
      C^1(I;L^2_{\mathrm{odd}}),
 \qquad
 \|u\|_{X(I)}=\sup_{t\in I}E_0(u(t),\pt u(t)),
\]
where oddness is understood with respect to $x$.
Given $u\in X(I)$, let $\mathcal D u$ be the solution of
the linear equation with source $\calF(u)$ and the
prescribed initial data. By Duhamel's formula and the nonlinear estimate, we have
\[
 \begin{aligned}
 \|\mathcal D u\|_{X(I)}
 &\leq C\eps_0+Ch(R^2+R^3),\\
 \|\mathcal D u-\mathcal D w\|_{X(I)}
 &\leq Ch(R+R^2)\|u-w\|_{X(I)}
 \end{aligned}
\]
whenever $\|u\|_{X(I)},\|w\|_{X(I)}\leq R$.
Fix $R>0$ such that $C\eps_0\leq \frac{R}{2}$ and choose
$h>0$ sufficiently small that $Ch(R+R^2)\leq\frac{1}{4}$.
Since $\calF$ preserves oddness, $\mathcal D$ is a
contraction on the closed ball of radius $R$ in $X(I)$.
We thus obtain a local odd solution in the energy space,
with an existence time depending only on the size of
the initial data.

To establish uniqueness in the full energy class, we
write $L=-\px^2+2+V(x)$, where $V\in L^\infty_x$.
Let $u$ and $w$ be two energy solutions on a common
interval $J=[1,T]$ such that
\[
 \sup_{t\in J}\max\bigl(\|u(t)\|_{H^1_{x,y}},
                       \|w(t)\|_{H^1_{x,y}}\bigr)
 \leq R_J.
\]
Their difference $d=u-w$ satisfies
\[
 (\pt^2-\px^2-\py^2+2)d
 =-Vd+\calF(u)-\calF(w).
\]
Since the right-hand side belongs to $C(J;L^2_{x,y})$,
linear uniqueness yields the Duhamel representation
for $d$. The free energy estimate and the nonlinear
estimate above then give
\[
 \begin{aligned}
 E_0(d(t),\pt d(t))
 &\lesssim E_0(d(1),\pt d(1)) +(1+R_J+R_J^2)
 \int_1^t E_0(d(s),\pt d(s))\ud s.
 \end{aligned}
\]
By Gronwall's inequality, we deduce
\[
 \sup_{t\in J}E_0(d(t),\pt d(t))
 \leq C_{R_J,T}E_0(d(1),\pt d(1)).
\]
This proves uniqueness and continuous dependence on
the initial data.

    \medskip
    \noindent\emph{Step 3. Persistence of regularity.}
    For smooth data we write the equation in the form
    $(\pt^2-\Delta+1)u=(2-3H^2)u-3Hu^2-u^3$.
    For $d=2,3$ and integers $k\geq1$, the product rule,
    H\"older's inequality and the Sobolev embedding
    $H^1_{x,y}\hookrightarrow L^{2d}_{x,y}$
    give, for $|\alpha|\leq k$,
    \[
    \begin{aligned}
     \|\partial^\alpha(u^d)\|_{L^2_{x,y}}
       &\lesssim_k
       \sum_{\alpha_1+\cdots+\alpha_d=\alpha}
             \prod_{j=1}^d\|\partial^{\alpha_j}u\|_{L^{2d}_{x,y}}\lesssim_k\sum_{\alpha_1+\cdots+\alpha_d=\alpha}
             \prod_{j=1}^d\|u\|_{H^{1+|\alpha_j|}_{x,y}}
        \lesssim_k\|u\|_{H^{k+1}_{x,y}}\|u\|_{H^1_{x,y}}^{d-1}.
    \end{aligned}
    \]
    In the last inequality, interpolation assigns the exponent
    $\frac{|\alpha_j|}{k}$ of the higher norm to the $j$th factor, and we use
    that $\sum_j\frac{|\alpha_j|}{k}\leq1$. Multiplication by $H$ and $2-3H^2$
    is bounded on $H^k_{x,y}$ since their derivatives through order
    $k$ are bounded. For the higher energy norm
    $X_k(t)=\|u(t)\|_{H^{k+1}_{x,y}}+\|\pt u(t)\|_{H^k_{x,y}}$,
    the free energy inequality therefore yields
    \[
     X_k(t)\lesssim_k X_k(1)
       +\int_1^t\bigl(1+\|u(s)\|_{H^1_{x,y}}
                         +\|u(s)\|_{H^1_{x,y}}^2\bigr)X_k(s)\ud s .
    \]
    Combining the local construction in $H^{k+1}_{x,y}\times H^k_{x,y}$
    with Gronwall's inequality, we conclude that these norms are
    finite on every compact subinterval of the energy lifespan.

    \medskip
   \noindent\emph{Step 4. Conservation and continuation.}
For smooth odd data, conservation of energy follows by
multiplying the perturbation equation by $\pt u$ and
integrating over $\bbR^2$. By Step~3, this computation
is justified throughout the interval of existence in
the energy space. For general odd data in
$H^1_{x,y}\times L^2_{x,y}$, we approximate the initial
data by smooth odd data. Iterating the local difference
estimate of Step~2, we obtain convergence of the
corresponding solutions in the energy space, uniformly
on compact time intervals of existence. By continuity
of $\mathscr E$ in the energy topology, we deduce that
\[
 \mathscr E(u(t),\pt u(t))
 =\mathscr E(u(1),\pt u(1)).
\]

Fix $\delta>0$ as in Step~1 and choose $\delta_0>0$
sufficiently small so that, by
\eqref{equ:prelim_proof_E2_equivalence},
$Q(1)<\frac{\delta^2}{4}$ whenever $\eps_0\leq\delta_0$.
As long as $Q(t)\leq\delta^2$, the coercivity estimates
of Step~1 and conservation of energy give
\[
 \begin{aligned}
 Q(t)
 &\leq 2\mathscr E(u(t),\pt u(t))=2\mathscr E(u(1),\pt u(1))
 \leq 3Q(1)<\frac{3}{4}\delta^2.
 \end{aligned}
\]
Since $Q$ is continuous in time, there cannot be a first
time at which $Q(t)=\delta^2$. Thus the above estimate
holds throughout the maximal interval of existence.
In particular,
\[
 E_0(u(t),\pt u(t))
 \lesssim Q(t)^{\frac{1}{2}}
 \lesssim Q(1)^{\frac{1}{2}}
 \lesssim\eps_0.
\]
Since the local existence time in Step~2 depends only
on the size of the energy norm, this uniform bound
allows us to continue the solution globally. Continuous
dependence on any finite time interval follows by
iterating the local difference estimate.

Finally, using $a=\jap{Y,u}_x$ and $\|Y\|_{L_x^2}=1$,
we obtain
\[
 \|a\|_{H_y^1}+\|\pt a\|_{L_y^2}
 \leq E_0(u,\pt u).
\]
By the definition of $f$ in \eqref{equ:prelim_f},
\[
 \|f\|_{H_y^1}
 \lesssim \|a\|_{H_y^1}+\|\pt a\|_{L_y^2}.
\]
Moreover, since $v=u-aY$ and $Y\in H_x^1$, we have
\[
 \begin{aligned}
 E_0(v,\pt v)
 &\lesssim E_0(u,\pt u)
           +\|a\|_{H_y^1}+\|\pt a\|_{L_y^2}\lesssim E_0(u,\pt u).
 \end{aligned}
\]
Combining these estimates with the uniform energy bound
for $u$ proves \eqref{equ:prelim_low_energy} and completes
the proof of Proposition~\ref{prop:prelim_energy}.
\end{proof}

\subsection{Weighted multiplier estimates} \label{subsec:prelim_weights}
We first fix some notation and record the product estimates
used in the subsequent analysis. For the local smoothing
estimates, we fix the weight
\begin{equation}\label{equ:prelim_rho}
    \rho(x):=\jap{x}^{-4}.
\end{equation}
We denote by $P_n=P_n(D)$, $n\geq0$, the inhomogeneous
Littlewood--Paley projections in the spatial Fourier variables
$(\xi,p)$, where $P_n$ localizes to frequencies of size $2^n$
for $n\geq1$, and $P_0$ to frequencies of size $\lesssim1$.

To estimate the nonlinear terms, we shall use the fractional
Leibniz rule of Kato--Ponce and
Kenig--Ponce--Vega~\cite{kato_ponce,kpv}, in the
inhomogeneous form given in
\cite[(1.15) and the following paragraph]{li}.
Let $J=(1-\Delta)^{\frac{1}{2}}$ on $\bbR^d$, $d=1,2$.
For $1<p<\infty$ and $1<p_1,p_2,q_1,q_2\leq\infty$
satisfying
\[
    \frac{1}{p}=\frac{1}{p_1}+\frac{1}{q_1}
           =\frac{1}{p_2}+\frac{1}{q_2},
\]
we have
\begin{equation} \label{equ:prelim_fractional_leibniz}
    \bigl\| J^{\frac{1}{2}}(gh) \bigr\|_{L^p(\bbR^d)} \lesssim \bigl\| J^{\frac{1}{2}} g \bigr\|_{L^{p_1}(\bbR^d)} \|h\|_{L^{q_1}(\bbR^d)} + \|g\|_{L^{p_2}(\bbR^d)} \bigl\| J^{\frac{1}{2}} h \bigr\|_{L^{q_2}(\bbR^d)}.
\end{equation}
In particular, in dimension one, the Sobolev embeddings
\[
    H^1_y\hookrightarrow L^\infty_y\cap W^{\frac{1}{2},4}_y,
    \qquad
    H^{\frac{1}{2}}_y\hookrightarrow L^4_y
\]
and \eqref{equ:prelim_fractional_leibniz} yield
\begin{equation}\label{equ:prelim_internal_product}
    \begin{aligned}
        \|gh\|_{H^{\frac{1}{2}}_y}
        &\lesssim
        \|g\|_{L^\infty_y}\|h\|_{H^{\frac{1}{2}}_y}
        +\|J_y^{\frac{1}{2}}g\|_{L^4_y}\|h\|_{L^4_y}\lesssim \|g\|_{H^1_y}\|h\|_{H^{\frac{1}{2}}_y}.
    \end{aligned}
\end{equation}
In dimension two, we shall use
\eqref{equ:prelim_fractional_leibniz} with
$p\in\{2,\frac{4}{3},4\}$.
The next lemma provides the boundedness of the operators arising from
the factorization of $L$ on the Sobolev spaces used below, with and
without weights.

\begin{lemma} \label{lem:prelim_weights}
    Let $w\in\{1,\rho,\rho^{-1}\}$, $1<p<\infty$, $|s|\le1$, and
    $\gamma\in C_b^\infty(\bbR_x)$. For each of the operators
    \[
       T=M_j(D_x)\ (0\le j\le2),\quad W,\quad W^*,\quad \Pc,\quad
       \gamma,\quad \Lambda^{-1}\gamma\Lambda,\quad
       \Lambda\gamma\Lambda^{-1},
    \]
    we have $\|wTw^{-1}h\|_{W^{s,p}_{x,y}}\lesssim\|h\|_{W^{s,p}_{x,y}}$,
    with $\Pc$ acting on odd functions. If $T=M_j(D_x)$ or $T=\gamma$,
    we also have
    \[
      \|J_x^{\frac{1}{2}}(wTw^{-1}h)\|_{H^{\frac{1}{2}}_{x,y}}
         \lesssim \|J_x^{\frac{1}{2}}h\|_{H^{\frac{1}{2}}_{x,y}} .
    \]
\end{lemma}
\begin{proof}
    \noindent \emph{Bounds for the fixed operators.}
    For $w=\rho^{\pm1}$, Peetre's inequality
    $\jap{x}\leq\sqrt2\jap{x-z}\jap z$ and its version with $x,x-z$
    interchanged give the first bound below. For the second, we write
    $\log w(x)-\log w(x-z)=\int_0^z(\log w)'(x-v)\ud v$ and use that the
    derivatives of $\log w$ of positive order are bounded. We obtain
    \begin{equation} \label{equ:prelim_weight_ratios}
        \frac{w(x)}{w(x-z)} \lesssim \jap{z}^4, \qquad \biggl| \px^j \Bigl( \frac{w(x)}{w(x-z)} - 1 \Bigr) \biggr| \lesssim_j |z| \jap{z}^{C_j}, \quad j = 0,1,2.
    \end{equation}
    Consequently, for a fixed convolution kernel $\calK$ in $x$, Young's inequality gives
    \begin{equation*}
        \bigl\| w \, \calK * (w^{-1}h) \bigr\|_{L^p_{x,y}} \lesssim \Bigl( \int |\calK(z)| \jap{z}^4 \ud z \Bigr) \|h\|_{L^p_{x,y}}.
    \end{equation*}
    By Lemma~\ref{lem:prelim_spectral}(v), after subtraction of their constant parts the normal multipliers in $W$ and $W^*$ have integrable kernels with all polynomial moments, and the preceding inequality therefore yields the weighted $L^p_{x,y}$ bounds.

The $W^{1,p}_{x,y}$ bounds follow from the $L^p_{x,y}$ bounds
and the identities
\[
    [\px,wM(D_x)w^{-1}]=[b,wM(D_x)w^{-1}],
    \qquad
    [\py,wM(D_x)w^{-1}]=0,
\]
where $b=\frac{w'}{w}\in L^\infty_x$. For multiplication by $\gamma(x)$,
the Leibniz rule gives the corresponding bounds with constant
$C(\|\gamma\|_{L^\infty_x}+\|\gamma'\|_{L^\infty_x})$.

On odd functions, $I-\Pc$ is the projection onto $Y$, so that
\[
    w(I-\Pc)w^{-1}h
    =(wY)(x)\int_\bbR(w^{-1}Y)(s)h(s,y)\ud s.
\]
Since $wY,w^{-1}Y\in\mathcal S(\bbR)$, H\"older's inequality
and differentiation of the above expression give
\[
    \|w(I-\Pc)w^{-1}h\|_{W^{j,p}_{x,y}}
    \lesssim
    \|wY\|_{W^{j,p}_x}
    \|w^{-1}Y\|_{L^{p'}_x}
    \|h\|_{W^{j,p}_{x,y}},
    \qquad j=0,1.
\]
The same bounds therefore hold for $w\Pc w^{-1}$. 
Interpolating between the $L^p$ and $W^{1,p}$ estimates
gives the bounds for $0<s<1$. The bounds for $-1\leq s<0$
follow by duality, using the estimates for the adjoint
operators with weight $w^{-1}$ and exponent $p'$.

\medskip
\noindent\emph{Bounds for the conjugated operators.}
For the estimate of $\Lambda\gamma\Lambda^{-1}$, we use
the convolution kernel of $\Lambda^{-1}$. Writing
$X=(x,y)$ and $Z=(z_1,z_2)$, the heat kernel representation
gives, for $Z\neq0$,
\[
    K_{-1}(Z)
    =\frac{1}{4\pi^{\frac{3}{2}}}\int_0^\infty
       t^{-\frac{3}{2}}e^{-2t-\frac{|Z|^2}{4t}}\ud t
    =\frac{e^{-\sqrt2|Z|}}{2\pi|Z|}.
\]
 To evaluate the integral, set $u=\frac{r}{2\sqrt{t}}$, where $r=|Z|$,
    and put $c=\frac{r}{\sqrt{2}}$. The resulting Gaussian integral
    $J(c)=\int_0^\infty e^{-u^2-\frac{c^2}{u^2}}\ud u$ satisfies
    \[
        J'(c)=-2c\int_0^\infty u^{-2}e^{-u^2-\frac{c^2}{u^2}}\ud u=-2J(c)
        \qquad(c>0)
    \]
    by the substitution $v=\frac{c}{u}$. Since $J(0)=\frac{\sqrt{\pi}}{2}$ and
    $J(c)\to J(0)$ as $c\downarrow0$, the time integral in the kernel
    formula equals $\frac{4J(c)}{r}=\frac{2\sqrt{\pi}\,e^{-\sqrt{2}r}}{r}$.
    Differentiation away from the origin gives
    \[
      |\nabla K_{-1}(Z)|
        =\frac{e^{-\sqrt2 r}}{2\pi}
                       \left(\frac{1}{r^2}+\frac{\sqrt2}{r}\right).
    \]
    Thus $K_{-1}$ and its gradient are bounded by $Cr^{-1}$ and
    $Cr^{-2}$, respectively, for $0<r\le1$, and both decay
    exponentially for $r\ge1$.
    The multipliers $\partial_j\Lambda^{-1}$ are bounded on
    $L^p_{x,y}$, $1<p<\infty$, by the Mikhlin--H\"ormander multiplier
    theorem~\cite[Theorem~2.5]{hormander}.
    For $T=\Lambda^{-1}$ or $T=\partial_j\Lambda^{-1}$, the weighted
    commutator has the absolutely integrable kernel
    \begin{equation*}
        K_T(Z)\left(\frac{w(x)}{w(x-z_1)}-1\right),\qquad
        \left|K_T(Z)\left(\frac{w(x)}{w(x-z_1)}-1\right)\right|
        \lesssim \mathbf1_{|Z|\leq1}|Z|^{-1}
              +\mathbf1_{|Z|>1}e^{-c|Z|}\jap{Z}^{C}.
    \end{equation*}
    Here the factor $|z_1|$ is provided by \eqref{equ:prelim_weight_ratios}.
    By Young's inequality and the unweighted bounds, we infer that
    \begin{equation*}
        \|w\Lambda^{-1}w^{-1}h\|_{W^{1,p}_{x,y}}
        +\sum_{j=1}^2\|w\partial_j\Lambda^{-1}w^{-1}h\|_{L^p_{x,y}}
        \lesssim_p\|h\|_{L^p_{x,y}}.
    \end{equation*}
    In the first term we also use that
    $\frac{\partial_j w}{w}\in L^\infty_{x,y}$. Since
    $\Lambda=2\Lambda^{-1}-\sum_j\partial_j\Lambda^{-1}\partial_j$,
    the same bounds yield
    \begin{equation*}
        \|w\Lambda w^{-1}h\|_{L^p_{x,y}}\lesssim_p\|h\|_{W^{1,p}_{x,y}}.
    \end{equation*}
    Inserting multiplication by $\gamma$ between these two maps
    proves the weighted $L^p_{x,y}$ bound for
    $\Lambda\gamma\Lambda^{-1}$. Taking adjoints, with $w^{-1}$ and
    $p'$ in place of $w$ and $p$, proves the bound for
    $\Lambda^{-1}\gamma\Lambda$. Finally, the commutator identities
    \begin{equation*}
        [\partial_j,\Lambda\gamma\Lambda^{-1}]
        =\Lambda(\partial_j\gamma)\Lambda^{-1},\qquad
        [\partial_j,\Lambda^{-1}\gamma\Lambda]
        =\Lambda^{-1}(\partial_j\gamma)\Lambda
    \end{equation*}
    also yield the weighted $W^{1,p}_{x,y}$ estimates. Indeed, writing
    $b_j=w^{-1}\partial_jw$, we have
    \[
       [\partial_j,wTw^{-1}]
         =[b_j,wTw^{-1}]+w[\partial_j,T]w^{-1}.
    \]
    In the first commutator $b_j$ is bounded. For the second term,
    apply the preceding $L^p$ estimate to the coefficient $\partial_j\gamma$. 
    The $L^p$ estimates for $wTw^{-1}$ and its commutators
with $\px$ and $\py$ give
\[
    \|wTw^{-1}h\|_{W^{1,p}_{x,y}}
    \lesssim \|h\|_{W^{1,p}_{x,y}}.
\]
By interpolation and duality, we obtain the bounds for $|s|\leq1$.

\medskip
\noindent\emph{Bounds in the mixed norm.}
Using $\jap{\xi}\jap{(\xi,p)}
\sim\jap{\xi}^2+\jap{\xi}\jap{p}$, we have
\begin{equation}\label{equ:prelim_mixed_local}
    \|J_x^{\frac{1}{2}}h\|_{H^{\frac{1}{2}}_{x,y}}^2
    \sim \|h\|_{L_y^2H_x^1}^2
    +\|J_y^{\frac{1}{2}}h\|_{L_y^2H_x^{\frac{1}{2}}}^2.
\end{equation}
The weighted kernel bounds and the commutator identity
with $\px$ show that the conjugated normal multipliers
are bounded on $H_x^j$, $j=0,1$. The same holds for
multiplication by the coefficients by the Leibniz rule.
By interpolation, these operators are also bounded on
$H_x^{\frac{1}{2}}$. Denoting any such operator by $S$ and using
$[S,J_y^{\frac{1}{2}}]=0$, we deduce from
\eqref{equ:prelim_mixed_local} that
\[
    \begin{aligned}
        \|J_x^{\frac{1}{2}}Sh\|_{H^{\frac{1}{2}}_{x,y}}^2
        &\lesssim \|Sh\|_{L_y^2H_x^1}^2
        +\|SJ_y^{\frac{1}{2}}h\|_{L_y^2H_x^{\frac{1}{2}}}^2\lesssim \|h\|_{L_y^2H_x^1}^2
        +\|J_y^{\frac{1}{2}}h\|_{L_y^2H_x^{\frac{1}{2}}}^2\lesssim \|J_x^{\frac{1}{2}}h\|_{H^{\frac{1}{2}}_{x,y}}^2.
    \end{aligned}
\] 
This completes the proof of the lemma.
\end{proof}

\subsection{Strichartz estimates and local smoothing estimates} \label{subsec:prelim_homogeneous}

For the analysis of the radiation equation
\eqref{equ:prelim_half_wave}, we record the following
Strichartz and local smoothing estimates adapted to our applications for the free
Klein--Gordon group, together with their dual estimates.
The oddness assumption is needed only for local smoothing.  The proof of the smoothing estimates draws on one-dimensional arguments in \cite{chen_nls,chen_pusateri_nongeneric,kairzhan_pusateri}. Here the localization depends only on $x$.

\begin{lemma} \label{lem:prelim_homogeneous}
    For $\sigma\in\{\pm1\}$ and $g\in H^{\frac{1}{2}}_{x,y}$ we have
    \begin{equation} \label{equ:prelim_free_strichartz}
        \bigl\| e^{\ii\sigma t\Lambda} g \bigr\|_{L^4_{t,x,y}} \lesssim \|g\|_{H^{\frac{1}{2}}_{x,y}}.
    \end{equation}
    For every $g\in L^2_{x,y}$ odd in $x$, with $\rho$ given by \eqref{equ:prelim_rho}, we also have
    \begin{equation} \label{equ:prelim_hom_smoothing}
        \bigl\| J_x^{\frac{1}{2}}(\rho e^{\ii\sigma t\Lambda}\Lambda^{-1}g)\bigr\|_{L^2_t H^{\frac{1}{2}}_{x,y}} + \bigl\| \rho J_y^{-\frac{1}{2}} e^{\ii\sigma t\Lambda} g \bigr\|_{L^2_{t,x,y}} \lesssim \|g\|_{L^2_{x,y}}.
    \end{equation}
    Consequently, for every interval $I$ and every $F$ (odd in $x$ in the second estimate),
    \begin{equation} \label{equ:prelim_dual}
        \Bigl\| \int_I e^{-\ii\sigma t\Lambda} F(t)\ud t \Bigr\|_{L^2_{x,y}} \lesssim \bigl\| J^{\frac{1}{2}}F \bigr\|_{L^{\frac{4}{3}}_{t,x,y}(I\times\bbR^2)}, \qquad \Bigl\| \int_I e^{-\ii\sigma t\Lambda} F(t)\ud t \Bigr\|_{L^2_{x,y}} \lesssim \bigl\| \rho^{-1}J_y^{\frac{1}{2}}F \bigr\|_{L^2_{t,x,y}(I\times\bbR^2)}.
    \end{equation}
\end{lemma}
\begin{proof}
    The free estimate is due to Strichartz~\cite[Corollary~2(a)]{strichartz}.
    In dimension two, its spacetime exponents satisfy $4\leq q\leq6$.
    Applying this result with $q=4$, mass $\sqrt2$, zero source, and Cauchy
    data $(g,\ii\sigma\Lambda g)$, we obtain
    \[
       \|e^{\ii\sigma t\Lambda}g\|_{L^4_{t,x,y}}
       \lesssim\|\Lambda^{\frac{1}{2}}g\|_{L^2_{x,y}}
          +\|\Lambda^{-\frac{1}{2}}(\ii\sigma\Lambda g)\|_{L^2_{x,y}}
       \lesssim\|g\|_{H^{\frac{1}{2}}_{x,y}},
    \]
    which is \eqref{equ:prelim_free_strichartz}. For formulations with
    separate time and space exponents, see D'Ancona--Fanelli
    \cite[Appendix~A, Theorem~A.4]{dancona_fanelli} and
    Schottdorf~\cite[Proposition~8]{schottdorf}.

    We now turn to the smoothing estimates. Let $\breve g(\xi,p)$ denote
    the sine transform in $x$ and Fourier transform in $y$, and put
    $\Omega=(2+\xi^2+p^2)^{\frac{1}{2}}$. The sine basis is
    $\pi^{-\frac{1}{2}}\sin(x\xi)$ for $\xi>0$. At fixed $p$, we change variables
    from $\xi$ to $\tau=\sigma\Omega$, so that
    $|\ud\tau|=\left(\frac{\xi}{\Omega}\right)\ud\xi$. Plancherel's theorem in $(t,y)$ then
    gives, for $s=0,\frac{1}{2},1$ and scalar multipliers $m=m(\xi,p)$ even
    in $\xi$,
    \begin{equation}\label{equ:prelim_proof_smoothing_identity}
      \|J_x^s(\rho e^{\ii\sigma t\Lambda}m(D)g)\|_{L^2_{t,x,y}}^2
       =2\int_\bbR\int_0^\infty
       \frac{\Omega}{\xi}\|\rho\sin(\cdot\,\xi)\|_{H_x^s}^2
           |m(\xi,p)\breve g(\xi,p)|^2\ud\xi\ud p .
    \end{equation}
    The identity holds first for smooth Fourier data compactly supported
    away from $\xi=0$. The Jacobian $\frac{\Omega}{\xi}$ is singular at
    $\xi=0$, but oddness provides a factor of $\xi$ there, since
    $|\sin(x\xi)|\leq |x|\xi$. More precisely, for
    $b_\xi(x)=\rho(x)\sin(x\xi)$, the bounds $x\rho\in L^2_x$ and
    $|\rho'|\lesssim\rho$ imply
    \[
       \|b_\xi\|_{L^2_x}\lesssim\min(\xi,1),\qquad
       \|b_\xi\|_{H^1_x}\lesssim\xi,\qquad
       \|b_\xi\|_{H^{\frac{1}{2}}_x}^2
          \le\|b_\xi\|_{L^2_x}\|b_\xi\|_{H^1_x}
          \lesssim\xi\min(\xi,1).
    \]
    In view of \eqref{equ:prelim_mixed_local}, the first term of
    \eqref{equ:prelim_hom_smoothing} requires the two choices
    $(s,m)=(1,\Omega^{-1})$ and
    $(\frac{1}{2},\jap p^{\frac{1}{2}}\Omega^{-1})$ in
    \eqref{equ:prelim_proof_smoothing_identity}. The corresponding
    squared multiplier bounds are, respectively,
    \[
        \frac{\xi^2}{\Omega\xi}\le1,\qquad
        \frac{\jap p\,\xi\min(\xi,1)}{\Omega\xi}\le1 .
    \]
   For the second term in \eqref{equ:prelim_hom_smoothing},
we take $(s,m)=(0,\jap p^{-\frac{1}{2}})$ in
\eqref{equ:prelim_proof_smoothing_identity}. Using
$\Omega\lesssim\jap p+\xi$, we have
\[
    \frac{\Omega\min(\xi^2,1)}{\xi\jap p}
    \lesssim \min(\xi,\xi^{-1})
    +\frac{\min(\xi^2,1)}{\jap p}
    \lesssim 1.
\]
This proves \eqref{equ:prelim_hom_smoothing} by density.

To prove \eqref{equ:prelim_dual}, we use
\eqref{equ:prelim_free_strichartz} to estimate, for
$g\in L^2_{x,y}$,
\[
    \begin{aligned}
        \left|\jap{g,\int_I e^{-\ii\sigma t\Lambda}
        F(t)\ud t}_{x,y}\right|
        &=\left|\int_I
        \jap{J^{-\frac{1}{2}}e^{\ii\sigma t\Lambda}g,
        J^{\frac{1}{2}}F}_{x,y}\ud t\right|\\
        &\leq
        \|e^{\ii\sigma t\Lambda}J^{-\frac{1}{2}}g\|_{L^4_{t,x,y}}
        \|J^{\frac{1}{2}}F\|_{L^{\frac{4}{3}}_{t,x,y}(I\times\bbR^2)}\\
        &\lesssim
        \|g\|_{L^2_{x,y}}
        \|J^{\frac{1}{2}}F\|_{L^{\frac{4}{3}}_{t,x,y}(I\times\bbR^2)}.
    \end{aligned}
\]
If $F$ is odd in $x$, we may take $g$ odd in $x$ as well.
Since $\rho$ commutes with $J_y^{\frac{1}{2}}$, we obtain from
\eqref{equ:prelim_hom_smoothing} that
\[
    \begin{aligned}
        \left|\int_I
        \jap{e^{\ii\sigma t\Lambda}g,F}_{x,y}\ud t\right|
        &=\left|\int_I
        \jap{\rho J_y^{-\frac{1}{2}}e^{\ii\sigma t\Lambda}g,
        \rho^{-1}J_y^{\frac{1}{2}}F}_{x,y}\ud t\right|\\
        &\leq
        \|\rho J_y^{-\frac{1}{2}}e^{\ii\sigma t\Lambda}g\|_{L^2_{t,x,y}}
        \|\rho^{-1}J_y^{\frac{1}{2}}F\|_{L^2_{t,x,y}(I\times\bbR^2)}\\
        &\lesssim
        \|g\|_{L^2_{x,y}}
        \|\rho^{-1}J_y^{\frac{1}{2}}F\|_{L^2_{t,x,y}(I\times\bbR^2)}.
    \end{aligned}
\]
Taking the supremum over $\|g\|_{L^2_{x,y}}\leq1$
gives both estimates in \eqref{equ:prelim_dual}.
\end{proof}

\subsection{Retarded estimates} \label{subsec:prelim_retarded}

For a source $F$ on an interval $I = [t_0,t_1]$ we consider the retarded Duhamel integral
\begin{equation} \label{equ:prelim_retarded}
    w_\sigma(t) := \int_{t_0}^t e^{\ii\sigma(t-s)\Lambda}\Lambda^{-1}F(s)\ud s, \qquad t \in I,
\end{equation}
which solves $(\pt - \ii\sigma\Lambda)w_\sigma = \Lambda^{-1}F$ with $w_\sigma(t_0) = 0$. We consider three source spaces, namely $L^1_t(I;L^2_{x,y})$, the weighted space defined by $\rho^{-1}J_y^{\frac{1}{2}}F \in L^2_{t,x,y}(I\times\bbR^2)$, and the dual Strichartz space defined by $J^{\frac{1}{2}}F \in L^{\frac{4}{3}}_{t,x,y}(I\times\bbR^2)$.

For the spacetime bounds, one may restrict the time integral to $s<t$
by the Christ--Kiselev lemma. For the smoothing estimate with a weighted source, we use
the resolvent in the normal variable $x$ to obtain bounds
uniform in the tangential frequency. The restriction to odd
functions in $x$ allows us to obtain these bounds also at
the normal spectral threshold. For the resolvent method in
inhomogeneous Kato smoothing we refer to
D'Ancona~\cite[Theorem~2.3 and its proof]{dancona}. A related weighted
$L^2_t$ estimate for the two-dimensional Schr\"odinger equation was proved
by Mizumachi~\cite[Lemma~2.3]{mizumachi}. Similar one-dimensional arguments can be found in \cite{chen_nls,cl}. Here too, the localization depends only on $x$.

\begin{lemma} \label{lem:prelim_retarded}
    Let $F$ be odd in $x$. Then the retarded integral \eqref{equ:prelim_retarded} satisfies
    \begin{equation} \label{equ:prelim_retarded_bound}
        \begin{aligned}
            &\bigl\| \Lambda w_\sigma \bigr\|_{L^\infty_t(I;L^2_{x,y})} + \bigl\| J^{\frac{1}{2}}w_\sigma \bigr\|_{L^4_{t,x,y}(I\times\bbR^2)} + \bigl\| J_x^{\frac{1}{2}}(\rho w_\sigma)\bigr\|_{L^2_t(I;H^{\frac{1}{2}}_{x,y})} \\
            &\qquad \lesssim \min\Bigl\{ \|F\|_{L^1_t(I;L^2_{x,y})}, \, \bigl\| \rho^{-1}J_y^{\frac{1}{2}}F \bigr\|_{L^2_{t,x,y}(I\times\bbR^2)}, \, \bigl\| J^{\frac{1}{2}}F \bigr\|_{L^{\frac{4}{3}}_{t,x,y}(I\times\bbR^2)} \Bigr\}.
        \end{aligned}
    \end{equation}
\end{lemma}
\begin{proof}
    \noindent \emph{Step 1. Estimates from the homogeneous bounds.}
    By unitarity,
\[
    \|\Lambda w_\sigma(t)\|_{L^2_{x,y}}
    =\Big\|\int_{t_0}^t e^{-\ii\sigma s\Lambda}F(s)\ud s
    \Big\|_{L^2_{x,y}}.
\]
The energy estimates follow from the triangle inequality
and \eqref{equ:prelim_dual} applied on $[t_0,t]$.
For $F\in L^1_t(I;L^2_{x,y})$, Minkowski's inequality
and Lemma~\ref{lem:prelim_homogeneous} also give the two
spacetime estimates.

For the other two source spaces, consider first the integral
over the whole interval $I$,
\[
    \int_I e^{\ii\sigma(t-s)\Lambda}\Lambda^{-1}F(s)\ud s
    =e^{\ii\sigma t\Lambda}\Lambda^{-1}g,
    \qquad
    g=\int_I e^{-\ii\sigma s\Lambda}F(s)\ud s.
\]
By Lemma~\ref{lem:prelim_homogeneous} and
\eqref{equ:prelim_dual},
\[
    \begin{aligned}
        &\|J^{\frac{1}{2}}e^{\ii\sigma t\Lambda}\Lambda^{-1}g
        \|_{L^4_{t,x,y}}
        +\|J_x^{\frac{1}{2}}(\rho e^{\ii\sigma t\Lambda}
        \Lambda^{-1}g)\|_{L^2_tH^{\frac{1}{2}}_{x,y}}\lesssim \|g\|_{L^2_{x,y}}\\
        &\qquad\lesssim
        \min\Big\{
        \|J^{\frac{1}{2}}F\|_{L^{\frac{4}{3}}_{t,x,y}(I\times\bbR^2)},
        \|\rho^{-1}J_y^{\frac{1}{2}}F\|_{L^2_{t,x,y}(I\times\bbR^2)}
        \Big\}.
    \end{aligned}
\]
The Christ--Kiselev lemma~\cite{ck} allows us to restrict
the integral to $s<t$ in both spacetime estimates for the
$L^{\frac{4}{3}}_t$ source, and in the Strichartz estimate for the
weighted $L^2_t$ source. It remains to prove the local
smoothing estimate for the weighted $L^2_t$ source.

\medskip
\noindent\emph{Step 2. Bounds for the Dirichlet resolvent.}
By oddness, we may work on the half-line with the Dirichlet
boundary condition at $x=0$. For $\Im\kappa>0$, the kernel
of the resolvent $(-\px^2-\kappa^2)^{-1}$ is
\[
    \calG_\kappa(x,s)
    =\frac{\ii}{2\kappa}
    \left(e^{\ii\kappa|x-s|}-e^{\ii\kappa(x+s)}\right),
    \qquad x,s>0.
\]
The same expression defines $\calG_\kappa$ for
$\kappa\in\bbR\setminus\{0\}$.
For $x\geq s$, we write
\[
    \calG_\kappa(x,s)
    =e^{\ii\kappa x}\frac{\sin(\kappa s)}{\kappa}
    =\frac{1}{2}\int_{-s}^s e^{\ii\kappa(x+z)}\ud z.
\]
By symmetry and the inequality $x+z\ge0$ on the integration interval,
    we obtain, for $x,s>0$ with $x\ne s$,
    \begin{equation*}
        |\calG_\kappa(x,s)| \leq \min(x,s), \qquad |\px\calG_\kappa(x,s)| \leq \frac{1}{2}\Bigl( \bigl| e^{\ii\kappa|x-s|} \bigr| + \bigl| e^{\ii\kappa(x+s)} \bigr| \Bigr) \leq 1.
    \end{equation*}
    Since $|\rho'| \lesssim \rho$, the  Hilbert--Schmidt norms satisfy
    \begin{equation*}
        \begin{aligned}
            \iint_{(0,\infty)^2} \bigl| \rho(x)\calG_\kappa(x,s)\rho(s) \bigr|^2 \ud x\ud s &\leq \|\rho\|_{L^2_x(0,\infty)}^2 \, \|s\rho(s)\|_{L^2_s(0,\infty)}^2, \\
            \iint_{(0,\infty)^2} \bigl| \px\bigl[ \rho(x)\calG_\kappa(x,s) \bigr]\rho(s) \bigr|^2\ud x\ud s &\lesssim \|\rho\|_{L^2_x(0,\infty)}^2\bigl( \|\rho\|_{L^2_s(0,\infty)}^2 + \|s\rho(s)\|_{L^2_s(0,\infty)}^2 \bigr),
        \end{aligned}
    \end{equation*}
    and consequently
    \begin{equation} \label{equ:prelim_resolvent_bound}
        \bigl\| \rho\,\calG_\kappa\rho g \bigr\|_{H^1_x(0,\infty)} \lesssim \|g\|_{L^2_s(0,\infty)}, \qquad \Im\kappa \geq 0,
    \end{equation}
    with a constant independent of $\kappa$. At $\kappa=0$ the kernel
    is $\min(x,s)$, by the integral representation above and symmetry.
    Since the value of the kernel at $x=0$ is zero for every $\kappa$,
    the odd extension belongs to $H^1_x(\bbR)$, and both norms in
    \eqref{equ:prelim_resolvent_bound} acquire the same factor $\sqrt2$.

    \medskip
    \noindent \emph{Step 3. The endpoint local smoothing estimate.}
    For $\epsilon > 0$ we consider the damped retarded integral
    \begin{equation} \label{equ:prelim_damped}
        w_{\sigma,\epsilon}(t) := \int_{s<t} e^{-\epsilon(t-s)}e^{\ii\sigma(t-s)\Lambda}\Lambda^{-1}F(s)\ud s.
    \end{equation}
    We extend $F$ by zero outside $I$. For each spectral value $\lambda$,
    the time kernel is integrable, with Fourier multiplier
    \begin{equation} \label{equ:prelim_causal_boundary}
        \int_0^\infty e^{-\epsilon t}e^{\ii\sigma\lambda t}e^{-\ii\tau t}\ud t = \frac{1}{\epsilon + \ii(\tau - \sigma\lambda)} = \frac{-\ii}{\tau - \sigma\lambda - \ii\epsilon}.
    \end{equation}
    We first consider the region $\sigma=+$, $\tau\geq0$, where
    the denominator can vanish as $\epsilon\downarrow0$. Writing
    $z=\tau-\ii\epsilon$, we separate the pole from an elliptic term
    by means of the identity
    \begin{equation*}
        \frac{1}{\lambda(z-\lambda)} = \frac{2}{z^2 - \lambda^2} + \frac{1}{\lambda(z+\lambda)},
    \end{equation*}
    which is valid for every $\lambda>0$.
    For fixed tangential frequency $p$ let $\kappa$ be the
    root of $\kappa^2=z^2-p^2-2$ with $\Im\kappa>0$. On the odd
    subspace, $(z^2-\Lambda^2)^{-1}=-(-\px^2-\kappa^2)^{-1}$
    is the negative of the Dirichlet resolvent on the half-line.
    As $\epsilon\downarrow0$ the root tends to
    $-\sqrt{\tau^2-p^2-2}$ above the threshold
    $\tau=\sqrt{p^2+2}$, to zero at the threshold, and to
    $\ii\sqrt{p^2+2-\tau^2}$ below it.
    The estimate \eqref{equ:prelim_resolvent_bound} is uniform in all three cases. For the second term, $\Re z \geq 0$ implies $|z + \lambda| \geq \lambda$ and hence
    \begin{equation*}
        \sup_{\xi,p} \frac{\jap{\xi}}{\lambda(\xi,p)\,|z + \lambda(\xi,p)|} \leq \sup_{\xi,p}\frac{\jap{\xi}}{\lambda(\xi,p)^2} \leq 1,
    \end{equation*}
    so that this  term maps $L^2_x$ into $H^1_x$ uniformly. Since multiplication by $\rho$ is bounded on $H^1_x$ and $\rho \leq 1$, it satisfies the same weighted bound as \eqref{equ:prelim_resolvent_bound}. If $\sigma\tau\leq0$, then
    $|\tau-\sigma\lambda-\ii\epsilon|\geq\lambda$, so that the full
    multiplier is elliptic with the same bound. The case
    $\sigma=-$, $\tau<0$ follows from the case just proved by the substitution
    $(\tau,\sigma)\mapsto(-\tau,-\sigma)$ and complex conjugation. Denoting by $\widehat F(\tau,x,p)$ the Fourier transform in $(t,y)$, we conclude
    \begin{equation*}
        \bigl\| \rho\,\widehat{w_{\sigma,\epsilon}}(\tau,\cdot,p) \bigr\|_{H^1_x} \lesssim \bigl\| \rho^{-1}\widehat F(\tau,\cdot,p) \bigr\|_{L^2_x}
    \end{equation*}
    with implicit constant independent of $\tau$, $p$, and $\epsilon$.
    In particular the bound persists as $\epsilon\downarrow0$ when
    $\sigma\tau>0$ and $\tau^2=p^2+2$, since at this threshold the limiting
    Dirichlet kernel in Step~2 is $\min(x,s)$.
    Multiplying by $\jap{p}^{\frac{1}{2}}$ and using Plancherel's theorem
in $(t,y)$, we obtain
\[
    \bigl\|J_y^{\frac{1}{2}}(\rho w_{\sigma,\epsilon})
    \bigr\|_{L^2_tH_x^1L_y^2}
    \lesssim
    \|\rho^{-1}J_y^{\frac{1}{2}}F\|_{L^2_{t,x,y}}.
\]
In view of \eqref{equ:prelim_mixed_local}, this gives
\[
    \|J_x^{\frac{1}{2}}(\rho w_{\sigma,\epsilon})
    \|_{L^2_tH^{\frac{1}{2}}_{x,y}}
    \lesssim
    \|\rho^{-1}J_y^{\frac{1}{2}}F\|_{L^2_{t,x,y}},
\]
uniformly in $\epsilon>0$.

For smooth compactly supported odd $F$, dominated convergence
in the Duhamel integral gives
$w_{\sigma,\epsilon}\to w_\sigma$ in
$C_{\mathrm{loc}}(I;H^1_{x,y})$ as $\epsilon\downarrow0$.
By weak compactness and lower semicontinuity, we deduce that
\[
    \|J_x^{\frac{1}{2}}(\rho w_\sigma)\|_{L^2_t(I;H^{\frac{1}{2}}_{x,y})}
    \lesssim
    \|\rho^{-1}J_y^{\frac{1}{2}}F\|_{L^2_{t,x,y}}.
\]
By density and the energy estimate proved in Step~1,
the bound extends to all odd sources satisfying
$\rho^{-1}J_y^{\frac{1}{2}}F\in L^2_{t,x,y}$.
This completes the proof.
\end{proof}

\section{Spacetime norms and the coupled bootstrap} \label{sec:bootstrap}

In this section we establish global spacetime bounds for the
internal mode and the radiation. The two components must be
estimated together. Indeed, by the linear estimates of the
previous section, the contribution of $Ga^2$ to the radiation
is controlled by $\|a^2\|_{L^2_tH^{\frac{1}{2}}_y}$, while the estimate
for this norm relies in turn on the radiation generated near
the resonant normal frequency $\xi=2$.

We first introduce the spacetime norms and formulate the main
estimates in Propositions~\ref{prop:internal_square}
and~\ref{prop:radiation}, whose proofs are given in
Sections~\ref{sec:internal} and~\ref{sec:radiation}, respectively.
We then combine these estimates to obtain the global bounds
in Proposition~\ref{prop:global_spacetime}.
\subsection{Spacetime norms} \label{subsec:bootstrap_norms}

Let $I=[t_0,t_1]$ or $I=[t_0,\infty)$. For the radiation half Klein--Gordon waves
$U=(U_+,U_-)$ we set
\begin{equation} \label{equ:bootstrap_Z}
    \|U\|_{\calZ(I)} := \bigl\| \Lambda U \bigr\|_{L^\infty_t(I;L^2_{x,y})} + \bigl\| J^{\frac{1}{2}}U \bigr\|_{L^4_{t,x,y}(I\times\bbR^2)} + \bigl\| J_x^{\frac{1}{2}}(\rho U) \bigr\|_{L^2_t(I;H^{\frac{1}{2}}_{x,y})}.
\end{equation}
The same notation applies to a single half-wave. The weight
$\rho=\jap{x}^{-4}$ restricts the third term to a neighborhood of the
wall. For a source $F=F_1+F_2+F_3$ the corresponding norms are
\begin{equation} \label{equ:bootstrap_source_norms}
  \|F_1\|_{L^1_t(I;L^2_{x,y})},\qquad
  \|\rho^{-1}J_y^{\frac{1}{2}}F_2\|_{L^2_{t,x,y}(I\times\bbR^2)},\qquad
  \|J^{\frac{1}{2}}F_3\|_{L^{\frac{4}{3}}_{t,x,y}(I\times\bbR^2)}.
\end{equation}
The second norm applies to $Ga^2$ because
$\rho^{-1}G\in L^2_x$. The third applies to products of three radiation
factors. Indeed, the fractional Leibniz rule at each time and H\"older's
inequality in time give
\[
  \|J^{\frac{1}{2}}(v^3)\|_{L^{\frac{4}{3}}_{t,x,y}}
  \lesssim \|J^{\frac{1}{2}}v\|_{L^4_{t,x,y}}\|v\|_{L^4_{t,x,y}}^2.
\]
We shall also need $\|J^{\frac{1}{2}}F\|_{L^2_{t,x,y}}$ when the source occurs
as an input to the radiation normal form.
\begin{proposition} \label{prop:bootstrap_linear}
    Let $w_\sigma$ and $F_\sigma$ be odd in $x$ and satisfy $(\pt - \ii\sigma\Lambda)w_\sigma = \Lambda^{-1}F_\sigma$ on $I$. For every decomposition $F_\sigma = F_{\sigma,1} + F_{\sigma,2} + F_{\sigma,3}$, set $w = (w_+,w_-)$ and $F_j = (F_{+,j},F_{-,j})$ for $j=1,2,3$. Then we have
    \begin{equation} \label{equ:bootstrap_linear_bound}
        \begin{aligned}
            \|w\|_{\calZ(I)} \lesssim \biggl( &\bigl\| \Lambda w(t_0) \bigr\|_{L^2_{x,y}} + \bigl\| F_1 \bigr\|_{L^1_t(I;L^2_{x,y})} + \bigl\| (\rho^{-1}J_y^{\frac{1}{2}}F_2) \bigr\|_{L^2_{t,x,y}(I\times\bbR^2)} + \bigl\| J^{\frac{1}{2}}F_3 \bigr\|_{L^{\frac{4}{3}}_{t,x,y}(I\times\bbR^2)} \biggr).
        \end{aligned}
    \end{equation}
    If $I = [1,\infty)$ and a fixed decomposition has finite norms \eqref{equ:bootstrap_source_norms}, then the profiles $e^{-\ii\sigma t\Lambda}w_\sigma(t)$ converge in the norm $\|\Lambda\,\cdot\,\|_{L^2_{x,y}}$ as $t \to \infty$.
\end{proposition}
\begin{proof}
    Since the projection onto odd functions is bounded with norm
    at most one in each of the spaces in
    \eqref{equ:bootstrap_source_norms}, we may assume that
    each $F_{\sigma,j}$ is odd in $x$. By Duhamel's formula,
    \begin{equation}\label{equ:bootstrap_proof_duhamel}
        w_\sigma(t)
        =e^{\ii\sigma(t-t_0)\Lambda}w_\sigma(t_0)
        +\sum_{j=1}^3\int_{t_0}^t
        e^{\ii\sigma(t-s)\Lambda}\Lambda^{-1}
        F_{\sigma,j}(s)\ud s.
    \end{equation}
    The estimate \eqref{equ:bootstrap_linear_bound} follows
    from unitarity and Lemmas~\ref{lem:prelim_homogeneous}
    and~\ref{lem:prelim_retarded}.

    Suppose now that $I=[1,\infty)$. For $t_2\geq t_1\geq T$,
    using \eqref{equ:prelim_dual}, we have
    \[
        \begin{aligned}
            &\|\Lambda(e^{-\ii\sigma t_2\Lambda}w_\sigma(t_2)
            -e^{-\ii\sigma t_1\Lambda}w_\sigma(t_1))\|_{L^2_{x,y}}=\Big\|\int_{t_1}^{t_2}
            e^{-\ii\sigma s\Lambda}F_\sigma(s)\ud s
            \Big\|_{L^2_{x,y}}\\
            &\quad\lesssim
            \|F_{\sigma,1}\|_{L^1_t([T,\infty);L^2_{x,y})}
            +\|\rho^{-1}J_y^{\frac{1}{2}}F_{\sigma,2}\|
            _{L^2_{t,x,y}([T,\infty)\times\bbR^2)}\\
            &\qquad\quad
            +\|J^{\frac{1}{2}}F_{\sigma,3}\|
            _{L^{\frac{4}{3}}_{t,x,y}([T,\infty)\times\bbR^2)}.
        \end{aligned}
    \]
    By assumption, the right-hand side tends to zero as
    $T\to\infty$. Thus $e^{-\ii\sigma t\Lambda}w_\sigma(t)$
    converges in $H^1_{x,y}$.
\end{proof}

\subsection{The main bootstrap propositions} \label{subsec:bootstrap_propositions}

Since $v=W(U_++U_-)$, Lemmas~\ref{lem:prelim_spectral}(v)
and~\ref{lem:prelim_weights} give, using
$\|h\|_{L^2_xH_y^{\frac{1}{2}}}\le\|h\|_{H^{\frac{1}{2}}_{x,y}}$,
\begin{equation} \label{equ:bootstrap_internal_radiation_sizes}
    \bigl\| \rho v \bigr\|_{L^2_t(I;L^2_xH^{\frac{1}{2}}_y)} + \|v\|_{L^4_t(I;W^{\frac{1}{2},4}_{x,y})} \lesssim \|U\|_{\calZ(I)}.
\end{equation}
For $I = [1,T]$ we use only the two bootstrap quantities
\begin{equation} \label{equ:bootstrap_sizes}
    \begin{aligned}
        Z_T &:= \|U\|_{\calZ(I)}, \\
        A_T &:= \bigl\| a^2 \bigr\|_{L^2_t(I;H^{\frac{1}{2}}_y)} + \bigl\| f^2 \bigr\|_{L^2_t(I;H^{\frac{1}{2}}_y)}.
    \end{aligned}
\end{equation}
Since $\|a\|_{L^4_{t,y}}^2=\|a^2\|_{L^2_{t,y}}$ and
$H^{\frac{1}{2}}_y\hookrightarrow L^2_y$, we also have
$\|a\|_{L^4_{t,y}}^2+\|f\|_{L^4_{t,y}}^2\leq A_T$.
Both $Z_T$ and $A_T$ are finite and continuous in $T$ on compact
intervals. This follows from the embedding
$H^1_{x,y}\hookrightarrow W^{\frac{1}{2},4}_{x,y}$, the bound
\[
    \|J_x^{\frac{1}{2}}(\rho U(t))\|_{H^{\frac{1}{2}}_{x,y}}\leq
       \|\rho U(t)\|_{H^1_{x,y}}\lesssim\|U(t)\|_{H^1_{x,y}},
\]
and the fact that $a,f\in C(I;H^1_y)$ by
Proposition~\ref{prop:prelim_energy}.
We also use the uniform energy bound of that proposition in the form
\begin{equation} \label{equ:bootstrap_eps_a}
    \eps_a := \|a\|_{L^\infty_t(I;H^1_y)} \lesssim \eps_0.
\end{equation}
Unlike $Ga^2$, the quadratic radiation source
$W^*\Pc(Hv^2)$ is not localized in the normal variable.
We measure its contribution to the profile near the resonant normal frequency $\xi=2$ by
\begin{equation} \label{equ:bootstrap_GammaT}
    \Gamma_T := \Bigl\| \chi_0(D_x)\int_1^T e^{-\ii t\Lambda}\Gamma(U,U)(t)\ud t \Bigr\|_{L^2_{x,y}},
\end{equation}
where $\Gamma(U,U)=W^*\Pc(Hv^2)$ as in \eqref{equ:prelim_F_Gamma}, and
$\chi_0$ is the cutoff about $|\xi|=2$ fixed after
Lemma~\ref{lem:prelim_distorted}. We estimate $\Gamma_T$ in terms of
$Z_T$ and $A_T$ by the radiation normal form. The internal estimate,
proved in Section~\ref{sec:internal}, uses $\Gamma_T$ together with
the local smoothing and Strichartz norms of $v$.

\begin{proposition} \label{prop:internal_square}
    There exists $\delta_1 > 0$ such that the following holds. Let $u$ be the solution of Proposition~\ref{prop:prelim_energy} with $\eps_0 \leq \delta_1$, and let $I = [1,T]$. Then
    \begin{equation} \label{equ:bootstrap_internal_square}
        \begin{aligned}
            A_T \lesssim \Bigl( &\eps_0 + \Gamma_T + \eps_0\bigl\| \rho v \bigr\|_{L^2_t(I;L^2_xH^{\frac{1}{2}}_y)} + \eps_0\|v\|_{L^4_t(I;W^{\frac{1}{2},4}_{x,y})}^2 + \|v\|_{L^4_t(I;W^{\frac{1}{2},4}_{x,y})}^3 \Bigr).
        \end{aligned}
    \end{equation}
    The implicit constant is independent of $T$.
\end{proposition}

Section~\ref{sec:radiation} gives the converse bound and the estimate for $\Gamma_T$.

\begin{proposition} \label{prop:radiation}
    On every interval $I = [1,T]$ on which $Z_T \leq 1$ and $\eps_a \leq 1$, we have
    \begin{equation} \label{equ:bootstrap_radiation}
        Z_T \lesssim \bigl( \eps_{v,0} + A_T \bigr) + \bigl( \eps_aZ_T + Z_T^2 + A_TZ_T + Z_T^3 \bigr), \qquad \eps_{v,0} := E_0\bigl( v(1), \pt v(1) \bigr),
    \end{equation}
    and
    \begin{equation} \label{equ:bootstrap_GammaT_bound}
        \Gamma_T \lesssim \bigl( Z_T^2 + A_TZ_T + Z_T^3 \bigr).
    \end{equation}
    The implicit constant is independent of $T$.
\end{proposition}

\subsection{Global spacetime bounds} \label{subsec:bootstrap_proof}

The source $Ga^2$ contributes $C A_T$ to the radiation estimate. In
the estimate for $A_T$, however, the endpoint radiation profiles are
controlled by the relative energy. The only remaining occurrence of
$A_T$ on the right is then $C A_T Z_T$, from $\Gamma_T$.
\begin{proposition} \label{prop:global_spacetime}
    After decreasing $\delta_0$ in Proposition~\ref{prop:prelim_energy},
    the solution satisfies
    \begin{equation} \label{equ:bootstrap_global_spacetime}
        \|U\|_{\calZ([1,\infty))} + \|U^\nf\|_{\calZ([1,\infty))} + \bigl\| a^2 \bigr\|_{L^2_t([1,\infty);H^{\frac{1}{2}}_y)} + \bigl\| f^2 \bigr\|_{L^2_t([1,\infty);H^{\frac{1}{2}}_y)} \lesssim \eps_0.
    \end{equation}
\end{proposition}
\begin{proof}
    We first take smooth odd data with $\eps_0>0$. The case
    $\eps_0=0$ follows from uniqueness. The functions $T\mapsto Z_T,A_T$
    are continuous, and \eqref{equ:prelim_low_energy} gives
    $\eps_a+\eps_{v,0}\lesssim\eps_0$.

    \medskip
    \noindent \emph{Step 1. The coupled inequalities.}
    Put $X(T)=Z_T+A_T$. Suppose that $X(T)\le1$, that
    $\eps_0\le\min(1,\delta_1)$, and that the energy bound gives
    $\eps_a\le1$. In \eqref{equ:bootstrap_internal_square}, the two
    norms of $v$ are at most a constant times $Z_T$ by
    \eqref{equ:bootstrap_internal_radiation_sizes}. Substitution of
    \eqref{equ:bootstrap_GammaT_bound} gives
    \[
       A_T\lesssim \eps_0 + (Z_T^2+A_T Z_T+Z_T^3)
                        +\eps_0 Z_T+\eps_0 Z_T^2+Z_T^3 .
    \]
    Since $\eps_0 Z_T^2\le Z_T^2$, we can choose $C_0\ge1$ independent
    of $T$ to dominate the constants here, in the energy bounds for
    $\eps_a$, $\eps_{v,0}$ and $X(1)$, and in
    \eqref{equ:bootstrap_radiation} after substituting
    $\eps_a+\eps_{v,0}\lesssim\eps_0$. Then
    \begin{align}
     Z_T&\le C_0(\eps_0+A_T)
          +C_0(\eps_0 Z_T+Z_T^2+A_T Z_T+Z_T^3),\label{equ:bootstrap_coupled1}\\
     A_T&\le C_0(\eps_0+\eps_0 Z_T+Z_T^2+A_T Z_T+Z_T^3).
              \label{equ:bootstrap_coupled2}
    \end{align}
    For $C_0 Z_T\le\frac{1}{2}$, move $C_0 A_T Z_T$ to the left to obtain
    \begin{equation}\label{equ:bootstrap_proof_AT}
     A_T\le2C_0(\eps_0+\eps_0 Z_T+Z_T^2+Z_T^3).
    \end{equation}
    Add $A_T$ to \eqref{equ:bootstrap_coupled1} and use
    \eqref{equ:bootstrap_proof_AT} to estimate the linear term
    $(1+C_0)A_T$. Since $Z_T^3\le Z_T^2$ and
    $A_T Z_T\le X(T)^2$, this yields
    \[
    \begin{aligned}
      X(T)
       &\le C_0\bigl(\eps_0+\eps_0X(T)+3X(T)^2\bigr)+2C_0(1+C_0)\bigl(\eps_0+\eps_0X(T)+2X(T)^2\bigr).
    \end{aligned}
    \]
    In particular, with $C=8(1+C_0)^2$ we have
    \begin{equation}\label{equ:bootstrap_total}
      X(T)\le C\bigl(\eps_0+\eps_0 X(T)+X(T)^2\bigr).
    \end{equation}
    To identify $X(1)$, observe that $A_T$ and the
    finite-exponent time norms in $Z_T$ tend to zero as $T\downarrow1$,
    so $X(1)=\|\Lambda U(1)\|_{L^2_{x,y}}\le C_0\eps_0$.

    \medskip
    \noindent\emph{Step 2. Continuity argument.}
    We set $\Mb=2C$ and decrease $\delta_0$ so that
    \begin{equation}\label{equ:bootstrap_proof_threshold}
        \delta_0\leq\delta_1,\qquad
        \Mb\delta_0\leq\min(1,(2C_0)^{-1}),\qquad
        C\delta_0(1+\Mb)\leq\frac{1}{4} .
    \end{equation}
    The first two conditions in \eqref{equ:bootstrap_proof_threshold}
    ensure $\eps_0\le\min(1,\delta_1)$, $\eps_a\le C_0\eps_0\le1$,
    $X(T)\le1$, and $C_0 Z_T\le\frac{1}{2}$ whenever $X(T)\le\Mb\eps_0$.
    On such an interval \eqref{equ:bootstrap_total} and the last
    condition in \eqref{equ:bootstrap_proof_threshold} give
    \[
        X(T)\leq C\eps_0+C\eps_0(1+\Mb)X(T)
           \leq\frac{1}{2}\Mb\eps_0+\frac{1}{4}\Mb\eps_0
           =\frac{3}{4}\Mb\eps_0 .
    \]
    Since $X(1)\leq\frac{\Mb\eps_0}{2}$ and $X$ is continuous throughout
    the lifespan of the global energy solution, a first time at
    which $X(T)=\Mb\eps_0$ is impossible. The quadratic correction
    is bounded by $CZ_T^2$ by \eqref{equ:radiation_B_Z}, so
    $\|U^\nf\|_{\calZ([1,T])}\leq Z_T+CZ_T^2$. Taking $T\to\infty$ proves
    \eqref{equ:bootstrap_global_spacetime} for smooth data.

    \medskip
    \noindent \emph{Step 3. Passage to energy data.}
    We approximate both initial fields by smooth radial Fourier
    cutoffs valued in $[0,1]$ and converging pointwise to $1$.
    These cutoffs preserve oddness and give initial energy norms at most
    $\eps_0$. Proposition~\ref{prop:prelim_energy} gives convergence
    on $[1,T]$ in the energy norm. The radiation half Klein--Gordon waves converge
    in $C([1,T];H^1_{x,y})$, and \eqref{equ:radiation_B_energy_product}
    yields the same convergence for the corrected half Klein--Gordon waves. For any
    field $w$ on this interval, we have
    \[
       \|w\|_{\calZ([1,T])}
       \lesssim (1+(T-1)^{\frac{1}{4}}+(T-1)^{\frac{1}{2}})
            \|w\|_{C([1,T];H^1_{x,y})}.
    \]
    The $L^4$ term follows from $H^1_{x,y}\hookrightarrow
    W^{\frac{1}{2},4}_{x,y}$. For the smoothing term, Plancherel gives
    \[
       \|J_x^{\frac{1}{2}}(\rho w)\|_{H^{\frac{1}{2}}_{x,y}}^2
       =\int_{\bbR^2}\jap{\xi}\jap{(\xi,p)}
         |\widehat{\rho w}(\xi,p)|^2\ud\xi\ud p
       \leq \|\rho w\|_{H^1_{x,y}}^2\lesssim\|w\|_{H^1_{x,y}}^2.
    \]
    The squares of $a$ and $f$ converge on $[1,T]$ in
    $L_t^2H_y^{\frac{1}{2}}$ by \eqref{equ:prelim_internal_product} and the
    convergence of $a,f$ in $C([1,T];H_y^1)$. Letting $T\to\infty$, we
    obtain \eqref{equ:bootstrap_global_spacetime}.
\end{proof}
\section{Control of the internal mode} \label{sec:internal}

In this section we prove Proposition~\ref{prop:internal_square}.
We estimate the interactions near the frequency diagonal
using their coupling to the radiation through the Fermi golden rule,
and those away from the diagonal using bilinear dispersion.
To apply the latter estimate to the nonlinear evolution,
we first remove the quadratic self-interaction $\alpha a^2$
from the equation for $f$ by a normal form transformation.
\subsection{Normal form for the internal half Klein--Gordon wave} \label{subsec:internal_nf}

Equation \eqref{equ:prelim_f_equation} reads
\begin{equation*}
    (\pt - \ii\sigma\omega(D_y))f_\sigma = \Theta_\sigma, \qquad \Theta_\sigma = \frac{\sigma}{2\ii}\omega(D_y)^{-1}N_a, \qquad \sigma \in \{\pm1\}.
\end{equation*}
We use \eqref{equ:prelim_coefficients} to separate the terms in the source according to the number of radiation factors,
\begin{equation} \label{equ:internal_source_expansion}
    \begin{aligned}
        N_a&=\alpha a^2+\calC_a-\calR_v,\\
        \calC_a&:=\beta a^3+2a\jap{G,v}_x-3a^2\jap{Y^3,v}_x,\\
        \calR_v&:=3\jap{HY,v^2}_x+3a\jap{Y^2,v^2}_x+\jap{Y,v^3}_x.
    \end{aligned}
\end{equation}
We start by observing that for a half Klein--Gordon wave $g$ with forcing $\omega(D_y)^{-1}N$,
the off-diagonal estimate below involves the quantity
\[
    \int_I\|N(t)\|_{L^{\frac{4}{3}}_y}\|g(t)\|_{L^4_y}\ud t
    \leq
    \|N\|_{L^{\frac{4}{3}}_{t,y}}\|g\|_{L^4_{t,y}}.
\]
The $L^4_{t,y}$ bound we seek for the internal wave
is sufficient to estimate the cubic term and the leading
coupling to radiation. Indeed,
\[
    \begin{aligned}
        \|a^3\|_{L^{\frac{4}{3}}_{t,y}}
        &=\|a\|_{L^4_{t,y}}^3,\qquad
        \|a\jap{G,v}_x\|_{L^{\frac{4}{3}}_{t,y}}
        \leq\|a\|_{L^4_{t,y}}
              \|\jap{G,v}_x\|_{L^2_{t,y}},
    \end{aligned}
\]
where $\|\jap{G,v}_x\|_{L^2_{t,y}}$ is controlled by
local smoothing.
The terms in $\calR_v$ contain at least two factors of $v$
and are estimated separately in $L^1_tL^2_y$.
In contrast, the $L^4_{t,y}$ bound on $a$ yields
$a^2\in L^2_{t,y}$ but does not give an
$L^{\frac{4}{3}}_{t,y}$ bound for $a^2$ uniformly in $I$.
We therefore eliminate the quadratic term $\alpha a^2$
by a normal form transformation before applying the
off-diagonal estimate.

At input frequencies $k,\ell$ the product phase is
$\sigma\omega(k)+\tau\omega(\ell)$ and the output frequency is
$\omega(k+\ell)$. To cancel the term $\frac{\alpha\omega(D_y)^{-1}a^2}{2\ii}$
in the equation for $f$, we set
\begin{equation} \label{equ:internal_symbols}
    \begin{aligned}
        \Phi_{\sigma\tau}(k,\ell) &:= \sigma\omega(k) + \tau\omega(\ell) - \omega(k+\ell), \\
        n_{\sigma\tau}(k,\ell) &:= -\frac{\alpha}{2\,\omega(k+\ell)\,\Phi_{\sigma\tau}(k,\ell)}.
    \end{aligned}
\end{equation}
With the bilinear multiplier convention
\eqref{equ:prelim_bilinear_convention}, we define
the quadratic correction
\begin{equation}\label{equ:internal_Q2_definition}
    Q_2(f):=\sum_{\sigma,\tau\in\{\pm1\}}
    T_{n_{\sigma\tau}}(f_\sigma,f_\tau),
\end{equation}
and the corrected half-wave is
\begin{equation} \label{equ:internal_z_definition}
    z := f - Q_2(f).
\end{equation}
The phases from \eqref{equ:internal_symbols} do not vanish. Indeed, we have 
\begin{equation*}
    \omega(k) + \omega(\ell) \geq \bigl( (k+\ell)^2 + 4\mu^2 \bigr)^{\frac{1}{2}} > \omega(k+\ell),
\end{equation*}
and also $\omega(k) < \omega(p) + \omega(\ell)$ and $\omega(\ell) < \omega(p) + \omega(k)$, respectively. Hence, we have
\begin{equation} \label{equ:internal_phase_signs}
    \Phi_{++} > 0, \qquad \Phi_{+-} < 0, \qquad \Phi_{-+} < 0, \qquad \Phi_{--} = -\omega(k) - \omega(\ell) - \omega(p) < 0.
\end{equation}
At large parallel frequencies the positive phase may be small.
For instance, we have $\Phi_{++}(k,k)=\frac{3\mu^2}{2\omega(k)+\omega(2k)}$.
However, the factor $\omega(2k)^{-1}$ in \eqref{equ:internal_symbols} can compensate
for this loss. We will treat all frequency and sign combinations in
Lemma~\ref{lem:internal_multipliers} below. We have the following normal form transformation:
\begin{lemma} \label{lem:internal_nf_identity}
    The corrected half-wave $z = f - Q_2(f)$ satisfies
    \begin{equation} \label{equ:internal_z_exact}
        (\pt - \ii\omega(D_y))z = \frac{1}{2\ii}\omega(D_y)^{-1}(\calC_a-\calR_v) - \sum_{\sigma,\tau}\Bigl[ T_{n_{\sigma\tau}}(\Theta_\sigma, f_\tau) + T_{n_{\sigma\tau}}(f_\sigma, \Theta_\tau) \Bigr].
    \end{equation}
\end{lemma}
\begin{proof}
    We compute the time derivative of each bilinear term in $Q_2(f)$. By \eqref{equ:prelim_f_equation} and the definition of the bilinear multipliers, we have
    \begin{equation} \label{equ:internal_proof_nf_derivative}
        (\pt - \ii\omega(D_y))T_{n_{\sigma\tau}}(f_\sigma, f_\tau) = T_{\ii\Phi_{\sigma\tau}n_{\sigma\tau}}(f_\sigma, f_\tau) + T_{n_{\sigma\tau}}(\Theta_\sigma, f_\tau) + T_{n_{\sigma\tau}}(f_\sigma, \Theta_\tau).
    \end{equation}
    The normal-form coefficient was chosen so that
    \[
        \ii\Phi_{\sigma\tau}(k,\ell)n_{\sigma\tau}(k,\ell)
        =\frac{\alpha}{2\ii\omega(k+\ell)},
        \qquad
        \sum_{\sigma,\tau}f_\sigma f_\tau
        =(f_++f_-)^2=a^2.
    \]
    Summing \eqref{equ:internal_proof_nf_derivative} over $\sigma$ and $\tau$ gives
    \[
        \begin{aligned}
            (\pt-\ii\omega(D_y))Q_2(f)
            &= \frac{\alpha}{2\ii}\omega(D_y)^{-1}(a^2)
                +\sum_{\sigma,\tau\in\{\pm1\}}
            \Bigl[T_{n_{\sigma\tau}}(\Theta_\sigma,f_\tau)
                  +T_{n_{\sigma\tau}}(f_\sigma,\Theta_\tau)\Bigr].
        \end{aligned}
    \]
    Subtracting this from \eqref{equ:prelim_f_equation} with \(\sigma=+1\)
    and using \eqref{equ:internal_source_expansion} gives \eqref{equ:internal_z_exact}.
\end{proof}
To better represent the nonlinear terms in \eqref{equ:internal_z_exact}, we define the following symbols
\begin{equation} \label{equ:internal_t_symbols}
 \begin{aligned}
 t^{(1)}_{\sigma\tau}(k,\ell)
   &:=\frac{\omega(k+\ell)n_{\sigma\tau}(k,\ell)}{\omega(k)},\qquad
 t^{(2)}_{\sigma\tau}(k,\ell)
:=\frac{\omega(k+\ell)n_{\sigma\tau}(k,\ell)}{\omega(\ell)}.
 \end{aligned}
\end{equation}
As a consequence, we can write the equation of $z$ in the following form:
\begin{corollary} \label{cor:internal_z_forcing}
    The corrected half-wave \(z\) satisfies
    \begin{equation} \label{equ:internal_z_forcing}
        (\pt-\ii\omega(D_y))z=\omega(D_y)^{-1}N_z+H_z,
    \end{equation}
    where
    \[
        \begin{aligned}
            N_z &:= \frac{1}{2\ii}\calC_a
                - \frac{1}{2\ii}\sum_{\sigma,\tau\in\{\pm1\}}\Bigl[
                    \sigma T_{t^{(1)}_{\sigma\tau}}(\alpha a^2+\calC_a,f_\tau)
                    +\tau T_{t^{(2)}_{\sigma\tau}}(f_\sigma,\alpha a^2+\calC_a)\Bigr],\\
            H_z &:= -\frac{1}{2\ii}\omega(D_y)^{-1}\calR_v
                + \frac{1}{2\ii}\sum_{\sigma,\tau\in\{\pm1\}}\Bigl[
                    \sigma T_{n_{\sigma\tau}}(\omega(D_y)^{-1}\calR_v,f_\tau)
                    +\tau T_{n_{\sigma\tau}}(f_\sigma,\omega(D_y)^{-1}\calR_v)\Bigr].
        \end{aligned}
    \]
\end{corollary}
\begin{proof}
    By \eqref{equ:internal_source_expansion},
    \(\Theta_\sigma=\frac{\sigma}{2\ii}\omega(D_y)^{-1}(\alpha a^2+\calC_a-\calR_v)\).
    The definitions in \eqref{equ:internal_t_symbols} give
    \[
        \begin{aligned}
            T_{n_{\sigma\tau}}\bigl(\omega(D_y)^{-1}(\alpha a^2+\calC_a),f_\tau\bigr)
            &=\omega(D_y)^{-1}T_{t^{(1)}_{\sigma\tau}}(\alpha a^2+\calC_a,f_\tau),\\
            T_{n_{\sigma\tau}}\bigl(f_\sigma,\omega(D_y)^{-1}(\alpha a^2+\calC_a)\bigr)
            &=\omega(D_y)^{-1}T_{t^{(2)}_{\sigma\tau}}(f_\sigma,\alpha a^2+\calC_a).
        \end{aligned}
    \]
    Substituting into \eqref{equ:internal_z_exact} gives \eqref{equ:internal_z_forcing}.
\end{proof}
We will control \(N_z\) in \(L^{\frac{4}{3}}_{t,y}\) and \(H_z\) in \(L^1_tH^1_y\). See Lemma~\ref{lem:internal_forcing} below. To estimate the quadratic correction \(Q_2\) and the nonlinear forcing terms, we need the following estimates for the bilinear multiplier.

\begin{lemma} \label{lem:internal_multipliers}
Let $1<p_1,p_2,q<\infty$ with $\frac{1}{q}=\frac{1}{p_1}+\frac{1}{p_2}$.
For $b\in\{n_{\sigma\tau},t^{(1)}_{\sigma\tau},t^{(2)}_{\sigma\tau}\}$,
\begin{align}
 \|T_b(g,h)\|_{L^q_y}
 &\lesssim\|g\|_{L^{p_1}_y}\|h\|_{L^{p_2}_y},
 \label{equ:internal_multiplier_holder}\\
 \|T_b(g,h)\|_{L^q_y}+\|T_b(h,g)\|_{L^q_y}
 &\lesssim\|g\|_{H^1_y}^{\frac{1}{3}}\|g\|_{L^4_y}^{\frac{2}{3}}\|h\|_{L^q_y}
 \lesssim\|g\|_{H^1_y}\|h\|_{L^q_y}.
 \label{equ:internal_multiplier_energy_input}
\end{align}
For $n=n_{\sigma\tau}$ and $s\geq 0$,
\begin{equation} \label{equ:internal_multiplier_leibniz}
 \begin{aligned}
 \|J_y^sT_n(g,h)\|_{L^q_y}
 \lesssim{}&\|J_y^sg\|_{L^{p_1}_y}\|h\|_{L^{p_2}_y}
     +\|g\|_{L^{p_1}_y}\|J_y^sh\|_{L^{p_2}_y},
 \end{aligned}
\end{equation}
and
\begin{equation} \label{equ:internal_multiplier_H1}
 \|T_n(g,h)\|_{H^1_y}
 \lesssim\|g\|_{H^1_y}\|h\|_{H^1_y}.
\end{equation}
\end{lemma}

We will prove Lemma~\ref{lem:internal_multipliers} in Section~\ref{subsubsec:internal_scalar_multipliers}.

\subsubsection{Estimates for the quadratic correction}\label{subsubsec:internal_reconstruction}

The multiplier bounds give estimates for the quadratic correction \(Q_2\) and for the differences between the squares of the original and corrected waves.

\begin{corollary} \label{cor:internal_reconstruction}
For \(g\in H^1_y\), let \(Q_2(g)\) be defined by \eqref{equ:internal_Q2_definition} with \(g_+=g\) and \(g_-=\bar g\). Then
\begin{equation} \label{equ:internal_scalar_Q}
    \|Q_2(g)\|_{H^1_y} \lesssim \|g\|_{H^1_y}^2,
    \qquad
    \|Q_2(g)\|_{L^2_y} \lesssim \|g\|_{L^4_y}^2.
\end{equation}
For the solution \(f\) on a time interval \(I\subset[1,\infty)\), if $\eps_0$ is sufficiently small, then
\begin{equation} \label{equ:internal_L4_comparison}
    \begin{aligned}
        \|Q_2(f)(t)\|_{L^4_y} &\lesssim \eps_0\|f(t)\|_{L^4_y},\\
        \|z-f\|_{L^4_{t,y}} &\lesssim \eps_0\|f\|_{L^4_{t,y}},\\
        \sup_{t\in I}\|z(t)\|_{H^1_y} &\lesssim \eps_0,
    \end{aligned}
\end{equation}
and
\begin{equation} \label{equ:internal_reconstruction}
    \bigl\|f^2-z^2\bigr\|_{L^2_t(I;H^{\frac{1}{2}}_y)}
     +\bigl\|(f+\bar f)^2-(z+\bar z)^2\bigr\|_{L^2_t(I;H^{\frac{1}{2}}_y)}
     \lesssim\eps_0\|f\|_{L^4_{t,y}(I\times\bbR)}^2,
\end{equation}
with implicit constants independent of the time interval \(I\).
\end{corollary}
\begin{proof}
Taking \((p_1,p_2,q)=(4,4,2)\) in \eqref{equ:internal_multiplier_holder} gives
\[
 \|Q_2(g)\|_{L^2_y}
 \leq \sum_{\sigma,\tau}\|T_{n_{\sigma\tau}}(g_\sigma,g_\tau)\|_{L^2_y}
 \lesssim \|g\|_{L^4_y}^2.
\]
Differentiating \(T_{n_{\sigma\tau}}(g_\sigma,g_\tau)\) in \(y\) and applying
\eqref{equ:internal_multiplier_energy_input} with \(q=2\) gives
\[
 \begin{aligned}
 \|T_{n_{\sigma\tau}}(g_\sigma,g_\tau)\|_{H^1_y}
 &\lesssim \|T_{n_{\sigma\tau}}(g_\sigma,g_\tau)\|_{L^2_y}
      +\|T_{n_{\sigma\tau}}(\partial_yg_\sigma,g_\tau)\|_{L^2_y}
      +\|T_{n_{\sigma\tau}}(g_\sigma,\partial_yg_\tau)\|_{L^2_y}\\
 &\lesssim \|g\|_{H^1_y}^{\frac{4}{3}}\|g\|_{L^4_y}^{\frac{2}{3}}.
 \end{aligned}
\]
Summing over \(\sigma,\tau\) and using Gagliardo--Nirenberg with the \(L^2_y\) bound
from \eqref{equ:internal_scalar_Q} gives
\begin{equation} \label{equ:internal_Q_tame_proof}
 \begin{aligned}
 \|Q_2(g)\|_{H^1_y}
 &\lesssim\|g\|_{H^1_y}^{\frac{4}{3}}\|g\|_{L^4_y}^{\frac{2}{3}}
  \lesssim\|g\|_{H^1_y}^2,\\
 \|Q_2(g)\|_{L^\infty_y}
 &\lesssim \|Q_2(g)\|_{L^2_y}^{\frac{1}{2}}\|Q_2(g)\|_{H^1_y}^{\frac{1}{2}}
  \lesssim \|g\|_{H^1_y}^{\frac{2}{3}}\|g\|_{L^4_y}^{\frac{4}{3}}.
 \end{aligned}
\end{equation}
By \eqref{equ:internal_multiplier_energy_input} and
\eqref{equ:prelim_low_energy},
\[
 \begin{aligned}
 \|Q_2(f)(t)\|_{L^4_y}
 &\le\sum_{\sigma,\tau}
     \|T_{n_{\sigma\tau}}(f_\sigma(t),f_\tau(t))\|_{L^4_y}
     \lesssim\|f(t)\|_{H^1_y}\|f(t)\|_{L^4_y}
  \lesssim\eps_0\|f(t)\|_{L^4_y},\\
 \|z(t)-f(t)\|_{L^4_y} &= \|Q_2(f)(t)\|_{L^4_y}.
 \end{aligned}
\]
Taking the \(L^4_t\) norm gives the second bound in \eqref{equ:internal_L4_comparison}.
By \eqref{equ:prelim_low_energy} and \eqref{equ:internal_scalar_Q},
\[
    \|z(t)\|_{H^1_y}
    \leq \|f(t)\|_{H^1_y}+\|Q_2(f)(t)\|_{H^1_y}
    \lesssim \eps_0+\eps_0^2\lesssim\eps_0.
\]
We also have
\[
 \begin{aligned}
 f^2-z^2&=2fQ_2(f)-Q_2(f)^2,\\
 (f+\bar f)^2-(z+\bar z)^2
 &=2(f+\bar f)\bigl(Q_2(f)+\overline{Q_2(f)}\bigr)
     -\bigl(Q_2(f)+\overline{Q_2(f)}\bigr)^2.
 \end{aligned}
\]
Using
\(\|u^2\|_{H^{\frac{1}{2}}_y}\lesssim \|u\|_{L^\infty_y}\|u\|_{L^2_y}^{\frac{1}{2}}\|u\|_{H^1_y}^{\frac{1}{2}}
\lesssim\|u\|_{L^2_y}\|u\|_{H^1_y}\) and interpolating, we obtain
\[
 \begin{aligned}
 &\|f^2-z^2\|_{H^{\frac{1}{2}}_y}
   +\|(f+\bar f)^2-(z+\bar z)^2\|_{H^{\frac{1}{2}}_y}\\
 &\lesssim
 \bigl(\|f\|_{L^\infty_y}\|Q_2(f)\|_{L^2_y}\bigr)^{\frac{1}{2}}
 \bigl(\|f\|_{L^\infty_y}\|Q_2(f)\|_{H^1_y}
      +\|f\|_{H^1_y}\|Q_2(f)\|_{L^\infty_y}\bigr)^{\frac{1}{2}}
 +\|Q_2(f)\|_{L^2_y}\|Q_2(f)\|_{H^1_y}\\
 &\lesssim
 \bigl(\|f(t)\|_{H^1_y}+\|f(t)\|_{H^1_y}^2\bigr)\|f(t)\|_{L^4_y}^2
 \lesssim(\eps_0+\eps_0^2)\|f(t)\|_{L^4_y}^2,
 \end{aligned}
\]
where the second inequality uses \eqref{equ:internal_scalar_Q},
\eqref{equ:internal_Q_tame_proof}, and Gagliardo--Nirenberg.
Taking the $L_t^2(I)$ norm proves \eqref{equ:internal_reconstruction}.
\end{proof}

\subsubsection{The forcing of the corrected internal half-wave} \label{subsec:internal_forcing}

In this subsection, we give estimates for the nonlinear terms of \eqref{equ:internal_z_forcing}.

\begin{lemma} \label{lem:internal_forcing}
    Let $\eps_0$ be sufficiently small and let $I = [1,T]$. Then we have
    \begin{equation}\label{equ:internal_radiation_remainder}
        \begin{aligned}
            \bigl\| \calR_v \bigr\|_{L^1_t(I;L^2_y)}
            &\lesssim (1+\eps_0)\bigl\|\rho v\bigr\|_{L^2_t(I;L^2_xH^{\frac{1}{2}}_y)}^2
                + \bigl\|\rho v\bigr\|_{L^2_t(I;L^2_xH^{\frac{1}{2}}_y)}
                  \|v\|_{L^4_t(I;W^{\frac{1}{2},4}_{x,y})}^2,\\
            \bigl\| \calR_v \bigr\|_{L^2_{t,y}(I\times\bbR)}
            &\lesssim \eps_0\bigl\| \calR_v \bigr\|_{L^1_t(I;L^2_y)}^{\frac{1}{2}},
        \end{aligned}
    \end{equation}
    and
    \begin{equation}\label{equ:internal_coupling_cubic_bounds}
        \begin{aligned}
            \bigl\| \calC_a \bigr\|_{L^{\frac{4}{3}}_{t,y}(I\times\bbR)}
            &\lesssim \|f\|_{L^4_{t,y}(I\times\bbR)}^3
                + \|f\|_{L^4_{t,y}(I\times\bbR)}
                  \bigl\|\rho v\bigr\|_{L^2_t(I;L^2_xH^{\frac{1}{2}}_y)},\\
            \bigl\| \calC_a \bigr\|_{L^2_{t,y}(I\times\bbR)}
            &\lesssim \eps_0\Bigl(
                \|f\|_{L^4_{t,y}(I\times\bbR)}^2
                + \bigl\|\rho v\bigr\|_{L^2_t(I;L^2_xH^{\frac{1}{2}}_y)}
                \Bigr).
        \end{aligned}
    \end{equation}
    For \(N_z\) and \(H_z\) defined in Corollary~\ref{cor:internal_z_forcing}, we have
    \begin{equation} \label{equ:internal_Hz}
        \|H_z\|_{L^1_t(I;H^1_y)} \lesssim \bigl\| \calR_v \bigr\|_{L^1_t(I;L^2_y)}.
    \end{equation}
    \begin{align}
        \|N_z\|_{L^{\frac{4}{3}}_{t,y}(I\times\bbR)}
        &\lesssim \|f\|_{L^4_{t,y}(I\times\bbR)}^3
            +\|f\|_{L^4_{t,y}(I\times\bbR)}
             \bigl\|\rho v\bigr\|_{L^2_t(I;L^2_xH^{\frac{1}{2}}_y)},
        \label{equ:internal_Nz}\\
        \bigl\|(\pt-\ii\omega(D_y))z\bigr\|_{L^2_t(I;H^1_y)}
        &\lesssim \eps_0\Bigl(
            \|f\|_{L^4_{t,y}(I\times\bbR)}^2
            +\bigl\|\rho v\bigr\|_{L^2_t(I;L^2_xH^{\frac{1}{2}}_y)}
            +\bigl\|\calR_v\bigr\|_{L^1_t(I;L^2_y)}^{\frac{1}{2}}
            \Bigr).
        \label{equ:internal_Fz}
    \end{align}
\end{lemma}
\begin{proof}
    We first estimate the terms that are at least quadratic in $v$, and then the cubic self-interaction and coupling terms. All spacetime norms in this proof are taken on $I$.

    \medskip
    \noindent \emph{Proof of \eqref{equ:internal_radiation_remainder}.}
    At each fixed time we set
    \begin{equation*}
        h_v(y) := \|\rho v(t,\cdot,y)\|_{L^2_x}.
    \end{equation*}
    Using $H^{\frac{1}{2}}_y \hookrightarrow L^4_y$, we obtain
    \begin{equation*}
        \|h_v\|_{L^2_y}+\|h_v\|_{L^4_y}
        \lesssim \|\rho v(t)\|_{L^2_xH^{\frac{1}{2}}_y}.
    \end{equation*}
    Since $\rho^{-2}HY$, $\rho^{-2}Y^2$, and $\rho^{-1}Y$ are bounded, we have
    \begin{equation*}
        \begin{aligned}
            &\bigl\| \jap{HY,v^2}_x \bigr\|_{L^2_y}
                + \bigl\| a\jap{Y^2,v^2}_x \bigr\|_{L^2_y}
                \lesssim (1+\eps_0)\|h_v\|_{L^4_y}^2, \\
            &\bigl\| \jap{Y,v^3}_x \bigr\|_{L^2_y}
                \lesssim \|h_v\|_{L^4_y}\|v(t)\|_{L^8_yL^4_x}^2
                \lesssim \|\rho v(t)\|_{L^2_xH^{\frac{1}{2}}_y}
                \|v(t)\|_{W^{\frac{1}{2},4}_{x,y}}^2,
        \end{aligned}
    \end{equation*}
    where Minkowski's inequality and the one-dimensional Sobolev embedding in $y$ give
    \begin{equation*}
        \|v(t)\|_{L^8_yL^4_x}
        \leq \|v(t)\|_{L^4_xL^8_y}
        \lesssim \|v(t)\|_{W^{\frac{1}{2},4}_{x,y}}.
    \end{equation*}
    Integrating the quadratic terms with time exponents $(2,2)$ and
    the cubic term with exponents $(2,4,4)$ proves the $L^1_t(I;L^2_y)$
    bound in \eqref{equ:internal_radiation_remainder}.
    The energy bound also gives
    \begin{equation*}
        \begin{aligned}
            &\sup_{t\in I}
                \bigl\| \calR_v \bigr\|_{L^2_y}
                \lesssim \sup_{t\in I}\Bigl[
                (1+\|a(t)\|_{L^\infty_y})\|v(t)\|_{L^4_{x,y}}^2
                + \|v(t)\|_{L^6_{x,y}}^3
                \Bigr]
                \lesssim \eps_0^2.
        \end{aligned}
    \end{equation*}
    Consequently,
    \begin{equation*}
        \begin{aligned}
            &\bigl\| \calR_v \bigr\|_{L^2_{t,y}(I\times\bbR)}^2
                \leq
                \bigl\| \calR_v \bigr\|_{L^1_t(I;L^2_y)}
                \times \sup_{t\in I}
                \bigl\| \calR_v \bigr\|_{L^2_y}
                \lesssim \eps_0^2
                \bigl\| \calR_v \bigr\|_{L^1_t(I;L^2_y)}.
        \end{aligned}
    \end{equation*}
    This proves \eqref{equ:internal_radiation_remainder}.

    \medskip
    \noindent \emph{Proof of \eqref{equ:internal_coupling_cubic_bounds}.}
    The localized projections satisfy
    \begin{equation*}
        \begin{aligned}
            &\bigl\|\jap{G,v}_x\bigr\|_{L^2_{t,y}(I\times\bbR)}
                + \bigl\|\jap{Y^3,v}_x\bigr\|_{L^2_{t,y}(I\times\bbR)}
                \lesssim \bigl\|\rho v\bigr\|_{L^2_t(I;L^2_xH^{\frac{1}{2}}_y)}.
        \end{aligned}
    \end{equation*}
    Since $|a|\leq2|f|$ and $\|a\|_{L^\infty_{t,y}(I\times\bbR)}\lesssim \eps_0$, H\"older's inequality gives
    \begin{equation*}
        \begin{aligned}
            &\bigl\| \calC_a \bigr\|_{L^{\frac{4}{3}}_{t,y}(I\times\bbR)}
                \lesssim \Bigl(
                \|a\|_{L^4_{t,y}(I\times\bbR)}^3
                + \|a\|_{L^4_{t,y}(I\times\bbR)}
                    \bigl\|\jap{G,v}_x\bigr\|_{L^2_{t,y}(I\times\bbR)} \\
            &\qquad\qquad
                + \|a\|_{L^\infty_{t,y}(I\times\bbR)}
                    \|a\|_{L^4_{t,y}(I\times\bbR)}
                    \bigl\|\jap{Y^3,v}_x\bigr\|_{L^2_{t,y}(I\times\bbR)}
                \Bigr) \\
            &\qquad \lesssim \Bigl(
                \|f\|_{L^4_{t,y}(I\times\bbR)}^3
                + \|f\|_{L^4_{t,y}(I\times\bbR)}
                    \bigl\|\rho v\bigr\|_{L^2_t(I;L^2_xH^{\frac{1}{2}}_y)}
                \Bigr).
        \end{aligned}
    \end{equation*}
    \begin{equation*}
        \begin{aligned}
            &\bigl\| \calC_a \bigr\|_{L^2_{t,y}(I\times\bbR)}
                \lesssim \Bigl(
                \|a\|_{L^\infty_{t,y}(I\times\bbR)}
                    \|a^2\|_{L^2_{t,y}(I\times\bbR)}
                + \|a\|_{L^\infty_{t,y}(I\times\bbR)}
                    \bigl\|\jap{G,v}_x\bigr\|_{L^2_{t,y}(I\times\bbR)} \\
            &\qquad\qquad
                + \|a\|_{L^\infty_{t,y}(I\times\bbR)}^2
                    \bigl\|\jap{Y^3,v}_x\bigr\|_{L^2_{t,y}(I\times\bbR)}
                \Bigr) \\
            &\qquad \lesssim \eps_0\Bigl(
                \|f\|_{L^4_{t,y}(I\times\bbR)}^2
                + \bigl\|\rho v\bigr\|_{L^2_t(I;L^2_xH^{\frac{1}{2}}_y)}
                \Bigr).
        \end{aligned}
    \end{equation*}
    This is \eqref{equ:internal_coupling_cubic_bounds}.

    \medskip
    \noindent \emph{Proof of \eqref{equ:internal_Hz} and \eqref{equ:internal_Nz}.}
    By Lemma~\ref{lem:internal_multipliers} and the energy bound \eqref{equ:prelim_low_energy},
    \begin{equation*}
        \begin{aligned}
            \|H_z(t)\|_{H^1_y}
            &\lesssim (1+\eps_0)\|\calR_v(t)\|_{L^2_y},\\
            \|N_z(t)\|_{L^{\frac{4}{3}}_y}
            &\lesssim (1+\eps_0)\|\calC_a(t)\|_{L^{\frac{4}{3}}_y}
                          + \|f(t)\|_{L^4_y}^3.
        \end{aligned}
    \end{equation*}
    In the bilinear terms of \(N_z\), we use \(L^2_y\times L^4_y\to L^{\frac{4}{3}}_y\)
    for the contributions with \(a^2\) and \(L^{\frac{4}{3}}_y\times H^1_y\to L^{\frac{4}{3}}_y\)
    for those with \(\calC_a\). Taking the \(L^1_t\) norm gives
    \eqref{equ:internal_Hz}. Taking the \(L^{\frac{4}{3}}_t\) norm and using
    \eqref{equ:internal_coupling_cubic_bounds} gives
    \begin{equation*}
        \begin{aligned}
            \|N_z\|_{L^{\frac{4}{3}}_{t,y}(I\times\bbR)}
            &\lesssim \|\calC_a\|_{L^{\frac{4}{3}}_{t,y}(I\times\bbR)}
                         +\|f\|_{L^4_{t,y}(I\times\bbR)}^3\\
            &\lesssim \|f\|_{L^4_{t,y}(I\times\bbR)}^3
                         +\|f\|_{L^4_{t,y}(I\times\bbR)}
                          \|\rho v\|_{L^2_t(I;L^2_xH^{\frac{1}{2}}_y)}.
        \end{aligned}
    \end{equation*}

    \medskip
    \noindent \emph{Proof of \eqref{equ:internal_Fz}.}
    The bound \(\|\omega(D_y)^{-1}h\|_{H^1_y}\lesssim\|h\|_{L^2_y}\) implies
    \begin{align*}
            &\bigl\|(\pt-\ii\omega(D_y))f\bigr\|_{L^2_t(I;H^1_y)}
                \lesssim \|N_a\|_{L^2_{t,y}(I\times\bbR)} \\
            &\qquad \lesssim \Bigl(
                \|f\|_{L^4_{t,y}(I\times\bbR)}^2
                + \eps_0\bigl\|\rho v\bigr\|_{L^2_t(I;L^2_xH^{\frac{1}{2}}_y)}
                + \eps_0
                    \bigl\|\calR_v\bigr\|_{L^1_t(I;L^2_y)}^{\frac{1}{2}}
                \Bigr), \displaybreak[1]\\
            &\bigl\|(\pt-\ii\omega(D_y))z\bigr\|_{L^2_t(I;H^1_y)}
                \lesssim \Bigl(
                \bigl\|\calC_a\bigr\|_{L^2_{t,y}(I\times\bbR)}
                + \bigl\|\calR_v\bigr\|_{L^2_{t,y}(I\times\bbR)}
                + \eps_0\bigl\|(\pt-\ii\omega(D_y))f\bigr\|_{L^2_t(I;H^1_y)}
                \Bigr) \\
            &\qquad \lesssim \eps_0\Bigl(
                \|f\|_{L^4_{t,y}(I\times\bbR)}^2
                + \bigl\|\rho v\bigr\|_{L^2_t(I;L^2_xH^{\frac{1}{2}}_y)}
                + \bigl\|\calR_v\bigr\|_{L^1_t(I;L^2_y)}^{\frac{1}{2}}
                \Bigr),
    \end{align*}
    where in the first line we used $\|\alpha a^2\|_{L^2_{t,y}(I\times\bbR)}\lesssim \|f\|_{L^4_{t,y}(I\times\bbR)}^2$, \eqref{equ:internal_coupling_cubic_bounds}, and \eqref{equ:internal_radiation_remainder}.
\end{proof}

\subsubsection{Scalar multiplier estimates} \label{subsubsec:internal_scalar_multipliers}

In this subsection, we prove Lemma~\ref{lem:internal_multipliers}.

\begin{proof}[Proof of Lemma~\ref{lem:internal_multipliers}]

\medskip
\noindent\emph{1. Rationalizations.}
Write $p=k+\ell$ and define
\[
 R(k,\ell):=3\mu^2+4(k^2+k\ell+\ell^2)
 =3\mu^2+2(k^2+\ell^2)+2p^2.
\]
Using $\omega(s)^2=\mu^2+s^2$ and $\sigma^2=\tau^2=1$, we have
\begin{align*}
 &\Phi_{\sigma\tau}(k,\ell)
       [\sigma\omega(k)+\tau\omega(\ell)+\omega(p)]
     =[\sigma\omega(k)+\tau\omega(\ell)]^2-\omega(p)^2
     =\mu^2+2\sigma\tau\omega(k)\omega(\ell)-2k\ell,
 \end{align*}
and
\begin{align*}
 &[2\sigma\tau\omega(k)\omega(\ell)+\mu^2-2k\ell]
   [2\sigma\tau\omega(k)\omega(\ell)-\mu^2+2k\ell]
     =4\omega(k)^2\omega(\ell)^2-(\mu^2-2k\ell)^2\\
 &\qquad=4(\mu^2+k^2)(\mu^2+\ell^2)
          -\mu^4+4\mu^2k\ell-4k^2\ell^2
     =\mu^2[3\mu^2+4(k^2+k\ell+\ell^2)]
          =\mu^2R(k,\ell)>0.
\end{align*}
Consequently,
\begin{equation} \label{equ:internal_cm_phase}
 \frac{1}{\Phi_{\sigma\tau}(k,\ell)}
 =\frac{[\sigma\omega(k)+\tau\omega(\ell)+\omega(p)]
        [2\sigma\tau\omega(k)\omega(\ell)+2k\ell-\mu^2]}
       {\mu^2R(k,\ell)}.
\end{equation}
The numerator needed below satisfies
\begin{align*}
 &[\sigma\omega(k)+\tau\omega(\ell)]
       [2\sigma\tau\omega(k)\omega(\ell)+2k\ell-\mu^2]\\
 &\qquad=\sigma\omega(k)[2\omega(\ell)^2+2k\ell-\mu^2]
          +\tau\omega(\ell)[2\omega(k)^2+2k\ell-\mu^2]\\
 &\qquad=\sigma\omega(k)(\mu^2+2\ell p)
          +\tau\omega(\ell)(\mu^2+2kp)
     =\mu^2[\sigma\omega(k)+\tau\omega(\ell)]
          +2p[\sigma\ell\omega(k)+\tau k\omega(\ell)].
\end{align*}
Thus
\begin{equation} \label{equ:internal_cm_n}
 \begin{aligned}
 n_{\sigma\tau}(k,\ell)=-\frac{\alpha}{2\mu^2}\Bigg[
 &\frac{2\sigma\tau\omega(k)\omega(\ell)+2k\ell-\mu^2}{R}
     +\frac{2p}{\omega(p)}
       \frac{\sigma\ell\omega(k)+\tau k\omega(\ell)}{R}
     +\frac{\mu^2}{\omega(p)}
       \frac{\sigma\omega(k)+\tau\omega(\ell)}{R}
 \Bigg].
 \end{aligned}
\end{equation}
For $t^{(1)}_{\sigma\tau}$, division of the same numerator by
$\omega(k)$ gives
\begin{align*}
 &\frac{[\sigma\omega(k)+\tau\omega(\ell)+\omega(p)]
        [2\sigma\tau\omega(k)\omega(\ell)+2k\ell-\mu^2]}
       {\omega(k)}\\
 &\qquad=\sigma(\mu^2+2\ell p)
       +\frac{\tau\mu^2\omega(\ell)}{\omega(k)}
       +\frac{2\tau kp\omega(\ell)}{\omega(k)}
     +2\sigma\tau\omega(\ell)\omega(p)
       +\frac{(2k\ell-\mu^2)\omega(p)}{\omega(k)}.
\end{align*}
Hence
\begin{equation} \label{equ:internal_cm_t1}
 \begin{aligned}
 t^{(1)}_{\sigma\tau}(k,\ell)=-\frac{\alpha}{2\mu^2}\Bigg[
 &\frac{\sigma(\mu^2+2\ell p)}{R}
  +\frac{\mu^2}{\omega(k)}
       \frac{\tau\omega(\ell)-\omega(p)}{R}+\frac{2k}{\omega(k)}
       \frac{\tau p\omega(\ell)+\ell\omega(p)}{R}
  +\frac{2\sigma\tau\omega(\ell)\omega(p)}{R}
 \Bigg].
 \end{aligned}
\end{equation}
The symmetry of the two inputs gives
\[
 \begin{aligned}
 \Phi_{\sigma\tau}(k,\ell)&=\Phi_{\tau\sigma}(\ell,k),\qquad
 R(k,\ell)=R(\ell,k),\\
 t^{(2)}_{\sigma\tau}(k,\ell)&=t^{(1)}_{\tau\sigma}(\ell,k),\qquad
 T_{t^{(2)}_{\sigma\tau}}(g,h)=T_{t^{(1)}_{\tau\sigma}}(h,g).
 \end{aligned}
\]

\medskip
\noindent\emph{2. Factorization of the symbols.}
For $a,b\in\{k,\ell,p\}$, using
$\omega(a)=\mu^2\omega(a)^{-1}+a[a\omega(a)^{-1}]$ gives
\begin{align*}
 \frac{\omega(a)}{R}
 &=\frac{\mu^2}{R}\frac{1}{\omega(a)}
      +\frac{a}{R}\frac{a}{\omega(a)},\\
 \frac{\omega(a)\omega(b)}{R}
 &=\frac{\mu^4}{R}\frac{1}{\omega(a)}\frac{1}{\omega(b)}
   +\frac{\mu^2a}{R}\frac{a}{\omega(a)}\frac{1}{\omega(b)}
     +\frac{\mu^2b}{R}\frac{1}{\omega(a)}\frac{b}{\omega(b)}
   +\frac{ab}{R}\frac{a}{\omega(a)}\frac{b}{\omega(b)}.
\end{align*}
Therefore, applying these expansions to \eqref{equ:internal_cm_n} and
\eqref{equ:internal_cm_t1}, we can write each symbol as a finite linear combination of
\begin{equation} \label{equ:internal_cm_factorization}
 m_0(k+\ell)\frac{P(k,\ell)}{R(k,\ell)}m_1(k)m_2(\ell),
\end{equation}
where $P(k,\ell)$ is a polynomial in $k$ and $\ell$ with $\deg P\le 2$, and each $m_j(s)$ is one of
\[
 1,\qquad \omega(s)^{-1},\qquad s\omega(s)^{-1}.
\]
Hence we have
\begin{equation} \label{equ:internal_cm_operator_factorization}
 T_{m_0(k+\ell)\left(\frac{P}{R}\right)m_1(k)m_2(\ell)}(g,h)
 =m_0(D_y)T_{\frac{P}{R}}\bigl(m_1(D_y)g,m_2(D_y)h\bigr).
\end{equation}
By the classical one-dimensional Mikhlin multiplier theorem, \(m_j(D_y)\)
is bounded on \(W^{s,r}_y\) for \(s\in\mathbb R\) and \(1<r<\infty\).
So it suffices
to prove the corresponding estimates for \(T_{\frac{P}{R}}\).

\medskip
\noindent\emph{3. Bounds for \(T_{\frac{P}{R}}\).}
For a multi-index $\gamma=(\gamma_1,\gamma_2)$, let
$\partial^\gamma=\partial_k^{\gamma_1}\partial_\ell^{\gamma_2}$.
The polynomial identities
\[
 \begin{gathered}
 3\mu^2+2(k^2+\ell^2)\le R\le3\mu^2+6(k^2+\ell^2),\\
 \partial_kR=8k+4\ell,\qquad \partial_\ell R=4k+8\ell,\\
 \partial_k^2R=\partial_\ell^2R=8,\qquad
 \partial_k\partial_\ell R=4,\qquad
 \partial^\gamma R=0\quad(|\gamma|\ge3)
 \end{gathered}
\]
imply
\[
 \begin{aligned}
 |\partial^\gamma R|
   &\lesssim_\gamma(1+|k|+|\ell|)^{2-|\gamma|},\qquad
 |\partial^\gamma P|
   \lesssim_{\gamma,P}(1+|k|+|\ell|)^{2-|\gamma|}.
 \end{aligned}
\]
Induction on $|\gamma|$ therefore yields
\begin{equation} \label{equ:internal_R_symbol_bounds}
\begin{aligned}
 |\partial^\gamma R^{-1}|
 &\lesssim_\gamma(1+|k|+|\ell|)^{-2-|\gamma|},\\
 \left|\partial^\gamma\frac{P}{R}\right|
 &\le\sum_{\beta\le\gamma}\binom{\gamma}{\beta}
       |\partial^\beta P|\,|\partial^{\gamma-\beta}R^{-1}|\lesssim_{\gamma,P}(1+|k|+|\ell|)^{-|\gamma|}.
\end{aligned}
\end{equation}
Thus $\frac{P}{R}$ is a Coifman--Meyer symbol of order zero.
By the Coifman--Meyer multiplier theorem (see, e.g., \cite[Section~2.13]{muscalu_schlag}
and \cite[Theorem~1.1]{miyachi_tomita}), we have
\begin{align}
 \|T_{\frac{P}{R}}(u,v)\|_{L^q_y}
 &\lesssim\|u\|_{L^{p_1}_y}\|v\|_{L^{p_2}_y},
 \label{equ:internal_cm_core_holder}\\
 \|T_{\frac{P}{R}}(u,v)\|_{L^q_y}
 +\|T_{\frac{P}{R}}(v,u)\|_{L^q_y}
 &\lesssim\|u\|_{L^\infty_y}\|v\|_{L^q_y},\qquad 1<q<\infty.
 \label{equ:internal_cm_core_endpoint}
\end{align}

The factorization \eqref{equ:internal_cm_operator_factorization} transfers
\eqref{equ:internal_cm_core_holder} to \eqref{equ:internal_multiplier_holder}.
For \eqref{equ:internal_multiplier_energy_input}, apply
\eqref{equ:internal_cm_core_endpoint} and the Gagliardo--Nirenberg inequality. For \(s>0\), the inhomogeneous fractional Leibniz estimate
\cite[Corollary~2.6]{naibo_thomson} for \(T_{\frac{P}{R}}\) and commutation
with \(J_y^s\) in \eqref{equ:internal_cm_operator_factorization} give
\eqref{equ:internal_multiplier_leibniz}. The case \(s=0\) follows from
\eqref{equ:internal_multiplier_holder}. Finally, differentiating \(T_n(g,h)\)
in \(y\) and applying \eqref{equ:internal_multiplier_energy_input} with \(q=2\)
to each term gives \eqref{equ:internal_multiplier_H1}.
\end{proof}

\subsection{Near- and off-diagonal frequency decomposition}\label{subsec:internal_square_decomposition}

We now start to estimate $z^2$ through equation \eqref{equ:internal_z_forcing}. To do so, we decompose $z^2$ into a near-diagonal part and an off-diagonal part. We first define the frequency cutoff used in this decomposition.

For the two input frequencies $k,\ell$, we define
\begin{equation*}
    p = k + \ell, \qquad r = \frac{k-\ell}{2}, \qquad k = \frac{p}{2} + r, \qquad \ell = \frac{p}{2} - r.
\end{equation*}
We set
\begin{equation} \label{equ:internal_Omega}
    \Omega(\xi,p) := \bigl( 2 + \xi^2 + p^2 \bigr)^{\frac{1}{2}}, \qquad \Omega_2(p) := 2\omega\left(\frac{p}{2}\right) = \bigl( 6 + p^2 \bigr)^{\frac{1}{2}},
\end{equation}
so that $\Omega(2,p) = \Omega_2(p)$ is the frequency of the second harmonic. 
We fix $\theta \in C^\infty_c((-d_0,d_0))$ with $0 \leq \theta \leq 1$ and $\theta = 1$ near zero, where $0 < d_0 < 1$ is a fixed small constant chosen below, and we set
\begin{equation} \label{equ:internal_filter}
    \begin{gathered}
        \eta_p(\tau) := \theta\bigl( \Omega_2(p)(\tau - \Omega_2(p)) \bigr), \\
        h(p,r) := \omega\left(\frac{p}{2}+r\right) + \omega\left(\frac{p}{2}-r\right), \qquad m(p,r) := \eta_p\bigl( h(p,r) \bigr).
    \end{gathered}
\end{equation}
For the square of a given function $g$, we define its near-diagonal part as 
\begin{equation} \label{equ:internal_bd}
    \widehat{b_d(g)}(t,p) := \frac{1}{\sqrt{2\pi}}\int_\bbR m(p,r)\,\widehat g\left(t,\frac{p}{2}+r\right)\,\widehat g\left(t,\frac{p}{2}-r\right)\ud r,
\end{equation}
and its off-diagonal part as
\begin{equation} \label{equ:internal_bo}
    b_o(g) := g^2 - b_d(g).
\end{equation}
In the bilinear multiplier convention \eqref{equ:prelim_bilinear_convention},
we write
\[
    m_d(k,\ell):=m\left(k+\ell,\frac{k-\ell}{2}\right),
    \qquad b_d(g)=T_{m_d}(g,g),\qquad b_o(g)=T_{1-m_d}(g,g).
\]
The subscript $d$ refers to the region near the diagonal $k = \ell$, where the Klein--Gordon group velocities $\omega'(k)$ and $\omega'(\ell)$ are close, and the subscript $o$ to its smooth complement. We have the following identity
\begin{equation} \label{equ:internal_pair_identity}
    h(p,r)^2 - p^2 - 4\mu^2 = \frac{2\mu^2(k-\ell)^2}{\omega(k)\omega(\ell) + k\ell + \mu^2}.
\end{equation}
Since $\omega(k)\omega(\ell) + k\ell + \mu^2 > 0$, this identity gives $h(p,r) \geq \Omega_2(p)$, with equality precisely when $r=0$. Using $\omega''(q)=\mu^2\omega(q)^{-3}$ and Taylor's formula, we obtain
\begin{equation*}
    h(p,r)-\Omega_2(p)
    =\int_0^{|r|}(|r|-s)
       \bigl[\omega''\left(\frac{p}{2}+s\right)+\omega''\left(\frac{p}{2}-s\right)\bigr]\ud s
    \sim\frac{r^2}{\jap p^3},\qquad |r|\leq\frac{1}{4}\jap p.
\end{equation*}
Thus
$\Omega_2(p)(h(p,r)-\Omega_2(p))\sim \frac{r^2}{\jap{p}^2}$ there.
Hence, for sufficiently small $d_0$, there exist constants $c_1$, $c_2$ such that
\begin{equation*}
    m(p,r)=1\quad\text{if }|r|\leq c_1\jap p,
    \qquad
    \supp m\subset\{|r|\leq c_2\jap p\},
    \qquad 0<c_1<c_2<\frac{1}{4}.
\end{equation*}

Applying \eqref{equ:internal_bd} and \eqref{equ:internal_bo} with $g=z$, we obtain the decomposition
\begin{equation} \label{equ:internal_z2_decomposition}
    z^2 = \underbrace{b_d(z)}_{\text{near-diagonal part}} + \underbrace{b_o(z)}_{\text{off-diagonal part}}.
\end{equation}
We estimate the two terms separately. Near the diagonal
$k=\ell$, the normal spectral energy of the quadratic
interaction is close to $4\mu^2=6$, at which the
Fermi golden rule coefficient is positive.  Hence we control the near-diagonal part by the radiation estimate. Away from $k=\ell$, separation of the group
velocities gives a bilinear spacetime estimate. After estimating $z^2$, we use Corollary~\ref{cor:internal_reconstruction}
and the modulus estimate at the end of Subsection~\ref{subsec:internal_proof}
to obtain the corresponding estimates for $f^2$ and $a^2$.

\subsection{Control of the near-diagonal part by radiation} \label{subsec:internal_observability}

In this subsection, we estimate the near-diagonal part $b_d(z)$. For a scalar function $w(t,y)$ we define the frequency-localized radiation profile associated with the source $Gw$,
\begin{equation} \label{equ:internal_observation}
    \bigl( \calO_I[w] \bigr)(\xi,p) := \chi_0(\xi)\,\wtilG(\xi)\int_Ie^{-\ii t\Omega(\xi,p)}\,\widehat w(t,p)\ud t, \qquad \xi > 0, \ p \in \bbR,
\end{equation}
where $\chi_0$ is the cutoff fixed after Lemma~\ref{lem:prelim_distorted}
and $\widehat w(t,p)$ is the Fourier transform in $y$. By Lemma~\ref{lem:prelim_distorted}(i), the identity $W^*e^{-\ii tB} = e^{-\ii t\Lambda}W^*$, and the fact that $G$ depends only on $x$, the norm $\|\calO_I[w]\|_{L^2_{\xi,p}}$ coincides with
\begin{equation*}
    \Bigl\| \chi_0(D_x)\int_Ie^{-\ii t\Lambda}W^*(Gw)(t)\ud t \Bigr\|_{L^2_{x,y}}.
\end{equation*}

Thus $\calO_I[w]$ is the contribution of the source $Gw$ to the
radiation profile, restricted to normal frequencies near $\xi=2$. The estimate below bounds the near-diagonal part by this
radiation profile. The coupling condition used here is
\begin{equation*}
    \wtilG(2)\ne0,
\end{equation*}
which is the Fermi golden rule condition for the one-dimensional $\phi^4$ kink.
\begin{lemma} \label{lem:internal_observability}
    Let $I=[t_0,t_1]$ be bounded and let $d_0$ be sufficiently small.
    Assume $z \in C(I;H^1_y)$ with $F_z := (\pt - \ii\omega(D_y))z \in L^2_t(I;H^1_y)$, and set $M := \sup_I\|z\|_{H^1_y}$. Then, with a constant independent of $I$,
    \begin{equation} \label{equ:internal_observability}
        \bigl\| b_d(z) \bigr\|_{L^2_t(I;H^{\frac{1}{2}}_y)} \lesssim \Bigl( \bigl\| \calO_I\bigl[ (z+\bar z)^2 \bigr] \bigr\|_{L^2_{\xi,p}} + M^2 + M\|F_z\|_{L^2_t(I;H^1_y)} \Bigr).
    \end{equation}
\end{lemma}
\begin{proof}
    \noindent \emph{Step 1. Decomposition and estimate of the main term.}
    Fix $p$ and recall $k=\frac{p}{2}+r$ and $\ell=\frac{p}{2}-r$. By
    \eqref{equ:internal_filter} and \eqref{equ:internal_bd}, the spatial Fourier
    transform of $b_d(z)$ is
    \begin{equation*}
        \widehat{b_d(z)}(t,p)
        =\frac{1}{\sqrt{2\pi}}\int_\bbR \eta_p\bigl(\omega(k)+\omega(\ell)\bigr)
            \widehat z(t,k)\widehat z(t,\ell)\ud r.
    \end{equation*}
    For a given time interval $I$, we define the temporal Fourier transform on $I$ as
    \begin{equation*}
        w_I(\tau) := \int_I e^{-\ii t\tau}w(t)\ud t.
    \end{equation*}
    Applying this transform to $\widehat{b_d(z)}(t,p)$ gives
    \begin{equation*}
        \widehat{b_d(z)}_I(\tau,p)
        =\frac{1}{\sqrt{2\pi}}\int_\bbR \eta_p\bigl(\omega(k)+\omega(\ell)\bigr)
            \Bigl(\int_I e^{-\ii t\tau}
               \widehat z(t,k)\widehat z(t,\ell)\ud t\Bigr)\ud r.
    \end{equation*}

    Set $z_+=z$, $z_-=\bar z$, and
    $h_{\sigma_1\sigma_2}=\sigma_1\omega(k)+\sigma_2\omega(\ell)$
    for $\sigma_1,\sigma_2\in\{\pm1\}$. For sufficiently small $d_0$, the input cutoff satisfies
    \begin{equation*}
        \eta_p(h_{++})=\eta_p\bigl(\omega(k)+\omega(\ell)\bigr),\qquad
        \eta_p(h_{\sigma_1\sigma_2})=0
        \quad\text{if }(\sigma_1,\sigma_2)\ne(+,+).
    \end{equation*}
    Indeed, $h_{--}\leq-\Omega_2(p)$. The evenness of $\omega$ and the
    bound $|\omega'|\leq1$ give $|h_{+-}|,|h_{-+}|\leq|p|$, while
    $\Omega_2(p)-|p|=\frac{6}{\Omega_2(p)+|p|}\geq\frac{3}{\Omega_2(p)}$ and the
    cutoff vanishes unless $|\tau-\Omega_2(p)|<\frac{d_0}{\Omega_2(p)}$.
    Adding the three vanishing terms, we obtain
    \begin{equation*}
        \widehat{b_d(z)}_I(\tau,p)
        =\frac{1}{\sqrt{2\pi}}\sum_{\sigma_1,\sigma_2}\int_\bbR
          \eta_p(h_{\sigma_1\sigma_2})
          [\widehat{z_{\sigma_1}}(\cdot,k)
           \widehat{z_{\sigma_2}}(\cdot,\ell)]_I(\tau)\ud r.
    \end{equation*}

   The product of two free Klein--Gordon half-waves
with input frequencies $k$ and $\ell$ has the
oscillatory factor $e^{\ii t h_{\sigma_1\sigma_2}(k,\ell)}$.  Its full-line temporal transform is therefore
    supported at $\tau=h_{\sigma_1\sigma_2}$. This
    correspondence motivates us to replace the input cutoff
    $\eta_p(h_{\sigma_1\sigma_2})$ by $\eta_p(\tau)$. Write
    \begin{equation*}
        \eta_p(h)=\eta_p(\tau)+(\tau-h)\calK_p(\tau,h),
    \end{equation*}
    where
    \begin{equation*}
        \calK_p(\tau,x)=\frac{\eta_p(x)-\eta_p(\tau)}{\tau-x}.
    \end{equation*}
    The quotient extends to $x=\tau$ with value $-\eta_p'(\tau)$.
    Substituting and taking $\eta_p(\tau)$ outside the input sum gives
    \begin{equation} \label{equ:internal_obs_decomposition}
        \begin{aligned}
            \widehat{b_d(z)}_I(\tau,p)
            &=\frac{\eta_p(\tau)}{\sqrt{2\pi}}\sum_{\sigma_1,\sigma_2}
              \int_\bbR[\widehat{z_{\sigma_1}}(\cdot,k)
               \widehat{z_{\sigma_2}}(\cdot,\ell)]_I(\tau)\ud r\\
            &\quad+\frac{1}{\sqrt{2\pi}}\sum_{\sigma_1,\sigma_2}\int_\bbR
               \calK_p(\tau,h_{\sigma_1\sigma_2})(\tau-h_{\sigma_1\sigma_2})
               [\widehat{z_{\sigma_1}}(\cdot,k)
                \widehat{z_{\sigma_2}}(\cdot,\ell)]_I(\tau)\ud r.
        \end{aligned}
    \end{equation}
    For the first term,
    \begin{align*}
        \sum_{\sigma_1,\sigma_2}
          \widehat{z_{\sigma_1}}(t,k)\widehat{z_{\sigma_2}}(t,\ell)
        &=\bigl(\widehat z(t,k)+\widehat{\bar z}(t,k)\bigr)
          \bigl(\widehat z(t,\ell)+\widehat{\bar z}(t,\ell)\bigr)\\
        &=\widehat{z+\bar z}(t,k)\widehat{z+\bar z}(t,\ell).
    \end{align*}
    Using $\ell=p-k$ and $\ud r=\ud k$, we obtain
    \begin{align*}
        &\frac{\eta_p(\tau)}{\sqrt{2\pi}}
          \sum_{\sigma_1,\sigma_2}\int_\bbR
          [\widehat{z_{\sigma_1}}(\cdot,k)
           \widehat{z_{\sigma_2}}(\cdot,\ell)]_I(\tau)\ud r\\
        &\qquad=\frac{\eta_p(\tau)}{\sqrt{2\pi}}
          \int_I e^{-\ii t\tau}\int_\bbR
          \widehat{z+\bar z}(t,k)\widehat{z+\bar z}(t,p-k)\ud k\,\ud t\\
        &\qquad=\eta_p(\tau)\int_I e^{-\ii t\tau}
          \widehat{(z+\bar z)^2}(t,p)\ud t
          =\eta_p(\tau)\widehat{(z+\bar z)^2}_I(\tau,p).
    \end{align*}
    By \eqref{equ:internal_filter},
    \begin{equation*}
        \tau\in\supp\eta_p
        \quad\Longrightarrow\quad
        |\tau-\Omega_2(p)|
        \lesssim \frac{d_0}{\Omega_2(p)}.
    \end{equation*}
    For given $p$ and sufficiently small $d_0$, we can therefore set
    \begin{equation*}
        \tau=\Omega(\xi,p),\qquad
        \ud\tau=\frac{\xi}{\Omega(\xi,p)}\ud\xi .
    \end{equation*}
    On this region, we have
    \begin{equation*}
        |\xi-2|\lesssim d_0, \quad
        \chi_0(\xi)=1,\quad
        |\wtilG(\xi)|\geq\frac{1}{2}|\wtilG(2)|>0,\quad
        \jap{p}\frac{\xi}{\Omega(\xi,p)}\sim1.
    \end{equation*}
    For $\tau=\Omega(\xi,p)\in\supp\eta_p$, the definition
    \eqref{equ:internal_observation} and $\chi_0(\xi)=1$ give
    \begin{align*}
        \eta_p(\tau)\int_I e^{-\ii t\tau}\widehat{(z+\bar z)^2}(t,p)\ud t
        &=\eta_p(\Omega(\xi,p))\int_I e^{-\ii t\Omega(\xi,p)}
          \widehat{(z+\bar z)^2}(t,p)\ud t\\
        &=\frac{\eta_p(\Omega(\xi,p))}{\wtilG(\xi)}
          \bigl(\calO_I[(z+\bar z)^2]\bigr)(\xi,p).
    \end{align*}
    Hence we have
    \begin{equation} \label{equ:internal_proof_obs_main}
        \begin{aligned}
            &\int_\bbR\int_\bbR\jap{p}
              \Bigl|\eta_p(\tau)\int_I e^{-\ii t\tau}
                 \widehat{(z+\bar z)^2}(t,p)\ud t\Bigr|^2\ud\tau\ud p\\
            &\quad=\int_\bbR\int_{|\xi-2|\lesssim d_0}
              \frac{\jap{p}\xi}{\Omega(\xi,p)}
              \frac{|\eta_p(\Omega(\xi,p))|^2}{|\wtilG(\xi)|^2}
              \Bigl|\bigl(\calO_I[(z+\bar z)^2]\bigr)(\xi,p)\Bigr|^2\ud\xi\ud p\\
            &\quad\lesssim\int_\bbR\int_0^\infty
              \Bigl|\bigl(\calO_I[(z+\bar z)^2]\bigr)(\xi,p)\Bigr|^2\ud\xi\ud p
              =\bigl\|\calO_I\bigl[(z+\bar z)^2\bigr]\bigr\|_{L^2_{\xi,p}}^2.
        \end{aligned}
    \end{equation}

    By Plancherel in $t$ and $y$, \eqref{equ:internal_obs_decomposition}
    and \eqref{equ:internal_proof_obs_main} give
    \begin{equation} \label{equ:internal_obs_reduction}
        \begin{aligned}
            \|b_d(z)\|_{L^2_t(I;H^{\frac{1}{2}}_y)}
            &\sim \bigl\|\jap{p}^{\frac{1}{2}}\widehat{b_d(z)}_I(\tau,p)\bigr\|_{L^2_{\tau,p}}\\
            &\lesssim \bigl\|\calO_I\bigl[(z+\bar z)^2\bigr]\bigr\|_{L^2_{\xi,p}}\\
            &\quad+\Biggl\|
              \frac{\jap{p}^{\frac{1}{2}}}{\sqrt{2\pi}}
              \sum_{\sigma_1,\sigma_2}\int_\bbR
              \calK_p(\tau,h_{\sigma_1\sigma_2})(\tau-h_{\sigma_1\sigma_2})
              [\widehat{z_{\sigma_1}}(\cdot,k)\widehat{z_{\sigma_2}}(\cdot,\ell)]_I(\tau)\ud r
              \Biggr\|_{L^2_{\tau,p}}.
        \end{aligned}
    \end{equation}

    \medskip
    \noindent \emph{Step 2. The finite-interval identity for the correction.}
    It remains to estimate the second term on the right-hand side of
    \eqref{equ:internal_obs_reduction}. Set $F_{z,+}=F_z$ and $F_{z,-}=\overline{F_z}$. Since $\omega$ is
    real and even, the equation for $z$ and its complex conjugate give
    \[
        \partial_t\widehat{z_\sigma}(t,q)
        =\ii\sigma\omega(q)\widehat{z_\sigma}(t,q)
          +\widehat{F_{z,\sigma}}(t,q),\qquad \sigma\in\{\pm1\}.
    \]
    Set
    \[
        \calR(t,p,r):=
          \widehat{F_{z,\sigma_1}}(t,k)\widehat{z_{\sigma_2}}(t,\ell)
          +\widehat{z_{\sigma_1}}(t,k)\widehat{F_{z,\sigma_2}}(t,\ell).
    \]
    By the product rule,
    \begin{align*}
        \partial_t\bigl(\widehat{z_{\sigma_1}}(t,k)\widehat{z_{\sigma_2}}(t,\ell)\bigr)
        &=\bigl(\ii\sigma_1\omega(k)\widehat{z_{\sigma_1}}(t,k)
             +\widehat{F_{z,\sigma_1}}(t,k)\bigr)\widehat{z_{\sigma_2}}(t,\ell)\\
        &\quad+\widehat{z_{\sigma_1}}(t,k)\bigl(\ii\sigma_2\omega(\ell)
             \widehat{z_{\sigma_2}}(t,\ell)+\widehat{F_{z,\sigma_2}}(t,\ell)\bigr)\\
        &=\ii h_{\sigma_1\sigma_2}\widehat{z_{\sigma_1}}(t,k)
             \widehat{z_{\sigma_2}}(t,\ell)+\calR(t,p,r).
    \end{align*}
    Differentiating the product with the time Fourier factor gives
    \begin{align*}
        &\partial_t\bigl(e^{-\ii t\tau}\widehat{z_{\sigma_1}}(t,k)
              \widehat{z_{\sigma_2}}(t,\ell)\bigr)\\
        &\qquad=e^{-\ii t\tau}(\partial_t-\ii\tau)
              \bigl(\widehat{z_{\sigma_1}}(t,k)\widehat{z_{\sigma_2}}(t,\ell)\bigr)\\
        &\qquad=e^{-\ii t\tau}\calR(t,p,r)
              -\ii(\tau-h_{\sigma_1\sigma_2})e^{-\ii t\tau}
                  \widehat{z_{\sigma_1}}(t,k)\widehat{z_{\sigma_2}}(t,\ell).
    \end{align*}
    Integrating over $I=[t_0,t_1]$ and moving the boundary difference to
    the right gives
    \begin{equation} \label{equ:internal_finite_transform}
        \ii(\tau-h_{\sigma_1\sigma_2})
          [\widehat{z_{\sigma_1}}(\cdot,k)
           \widehat{z_{\sigma_2}}(\cdot,\ell)]_I(\tau)
        =\calR_I(\tau,p,r)
          -[e^{-\ii t\tau}\widehat{z_{\sigma_1}}(t,k)
                            \widehat{z_{\sigma_2}}(t,\ell)]_{t_0}^{t_1}.
    \end{equation}
    By \eqref{equ:internal_finite_transform}, the expression inside the
    second norm on the right-hand side of \eqref{equ:internal_obs_reduction} is
    \begin{equation} \label{equ:internal_observability_identity}
        -\frac{\ii\jap{p}^{\frac{1}{2}}}{\sqrt{2\pi}}
        \sum_{\sigma_1,\sigma_2}\int_\bbR \calK_p(\tau,h_{\sigma_1\sigma_2})
        \Bigl(\calR_I(\tau,p,r)
        -[e^{-\ii t\tau}\widehat{z_{\sigma_1}}(t,k)
                         \widehat{z_{\sigma_2}}(t,\ell)]_{t_0}^{t_1}\Bigr)\ud r.
    \end{equation}

    \medskip
    \noindent \emph{Step 3. Estimates for the kernel $\calK_p$.}
    The mean-value theorem gives
    $|\calK_p(\tau,x)|\leq\|\eta_p'\|_{L^\infty}
    \lesssim \Omega_2(p)$. Since $0\leq\eta_p\leq1$,
    we also have $|\calK_p(\tau,x)|\leq|\tau-x|^{-1}$ for $\tau\ne x$.
    Thus
    \begin{equation*}
        |\calK_p(\tau,x)|
        \lesssim \frac{\Omega_2(p)}{1+\Omega_2(p)|\tau-x|}.
    \end{equation*}
    We use this bound to prove
    \begin{align}
        &\sup_x\int_\bbR|\calK_p(\tau,x)|^2\ud\tau \lesssim \Omega_2(p), \label{equ:internal_K1} \\
        &\sup_{p,\tau}\ \Omega_2(p)\int_\bbR\frac{|\calK_p(\tau,h_{\sigma_1\sigma_2}(p,r))|^2}{\omega(k)^2\,\omega(\ell)^2}\ud r \lesssim 1. \label{equ:internal_K2}
    \end{align}
    For \eqref{equ:internal_K1}, set $s=\Omega_2(p)(\tau-x)$. Then
    \begin{equation*}
        \int_\bbR|\calK_p(\tau,x)|^2\ud\tau
        \lesssim \Omega_2(p)^2\int_\bbR
            \frac{\ud\tau}{(1+\Omega_2(p)|\tau-x|)^2}
        =\Omega_2(p)\int_\bbR\frac{\ud s}{(1+|s|)^2}
        \lesssim \Omega_2(p).
    \end{equation*}
    For \eqref{equ:internal_K2}, use $\ud r=\ud k$ and $\ell=p-k$ to obtain
    \begin{align*}
        &\Omega_2(p)\int_\bbR
          \frac{|\calK_p(\tau,h_{\sigma_1\sigma_2}(p,r))|^2}
               {\omega(k)^2\omega(\ell)^2}\ud r\lesssim\Omega_2(p)^3\int_\bbR
          \frac{1}{\omega(k)^2\omega(\ell)^2
             (1+\Omega_2(p)|\tau-h_{\sigma_1\sigma_2}|)^2}\ud k.
    \end{align*}
    When $|k|,|\ell|\geq \frac{|p|}{4}$,
    \begin{equation*}
        \Omega_2(p)^3\int_{|k|,|\ell|\geq \frac{|p|}{4}}
           \frac{\ud k}{\omega(k)^2\omega(\ell)^2}
        \lesssim\frac{\Omega_2(p)^3}{\langle p\rangle^2}\int_{|k|\geq \frac{|p|}{4}}
           \frac{\ud k}{\omega(k)^2}
        \lesssim 1.
    \end{equation*}
    On $|k|\leq \frac{|p|}{4}$, we have $|\ell|\geq\frac{3|p|}{4}$, so
    $\omega(\ell)\sim\Omega_2(p)$. For fixed $|p|\gtrsim 1$, differentiating the phase
    $h_{\sigma_1\sigma_2}=\sigma_1\omega(k)+\sigma_2\omega(p-k)$ gives
    \begin{align*}
        |\partial_k h_{\sigma_1\sigma_2}|
        &=\left|\sigma_1\frac{k}{\omega(k)}
                       -\sigma_2\frac{\ell}{\omega(\ell)}\right|
         \geq\frac{|\ell|}{\omega(\ell)}-\frac{|k|}{\omega(k)}\\
        &=\frac{\mu^2(\ell^2-k^2)}
              {\omega(k)^2\omega(\ell)^2
                \bigl(\frac{|\ell|}{\omega(\ell)}+\frac{|k|}{\omega(k)}\bigr)}
          \gtrsim\omega(k)^{-2}.
    \end{align*}
    Setting $s=h_{\sigma_1\sigma_2}$, we have
    $\omega(k)^{-2}\ud k\lesssim|\ud s|$, and
    \begin{equation*}
        \Omega_2(p)\int_{|k|\leq \frac{|p|}{4}}
        \frac{\omega(k)^{-2}\ud k}
             {(1+\Omega_2(p)|\tau-h_{\sigma_1\sigma_2}|)^2}
        \lesssim\Omega_2(p)\int_\bbR\frac{\ud s}{(1+\Omega_2(p)|\tau-s|)^2}
        \lesssim1.
    \end{equation*}
    Exchanging the two inputs gives the same bound on $|\ell|\leq\frac{|p|}{4}$.
    This proves \eqref{equ:internal_K2}.

    \medskip
    \noindent \emph{Step 4. Forcing and boundary terms.}
    Applying
    Cauchy--Schwarz in $r$ and \eqref{equ:internal_K2} gives
    \begin{equation} \label{equ:internal_proof_obs_forcing}
        \begin{aligned}
            &\iint \Omega_2(p)
                \Bigl|\int_\bbR\calK_p(\tau,h)\calR_I(\tau,p,r)\ud r\Bigr|^2\ud\tau\ud p\\
            &\quad\lesssim\iint
                \Bigl(\Omega_2(p)\int_\bbR
                  \frac{|\calK_p(\tau,h)|^2}{\omega(k)^2\omega(\ell)^2}\ud r\Bigr)
                \Bigl(\int_\bbR\omega(k)^2\omega(\ell)^2|\calR_I(\tau,p,r)|^2\ud r\Bigr)
                \ud\tau\ud p\\
            &\quad\lesssim\iiint\omega(k)^2\omega(\ell)^2
                  |\calR_I(\tau,p,r)|^2\ud r\ud\tau\ud p\\
            &\quad=2\pi\int_I\iint\omega(k)^2\omega(\ell)^2
                \bigl|\calR\bigl(t,p,r\bigr)\bigr|^2
                \ud k\ud\ell\ud t\\
            &\quad\lesssim\int_I\|F_z(t)\|_{H^1_y}^2\|z(t)\|_{H^1_y}^2\ud t
                \lesssim M^2\|F_z\|_{L^2_t(I;H^1_y)}^2.
        \end{aligned}
    \end{equation}
    For $t_*\in\{t_0,t_1\}$, using
    \eqref{equ:internal_K1}  and $\Omega_2(p)\lesssim\omega(k)+\omega(p-k)$ gives
    \begin{equation} \label{equ:internal_proof_obs_boundary}
        \begin{aligned}
            &\Bigl\|\Omega_2(p)^{\frac{1}{2}}\int_\bbR\calK_p(\tau,h)
              \widehat{z_{\sigma_1}}(t_*,k)\widehat{z_{\sigma_2}}(t_*,\ell)\ud r
              \Bigr\|_{L^2_{\tau,p}}\\
            &\quad\lesssim\Bigl\|\Omega_2(p)^{\frac{1}{2}}\int_\bbR
              \|\calK_p(\cdot,h)\|_{L^2_\tau}
              \bigl|\widehat{z_{\sigma_1}}(t_*,k)\widehat{z_{\sigma_2}}(t_*,\ell)\bigr|\ud r
              \Bigr\|_{L^2_p}\\
            &\quad\lesssim\Bigl\|\Omega_2(p)\int_\bbR
              \bigl|\widehat{z_{\sigma_1}}(t_*,k)\widehat{z_{\sigma_2}}(t_*,p-k)\bigr|\ud k
              \Bigr\|_{L^2_p}\\
            &\quad\lesssim\Bigl\|\int_\bbR\bigl(\omega(k)+\omega(p-k)\bigr)
              \bigl|\widehat{z_{\sigma_1}}(t_*,k)\widehat{z_{\sigma_2}}(t_*,p-k)\bigr|\ud k
              \Bigr\|_{L^2_p}\\
            &\quad\lesssim
              \|\omega\widehat{z_{\sigma_1}}(t_*,\cdot)\|_{L^2}
              \|\widehat{z_{\sigma_2}}(t_*,\cdot)\|_{L^1}
              +\|\widehat{z_{\sigma_1}}(t_*,\cdot)\|_{L^1}
              \|\omega\widehat{z_{\sigma_2}}(t_*,\cdot)\|_{L^2}
              \lesssim M^2.
        \end{aligned}
    \end{equation}
    The last bound uses $\|\widehat{z_\sigma}(t_*,\cdot)\|_{L^1}
    \lesssim \|\omega^{-1}\|_{L^2}\|\omega\widehat{z_\sigma}(t_*,\cdot)\|_{L^2}
    \lesssim M$.

    By \eqref{equ:internal_observability_identity},
    \eqref{equ:internal_proof_obs_forcing} and
    \eqref{equ:internal_proof_obs_boundary} bound the second term in
    \eqref{equ:internal_obs_reduction} by $M\|F_z\|_{L^2_t(I;H^1_y)}+M^2$. This gives
    \eqref{equ:internal_observability}.
\end{proof}

\subsection{Off-diagonal bilinear estimates}\label{subsec:internal_virial}

Away from the diagonal $k = \ell$ the group velocities $\omega'(k)$ and $\omega'(\ell)$ of two internal waves differ, and the phase $h(p,r)$ in \eqref{equ:internal_filter} is strictly monotone in $|r|$. The resulting spacetime estimate follows from the internal evolution, with the forcing terms kept on the right-hand side. For the forced equation, we express
$\|b_o(g)\|_{L^2_tH^{\frac{1}{2}}_y}^2$ in Fourier variables
and integrate by parts in time.

\begin{proposition} \label{prop:internal_offdiag}
    Let $g \in C(I;H^1_y)$, $N \in L^1_t(I;L^{\frac{4}{3}}_y)$, and $H_1 \in L^1_t(I;H^1_y)$ satisfy
    \begin{equation} \label{equ:internal_forced_equation}
        (\pt - \ii\omega(D_y))g = \omega(D_y)^{-1}N + H_1, \qquad M := \sup_I\|g\|_{H^1_y}.
    \end{equation}
    Then
    \begin{equation} \label{equ:internal_offdiag}
        \bigl\| b_o(g) \bigr\|_{L^2_t(I;H^{\frac{1}{2}}_y)}^2 \lesssim \Bigl( M^4 + M^2\int_I\|N(t)\|_{L^{\frac{4}{3}}_y}\|g(t)\|_{L^4_y}\ud t + M^3\|H_1\|_{L^1_t(I;H^1_y)} \Bigr).
    \end{equation}
\end{proposition}

For $g(t)=e^{\ii t\omega(D_y)}g_0$, the forcing terms vanish, so
\eqref{equ:internal_offdiag} controls the off-diagonal product in
$L^2_t(\bbR;H^{\frac{1}{2}}_y)$ solely by $\|g_0\|_{H^1_y}^2$.
It is an integrated estimate for the product,
not a pointwise decay rate for $g$. The corresponding bound for the full
square fails even for nonzero data with smooth compactly supported
Fourier transform, by \eqref{equ:overview_free_divergence}. The role of
Lemma~\ref{lem:internal_observability} is to supply the missing
near-diagonal bound through the coupling to radiation. Both estimates
control the $L_t^2H_y^{\frac{1}{2}}$ norm of a quadratic expression;
\eqref{equ:internal_offdiag} is written for the square of this norm,
which accounts for the endpoint term $M^4$ in place of $M^2$.

The forcing terms produced by time integration by parts are quadrilinear expressions with a Hilbert kernel. The mixed-norm argument below will also be used in the proof of Proposition~\ref{prop:current}. 

\subsubsection{Proof of Proposition~\ref{prop:internal_offdiag}} \label{subsubsec:internal_offdiag_proof}

\begin{proof}[Proof of Proposition~\ref{prop:internal_offdiag}]
    On a bounded interval $I=[t_0,t_1]$, it suffices to prove the estimate
    for frequency-localized fields. To retain the pairing of $N$ and $g$ in
    \eqref{equ:internal_offdiag}, we expand the spacetime norm after taking the square 
    and integrate by parts in time.
    We estimate the resulting singular integral form by the
    $L^2$ boundedness of the Hilbert transform for the endpoint
    terms and the terms involving $H_1$, and by a symbol
    factorization and mixed-norm multiplier estimates for
    the terms involving $N$.

    \medskip
    \noindent \emph{Step 1. Profiles and the four-factor expansion.}
    By \eqref{equ:internal_bd} and \eqref{equ:internal_bo}, the integrand for $\widehat{b_o(g)}(t,p)$ is even in $r$, so it suffices to consider \(r>0\). Define
    \[
        m_o(p,r):=\frac{2}{\sqrt{2\pi}}(1-m(p,r)).
    \]
    With $k=\frac{p}{2}+r$ and $\ell=\frac{p}{2}-r$, set
    \begin{equation} \label{equ:internal_offdiag_profile}
        \Phi(t,p,r):=e^{-\ii th(p,r)}\widehat g(t,k)\widehat g(t,\ell).
    \end{equation}
    Thus
    \[
        \widehat{b_o(g)}(t,p)
        =\int_0^\infty m_o(p,r)e^{\ii th(p,r)}\Phi(t,p,r)\ud r.
    \]
    Introducing $r'>0$, set
    \[
        \Delta(p,r,r'):=h(p,r)-h(p,r').
    \]
    Since $\Omega_2(p)\sim\jap p$, the target norm is equivalent to
    \begin{equation} \label{equ:internal_offdiag_energy_expansion}
        \begin{aligned}
            \mathcal I_o
            &:=\int_I\|\Omega_2(D_y)^{\frac{1}{2}}b_o(g)(t)\|_{L^2_y}^2\ud t\\
            &=\int_I\iiint_{\bbR\times(0,\infty)^2}
                \Omega_2(p)m_o(p,r)m_o(p,r')e^{-\ii t\Delta}
                \overline{\Phi(t,p,r)}\Phi(t,p,r')
                \ud p\ud r\ud r'\ud t.
        \end{aligned}
    \end{equation}

    \medskip
    \noindent \emph{Step 2. Integration by parts in time.}
    The forced equation gives
    \begin{equation*}
        \partial_t\bigl(\widehat g(t,k)\widehat g(t,\ell)\bigr)
        =\ii h(p,r)\widehat g(t,k)\widehat g(t,\ell)
          +\widehat{\mathcal R}(t,k,\ell),
    \end{equation*}
    where $\mathcal R=\mathcal R_N+\mathcal R_H$ and we define the
    forcing products by their Fourier transforms in $(y_1,y_2)$,
    \begin{align*}
        \widehat{\mathcal R_N}(t,k,\ell)
        &:=\frac{\widehat N(t,k)}{\omega(k)}\,\widehat g(t,\ell)
           +\widehat g(t,k)\,\frac{\widehat N(t,\ell)}{\omega(\ell)},\\
        \widehat{\mathcal R_H}(t,k,\ell)
        &:=\widehat{H_1}(t,k)\widehat g(t,\ell)
           +\widehat g(t,k)\widehat{H_1}(t,\ell).
    \end{align*}
    Differentiating the definition of $\Phi$ therefore gives
    \begin{equation} \label{equ:internal_offdiag_profile_derivative}
        \partial_t\Phi(t,p,r)=e^{-\ii th(p,r)}\widehat{\mathcal R}(t,k,\ell).
    \end{equation}
    At fixed $p,r,r'$, since $e^{-\ii t\Delta}
        =\partial_t\left(\frac{\ii}{\Delta}e^{-\ii t\Delta}\right)$,
    we have
    \begin{equation} \label{equ:internal_offdiag_time_ibp}
        \begin{aligned}
            &\int_{t_0}^{t_1}e^{-\ii t\Delta}
                  \overline{\Phi(t,p,r)}\Phi(t,p,r')\ud t=\left[
                  \frac{\ii e^{-\ii t\Delta}}{\Delta}
                  \overline{\Phi(t,p,r)}\Phi(t,p,r')
                  \right]_{t_0}^{t_1}\\
            &\qquad-\int_{t_0}^{t_1}\frac{\ii e^{-\ii t\Delta}}{\Delta}
                  \left(\overline{\partial_t\Phi(t,p,r)}\Phi(t,p,r')
                        +\overline{\Phi(t,p,r)}\partial_t\Phi(t,p,r')
                  \right)\ud t .
        \end{aligned}
    \end{equation}

    For functions $U(y_1,y_2),V(y_1,y_2)$, let $\widehat U,\widehat V$
    be their Fourier transforms in both variables. With
    $k'=\frac{p}{2}+r'$ and $\ell'=\frac{p}{2}-r'$, define
    \begin{equation} \label{equ:internal_offdiag_form}
        \mathfrak Q(U,V)
        :=\ii\pv\iiint_{\bbR\times(0,\infty)^2}
          \frac{\Omega_2(p)m_o(p,r)m_o(p,r')\,
                \overline{\widehat U(k,\ell)}\,\widehat V(k',\ell')}
               {h(p,r)-h(p,r')}\ud p\ud r\ud r'.
    \end{equation}
    The principal value is taken in $h(p,r)-h(p,r')$. Since the product
    $m_o(p,r)m_o(p,r')$ is symmetric in $r,r'$ and $\Delta$ is
    antisymmetric,
    $\mathfrak Q(V,U)=\overline{\mathfrak Q(U,V)}$.
    We have, by \eqref{equ:internal_offdiag_profile}--\eqref{equ:internal_offdiag_form}
    and the symmetry of $\mathfrak Q$,
    \begin{equation} \label{equ:internal_positive_commutator}
        \begin{aligned}
            \mathcal I_o
            &=\int_I\|\Omega_2(D_y)^{\frac{1}{2}}b_o(g)(t)\|_{L^2_y}^2\ud t\\
            &=\Bigl[\mathfrak Q\bigl(g(t,y_1)g(t,y_2),g(t,y_1)g(t,y_2)\bigr)\Bigr]_{t_0}^{t_1}\\
            &\quad-2\Re\int_I\mathfrak Q\bigl(\mathcal R_N(t),g(t,y_1)g(t,y_2)\bigr)\ud t\\
            &\quad-2\Re\int_I\mathfrak Q\bigl(\mathcal R_H(t),g(t,y_1)g(t,y_2)\bigr)\ud t.
        \end{aligned}
    \end{equation}

    The input norms for the endpoint and $H_1$ terms satisfy
    \begin{align*}
        \|g(t,y_1)g(t,y_2)\|_{H^1_{y_1}(H^1_{y_2})}
        &=\|g(t)\|_{H^1_y}^2\lesssim M^2,\\
        \|\mathcal R_H(t)\|_{H^1_{y_1}(H^1_{y_2})}
        &\lesssim M\|H_1(t)\|_{H^1_y}.
    \end{align*}
    For the $N$ term, we have
    \[
        \|\mathcal R_N(t)
        \|_{W^{1,\frac{4}{3}}_{y_1}(H^1_{y_2})+W^{1,\frac{4}{3}}_{y_2}(H^1_{y_1})}
        \lesssim\|N(t)\|_{L^{\frac{4}{3}}_y}\|g(t)\|_{H^1_y}.
    \]
Hence, to prove the desired estimate on $\mathcal I_o$, by \eqref{equ:internal_positive_commutator}, 
    it suffices to prove
    \begin{equation} \label{equ:internal_offdiag_energy}
        |\mathfrak Q(U,V)|
        \lesssim
        \|U\|_{H^1_{y_1}(H^1_{y_2})}\|V\|_{H^1_{y_1}(H^1_{y_2})},
    \end{equation}
    and
    \begin{equation} \label{equ:internal_offdiag_force}
        |\mathfrak Q(U,V)|
        \lesssim
        \|U\|_{W^{1,\frac{4}{3}}_{y_1}(H^1_{y_2})}\|V\|_{L^4_{y_1}(H^1_{y_2})}.
    \end{equation}

    \medskip
    \noindent \emph{Step 3. Proof of \eqref{equ:internal_offdiag_energy}.}
    The phase is strictly increasing in $r>0$, since
    \begin{equation} \label{equ:internal_proof_hr}
        \partial_rh(p,r)
          =\omega'(\frac{p}{2}+r)-\omega'(\frac{p}{2}-r)
          =\mu^2\int_{\frac{p}{2}-r}^{\frac{p}{2}+r}\omega(s)^{-3}\ud s>0.
    \end{equation}
    On the support of $m_o$ we have $r\geq c_1\jap p$ by the cutoff bounds following \eqref{equ:internal_pair_identity}. We claim that
    \begin{equation} \label{equ:internal_proof_phase_weights}
        \omega(k)\omega(\ell)\,\partial_rh\gtrsim1.
    \end{equation}
    Indeed, $\omega(k)\omega(\ell)\,\partial_rh=k\omega(\ell)-\ell\omega(k)$.
    If $k\ell\leq0$, then $k\geq0\geq\ell$, and
    \[
        \omega(k)\omega(\ell)\,\partial_rh\geq\mu(k-\ell)=2\mu r\geq2\mu c_1.
    \]
    If $k\ell>0$, a direct computation gives
    \[
        \omega(k)\omega(\ell)\,\partial_rh
        =\frac{2\mu^2r|p|}
               {|k|\omega(\ell)+|\ell|\omega(k)}
        \gtrsim\frac{r}{\jap p}\geq c_1,
    \]
    since $\max(|k|,|\ell|)\leq|p|$ in this case.

    For fixed $p$, the map $r\mapsto h(p,r)$ is a smooth bijection from
    $(0,\infty)$ onto $(\Omega_2(p),\infty)$. Change variables
    $s=h(p,r)$ and set
    \[
        \widetilde U(p,s)
        :=\frac{\Omega_2(p)^{\frac{1}{2}}m_o(p,r)\widehat U(k,\ell)}
                {\partial_rh(p,r)},
        \qquad s>\Omega_2(p),
    \]
    extending $\widetilde U$ by zero to $s\leq\Omega_2(p)$.
    At fixed $p$, $\ud s=\partial_rh(p,r)\ud r$. The change of variables
    $(p,r)=(k+\ell,\frac{k-\ell}{2})$ gives $\ud p\ud r=\ud k\ud\ell$ and
    sends $k>\ell$ to $r>0$. Using \eqref{equ:internal_proof_phase_weights}
    and $\Omega_2(p)\lesssim\omega(k)\omega(\ell)$, we have
    \begin{align*}
        \|\widetilde U\|_{L^2_{p,s}}^2
        &=\iint_{s>\Omega_2(p)}
            \frac{\Omega_2(p)m_o(p,r)^2}{[\partial_rh(p,r)]^2}
            |\widehat U(k,\ell)|^2\ud p\ud s\\
        &=\iint_{r>0}\frac{\Omega_2(p)m_o(p,r)^2}{\partial_rh(p,r)}
                    |\widehat U(k,\ell)|^2\ud p\ud r\\
        &\lesssim\iint_{k>\ell}\omega(k)^2\omega(\ell)^2|\widehat U(k,\ell)|^2
                    \ud k\ud\ell
        \lesssim\|U\|_{H^1_{y_1}(H^1_{y_2})}^2.
    \end{align*}
    The same bound applies to $\widetilde V$.

    Let $\mathcal H$ be the Hilbert transform in $s$, i.e.
    \[
        (\mathcal H v)(s)=\frac{1}{\pi}\pv\int_\bbR\frac{v(s')}{s-s'}\ud s'.
    \]
    The change of variables $s=h(p,r)$, $s'=h(p,r')$ gives
    \begin{equation*}
        \mathfrak Q(U,V)
        =\ii\pi\iint\overline{\widetilde U(p,s)}
                    (\mathcal H\widetilde V)(p,s)\ud s\ud p.
    \end{equation*}
    By Cauchy--Schwarz and the $L^2_s$ boundedness of $\mathcal H$,
    \[
        |\mathfrak Q(U,V)|
        \lesssim \|\widetilde U\|_{L^2_{p,s}}\|\widetilde V\|_{L^2_{p,s}}
        \lesssim \|U\|_{H^1_{y_1}(H^1_{y_2})}\|V\|_{H^1_{y_1}(H^1_{y_2})}.
    \]
    This proves \eqref{equ:internal_offdiag_energy}.

    \medskip
    \noindent \emph{Step 4. The mixed bounds.}
We first prove \eqref{equ:internal_offdiag_force} for functions
with smooth, compactly supported Fourier transforms, and then
extend the estimate to the stated spaces by density.

    \smallskip
    \noindent \emph{(a) The phase kernel in the lower frequencies.}
    Recall the frequency pairs
    \[
        (k,\ell)=(\frac{p}{2}+r,\frac{p}{2}-r),\qquad
        (k',\ell')=(\frac{p}{2}+r',\frac{p}{2}-r').
    \]
    Thus $p=k+\ell=k'+\ell'$ and $\ell,\ell'<\frac{p}{2}$. For fixed $p$, set
    \begin{gather*}
        Q_p(\ell,\ell')
        =\frac{h(p,r)-h(p,r')}{r'-r}
        =\frac{h(p,r)-h(p,r')}{\ell-\ell'},\\
        Q_p(\ell,\ell)=-\partial_rh(p,r)=\omega'(\ell)-\omega'(k)<0.
    \end{gather*}
    Define
    \[
        \nu(p,\ell)=
        \begin{cases}
            \sqrt{\frac{\pi}{2}}\,m_o(p,\frac{p}{2}-\ell),&\ell<\frac{p}{2},\\
            0,&\ell\geq \frac{p}{2}.
        \end{cases}
    \]
    The zero extension is smooth because $m=1$ near $r=0$. Then
    \[
        \frac{m_o(p,r)m_o(p,r')}{h(p,r)-h(p,r')}
        =\frac{2}{\pi}
         \frac{\nu(p,\ell)\nu(p,\ell')}{(\ell-\ell')Q_p(\ell,\ell')}.
    \]
    Set
    \begin{align*}
        \widehat{F_1}(k,\ell)&=\omega(k)\omega(\ell)\widehat U(k,\ell),\qquad
        \widehat{F_2}(k',\ell')=\omega(\ell')\widehat V(k',\ell').
    \end{align*}
    And define
    \[
        c_o(p,\ell,\ell')
        =\frac{2}{\pi}
         \frac{\Omega_2(p)\nu(p,\ell)\nu(p,\ell')}
              {Q_p(\ell,\ell')\omega(k)\omega(\ell)\omega(\ell')}.
    \]
    Then
    \begin{equation} \label{equ:internal_proof_forms}
        \mathfrak Q(U,V)=\ii\pv\iiint
           \frac{c_o(p,\ell,\ell')}{\ell-\ell'}
           \overline{\widehat{F_1}(k,\ell)}\,\widehat{F_2}(k',\ell')
           \ud p\ud \ell\ud\ell'.
    \end{equation}
    The norms in \eqref{equ:internal_offdiag_force} are equivalent to the
    $L^{\frac{4}{3}}_{y_1}(L^2_{y_2})$ norm of $F_1$ and the $L^4_{y_1}(L^2_{y_2})$
    norm of $F_2$.

    \smallskip
    \noindent \emph{(b) Expansion of the symbol $c_o$.}
    Set
    \[
        u(s):=\omega(s)+s,\qquad t_p(s):=\frac{u(s)}{u(p-s)}.
    \]
    We first prove that
    \begin{equation} \label{equ:internal_secant}
        -\frac{1}{\omega(\ell)\omega(\ell')Q_p(\ell,\ell')}
        =\frac{1}{2\mu^2}
         \left(\frac{u(\ell)}{\omega(\ell)}\frac{u(\ell')}{\omega(\ell')}
               +\frac{\mu}{\omega(\ell)}\frac{\mu}{\omega(\ell')}\right)
         \left(1+\frac{\mu^2}{u(k)u(k')}\right)
         \sum_{j\geq0}t_p(\ell)^jt_p(\ell')^j.
    \end{equation}
    The cutoff formula \eqref{equ:internal_filter} and the rational identity
    \eqref{equ:internal_pair_identity} imply that there exist $0<c_1<c_2<\frac{1}{4}$ such that
    \begin{gather*}
        \supp\nu\subset\{\ell\leq \frac{p}{2}-c_1\jap p\},\\
        \supp(\partial_p\nu,\partial_\ell\nu)
            \subset\{c_1\jap p\leq \frac{p}{2}-\ell\leq c_2\jap p\},\\
        |\partial_p\nu|+|\partial_\ell\nu|\lesssim \jap p^{-1}.
    \end{gather*}
    The derivative bound follows by differentiating the Taylor formula after
    \eqref{equ:internal_pair_identity} and applying the chain rule with
    $r=\frac{p}{2}-\ell$.

    Since $u(s)>0$ is increasing, $t_p(\ell)$ is also increasing in $\ell$ for
    fixed $p$. Thus there exists a universal constant $0<\rho<1$ which is independent of $p$ such that on $\supp\nu$,
    \[
        0<t_p(\ell)\leq t_p(\frac{p}{2}-c_1\jap p)\leq
        \rho<1.
    \]
    Since $(\omega(s)-s)u(s)=\mu^2$, we have
    $2\omega(s)=u(s)+\frac{\mu^2}{u(s)}$ and $2s=u(s)-\frac{\mu^2}{u(s)}$. Thus
    \begin{align*}
        \frac{\omega(\ell)-\omega(\ell')}{\ell-\ell'}
        &=\frac{\ell+\ell'}{\omega(\ell)+\omega(\ell')}
         =\frac{1-\frac{\mu^2}{u(\ell)u(\ell')}}{1+\frac{\mu^2}{u(\ell)u(\ell')}}=1-\frac{2\mu^2}{u(\ell)u(\ell')+\mu^2}.
    \end{align*}
    Since $k-k'=-(\ell-\ell')$, we have
    \begin{equation} \label{equ:internal_proof_Q}
        \begin{aligned}
            Q_p(\ell,\ell')
            &=\frac{\omega(\ell)-\omega(\ell')}{\ell-\ell'}
             -\frac{\omega(k)-\omega(k')}{k-k'}\\
            &=-\frac{2\mu^2}{u(\ell)u(\ell')+\mu^2}
              +\frac{2\mu^2}{u(k)u(k')+\mu^2}\\
            &=\frac{-2\mu^2[u(k)u(k')+\mu^2]+2\mu^2[u(\ell)u(\ell')+\mu^2]}
              {[u(\ell)u(\ell')+\mu^2][u(k)u(k')+\mu^2]}\\
            &=-\frac{2\mu^2[u(k)u(k')-u(\ell)u(\ell')]}
              {[u(\ell)u(\ell')+\mu^2][u(k)u(k')+\mu^2]}.
        \end{aligned}
    \end{equation}
    On the support of the two cutoffs, $t_p(\ell)t_p(\ell')\leq\rho^2<1$.
    Taking the reciprocal and expanding the geometric factor gives
    \begin{equation} \label{equ:internal_ranktwo}
        \begin{aligned}
            -\frac{1}{\omega(\ell)\omega(\ell')Q_p}
            &=
              \frac{[u(\ell)u(\ell')+\mu^2]
                    [u(k)u(k')+\mu^2]}
              {2\mu^2\omega(\ell)\omega(\ell')
               [u(k)u(k')-u(\ell)u(\ell')]}\\
            &=
              \frac{u(\ell)u(\ell')+\mu^2}{2\mu^2\omega(\ell)\omega(\ell')}
              \frac{1+\frac{\mu^2}{u(k)u(k')}}{1-\frac{u(\ell)u(\ell')}{u(k)u(k')}}\\
            &=
              \frac{u(\ell)u(\ell')+\mu^2}{2\mu^2\omega(\ell)\omega(\ell')}
              \left(1+\frac{\mu^2}{u(k)u(k')}\right)
              \frac{1}{1-t_p(\ell)t_p(\ell')}\\
            &=
              \frac{1}{2\mu^2}
              \left(\frac{u(\ell)}{\omega(\ell)}\frac{u(\ell')}{\omega(\ell')}
                    +\frac{\mu}{\omega(\ell)}\frac{\mu}{\omega(\ell')}\right)
              \left(1+\frac{\mu^2}{u(k)u(k')}\right)
              \sum_{j\geq0}t_p(\ell)^jt_p(\ell')^j.
        \end{aligned}
    \end{equation}
    This proves \eqref{equ:internal_secant}.

    Equation \eqref{equ:internal_ranktwo} separates $c_o$ into products,
    with one multiplier for each input in \eqref{equ:internal_proof_forms}.
    For $i_1,i_2\in\{1,2\}$ and $j\geq0$, define the coefficients by
    \begin{align*}
        (b_{1i_2j},b_{2i_2j})(p,\ell)
        &:=\frac{\Omega_2(p)}{\omega(k)}
          \nu(p,\ell)t_p(\ell)^j
          \left(\frac{\mu}{u(k)}\right)^{i_2-1}
          \left(\frac{u(\ell)}{\omega(\ell)},\frac{\mu}{\omega(\ell)}\right),\\
        (d_{1i_2j},d_{2i_2j})(p,\ell')
        &:=\nu(p,\ell')t_p(\ell')^j
          \left(\frac{\mu}{u(k')}\right)^{i_2-1}
          \left(\frac{u(\ell')}{\omega(\ell')},\frac{\mu}{\omega(\ell')}\right).
    \end{align*}
    With these coefficients,
    \begin{equation} \label{equ:internal_proof_cHcL}
        c_o(p,\ell,\ell')
        =-\frac{1}{\pi\mu^2}
            \sum_{i_1=1}^2\sum_{i_2=1}^2\sum_{j\geq0}
                b_{i_1i_2j}(p,\ell)d_{i_1i_2j}(p,\ell').
    \end{equation}

    \smallskip
    \noindent \emph{(c) Fourier inversion and mixed-norm bounds.}
    Fix a product $b_{i_1i_2j}(p,\ell)d_{i_1i_2j}(p,\ell')$ in
    \eqref{equ:internal_proof_cHcL} and set
    \begin{align*}
        \widehat G(k,\ell)&=b_{i_1i_2j}(p,\ell)\widehat{F_1}(k,\ell),\qquad
        \widehat H(k',\ell')=d_{i_1i_2j}(p,\ell')\widehat{F_2}(k',\ell').
    \end{align*}
    Expanding the Fourier transforms gives
    \begin{align*}
        \overline{\widehat G(k,\ell)}
        &=\frac{1}{2\pi}\iint_{\bbR^2} e^{\ii(ky_1+\ell y_2)}
                    \overline{G(y_1,y_2)}\ud y_1\ud y_2,\\
        \widehat H(k',\ell')
        &=\frac{1}{2\pi}\iint_{\bbR^2} e^{-\ii(k'z_1+\ell'z_2)}
                    H(z_1,z_2)\ud z_1\ud z_2.
    \end{align*}
    Set $\delta=\ell-\ell'$. Then $k'=k+\delta$, $\ell'=\ell-\delta$,
    and $\ud p\ud\ell\ud\ell'=\ud k\ud\ell\ud\delta$. The phase becomes
    \[
        ky_1+\ell y_2-k'z_1-\ell'z_2
        =k(y_1-z_1)+\ell(y_2-z_2)+\delta(z_2-z_1).
    \]
    Substituting the Fourier transforms gives
    \begin{align*}
        &\pv\iiint
          \frac{\overline{\widehat G(k,\ell)}\widehat H(k',\ell')}
               {\ell-\ell'}\ud p\ud\ell\ud\ell'\\
        &\quad=\frac{1}{(2\pi)^2}\pv\iiint\frac{1}{\delta}
            \iiiint e^{\ii[k(y_1-z_1)+\ell(y_2-z_2)+\delta(z_2-z_1)]}
            \overline{G(y_1,y_2)}H(z_1,z_2)
            \ud y_1\ud y_2\ud z_1\ud z_2\ud k\ud\ell\ud\delta .
    \end{align*}
    Integrating in the
    $k,\ell$ variables gives
    \[
        \iint e^{\ii[k(y_1-z_1)+\ell(y_2-z_2)]}\ud k\ud\ell
        =(2\pi)^2\delta_0(y_1-z_1)\delta_0(y_2-z_2),
    \]
    where $\delta_0$ is the Dirac distribution. Integrating in $\delta$ gives
    \[
        \pv\int_\bbR\frac{e^{\ii\delta(y_2-y_1)}}{\delta}\ud\delta
        =\ii\pi\sgn(y_2-y_1).
    \]
    Thus
    \[
        \pv\iiint
            \frac{\overline{\widehat G(k,\ell)}\,\widehat H(k',\ell')}
                 {\ell-\ell'}\ud p\ud\ell\ud\ell'
        =\ii\pi\iint\sgn(y_2-y_1)
            \overline{G(y_1,y_2)}H(y_1,y_2)\ud y_1\ud y_2.
    \]
    Applying H\"older's inequality,  we have
    \[
        \left|\frac{1}{\mu^2}\iint\sgn(y_2-y_1)
            \overline{G(y_1,y_2)}H(y_1,y_2)\ud y_1\ud y_2\right|
        \lesssim
            \|G\|_{L^{\frac{4}{3}}_{y_1}(L^2_{y_2})}
            \|H\|_{L^4_{y_1}(L^2_{y_2})}.
    \]

    For both multiplier estimates, we differentiate in $k$ at fixed
    $\ell$. For $\gamma\in\{0,1\}$, we claim that
    \begin{equation} \label{equ:internal_offdiag_multiplier_bounds}
        \begin{aligned}
            \sup_\ell\left|\partial_k^\gamma[b_{i_1i_2j}(k+\ell,\ell)]\right|
                &\lesssim \jap k^{-\gamma}(1+j)\rho^j,\\
            \sup_\ell\left|\partial_k^\gamma[d_{i_1i_2j}(k+\ell,\ell)]\right|
                &\lesssim \jap k^{-\gamma}(1+j)\rho^j.
        \end{aligned}
    \end{equation}
    On the support of $\nu(k+\ell,\ell)$ we have $\ell<k$.
    Since $u(k)=\omega(k)+k=\frac{\mu^2}{\omega(k)-k}$, we have
    \[
        u(k)\sim
        \begin{cases}
            \omega(k),& k\geq0,\\
            \omega(k)^{-1},& k<0.
        \end{cases}
    \]
    We also have $\Omega_2(k+\ell)\leq\omega(k)+\omega(\ell)$. The
    coefficients in both symbols are bounded once we show, for $i_2=1,2$,
    \[
        \left(1+\frac{\Omega_2(k+\ell)}{\omega(k)}\right)
        \left(\frac{\mu}{u(k)}\right)^{i_2-1}
        \frac{u(\ell)+\mu}{\omega(\ell)}\lesssim 1.
    \]
    If $k\geq0$, then $\frac{\mu}{u(k)}\leq1$. When $\ell\geq0$, we have
    $\omega(\ell)\leq\omega(k)$, and all factors are bounded. When
    $\ell<0$, we have $\frac{u(\ell)+\mu}{\omega(\ell)}\lesssim\omega(\ell)^{-1}$,
    so the product is bounded by
    \[
        \left(1+\frac{\Omega_2(k+\ell)}{\omega(k)}\right)
        \frac{1}{\omega(\ell)}\lesssim1.
    \]
    If $k<0$, then $\ell<k<0$, so
    $\omega(k)\leq\Omega_2(k+\ell)\lesssim\omega(\ell)$. We have
    $\left(\frac{\mu}{u(k)}\right)^{i_2-1}\lesssim\omega(k)$ and
    $\frac{u(\ell)+\mu}{\omega(\ell)}\lesssim\omega(\ell)^{-1}$. Hence the
    product is bounded by a fixed constant times
    \[
        \frac{\Omega_2(k+\ell)}{\omega(k)}
        \,\omega(k)\,\frac{1}{\omega(\ell)}
        =\frac{\Omega_2(k+\ell)}{\omega(\ell)}\lesssim1.
    \]
    With $\ell$ fixed, the same coefficient estimates give a bound of
    order $\jap k^{-1}$ after one $k$ derivative. On the support of
    $\nu(k+\ell,\ell)$ we have $t_{k+\ell}(\ell)\leq\rho$. The cutoff
    derivative is supported where $\jap k\lesssim\jap{k+\ell}$, so
    part~(b) of Step~4 and $\omega(k)\sim\jap k$ give
    \begin{align*}
        \left|\partial_k[t_{k+\ell}(\ell)^j]\right|
            &=\frac{j}{\omega(k)}t_{k+\ell}(\ell)^j
              \lesssim j\jap k^{-1}\rho^j,\\
        \left|\partial_k[\nu(k+\ell,\ell)]\right|
            &=\left|(\partial_p\nu)(k+\ell,\ell)\right|
              \lesssim\jap k^{-1}.
    \end{align*}
    Hence we prove \eqref{equ:internal_offdiag_multiplier_bounds}.
    The one-dimensional Mikhlin multiplier theorem (see \cite[Corollary~4.4 and Remark~4.5]{girardi_weis})
    therefore gives
    \begin{align*}
        \|G\|_{L^{\frac{4}{3}}_{y_1}(L^2_{y_2})}
        &\lesssim (1+j)\rho^j\|F_1\|_{L^{\frac{4}{3}}_{y_1}(L^2_{y_2})},\\
        \|H\|_{L^4_{y_1}(L^2_{y_2})}
        &\lesssim (1+j)\rho^j\|F_2\|_{L^4_{y_1}(L^2_{y_2})}.
    \end{align*}
 Summing
    the bounds for the separated terms gives
    \begin{align*}
        |\mathfrak Q(U,V)|
        &\lesssim \sum_{j\geq0}(1+j)^2\rho^{2j}
          \|F_1\|_{L^{\frac{4}{3}}_{y_1}(L^2_{y_2})}
          \|F_2\|_{L^4_{y_1}(L^2_{y_2})}\\
        &\lesssim \|F_1\|_{L^{\frac{4}{3}}_{y_1}(L^2_{y_2})}
          \|F_2\|_{L^4_{y_1}(L^2_{y_2})}.
    \end{align*}
    This proves \eqref{equ:internal_offdiag_force}.

    \smallskip
    \noindent \emph{(d) The estimate with the variables interchanged.}
    The functions $h(p,r)$, $m_o(p,r)$, and $\Omega_2(p)$ are even in $p$.
    In \eqref{equ:internal_offdiag_form}, the change $p\mapsto-p$ at
    fixed $r,r'$ sends $(k,\ell)$ to $(-\ell,-k)$ and $(k',\ell')$
    to $(-\ell',-k')$. Hence
    \[
        \mathfrak Q(U(y_1,y_2),V(y_1,y_2))=\mathfrak Q\bigl(U(-y_2,-y_1),V(-y_2,-y_1)\bigr).
    \]
    Applying \eqref{equ:internal_offdiag_force} also gives
    \[
        |\mathfrak Q(U,V)|
        \lesssim
        \|U\|_{W^{1,\frac{4}{3}}_{y_2}(H^1_{y_1})}\|V\|_{L^4_{y_2}(H^1_{y_1})}.
    \]

    Using the input bounds of Step~2, we apply \eqref{equ:internal_offdiag_energy}
    to the endpoint and $H_1$ terms and the two versions of
    \eqref{equ:internal_offdiag_force} to the summands of $\mathcal R_N$.
    Inserting these bounds into \eqref{equ:internal_positive_commutator}
    gives \eqref{equ:internal_offdiag}.
\end{proof}

    \begin{remark}\label{rem:internal_offdiag_pv}
    To justify the principal value in \eqref{equ:internal_positive_commutator},
    we integrate by parts on $|\Delta|>\delta$ and let
    $\delta\downarrow0$, using the strong $L^2$ convergence of the truncated
    Hilbert transforms and domination in time from Step~3 and Bernstein's inequality.
    At $\ell'=\ell$ on the kernel support, the phase cutoff removes a width
    $\frac{\delta}{\partial_r h(p,r)}+O(\delta^2)$ on each side, so it gives the same
    principal value as symmetric truncation in $\ell-\ell'$.
\end{remark}

\subsection{Proof of Proposition~\ref{prop:internal_square}} \label{subsec:internal_proof}

\begin{proof}[Proof of Proposition~\ref{prop:internal_square}]
    Fix $I=[1,T]$. All constants
    below are independent of $T$.

    \medskip
    \noindent \emph{Step 1. Decomposition and estimate of $z^2$.}
    The decomposition \eqref{equ:internal_z2_decomposition} gives
    \[
        z^2=b_d(z)+b_o(z),\qquad
        \|z^2\|_{L^2_t(I;H^{\frac{1}{2}}_y)}
        \leq\|b_d(z)\|_{L^2_t(I;H^{\frac{1}{2}}_y)}
           +\|b_o(z)\|_{L^2_t(I;H^{\frac{1}{2}}_y)}.
    \]
    Apply Lemma~\ref{lem:internal_observability} to $z$, with
    $M=\sup_{t\in I}\|z(t)\|_{H^1_y}\lesssim\eps_0$ by
    \eqref{equ:internal_L4_comparison} and
    $F_z=(\pt-\ii\omega(D_y))z$ bounded by \eqref{equ:internal_Fz}.
    Substitution gives
    \begin{equation} \label{equ:internal_proof_bd}
        \begin{aligned}
            &\bigl\|b_d(z)\bigr\|_{L^2_t(I;H^{\frac{1}{2}}_y)}
                \lesssim \bigl\|\calO_I[(z+\bar z)^2]\bigr\|_{L^2_{\xi,p}}+ \eps_0^2 \\
            &\qquad+ \eps_0^2\Bigl(\|f\|_{L^4_{t,y}(I\times\bbR)}^2+\|\rho v\|_{L^2_t(I;L^2_xH^{\frac{1}{2}}_y)}
                +\bigl\|\calR_v\bigr\|_{L^1_t(I;L^2_y)}^{\frac{1}{2}}\Bigr).
        \end{aligned}
    \end{equation}

    Apply Proposition~\ref{prop:internal_offdiag} with $g = z$, $N = N_z$, and $H_1 = H_z$, using the decomposition \eqref{equ:internal_z_forcing}. By \eqref{equ:internal_L4_comparison}, \eqref{equ:internal_Hz}, and \eqref{equ:internal_Nz}, we obtain
    \begin{equation} \label{equ:internal_proof_bo}
        \begin{aligned}
            &\bigl\|b_o(z)\bigr\|_{L^2_t(I;H^{\frac{1}{2}}_y)}^2
                \lesssim \eps_0^4+ \eps_0^2\Bigl(\|f\|_{L^4_{t,y}(I\times\bbR)}^4+\|f\|_{L^4_{t,y}(I\times\bbR)}^2\|\rho v\|_{L^2_t(I;L^2_xH^{\frac{1}{2}}_y)}\Bigr)
                + \eps_0^3\bigl\|\calR_v\bigr\|_{L^1_t(I;L^2_y)}.
        \end{aligned}
    \end{equation}
    Combining \eqref{equ:internal_proof_bd} with the square root of
    \eqref{equ:internal_proof_bo} and the remainder bound in
    \eqref{equ:internal_radiation_remainder}, we obtain
    \begin{equation} \label{equ:internal_proof_z2_observation}
        \begin{aligned}
            \|z^2\|_{L^2_t(I;H^{\frac{1}{2}}_y)}
            &\lesssim \bigl\|\calO_I[(z+\bar z)^2]\bigr\|_{L^2_{\xi,p}}
                    +\eps_0^2+\eps_0\|f\|_{L^4_{t,y}(I\times\bbR)}^2\\
            &\quad+\eps_0\|\rho v\|_{L^2_t(I;L^2_xH^{\frac{1}{2}}_y)}
                    +\eps_0\|v\|_{L^4_t(I;W^{\frac{1}{2},4}_{x,y})}^2.
        \end{aligned}
    \end{equation}

    \medskip
    \noindent \emph{Step 2. Comparing the observations of $(z+\bar z)^2$ and $a^2$.}
    For every scalar function $w$, the weighted dual local smoothing estimate applied to the source $Gw$ gives the operator bound
    \begin{equation} \label{equ:internal_proof_obs_operator}
        \|\calO_I[w]\|_{L^2_{\xi,p}} \lesssim \bigl\| \rho^{-1}Gw \bigr\|_{L^2_t(I;L^2_xH^{\frac{1}{2}}_y)} \lesssim \|w\|_{L^2_t(I;H^{\frac{1}{2}}_y)}.
    \end{equation}
    Applying \eqref{equ:internal_proof_obs_operator} with $w=(z+\bar z)^2-a^2$ and using
    \eqref{equ:internal_reconstruction} with $a=f+\bar f$, we obtain
    \begin{equation} \label{equ:internal_proof_z_observed}
        \bigl\|\calO_I[(z+\bar z)^2]-\calO_I(a^2)\bigr\|_{L^2_{\xi,p}}
        \lesssim\eps_0\|f\|_{L^4_{t,y}(I\times\bbR)}^2.
    \end{equation}

    \medskip
    \noindent \emph{Step 3. Estimate of $\calO_I(a^2)$.}
    By \eqref{equ:prelim_low_energy},
    \begin{equation} \label{equ:internal_proof_energy}
        \sup_{t\in I}\Bigl( \|a(t)\|_{H^1_y} + \|f(t)\|_{H^1_y} + \|\pt v(t)\|_{L^2_{x,y}} + \|Bv(t)\|_{L^2_{x,y}} \Bigr) \lesssim \eps_0.
    \end{equation}
    Since $B$ is independent of time, \eqref{equ:prelim_v} implies
    \begin{equation*}
        \pt\Bigl[ e^{-\ii tB}\bigl( \pt v + \ii Bv \bigr) \Bigr] = e^{-\ii tB}\bigl( \pt^2v + B^2v \bigr) = e^{-\ii tB}\calT.
    \end{equation*}
    Upon integrating over $I$ and isolating the contribution of $Ga^2$, we obtain
    \begin{equation*}
        \int_Ie^{-\ii tB}Ga^2\ud t = \Bigl[ e^{-\ii tB}\bigl( \pt v + \ii Bv \bigr) \Bigr]_{t=1}^{t=T} - \int_Ie^{-\ii tB}\bigl( \calT - Ga^2 \bigr)\ud t.
    \end{equation*}
    We apply $W^*$, use $W^*e^{-\ii tB} = e^{-\ii t\Lambda}W^*$, and then apply $\chi_0(D_x)$. By the discussion following \eqref{equ:internal_observation}, the $L^2_{x,y}$ norm of the resulting left-hand side equals the $L^2_{\xi,p}$ norm of $\calO_I(a^2)$. By \eqref{equ:internal_proof_energy}, the boundary term is $\lesssim \eps_0$ in $L^2_{x,y}$. Expanding $\calT - Ga^2$ by means of \eqref{equ:prelim_T} and using \eqref{equ:prelim_F_Gamma} and \eqref{equ:bootstrap_GammaT} for the non-localized quadratic term, we arrive at
    \begin{equation} \label{equ:internal_proof_a_obs_list}
        \bigl\| \calO_I(a^2) \bigr\|_{L^2_{\xi,p}} \lesssim \eps_0 + 3\Gamma_T + \mathrm{I} + \mathrm{II} + \mathrm{III} + \mathrm{IV},
    \end{equation}
    where, with the notation $\calO_I^W[F] := \chi_0(D_x)\int_Ie^{-\ii t\Lambda}W^*\Pc F(t)\ud t$,
    \begin{equation*}
        \begin{aligned}
            \mathrm{I} &:= \bigl\| \calO_I^W\bigl[ 6aHYv \bigr] \bigr\|_{L^2_{x,y}} + \bigl\| \calO_I^W\bigl[ 3a^2Y^2v \bigr] \bigr\|_{L^2_{x,y}}, &\qquad \mathrm{II} &:= \bigl\| \calO_I^W\bigl[ 3aYv^2 \bigr] \bigr\|_{L^2_{x,y}}, \\
            \mathrm{III} &:= \bigl\| \calO_I^W\bigl[ a^3Y^3 \bigr] \bigr\|_{L^2_{x,y}}, &\qquad \mathrm{IV} &:= \bigl\| \calO_I^W\bigl[ v^3 \bigr] \bigr\|_{L^2_{x,y}}.
        \end{aligned}
    \end{equation*}
    We now estimate each term on the right-hand side of \eqref{equ:internal_proof_a_obs_list}. For the first three terms we use that, for a source $F$ that is odd in $x$, the weighted dual local smoothing estimate \eqref{equ:prelim_dual} and Lemma~\ref{lem:prelim_weights} give
    \begin{equation} \label{equ:internal_proof_weighted_dual}
        \bigl\| \calO_I^W[F] \bigr\|_{L^2_{x,y}} \lesssim \bigl\| \rho^{-1}J_y^{\frac{1}{2}}W^*\Pc F \bigr\|_{L^2_{t,x,y}(I\times\bbR^2)} \lesssim \bigl\| \rho^{-1}F \bigr\|_{L^2_t(I;L^2_xH^{\frac{1}{2}}_y)}.
    \end{equation}

    \medskip
    \noindent \emph{Contribution of the term $\mathrm I$.}
    By \eqref{equ:prelim_internal_product}, we have
    \begin{equation*}
        \bigl\| \rho^{-1}aHYv \bigr\|_{L^2_xH^{\frac{1}{2}}_y} \lesssim \|a\|_{H^1_y}\bigl\| \rho v \bigr\|_{L^2_xH^{\frac{1}{2}}_y}, \qquad \bigl\| \rho^{-1}a^2Y^2v \bigr\|_{L^2_xH^{\frac{1}{2}}_y} \lesssim \|a\|_{H^1_y}^2\bigl\| \rho v \bigr\|_{L^2_xH^{\frac{1}{2}}_y}.
    \end{equation*}
    Taking $L^2_t$ norms and using \eqref{equ:internal_proof_weighted_dual} and \eqref{equ:internal_proof_energy}, we obtain
    \begin{equation} \label{equ:internal_proof_term1}
        \mathrm I \lesssim \eps_0\|\rho v\|_{L^2_t(I;L^2_xH^{\frac{1}{2}}_y)}.
    \end{equation}

    \medskip
    \noindent \emph{Contribution of the term $\mathrm{II}$.}
    We have
    \begin{equation*}
        \bigl\| \rho^{-1}aYv^2 \bigr\|_{L^2_xH^{\frac{1}{2}}_y} \lesssim \|a\|_{H^1_y}\|v\|_{L^4_xW^{\frac{1}{2},4}_y}^2 \lesssim \eps_0\|v\|_{W^{\frac{1}{2},4}_{x,y}}^2,
    \end{equation*}
    hence
    \begin{equation} \label{equ:internal_proof_term2}
        \mathrm{II} \lesssim \eps_0\Bigl( \int_I\|v(t)\|_{W^{\frac{1}{2},4}_{x,y}}^4\ud t \Bigr)^{\frac{1}{2}} = \eps_0\|v\|_{L^4_t(I;W^{\frac{1}{2},4}_{x,y})}^2.
    \end{equation}

    \medskip
    \noindent \emph{Contribution of the term $\mathrm{III}$.}
    We estimate as follows
    \[
        \begin{aligned}
            \|a^3\|_{H^{\frac{1}{2}}_y}
            &\leq \|a^3\|_{L^2_y}^{\frac{1}{2}}\|a^3\|_{H^1_y}^{\frac{1}{2}}
             \lesssim \|a\|_{L^\infty_y}^{\frac{3}{2}}\|a\|_{L^4_y}\|a\|_{H^1_y}^{\frac{1}{2}}\\
            &\lesssim \|a\|_{H^1_y}\|a\|_{L^4_y}^2
             \lesssim \eps_0\|f\|_{L^4_y}^2,
        \end{aligned}
    \]
    hence
    \begin{equation} \label{equ:internal_proof_term3}
        \begin{aligned}
            \mathrm{III}&\lesssim \bigl\|\rho^{-1}Y^3a^3\bigr\|_{L^2_t(I;L^2_xH^{\frac{1}{2}}_y)}
                \lesssim \eps_0\Bigl(\int_I\|f(t)\|_{L^4_y}^4\ud t\Bigr)^{\frac{1}{2}}
             = \eps_0\|f\|_{L^4_{t,y}(I\times\bbR)}^2.
        \end{aligned}
    \end{equation}

    \medskip
    \noindent \emph{Contribution of the term $\mathrm{IV}$.}
    For the cubic term in the radiation we use the Strichartz estimate in \eqref{equ:prelim_dual}. Together with Lemma~\ref{lem:prelim_weights} it gives
    \begin{equation*}
        \mathrm{IV} \lesssim \bigl\| J^{\frac{1}{2}}W^*\Pc\bigl( v^3 \bigr) \bigr\|_{L^{\frac{4}{3}}_{t,x,y}(I\times\bbR^2)} \lesssim \bigl\| v^3 \bigr\|_{L^{\frac{4}{3}}_t(I;W^{\frac{1}{2},\frac{4}{3}}_{x,y})}.
    \end{equation*}
    Since $\|v(t)^3\|_{W^{\frac{1}{2},\frac{4}{3}}_{x,y}} \lesssim \|v(t)\|_{W^{\frac{1}{2},4}_{x,y}}\|v(t)\|_{L^4_{x,y}}^2 \lesssim \|v(t)\|_{W^{\frac{1}{2},4}_{x,y}}^3$, we have
    \begin{equation} \label{equ:internal_proof_term4}
        \mathrm{IV} \lesssim \Bigl( \int_I\|v(t)\|_{W^{\frac{1}{2},4}_{x,y}}^4\ud t \Bigr)^{\frac{3}{4}} = \|v\|_{L^4_t(I;W^{\frac{1}{2},4}_{x,y})}^3.
    \end{equation}
    Inserting \eqref{equ:internal_proof_term1}--\eqref{equ:internal_proof_term4} into \eqref{equ:internal_proof_a_obs_list}, we conclude
    \begin{equation} \label{equ:internal_proof_a_observed}
        \begin{aligned}
            \bigl\|\calO_I(a^2)\bigr\|_{L^2_{\xi,p}} &\lesssim \Bigl(\eps_0+\Gamma_T
                +\eps_0\|\rho v\|_{L^2_t(I;L^2_xH^{\frac{1}{2}}_y)}+\eps_0\|f\|_{L^4_{t,y}(I\times\bbR)}^2 \\
            &\quad+\eps_0\|v\|_{L^4_t(I;W^{\frac{1}{2},4}_{x,y})}^2+\|v\|_{L^4_t(I;W^{\frac{1}{2},4}_{x,y})}^3\Bigr).
        \end{aligned}
    \end{equation}

    Combining \eqref{equ:internal_proof_z2_observation},
    \eqref{equ:internal_proof_z_observed}, and \eqref{equ:internal_proof_a_observed},
    we get
    \begin{equation} \label{equ:internal_proof_z2}
        \begin{aligned}
            \bigl\|z^2\bigr\|_{L^2_t(I;H^{\frac{1}{2}}_y)}
            &\leq C\Bigl(\eps_0+\Gamma_T+\eps_0\|\rho v\|_{L^2_t(I;L^2_xH^{\frac{1}{2}}_y)} \\
            &\qquad+\eps_0\|v\|_{L^4_t(I;W^{\frac{1}{2},4}_{x,y})}^2+\|v\|_{L^4_t(I;W^{\frac{1}{2},4}_{x,y})}^3\Bigr)+C\eps_0\|f\|_{L^4_{t,y}(I\times\bbR)}^2.
        \end{aligned}
    \end{equation}
    For sufficiently small \(\eps_0\), \eqref{equ:internal_L4_comparison} gives
    \[
        \|f\|_{L^4_{t,y}(I\times\bbR)}^2
        \leq 2\|z\|_{L^4_{t,y}(I\times\bbR)}^2
        \leq 2\|z^2\|_{L^2_t(I;H^{\frac{1}{2}}_y)}.
    \]
    Hence
    \begin{equation} \label{equ:internal_proof_z2_final}
        \begin{aligned}
            \|z^2\|_{L^2_t(I;H^{\frac{1}{2}}_y)}
            &\lesssim\eps_0+\Gamma_T
               +\eps_0\|\rho v\|_{L^2_t(I;L^2_xH^{\frac{1}{2}}_y)}
                +\eps_0\|v\|_{L^4_t(I;W^{\frac{1}{2},4}_{x,y})}^2
               +\|v\|_{L^4_t(I;W^{\frac{1}{2},4}_{x,y})}^3.
        \end{aligned}
    \end{equation}
    By \eqref{equ:internal_reconstruction} and the comparison $\|f\|_{L^4_{t,y}(I\times\bbR)}^2 \leq 2\|z^2\|_{L^2_t(I;H^{\frac{1}{2}}_y)}$,
    \begin{equation} \label{equ:internal_proof_f2}
        \begin{aligned}
            \bigl\|f^2\bigr\|_{L^2_t(I;H^{\frac{1}{2}}_y)}
            &\leq \bigl\|z^2\bigr\|_{L^2_t(I;H^{\frac{1}{2}}_y)}
             +\bigl\|f^2-z^2\bigr\|_{L^2_t(I;H^{\frac{1}{2}}_y)}
             \lesssim \bigl\|z^2\bigr\|_{L^2_t(I;H^{\frac{1}{2}}_y)}.
        \end{aligned}
    \end{equation}
    To pass from $f^2$ to $a^2$, we use $a = f + \bar f$ and the fact that $\||f|^2\|_{H^{\frac{1}{2}}_y} \lesssim \|f^2\|_{H^{\frac{1}{2}}_y}$. Since $a^2 = f^2 + \bar f^2 + 2|f|^2$, we have
    \begin{equation} \label{equ:internal_proof_a2}
        \bigl\| a^2 \bigr\|_{H^{\frac{1}{2}}_y} \leq 2\bigl\| f^2 \bigr\|_{H^{\frac{1}{2}}_y} + 2\bigl\| |f|^2 \bigr\|_{H^{\frac{1}{2}}_y} \lesssim \bigl\| f^2 \bigr\|_{H^{\frac{1}{2}}_y}.
    \end{equation}
    Combining \eqref{equ:internal_proof_z2_final}, \eqref{equ:internal_proof_f2}, and \eqref{equ:internal_proof_a2} yields the asserted bound \eqref{equ:bootstrap_internal_square}.
\end{proof}

\section{Control of the radiation} \label{sec:radiation}
In this section, we prove Proposition~\ref{prop:radiation}.
Since $G$ is localized in $x$, the contribution of $Ga^2$
to the radiation is controlled by the local smoothing estimate
in terms of $\|a^2\|_{L^2_t(I;H^{\frac{1}{2}}_y)}$.
The same argument does not apply to $Hv^2$, since
$H(x)\to\pm1$ as $x\to\pm\infty$.
We use a quadratic normal form transformation to replace
this term by quadratic terms with localized coefficients
and nonlinear terms of degree at least three.

The resulting terms are estimated in the source spaces
specified in \eqref{equ:bootstrap_source_norms}, yielding
the bound for $Z_T$ uniformly in $T$.
The normal form transformation also provides the bound
for $\Gamma_T$ in \eqref{equ:bootstrap_GammaT},
which measures the contribution of $Hv^2$ to the radiation
profile near the resonant normal frequencies $|\xi|=2$.

\subsection{The quadratic normal form for the radiation} \label{subsec:radiation_nf}

Recall the definitions of the Klein--Gordon half-waves $U_\sigma$ and the source terms
$F$ and $\Gamma$ in
\eqref{equ:prelim_U}--\eqref{equ:prelim_F_Gamma}.
Since $W^*\Pc=W^*$, we have
\[
    \Gamma(U,U)=W^*(Hv^2).
\]
To express $\Gamma$ in terms of $U_\pm$, we use
\eqref{equ:prelim_W_expansion} to write
\[
    v=W(U_++U_-)
     =\sum_{\tau\in\{\pm1\}}\sum_{j=0}^2
       c_j M_j(D_x)U_\tau,
    \qquad
    W^*=\sum_{j=0}^2\overline{M_j}(D_x)c_j,
\]
where $\overline{M_j}(D_x)$ denotes the Fourier multiplier
with symbol $\overline{M_j(\xi)}=(-1)^jM_j(\xi)$.

For $j=(j_0,j_1,j_2)\in\{0,1,2\}^3$, set
\[
    \beta_j(x):=c_{j_0}(x)H(x)c_{j_1}(x)c_{j_2}(x).
\]
Substituting the above expansions into $W^*(Hv^2)$, we obtain
\begin{equation}\label{equ:radiation_Gamma}
    \Gamma(U,U)
    =\sum_{j,\tau,\kappa}
      \overline{M_{j_0}}(D_x)
      \Bigl[
        \beta_j(x)
        \bigl(M_{j_1}(D_x)U_\tau\bigr)
        \bigl(M_{j_2}(D_x)U_\kappa\bigr)
      \Bigr],
\end{equation}
where the sum is taken over $j\in\{0,1,2\}^3$
and $\tau,\kappa\in\{\pm1\}$.

We apply Shatah's quadratic normal form method~\cite{shatah}
to each summand of \eqref{equ:radiation_Gamma}, leaving $\beta_j$
outside the bilinear multiplier. For the treatment of singular
quadratic terms in distorted Fourier variables in one dimension,
see~\cite{germain_pusateri}.
With the bilinear multiplier convention
\eqref{equ:prelim_bilinear_convention}, write
$\zeta_i=(\xi_i,p_i)$ for $i=1,2$, set
$h_{\tau\kappa}:=\tau\lambda(\zeta_1)+\kappa\lambda(\zeta_2)$, and define
\begin{equation} \label{equ:radiation_b}
    b_{\tau\kappa}(\zeta_1,\zeta_2) := \frac{1}{\lambda(\zeta_1+\zeta_2)^2 - h_{\tau\kappa}^2}.
\end{equation}
Expanding the denominator gives
\[
 \lambda(\zeta_1+\zeta_2)^2-h_{\tau\kappa}^2
 =2\zeta_1\cdot\zeta_2-2-2\tau\kappa\lambda(\zeta_1)\lambda(\zeta_2).
\]
Direct computations yield
\begin{align}
    b_{\tau\kappa} &= -\frac{2\zeta_1\cdot\zeta_2-2 + 2\tau\kappa\lambda(\zeta_1)\lambda(\zeta_2)}{d_*}, \label{equ:radiation_b_rational} \\
    d_* &:= 4\lambda(\zeta_1)^2\lambda(\zeta_2)^2 - (2\zeta_1\cdot\zeta_2-2)^2 \notag \\
    &= 12 + 8\bigl( |\zeta_1|^2 + |\zeta_2|^2 + \zeta_1\cdot\zeta_2 \bigr) + 4\bigl( \xi_1p_2 - p_1\xi_2 \bigr)^2, \label{equ:radiation_nf_d}
\end{align}
where the last identity follows from $4\lambda(\zeta_1)^2\lambda(\zeta_2)^2 = 4(2+|\zeta_1|^2)(2+|\zeta_2|^2)$, and $|\zeta_1|^2|\zeta_2|^2 - (\zeta_1\cdot\zeta_2)^2 = (\xi_1p_2 - p_1\xi_2)^2$. Since $|\zeta_1|^2 + |\zeta_2|^2 + \zeta_1\cdot\zeta_2 \geq \frac{1}{2}(|\zeta_1|^2 + |\zeta_2|^2)$, we have $d_* \gtrsim 1$.

For pairs of half Klein--Gordon waves $U$, $V$ we define
\begin{equation} \label{equ:radiation_Bnf}
    \begin{aligned}
        \calB_\sigma(U,V) &:= \frac{3}{2}\sum_{j,\tau,\kappa}\overline{M_{j_0}}(D_x)\Bigl[ \beta_jT_{b_{\tau\kappa}}\bigl( M_{j_1}(D_x)U_\tau, M_{j_2}(D_x)V_\kappa \bigr) \\
        &\qquad + \sigma\Lambda^{-1}\bigl\{ \beta_jT_{h_{\tau\kappa}b_{\tau\kappa}}\bigl( M_{j_1}(D_x)U_\tau, M_{j_2}(D_x)V_\kappa \bigr) \bigr\} \Bigr].
    \end{aligned}
\end{equation}
We write $\calB(U,V) := (\calB_+(U,V),\calB_-(U,V))$ and define the corrected half Klein--Gordon waves by
\begin{equation} \label{equ:radiation_Unf}
    U_\sigma^\nf := U_\sigma + \calB_\sigma(U,U).
\end{equation}
We also define $U^\nf := (U_+^\nf,U_-^\nf)$. It is easy to see  $U_-^\nf=\overline{U_+^\nf}$. We further define the localized quadratic term and the remainder of degree at least three by
\begin{align}
    \Qloc(U,U) &:= \sum_{j,\tau,\kappa}\overline{M_{j_0}}(D_x)\Bigl[ -\beta_j''\,T_{b_{\tau\kappa}}\bigl( M_{j_1}(D_x)U_\tau, M_{j_2}(D_x)U_\kappa \bigr) \notag \\
    &\qquad - 2\beta_j'\,\px T_{b_{\tau\kappa}}\bigl( M_{j_1}(D_x)U_\tau, M_{j_2}(D_x)U_\kappa \bigr) \Bigr], \label{equ:radiation_Qloc} \\
    \calC_\sigma &:= 2\ii\sigma\Lambda\Bigl[ \calB_\sigma(\calN,U) + \calB_\sigma(U,\calN) \Bigr], \label{equ:radiation_C}
\end{align}
where $\calN = (\calN_+,\calN_-)$ is the forcing in \eqref{equ:prelim_half_wave} and $\calC := (\calC_+,\calC_-)$.

The choice \eqref{equ:radiation_Bnf} makes the two terms containing $\beta_jT_{hb}$ cancel under time differentiation, so the remaining second-order operator has the local commutator $[\Lambda^2,\beta_j]w=-\beta_j^{\prime\prime}w-2\beta_j^{\prime}\px w$. Indeed, we have the following equation.

\begin{proposition} \label{prop:radiation_nf}
    The corrected half Klein--Gordon waves satisfy
    \begin{equation} \label{equ:radiation_nf_evolution}
        (\pt - \ii\sigma\Lambda)U_\sigma^\nf = -\frac{\ii\sigma}{2\Lambda}\Bigl[ F + 3\Qloc(U,U) + \calC_\sigma \Bigr].
    \end{equation}
    The term $F$ is defined in \eqref{equ:prelim_F_Gamma}. The terms in $\Qloc$, defined in \eqref{equ:radiation_Qloc}, are quadratic with coefficients localized in $x$, and the terms in $\calC_\sigma$, defined in \eqref{equ:radiation_C}, are cubic and quartic. All terms are odd in $x$.
\end{proposition}
\begin{proof}
    Recall from \eqref{equ:prelim_half_wave} and \eqref{equ:prelim_F_Gamma}
    that the uncorrected radiation half Klein--Gordon waves satisfy
    \begin{equation*}
        (\pt-\ii\sigma\Lambda)U_\sigma
        = \calN_\sigma
        = -\frac{\ii\sigma}{2\Lambda}\bigl(F-3\Gamma(U,U)\bigr),
        \qquad \sigma\in\{\pm1\}.
    \end{equation*}
    Fix $j$, $\tau$, $\kappa$ and write $g_1 := M_{j_1}(D_x)U_\tau$, $g_2 := M_{j_2}(D_x)U_\kappa$, $\beta := \beta_j$, $b := b_{\tau\kappa}$, and $h := h_{\tau\kappa}$.
    Since $M_{j_1}(D_x)$ and $M_{j_2}(D_x)$ commute with $\Lambda$, substituting the half Klein--Gordon wave equations gives, for $m\in\{b,hb\}$,
    \begin{equation*}
        \begin{aligned}
            \pt T_m(g_1,g_2)
            &= \ii T_{hm}(g_1,g_2)
            + T_m\bigl(M_{j_1}(D_x)\calN_\tau,g_2\bigr)
            + T_m\bigl(g_1,M_{j_2}(D_x)\calN_\kappa\bigr).
        \end{aligned}
    \end{equation*}
    Applying $\pt-\ii\sigma\Lambda$ to the bracket in \eqref{equ:radiation_Bnf} with $V=U$, the terms $\ii\beta T_{hb}(g_1,g_2)$ and $-\ii\beta T_{hb}(g_1,g_2)$ cancel,  and the remaining terms with these inputs are
    \begin{equation*}
        \begin{aligned}
            -\ii\sigma\Lambda\beta T_b + \ii\sigma\Lambda^{-1}\beta T_{h^2b}
            &= -\ii\sigma\Lambda^{-1}\Bigl( \Lambda^2\beta T_b - \beta T_{h^2b} \Bigr) \\
            &= -\ii\sigma\Lambda^{-1}\Bigl( \beta T_{(\lambda(\zeta_1+\zeta_2)^2-h^2)b} + [\Lambda^2,\beta]T_b \Bigr) \\
            &= -\ii\sigma\Lambda^{-1}\Bigl( \beta g_1g_2 - \beta''T_b - 2\beta'\px T_b \Bigr).
        \end{aligned}
    \end{equation*}
    Here $\Lambda^2T_b = T_{\lambda(\zeta_1+\zeta_2)^2b}$ and
    $[\Lambda^2,\beta]w=-\beta''w-2\beta'\px w$.
    By \eqref{equ:radiation_b}, the symbol $(\lambda(\zeta_1+\zeta_2)^2-h^2)b$
    equals $1$, so $T_{(\lambda(\zeta_1+\zeta_2)^2-h^2)b}(g_1,g_2)
    = T_1(g_1,g_2) = g_1g_2$.

    We now apply the factor $\frac{3}{2}\overline{M_{j_0}}(D_x)$ from
    \eqref{equ:radiation_Bnf} and sum over $j,\tau,\kappa$.
    Since $\overline{M_{j_0}}(D_x)$ commutes with $\Lambda^{-1}$,
    the product term $\beta g_1g_2$ contributes
    \begin{equation*}
        -\frac{3\ii\sigma}{2\Lambda}
        \sum_{j,\tau,\kappa}\overline{M_{j_0}}(D_x)
        \Bigl[\beta_j
        \bigl(M_{j_1}(D_x)U_\tau\bigr)
        \bigl(M_{j_2}(D_x)U_\kappa\bigr)\Bigr]
        = -\frac{3\ii\sigma}{2\Lambda}\Gamma(U,U)
    \end{equation*}
    by \eqref{equ:radiation_Gamma}. The same sum of the commutator terms gives
    $-\frac{3\ii\sigma}{2\Lambda}\Qloc(U,U)$ by \eqref{equ:radiation_Qloc}.
    The terms in which one input comes from the forcing sum to
    \begin{equation*}
        \calB_\sigma(\calN,U) + \calB_\sigma(U,\calN)
        = -\frac{\ii\sigma}{2\Lambda}\calC_\sigma.
    \end{equation*}
    Combining these three contributions gives
    \begin{equation*}
        (\pt-\ii\sigma\Lambda)\calB_\sigma(U,U)
        =-\frac{\ii\sigma}{2\Lambda}
          \bigl(3\Gamma(U,U)+3\Qloc(U,U)+\calC_\sigma\bigr).
    \end{equation*}
    Hence we have \eqref{equ:radiation_nf_evolution}.
    Since $\calN$ contains quadratic and cubic terms, $\calC_\sigma$ is cubic and quartic.

    It remains to verify the parity of all terms. To this end we let $\calR_xh(x,y) := h(-x,y)$. Since $M_j(-\xi) = (-1)^jM_j(\xi)$ and $c_j(-x) = (-1)^jc_j(x)$, we have
    \begin{equation*}
        \calR_xM_j(D_x) = (-1)^jM_j(D_x)\calR_x, \qquad \beta_j(-x) = (-1)^{1+j_0+j_1+j_2}\beta_j(x).
    \end{equation*}
    Since $U_\tau$ and $U_\kappa$ are odd, $\beta_jT_b(M_{j_1}(D_x)U_\tau, M_{j_2}(D_x)U_\kappa)$ has parity $(-1)^{1+j_0}$; here we used that $b$ and $h$ are invariant under the simultaneous reflection $(\xi_1,\xi_2) \mapsto (-\xi_1,-\xi_2)$. Applying $\overline{M_{j_0}}(D_x)$ produces odd parity. In the term with $\beta_j'\px$ the two additional changes of parity cancel. All summands are therefore odd in $x$, which finishes the proof of the proposition.
\end{proof}

\subsection{Bilinear estimates for the radiation normal form} \label{subsec:radiation_bilinear}
For the bilinear operators, we have the following estimates:
\begin{lemma} \label{lem:radiation_bilinear}
Let $b=b_{\tau\kappa}$ and
$h=h_{\tau\kappa}$.
\begin{enumerate}[leftmargin=1.8em,label=(\roman*)]
\item For the balanced interaction,
\begin{equation} \label{equ:radiation_bilinear_balanced}
 \begin{aligned}
 &\|\Lambda T_b(f,g)\|_{L^2_{x,y}}
  +\|T_{hb}(f,g)\|_{L^2_{x,y}}\lesssim
 \|J^{\frac{1}{2}}f\|_{L^4_{x,y}}\|J^{\frac{1}{2}}g\|_{L^4_{x,y}}.
 \end{aligned}
\end{equation}
\item For a forcing term $F$,
\begin{equation} \label{equ:radiation_bilinear_cubic}
 \begin{aligned}
 &\bigl\|J^{\frac{1}{2}}\Lambda T_b(\Lambda^{-1}F,g)\bigr\|_{L^{\frac{4}{3}}_{x,y}}
  +\bigl\|J^{\frac{1}{2}}T_{hb}(\Lambda^{-1}F,g)\bigr\|_{L^{\frac{4}{3}}_{x,y}}\lesssim
 \bigl\|J^{\frac{1}{2}}F\bigr\|_{L^2_{x,y}}
 \bigl\|J^{\frac{1}{2}}g\bigr\|_{L^4_{x,y}}.
 \end{aligned}
\end{equation}
The bound also holds with $\Lambda^{-1}F$ in the second input and $g$ in the
first.
\item For every Schwartz coefficient $c(x)$,
\begin{equation} \label{equ:radiation_bilinear_local}
 \begin{aligned}
 &\bigl\|[cT_b(f,g)]\bigr\|_{L^2_{x,y}}
  +\bigl\|[c\px T_b(f,g)]\bigr\|_{L^2_{x,y}}\lesssim_c
 \bigl\|J_x^{\frac{1}{2}}(\rho f)\bigr\|_{H^{\frac{1}{2}}_{x,y}}
 \bigl\|J_x^{\frac{1}{2}}(\rho g)\bigr\|_{H^{\frac{1}{2}}_{x,y}}.
 \end{aligned}
\end{equation}
\end{enumerate}
The same estimates hold after applying any of the fixed Fourier
multipliers $M_j(D_x)$ or $\overline{M_j}(D_x)$ to either argument
or to the resulting bilinear expression.
\end{lemma}

The proof is technical and is given in Subsection~\ref{subsec:radiation_multiplier_proof}.

\subsection{Estimates for the normal form and its remainders} \label{subsec:radiation_coordinates}

As a result of Lemma~\ref{lem:radiation_bilinear}, we have the following estimates for the normal form correction. For the localized quadratic term, we use local smoothing estimates. We also estimate the two remainders in the source spaces of Proposition~\ref{prop:bootstrap_linear}.

\begin{proposition} \label{prop:radiation_coordinates}
    Uniformly on every interval $I$,
    \begin{align}
        \|\calB(U,U)\|_{\calZ(I)}
        &\lesssim \|U\|_{\calZ(I)}^2,
        \label{equ:radiation_B_Z}\\
        \bigl\|\Qloc(U,U)\bigr\|_{L^1_t(I;L^2_{x,y})}
        &\lesssim
        \bigl\|J_x^{\frac{1}{2}}(\rho U)\bigr\|_{L^2_t(I;H^{\frac{1}{2}}_{x,y})}^2,
        \label{equ:radiation_Q_Y}\\
        \bigl\|J^{\frac{1}{2}}\calC\bigr\|_{L^{\frac{4}{3}}_{t,x,y}(I\times\bbR^2)}
        &\lesssim
        \bigl\|J^{\frac{1}{2}}U\bigr\|_{L^4_{t,x,y}(I\times\bbR^2)}
        \bigl\|J^{\frac{1}{2}}W^*\calT\bigr\|_{L^2_{t,x,y}(I\times\bbR^2)}.
        \label{equ:radiation_C_R}
    \end{align}
    The map $U\mapsto U+\calB(U,U)$ is analytic and locally
    invertible near zero.
\end{proposition}
\begin{proof}
    \noindent\emph{Energy bounds and inversion.}
    The balanced estimate \eqref{equ:radiation_bilinear_balanced}
    and Lemma~\ref{lem:prelim_weights} give
    \begin{equation} \label{equ:radiation_B_balanced_energy}
        \bigl\|\Lambda\calB(U,V)\bigr\|_{L^2_{x,y}}
        \lesssim
        \bigl\|J^{\frac{1}{2}}U\bigr\|_{L^4_{x,y}}
        \bigl\|J^{\frac{1}{2}}V\bigr\|_{L^4_{x,y}}.
    \end{equation}
    Sobolev embedding gives
    \[
        \|J^{\frac{1}{2}}w\|_{L^4_{x,y}}
        \lesssim \|J^{\frac{1}{2}}w\|_{H^{\frac{1}{2}}_{x,y}}
        \leq \|\Lambda w\|_{L^2_{x,y}}.
    \]
    Applying this to both inputs in \eqref{equ:radiation_B_balanced_energy}
    and using
    $\calB(U,U)-\calB(V,V)=\calB(U-V,U)+\calB(V,U-V)$ gives
    \begin{equation} \label{equ:radiation_B_energy_product}
        \begin{aligned}
            \bigl\|\Lambda\calB(U,V)\bigr\|_{L^2_{x,y}}
            &\leq C
            \bigl\|\Lambda U\bigr\|_{L^2_{x,y}}
            \bigl\|\Lambda V\bigr\|_{L^2_{x,y}},\\
            \bigl\|\Lambda[\calB(U,U)-\calB(V,V)]\bigr\|_{L^2_{x,y}}
            &\leq C
            \bigl(\|\Lambda U\|_{L^2_{x,y}}+\|\Lambda V\|_{L^2_{x,y}}\bigr)
            \|\Lambda(U-V)\|_{L^2_{x,y}}.
        \end{aligned}
    \end{equation}
    The contraction principle gives the
    inverse and its Lipschitz bound. 

    \medskip
    \noindent\emph{The normal-form correction.}
    Since $\jap{\xi}^{\frac{1}{2}}\jap{\zeta}^{\frac{1}{2}}\leq\lambda(\zeta)$, we have
    \[
        \|J_x^{\frac{1}{2}}(\rho w)\|_{H^{\frac{1}{2}}_{x,y}}
        \lesssim \|\Lambda w\|_{L^2_{x,y}}.
    \]
    For the Strichartz component, apply the Sobolev bound to the output and
    to one input in \eqref{equ:radiation_B_balanced_energy}, then use H\"older
    in time with exponents $\infty$ and $4$. For the local smoothing
    component, use the preceding weighted bound on the output in
    \eqref{equ:radiation_B_balanced_energy} and H\"older in time with both
    inputs in $L^4_t$. Together with \eqref{equ:radiation_B_energy_product}
    for the energy component, this yields
    \begin{align*}
        \|\calB(U,U)\|_{\calZ(I)}
        &\lesssim
        \|\Lambda U\|_{L^\infty_t(I;L^2_{x,y})}^2+
        \|\Lambda U\|_{L^\infty_t(I;L^2_{x,y})}\|J^{\frac{1}{2}}U\|_{L^4_{t,x,y}(I\times\bbR^2)}+\|J^{\frac{1}{2}}U\|_{L^4_{t,x,y}(I\times\bbR^2)}^2\\
        &\lesssim\|U\|_{\calZ(I)}^2.
    \end{align*}

    \medskip
    \noindent\emph{The localized quadratic remainder.}
    Since $\beta_j'$ and $\beta_j''$ are Schwartz,
    \eqref{equ:radiation_bilinear_local} applied to each term in
    \eqref{equ:radiation_Qloc} yields
    \[
        \bigl\|\Qloc(U,U)(t)\bigr\|_{L^2_{x,y}}
        \lesssim \bigl\|J_x^{\frac{1}{2}}(\rho U(t))\bigr\|_{H^{\frac{1}{2}}_{x,y}}^2.
    \]
    Integration in time gives \eqref{equ:radiation_Q_Y}.

    \medskip
    \noindent\emph{The higher-order remainder.}
    Substituting $\calN_\tau=-\frac{\ii\tau\Lambda^{-1}W^*\calT}{2}$ into
    \eqref{equ:radiation_C} gives summands of the forms
    \[
        \Lambda[\beta_jT_b(\Lambda^{-1}W^*\calT,g)],
        \qquad
        \beta_jT_{hb}(\Lambda^{-1}W^*\calT,g),
    \]
    or the corresponding expressions with the two arguments interchanged.
    The fixed Fourier multipliers from \eqref{equ:radiation_Bnf} act on
    $W^*\calT$, $g=U_\kappa$, and the resulting bilinear expression. Thus
    \eqref{equ:radiation_bilinear_cubic}, Lemma~\ref{lem:prelim_weights},
    and H\"older's inequality give
    \begin{align*}
        \|J^{\frac{1}{2}}\calC(t)\|_{L^{\frac{4}{3}}_{x,y}}
        &\lesssim
        \|J^{\frac{1}{2}}U(t)\|_{L^4_{x,y}}
        \|J^{\frac{1}{2}}W^*\calT(t)\|_{L^2_{x,y}},\\
        \|J^{\frac{1}{2}}\calC\|_{L^{\frac{4}{3}}_{t,x,y}(I\times\bbR^2)}
        &\lesssim
        \|J^{\frac{1}{2}}U\|_{L^4_{t,x,y}(I\times\bbR^2)}
        \|J^{\frac{1}{2}}W^*\calT\|_{L^2_{t,x,y}(I\times\bbR^2)},
    \end{align*}
    proving \eqref{equ:radiation_C_R}.
\end{proof}

\subsection{Estimates for the nonlinear radiation sources} \label{subsec:radiation_sources}

In this subsection, we give an estimate on the entire forcing $W^*\calT$ in $L^2_{t,x,y}$ with a half derivative, which will be used later. We then decompose $F$ into terms in the three source spaces, using spatial localization for terms with an internal factor and the dual Strichartz estimate for $v^3$. Recall that $\eps_a=\|a\|_{L^\infty_t(I;H^1_y)}\lesssim\eps_0$.

\begin{lemma} \label{lem:radiation_sources}
    Uniformly on $I$,
    \begin{equation} \label{equ:radiation_P_total}
        \begin{aligned}
            \bigl\| J^{\frac{1}{2}}W^*\calT \bigr\|_{L^2_{t,x,y}(I\times\bbR^2)} &\lesssim \Bigl[ (1+\eps_a)\bigl\| a^2 \bigr\|_{L^2_t(I;H^{\frac{1}{2}}_y)}
                + (\eps_a + \eps_a^2)\bigl\| J_x^{\frac{1}{2}}(\rho U) \bigr\|_{L^2_t(I;H^{\frac{1}{2}}_{x,y})} \\
            &\qquad\quad + \Bigl(1 + \eps_a + \bigl\| \Lambda U \bigr\|_{L^\infty_t(I;L^2_{x,y})}\Bigr)
                \bigl\| J^{\frac{1}{2}}U \bigr\|_{L^4_{t,x,y}(I\times\bbR^2)}^2 \Bigr].
        \end{aligned}
    \end{equation}
    There is a decomposition $F = F_1 + F_2 + F_3$, specified in the proof, for which
    \begin{equation} \label{equ:radiation_F_source}
        \begin{aligned}
            &\bigl\| F_1 \bigr\|_{L^1_t(I;L^2_{x,y})} + \bigl\| (\rho^{-1}J_y^{\frac{1}{2}}F_2) \bigr\|_{L^2_{t,x,y}(I\times\bbR^2)} + \bigl\| J^{\frac{1}{2}}F_3 \bigr\|_{L^{\frac{4}{3}}_{t,x,y}(I\times\bbR^2)} \\
            &\qquad \lesssim \Bigl[ (1+\eps_a)\bigl\| a^2 \bigr\|_{L^2_t(I;H^{\frac{1}{2}}_y)}
                + (\eps_a + \eps_a^2)\bigl\| J_x^{\frac{1}{2}}(\rho U) \bigr\|_{L^2_t(I;H^{\frac{1}{2}}_{x,y})} \\
            &\qquad\quad + \eps_a\bigl\| J_x^{\frac{1}{2}}(\rho U) \bigr\|_{L^2_t(I;H^{\frac{1}{2}}_{x,y})}^2
                + \bigl\| J^{\frac{1}{2}}U \bigr\|_{L^4_{t,x,y}(I\times\bbR^2)}^3 \Bigr].
        \end{aligned}
    \end{equation}
\end{lemma}
\begin{proof}
    We order the terms of \eqref{equ:prelim_T} by the number of radiation factors and estimate them one by one:
    \begin{equation*}
        \calT = Ga^2 - a^3\Pc\bigl( Y^3 \bigr) - 6a\Pc\bigl( HYv \bigr) - 3a^2\Pc\bigl( Y^2v \bigr) - 3\Pc\bigl( Hv^2 \bigr) - 3a\Pc\bigl( Yv^2 \bigr) - \Pc\bigl( v^3 \bigr).
    \end{equation*}

    \medskip
    \noindent \emph{Contributions with at most one radiation factor.}
    For a fixed Schwartz coefficient $c(x)$, tensor product Sobolev estimates and \eqref{equ:prelim_internal_product} give
    \begin{equation*}
        \begin{aligned}
            \bigl\| J^{\frac{1}{2}}(ca^2) \bigr\|_{L^2_{t,x,y}} &\lesssim_c \bigl\| a^2 \bigr\|_{L^2_tH^{\frac{1}{2}}_y}, \qquad \bigl\| J^{\frac{1}{2}}(ca^3) \bigr\|_{L^2_{t,x,y}} \lesssim_c \|a\|_{L^\infty_tH^1_y}\bigl\| a^2 \bigr\|_{L^2_tH^{\frac{1}{2}}_y}, \\
            \bigl\| J^{\frac{1}{2}}(ca^jv) \bigr\|_{L^2_{t,x,y}} &\lesssim_c \|a\|_{L^\infty_tH^1_y}^j\bigl\| (\rho v) \bigr\|_{L^2_tH^{\frac{1}{2}}_{x,y}}, \qquad j = 1,2.
        \end{aligned}
    \end{equation*}
    The same bounds hold with the left-hand sides replaced by $\|\bigl(\rho^{-1}J_y^{\frac{1}{2}}(\cdot)\bigr)\|_{L^2_{t,x,y}}$, since all derivatives of $\rho^{-2}c$ are bounded. By Lemma~\ref{lem:prelim_weights}, the estimates remain valid after applying the fixed projection $\Pc$ and the operators $W$ and $W^*$.

    \medskip
    \noindent \emph{Contributions with two or three radiation factors.}
    By $H^1_{x,y}\hookrightarrow W^{\frac{1}{2},4}_{x,y}$ and
    $H^1_y\hookrightarrow L^\infty_y$,
    \[
      \|aY\|_{L^\infty_{x,y}\cap W^{\frac{1}{2},4}_{x,y}}
      \lesssim\|a\|_{H^1_y}.
    \]
    Applying \eqref{equ:prelim_fractional_leibniz} in space and
    H\"older in time gives
    \begin{equation*}
        \begin{aligned}
            \bigl\| J^{\frac{1}{2}}(Hv^2) \bigr\|_{L^2_tL^2_{x,y}} &\lesssim \bigl\|  v \bigr\|_{L^4_tW^{\frac{1}{2},4}_{x,y}}^2 \lesssim \bigl\| J^{\frac{1}{2}}U \bigr\|_{L^4_{t,x,y}(I\times\bbR^2)}^2, \\
            \bigl\| J^{\frac{1}{2}}(aYv^2) \bigr\|_{L^2_tL^2_{x,y}} &\lesssim \eps_a\bigl\| J^{\frac{1}{2}}U \bigr\|_{L^4_{t,x,y}(I\times\bbR^2)}^2.
        \end{aligned}
    \end{equation*}
    For three factors the half derivative can fall on any one of them:
    \begin{equation} \label{equ:radiation_triple_H}
        \begin{aligned}
            \|f_1f_2f_3\|_{H^{\frac{1}{2}}_{x,y}}
            &\lesssim \bigl\| J^{\frac{1}{2}}f_1 \bigr\|_{L^4_{x,y}}
                \|f_2\|_{L^8_{x,y}}\|f_3\|_{L^8_{x,y}} \\
            &\quad + \|f_1\|_{L^8_{x,y}}
                \bigl\| J^{\frac{1}{2}}f_2 \bigr\|_{L^4_{x,y}}
                \|f_3\|_{L^8_{x,y}}
                + \|f_1\|_{L^8_{x,y}}\|f_2\|_{L^8_{x,y}}
                \bigl\| J^{\frac{1}{2}}f_3 \bigr\|_{L^4_{x,y}} \\
            &\lesssim \|f_1\|_{H^1_{x,y}}\|f_2\|_{W^{\frac{1}{2},4}_{x,y}}\|f_3\|_{W^{\frac{1}{2},4}_{x,y}},
        \end{aligned}
    \end{equation}
    where we used the two-dimensional embeddings $H^1_{x,y} \hookrightarrow W^{\frac{1}{2},4}_{x,y}\cap L^8_{x,y}$ and $W^{\frac{1}{2},4}_{x,y} \hookrightarrow L^8_{x,y}$. Consequently,
    \begin{equation*}
        \begin{aligned}
            \bigl\| J^{\frac{1}{2}}(v^3) \bigr\|_{L^2_tL^2_{x,y}}
            &\lesssim \bigl\|  v \bigr\|_{L^\infty_tH^1_{x,y}}\bigl\|  v \bigr\|_{L^4_tW^{\frac{1}{2},4}_{x,y}}^2 \\
            &\lesssim \bigl\| \Lambda U \bigr\|_{L^\infty_t(I;L^2_{x,y})}
                \bigl\| J^{\frac{1}{2}}U \bigr\|_{L^4_{t,x,y}(I\times\bbR^2)}^2.
        \end{aligned}
    \end{equation*}
    Adding the seven contributions proves \eqref{equ:radiation_P_total}.

    \medskip
    \noindent \emph{Estimates in the three source spaces.}
    For \eqref{equ:radiation_F_source} we use the fixed decomposition
    \begin{equation*}
        \begin{aligned}
            F_1 &:= -3W^*\Pc\bigl( aYv^2 \bigr), \qquad F_3 := -W^*\Pc\bigl( v^3 \bigr), \\
            F_2 &:= W^*\Bigl[ Ga^2 - a^3\Pc\bigl( Y^3 \bigr) - 6a\Pc\bigl( HYv \bigr) - 3a^2\Pc\bigl( Y^2v \bigr) \Bigr].
        \end{aligned}
    \end{equation*}
    The weighted estimates for the contributions with at most one radiation factor control $F_2$. For $F_1$ we have
    \begin{equation*}
        \begin{aligned}
            \bigl\| F_1 \bigr\|_{L^1_tL^2_{x,y}}
            &\lesssim \eps_a\bigl\| (\rho v) \bigr\|_{L^2_tL^4_{x,y}}^2 \lesssim \eps_a\bigl\| J_x^{\frac{1}{2}}(\rho U) \bigr\|_{L^2_t(I;H^{\frac{1}{2}}_{x,y})}^2.
        \end{aligned}
    \end{equation*}
    For $F_3$ we have
    \begin{equation*}
        \begin{aligned}
            \bigl\| J^{\frac{1}{2}}F_3 \bigr\|_{L^{\frac{4}{3}}_{t,x,y}}
            &\lesssim \bigl\|  v \bigr\|_{L^4_tW^{\frac{1}{2},4}_{x,y}}^3 \lesssim \bigl\| J^{\frac{1}{2}}U \bigr\|_{L^4_{t,x,y}(I\times\bbR^2)}^3.
        \end{aligned}
    \end{equation*}
    These bounds prove \eqref{equ:radiation_F_source}.
\end{proof}

\subsection{Proof of Proposition~\ref{prop:radiation}} \label{subsec:radiation_proof}

\begin{proof}[Proof of Proposition~\ref{prop:radiation}]
    \noindent\emph{The radiation estimate.}
    Apply Proposition~\ref{prop:bootstrap_linear} to
    \eqref{equ:radiation_nf_evolution}, with the decomposition of $F$ from
    the proof of Lemma~\ref{lem:radiation_sources}. Use $F_1+3\Qloc$ in $L^1_tL^2_{x,y}$,
    $F_2$ in the weighted source space, and $F_3+\calC_\sigma$ in the
    dual Strichartz space. By
    \eqref{equ:radiation_B_energy_product},
    \begin{align*}
        \|\Lambda U^\nf(1)\|_{L^2_{x,y}}
        &\leq\|\Lambda U(1)\|_{L^2_{x,y}}
            +\|\Lambda\calB(U(1),U(1))\|_{L^2_{x,y}}\\
        &\lesssim\eps_{v,0}+\eps_{v,0}^2.
    \end{align*}
    Equations \eqref{equ:radiation_Q_Y} and \eqref{equ:radiation_F_source}, together with \eqref{equ:radiation_C_R} and \eqref{equ:radiation_P_total}, give
    \begin{align*}
        \|U^\nf\|_{\calZ([1,T])}
        &\lesssim \eps_{v,0}+\eps_{v,0}^2
            +(1+\eps_a)A_T+(\eps_a+\eps_a^2)Z_T\\
        &\quad+\eps_aZ_T^2+Z_T^3+Z_T^2\\
        &\quad+Z_T\bigl[(1+\eps_a)A_T
            +(\eps_a+\eps_a^2)Z_T
            +(1+\eps_a+Z_T)Z_T^2\bigr].
    \end{align*}
    Since $U=U^\nf-\calB(U,U)$, \eqref{equ:radiation_B_Z} yields
    \begin{align*}
        Z_T
        &\leq\|U^\nf\|_{\calZ([1,T])}
            +\|\calB(U,U)\|_{\calZ([1,T])}\\
        &\lesssim\|U^\nf\|_{\calZ([1,T])}+Z_T^2\\
        &\lesssim
        \eps_{v,0}+A_T+\eps_aZ_T+Z_T^2+A_TZ_T+Z_T^3,
    \end{align*}
    where $Z_T,\eps_a\leq1$ and
    $\eps_{v,0}\lesssim Z_T$ absorb the higher powers.
    This proves \eqref{equ:bootstrap_radiation}.

    \medskip
    \noindent\emph{The estimate for $\Gamma_T$.}
    Subtract \eqref{equ:prelim_half_wave} for $U_+$ from
    \eqref{equ:radiation_nf_evolution} for $U_+^\nf$, multiply by
    $2\ii e^{-\ii t\Lambda}\Lambda$, and integrate:
    \begin{equation} \label{equ:radiation_obs_identity}
        3\int_{t_0}^{t_1}e^{-\ii t\Lambda}\Gamma\ud t
        =2\ii\Bigl[e^{-\ii t\Lambda}\Lambda\calB_+(U,U)\Bigr]_{t_0}^{t_1}
        -\int_{t_0}^{t_1}e^{-\ii t\Lambda}
            \bigl(3\Qloc+\calC_+\bigr)\ud t .
    \end{equation}
    Use the boundedness of $\chi_0(D_x)$, unitarity for the
    $\Qloc$ integral, and the dual Strichartz estimate
    \eqref{equ:prelim_dual} for $\calC_+$. By
    \eqref{equ:radiation_B_energy_product}, \eqref{equ:radiation_Q_Y},
    and \eqref{equ:radiation_C_R}, we obtain
    \begin{align*}
        \Gamma_T
        &\lesssim
        \sup_{1\leq t\leq T}\|\Lambda\calB_+(U,U)(t)\|_{L^2_{x,y}}
        +\|\Qloc\|_{L^1_t(I;L^2_{x,y})}
        +\|J^{\frac{1}{2}}\calC_+\|_{L^{\frac{4}{3}}_{t,x,y}}\\
        &\lesssim
        \|\Lambda U\|_{L^\infty_t(I;L^2_{x,y})}^2
        +\|J_x^{\frac{1}{2}}(\rho U)\|_{L^2_t(I;H^{\frac{1}{2}}_{x,y})}^2\\
        &\quad+
        \|J^{\frac{1}{2}}U\|_{L^4_{t,x,y}(I\times\bbR^2)}
        \|J^{\frac{1}{2}}W^*\calT\|_{L^2_{t,x,y}(I\times\bbR^2)}\\
        &\lesssim
        Z_T^2+Z_T\bigl[(1+\eps_a)A_T
        +(\eps_a+\eps_a^2)Z_T
        +(1+\eps_a+Z_T)Z_T^2\bigr]\\
        &\lesssim Z_T^2+A_TZ_T+Z_T^3.
    \end{align*}
    This proves \eqref{equ:bootstrap_GammaT_bound}.
\end{proof}

\subsection{Proof of the bilinear estimates} \label{subsec:radiation_multiplier_proof}

\begin{proof}[Proof of Lemma~\ref{lem:radiation_bilinear}(i) and (ii)]
\leavevmode\par
\noindent\pdfbookmark[3]{Energy and dual Strichartz bounds}{radiation-bilinear-energy}\textbf{1. Reduction to normalized operators.}

We prove (i) and (ii) together. Recall that
\[
\begin{gathered}
 \lambda(\zeta)=(2+|\zeta|^2)^{\frac{1}{2}},\qquad
 \jap{\zeta}=(1+|\zeta|^2)^{\frac{1}{2}},\\
 \widehat{\Lambda u}(\zeta)=\lambda(\zeta)\widehat u(\zeta),
 \qquad \widehat{Ju}(\zeta)=\jap{\zeta}\widehat u(\zeta).
\end{gathered}
\]
For \(i=1,2\), write the input frequency \(\zeta_i\) in its normal and
tangential components. The two inputs in \(T_a\) contribute to the output
at frequency \(\zeta=\zeta_1+\zeta_2\).
\[
\begin{gathered}
 \zeta_i=(\xi_i,p_i)\quad(i=1,2),\\
 \widehat{T_a(f,g)}(\zeta)=\frac{1}{2\pi}\int_{\bbR^2}
 a(\zeta-\eta,\eta)\widehat f(\zeta-\eta)\widehat g(\eta)\ud\eta.
\end{gathered}
\]
We also use
\[
 (\tau,\kappa)\in\{-1,1\}^2,\qquad
 h=\tau\lambda(\zeta_1)+\kappa\lambda(\zeta_2),\qquad
 b=\bigl(\lambda(\zeta_1+\zeta_2)^2-h^2\bigr)^{-1}.
\]
Each spatial derivative then can be written as
\[
 \px T_b(f,g)=\ii T_{(\xi_1+\xi_2)b}(f,g),\qquad
 \py T_b(f,g)=\ii T_{(p_1+p_2)b}(f,g).
\]
Write
\[
\begin{gathered}
 q\in\{1,\xi_1+\xi_2,p_1+p_2,h\},\qquad
 S_q:=\frac{qb}{\sqrt{\lambda(\zeta_1)\lambda(\zeta_2)}},\qquad
 R_q:=\frac{S_q}{\lambda(\zeta_1)}.
\end{gathered}
\]
In (i) we have
\[
\begin{aligned}
 \|\Lambda T_b(f,g)\|_{L^2_{x,y}}+\|T_{hb}(f,g)\|_{L^2_{x,y}}
 &\lesssim\sum_q\|T_{qb}(f,g)\|_{L^2_{x,y}}
 =\sum_q\|T_{S_q}(\Lambda^{\frac{1}{2}}f,\Lambda^{\frac{1}{2}}g)\|_{L^2_{x,y}}.
\end{aligned}
\]
In (ii) we have
\[
\begin{aligned}
 \|J^{\frac{1}{2}}\Lambda T_b(\Lambda^{-1}F,g)\|_{L^{\frac{4}{3}}_{x,y}}
 +\|J^{\frac{1}{2}}T_{hb}(\Lambda^{-1}F,g)\|_{L^{\frac{4}{3}}_{x,y}}
 &\lesssim\sum_q\|J^{\frac{1}{2}}T_{qb}(\Lambda^{-1}F,g)\|_{L^{\frac{4}{3}}_{x,y}}\\
 &=\sum_q\|J^{\frac{1}{2}}T_{R_q}(\Lambda^{\frac{1}{2}}F,\Lambda^{\frac{1}{2}}g)\|_{L^{\frac{4}{3}}_{x,y}}.
\end{aligned}
\]
Writing \(f,g\) for the inputs after normalization, it remains to prove
the two operator bounds
\begin{equation}\label{equ:radiation_angular_endpoints}
 \|T_{S_q}(f,g)\|_{L^2_{x,y}}\lesssim\|f\|_{L^4_{x,y}}\|g\|_{L^4_{x,y}},\qquad
 \|J^{\frac{1}{2}}T_{R_q}(f,g)\|_{L^{\frac{4}{3}}_{x,y}}\lesssim\|f\|_{L^2_{x,y}}\|g\|_{L^4_{x,y}}.
\end{equation}
We first decompose these operators and estimate the resulting blocks.
The proof of (iii) follows after the summation for (i) and (ii).

\medskip
\noindent\textbf{2. Radial and angular cutoffs.}

We separate the two input radii, the relative angle of the pair, and the
direction of each input. Choose the cutoff function 
\[
\begin{gathered}
 \varphi\in C_c^\infty(\bbR),\quad
 \varphi(-s)=\varphi(s),\quad 0\leq\varphi\leq1,\quad
 \varphi'(s)\leq0\ (s>0),\\
 \varphi(s)=1\ (|s|\leq1),\qquad \varphi(s)=0\ (|s|\geq2).
\end{gathered}
\]
Then define
\[
 \psi(s):=\varphi(s)-\varphi(2s).
\]
The frequency projections are defined as
\[
\begin{gathered}
 P_0(\zeta):=\varphi(|\zeta|),\qquad
 P_n(\zeta):=\psi(2^{-n}|\zeta|)\quad(n\geq1),\\
 \widehat{P_n f}(\zeta):=P_n(\zeta)\widehat f(\zeta).
\end{gathered}
\]
We also define the enlarged cutoff \(\widetilde P_n\) as
\[
\begin{gathered}
 \widetilde P_0(\zeta):=\varphi(2^{-1}|\zeta|),\qquad 
 \widetilde P_n(\zeta):=\varphi(2^{-n-2}|\zeta|)
                      -\varphi(2^{3-n}|\zeta|)\quad(n\ge1),\qquad
 \text{~hence~}  \widetilde P_nP_n=P_n .
\end{gathered}
\]
For \(n\geq1\), the cutoff \(\widetilde P_n\) equals one on
\(2^{n-2}\leq|\zeta|\leq2^{n+2}\).
For a pair of radial indices \(n_1,n_2\), denote the larger and smaller
indices by \(n\) and \(m\). The weight \(\lambda\) has size \(2^{n_i}\) on
input \(i\), including the low-frequency ball.
\[
\begin{gathered}
 n_1,n_2\geq0,\qquad n=\max(n_1,n_2),\qquad m=\min(n_1,n_2),\qquad
 \lambda(\zeta_i)\sim2^{n_i}\quad(\zeta_i\in\operatorname{supp}P_{n_i}).
\end{gathered}
\]
When \(m\geq1\), both input frequencies stay away from zero. We measure
their relative separation by 
\[
 s:=\left|\frac{\zeta_1}{|\zeta_1|}
       -\tau\kappa\frac{\zeta_2}{|\zeta_2|}\right|
 \in[0,2],\qquad m\geq1.
\]
The mass and angular contributions to the denominator
balance at $s\sim2^{-m}$ by \eqref{equ:radiation_angular_size}.
We stop the angular decomposition at this scale. For related
phase estimates and angular decompositions in Dirac--Klein--Gordon,
see~\cite{bejenaru_herr} and
\cite{candy_herr}.
For \(m\geq1\), we define the relative-direction cutoffs by
\[
 \psi_{j,m}(s):=
 \begin{cases}
  1-\varphi(2s),&j=0,\\
  \psi(2^js),&1\leq j<m,\\
  \varphi(2^ms),&j=m .
 \end{cases}
\]
Then
\[
 \psi_{j,m}(s)\ne0
 \quad\Longrightarrow\quad
 \begin{cases}
  \frac{1}{2}\leq s\leq2,&j=0,\\
  2^{-j-1}\leq s\leq2^{1-j},&1\leq j<m,\\
  0\leq s\leq2^{1-m},&j=m,
 \end{cases}
\]
and
\[
 \sum_{j=0}^{m}\psi_{j,m}(s)
 =1-\varphi(2s)+\sum_{j=1}^{m-1}\psi(2^js)+\varphi(2^ms)=1.
\]
We also extend the cutoffs to smooth even functions. They satisfy
\[
\begin{gathered}
 \psi_{j,m}(-s)=\psi_{j,m}(s),\quad \text{~with~}
 \left\|\frac{\mathrm d^d}{\mathrm ds^d}\psi_{j,m}\right\|_{L^\infty_s}
 \lesssim_d 2^{jd}\quad(0\leq j\leq m,\ d\geq0).
\end{gathered}
\]

Figure~\ref{fig:radiation-relative-angle} shows an intermediate layer
and the innermost layer with the first input direction held fixed.

\begin{figure}[!htbp]
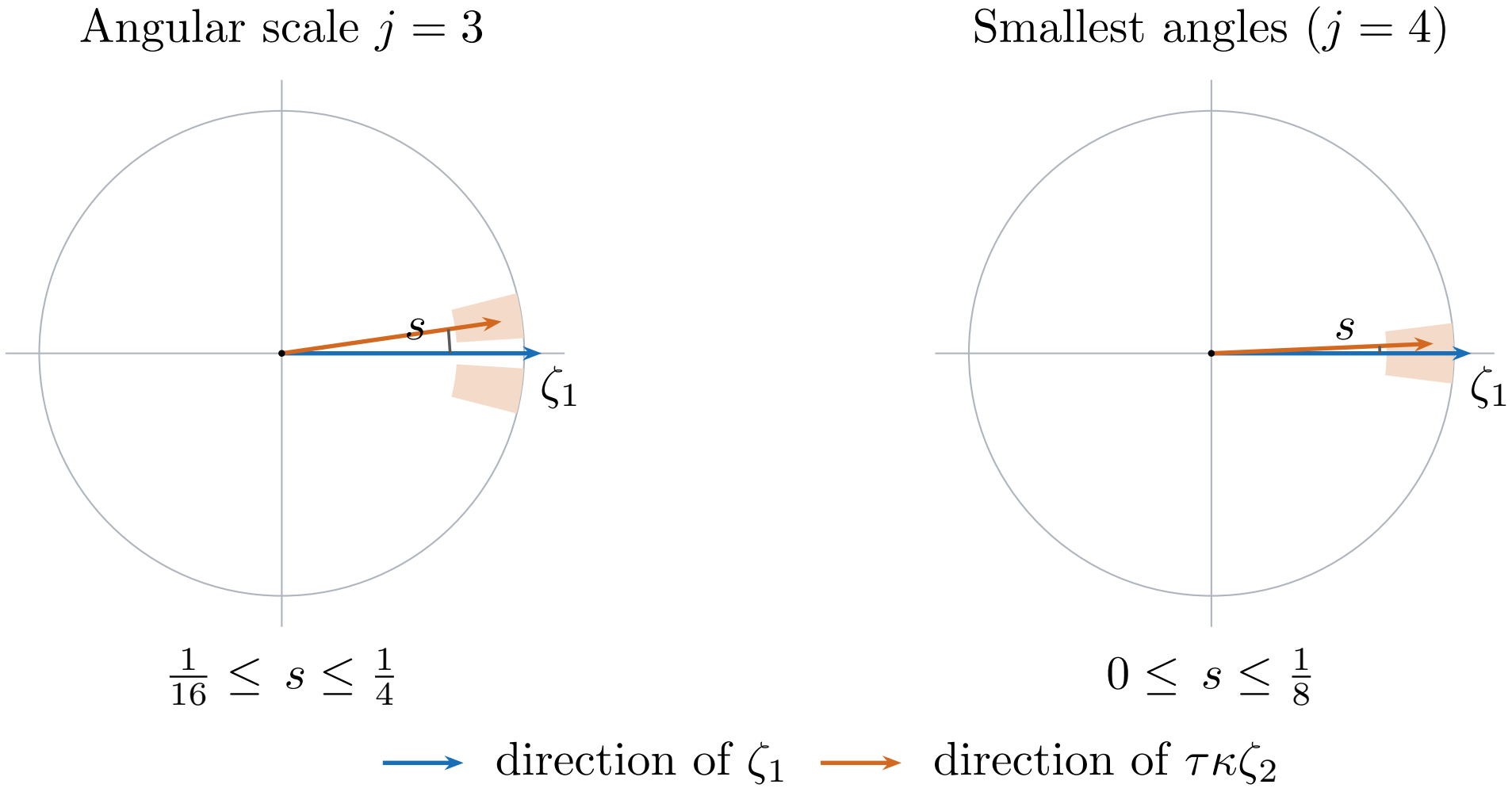

 \centering
 \resizebox{.77\linewidth}{!}{\RelativeAngleFigure}
 \caption{Relative-direction layers for \(m=4\). The segment labeled \(s\)
 joins the two directions at a common radius. The shaded regions show the
possible directions of \(\tau\kappa\zeta_2\) for the indicated layer.
The intermediate layer excludes a neighborhood of \(s=0\), whereas
the innermost layer includes \(s=0\).}
 \label{fig:radiation-relative-angle}
\end{figure}

Rotating both inputs together leaves \(s\) unchanged. To obtain fixed
axes for differentiating the symbol, we therefore localize each input
direction separately at the width \(2^{-j}\) of its relative-angle layer.
For fixed \(j\), the index \(k\) runs through the sector centers on the
unit circle.
\[
 \theta_{jk}:=
 \left(\cos\frac{2\pi k}{2^{j+3}},\ \sin\frac{2\pi k}{2^{j+3}}\right),
 \qquad k=0,\ldots,2^{j+3}-1.
\]
For
\(\zeta\ne0\), it is easy to see
\[
 \sum_{k=0}^{2^{j+3}-1}
   \varphi\!\left(2^j\left|\frac{\zeta}{|\zeta|}-\theta_{jk}\right|\right)
 \sim 1.
\]
We define the normalized angle cutoff by
\[
 \chi_{jk}(\zeta):=
 \frac{\varphi\!\left(2^j\left|\frac{\zeta}{|\zeta|}-\theta_{jk}\right|\right)}
      {\displaystyle\sum_{k'=0}^{2^{j+3}-1}
       \varphi\!\left(2^j\left|\frac{\zeta}{|\zeta|}-\theta_{jk'}\right|\right)}
 \qquad(\zeta\ne0).
\]
Then
\[
 \sum_{k=0}^{2^{j+3}-1}\chi_{jk}(\zeta_i)=1
 \qquad(i=1,2,\ \zeta_i\ne0).
\]

\medskip
\noindent\textbf{3. Decomposition and the operators on each block.}

We now insert the three partitions into \(T_{S_q}\) and \(T_{R_q}\).
For \(m\geq1\), a block specifies the two input annuli, their relative-angle
layer, and the sector of each input within that layer. For \(i=1,2\),
let \(k_i\in\{0,\ldots,2^{j+3}-1\}\) be the sector index for input \(i\). We define the block
\[
 B=(n_1,n_2,j,\theta_{jk_1},\theta_{jk_2}).
\]
For any symbol \(a\), its corresponding restriction on the block $B$ is defined as 
\[
 \left.a\right|_B(\zeta_1,\zeta_2):=
 a(\zeta_1,\zeta_2)\,\psi_{j,m}(s)
 P_{n_1}(\zeta_1)P_{n_2}(\zeta_2)\,\chi_{jk_1}(\zeta_1)\chi_{jk_2}(\zeta_2).
\]
For \(m=0\), we use only the
radial cutoffs:
\[
 m=0:\quad j=k_1=k_2=0,\qquad \left.a\right|_B=aP_{n_1}P_{n_2}.
\]
We have
\[
 \sum_B\left.a\right|_B
 =a.
\]
For \(m\geq1\), the triangle inequality and the three angular cutoffs give
\[
 \left.a\right|_B\ne 0
 \quad\Longrightarrow\quad
 |\theta_{jk_1}-\tau\kappa\theta_{jk_2}|\lesssim 2^{-j}.
\]
Hence for each fixed $k_1$, there are only $\mathcal{O}(1)$ values of $k_2$ such that $\left.a\right|_B\ne 0$. See Figure~\ref{fig:radiation-sector-pairs}.

\begin{figure}[!htbp]
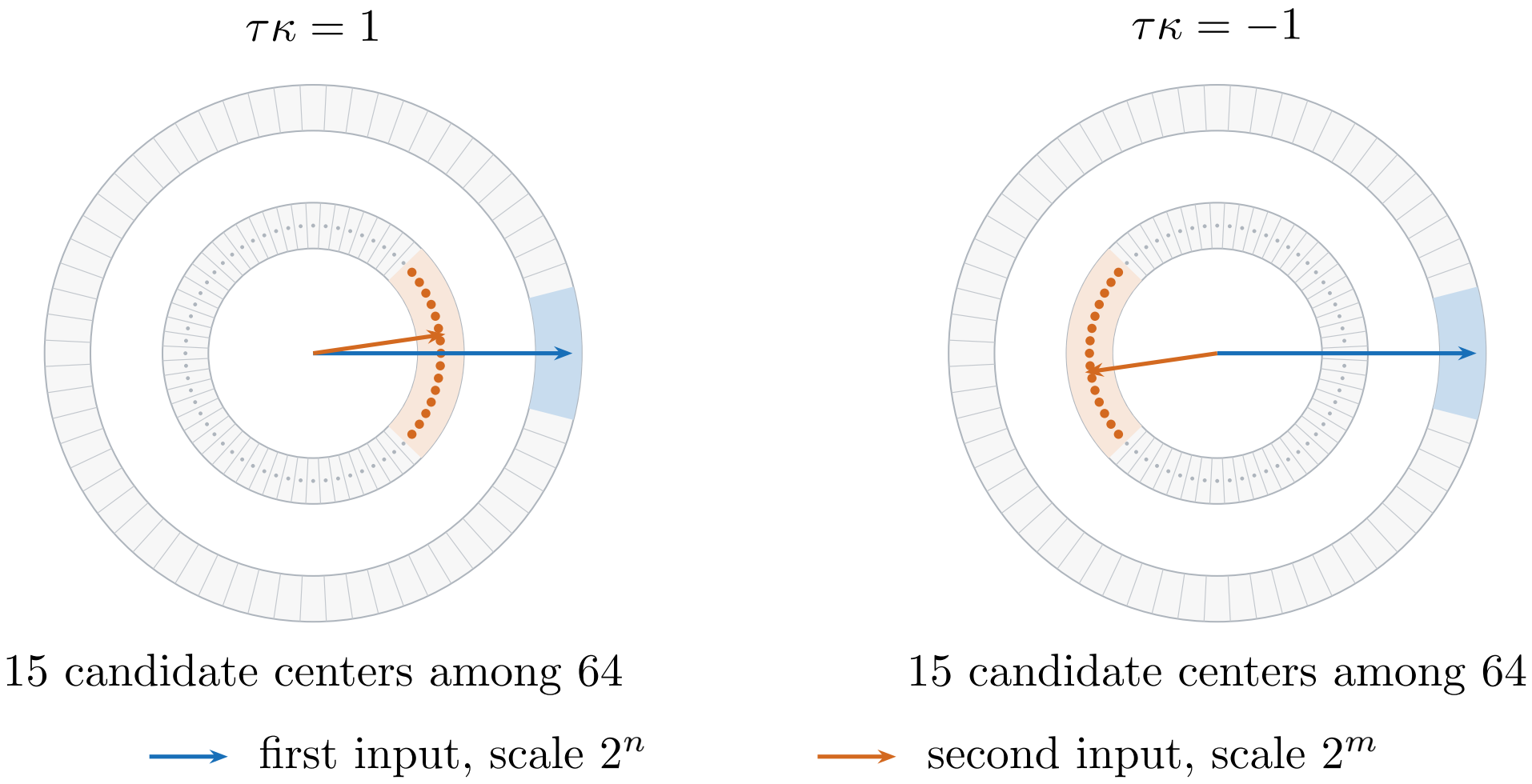

 \centering
 \resizebox{.78\linewidth}{!}{\SectorPairFigure}
 \caption{Candidate sector partners for \(j=3\), \(n_1=n=5\), and \(n_2=m=4\).
With the first sector fixed, the orange dots mark the centers
\(\theta_{jk_2}\) satisfying
\(|\theta_{jk_1}-\tau\kappa\theta_{jk_2}|\le6\cdot2^{-j}\).
A candidate pair still carries the relative-angle cutoff
\(\psi_{j,m}(s)\). Annuli are schematic.}
 \label{fig:radiation-sector-pairs}
\end{figure}

We define the enlarged angular cutoff by
\[
 \widetilde\chi_{jk}(\zeta):=\varphi\!\left(2^{j-2}
        \left|\frac{\zeta}{|\zeta|}-\theta_{jk}\right|\right).
\]
We also define the restrictions of functions on each block $B$ as
\[
 \widehat f_B=\widetilde P_{n_1}\widetilde\chi_{jk_1}\widehat f,\qquad
 \widehat g_B=\widetilde P_{n_2}\widetilde\chi_{jk_2}\widehat g .
\]
Consequently, \(\widetilde\chi_{jk_i}\chi_{jk_i}=\chi_{jk_i}\). Together with \(\widetilde P_{n_i}P_{n_i}=P_{n_i}\),
this yields
\[
 T_{\left.a\right|_B}(f,g)=T_{\left.a\right|_B}(f_B,g_B).
\]

When we need to resolve the output scale, we use
\(\sum_\ell P_\ell=I\) to decompose the block outputs.
\[
\begin{aligned}
 T_{S_q}(f,g)
 &=\sum_B T_{\left.S_q\right|_B}(f_B,g_B)
  =\sum_{\ell,B}P_\ell T_{\left.S_q\right|_B}(f_B,g_B),\\
 J^{\frac{1}{2}}T_{R_q}(f,g)
 &=\sum_B J^{\frac{1}{2}}T_{\left.R_q\right|_B}(f_B,g_B)
  =\sum_{\ell,B}J^{\frac{1}{2}}P_\ell T_{\left.R_q\right|_B}(f_B,g_B).
\end{aligned}
\]

Since \(|\zeta_1+\zeta_2|\leq|\zeta_1|+|\zeta_2|\lesssim2^n\),
we have \(2^\ell\lesssim2^n\).
Below we classify the blocks into several cases, and extract the main kernel $a$ of  $S_q$ and $R_q$ that will be estimated uniformly in the next step.

\smallskip
\noindent\emph{Case I. Separated input scales, \(n-m\geq4\).}
 The output frequency has size \(\sim2^n\).

\smallskip
\noindent\emph{I(a). The balanced operator \(T_{S_q}\).}
For either input ordering, we write
\[
 S_q=\underbrace{\frac{q}{2^n}
 \frac{2^n b}{\sqrt{\lambda(\zeta_1)\lambda(\zeta_2)}}}_{a}.
\]

\smallskip
\noindent\emph{I(b). The forcing operator $T_{R_q}$ with \(n_1=n\).}
The symbol
factorization is
\[
 R_q=2^{-n}\,
 \underbrace{\frac{2^n}{\lambda(\zeta_1)}
 \frac{q}{2^n}
 \frac{2^n b}{\sqrt{\lambda(\zeta_1)\lambda(\zeta_2)}}}_{a}.
\]

\smallskip
\noindent\emph{I(c). The forcing operator $T_{R_q}$ with \(n_1=m\).}
For every \(q\),
recombine the output projections within the block and write
\[
\begin{aligned}
 \sum_\ell J^{\frac{1}{2}}P_\ell T_{\left.R_q\right|_B}(f_B,g_B)
 &=J^{\frac{1}{2}}T_{\left.R_q\right|_B}(f_B,g_B),\\
 R_q&=2^{-m}\,
 \underbrace{\frac{2^m}{\lambda(\zeta_1)}\,\frac{q}{2^n}\,
 \frac{2^n b}{\sqrt{\lambda(\zeta_1)\lambda(\zeta_2)}}}_{a}.
\end{aligned}
\]

\smallskip
\noindent\emph{Case II. Comparable input scales, \(n-m\leq3\).}
The output can now be much smaller than \(2^n\). Since \(n-n_1\leq3\),
we have
\[
 R_q=2^{-n}\,\frac{2^n}{\lambda(\zeta_1)}S_q,\qquad
 \lambda(\zeta_1)\sim2^n .
\]

\smallskip
\noindent\emph{II(a). \(q\in\{1,\xi_1+\xi_2,p_1+p_2\}\).}
The balanced and forcing symbols factor as
\[
\begin{aligned}
 S_q&=2^{\ell-n}(2^{-\ell}q)
       \underbrace{\frac{2^n b}{\sqrt{\lambda(\zeta_1)\lambda(\zeta_2)}}}
                   _{a},\\
 R_q&=2^{-n}2^{\ell-n}(2^{-\ell}q)
       \underbrace{\frac{2^n}{\lambda(\zeta_1)}
                    \frac{2^n b}{\sqrt{\lambda(\zeta_1)\lambda(\zeta_2)}}}
                   _{a} .
\end{aligned}
\]

\smallskip
\noindent\emph{II(b). \(q=h\) and \(\tau=-\kappa\).}
Rationalize the difference of the dispersion factors:
\[
 \bigl(\lambda(\zeta_1)+\lambda(\zeta_2)\bigr)h
 =\tau(\xi_1+\xi_2)(\xi_1-\xi_2)
  +\tau(p_1+p_2)(p_1-p_2).
\]
In the balanced estimate, the normal and tangential
terms have distinct kernel symbols:
\[
\begin{aligned}
 S_h
 &=2^{\ell-n}\bigl(2^{-\ell}(\xi_1+\xi_2)\bigr)
   \underbrace{\frac{\tau(\xi_1-\xi_2)}
                    {\lambda(\zeta_1)+\lambda(\zeta_2)}
               \frac{2^n b}{\sqrt{\lambda(\zeta_1)\lambda(\zeta_2)}}}
               _{a\text{ for the normal term}}\\
 &\quad+2^{\ell-n}\bigl(2^{-\ell}(p_1+p_2)\bigr)
   \underbrace{\frac{\tau(p_1-p_2)}
                    {\lambda(\zeta_1)+\lambda(\zeta_2)}
               \frac{2^n b}{\sqrt{\lambda(\zeta_1)\lambda(\zeta_2)}}}
               _{a\text{ for the tangential term}} .
\end{aligned}
\]
For the forcing estimate, we write
\[
\begin{aligned}
 R_h
 &=2^{-n}2^{\ell-n}\bigl(2^{-\ell}(\xi_1+\xi_2)\bigr)
   \underbrace{\frac{2^n}{\lambda(\zeta_1)}
               \frac{\tau(\xi_1-\xi_2)}
                    {\lambda(\zeta_1)+\lambda(\zeta_2)}
               \frac{2^n b}{\sqrt{\lambda(\zeta_1)\lambda(\zeta_2)}}}
               _{a\text{ for the normal forcing term}}\\
 &\quad+2^{-n}2^{\ell-n}\bigl(2^{-\ell}(p_1+p_2)\bigr)
   \underbrace{\frac{2^n}{\lambda(\zeta_1)}
               \frac{\tau(p_1-p_2)}
                    {\lambda(\zeta_1)+\lambda(\zeta_2)}
               \frac{2^n b}{\sqrt{\lambda(\zeta_1)\lambda(\zeta_2)}}}
               _{a\text{ for the tangential forcing term}} .
\end{aligned}
\]

\smallskip
\noindent\emph{II(c). \(q=h\) and \(\tau=\kappa\).}
In this case \(|h|\sim2^n\). 

\smallskip
\noindent\emph{II(c)(i). Narrow layers, \(j\geq2\).}
In this case
\[
 |\zeta_1+\zeta_2|^2
 =|\zeta_1|^2+|\zeta_2|^2+2\zeta_1\cdot\zeta_2
 \geq\max\{|\zeta_1|^2,|\zeta_2|^2\}\gtrsim2^{2n}.
\]
We normalize \(h\) at the high input scale.
\[
\begin{aligned}
 S_h&=
      \underbrace{\frac{h}{2^n}
       \frac{2^n b}{\sqrt{\lambda(\zeta_1)\lambda(\zeta_2)}}}
       _{a},\\
 R_h&=2^{-n}
      \underbrace{\frac{2^n}{\lambda(\zeta_1)}\frac{h}{2^n}
       \frac{2^n b}{\sqrt{\lambda(\zeta_1)\lambda(\zeta_2)}}}
       _{a} .
\end{aligned}
\]

\smallskip
\noindent\emph{II(c)(ii). Broad layers, \(j\in\{0,1\}\).}
This also includes the low input ball \(m=j=0\), in which case \(n\leq3\).
Here we recombine the output projections:
\[
\begin{aligned}
 \sum_\ell P_\ell T_{\left.S_h\right|_B}(f_B,g_B)
 &=T_{\left.S_h\right|_B}(f_B,g_B),\\
 \sum_\ell J^{\frac{1}{2}}P_\ell T_{\left.R_h\right|_B}(f_B,g_B)
 &=J^{\frac{1}{2}}T_{\left.R_h\right|_B}(f_B,g_B).
\end{aligned}
\]
The symbols for these recombined blocks are
\[
\begin{aligned}
 S_h&=\underbrace{\frac{h}{2^n}
      \frac{2^n b}{\sqrt{\lambda(\zeta_1)\lambda(\zeta_2)}}}
      _{a},\\
 R_h&=2^{-n}\underbrace{\frac{2^n}{\lambda(\zeta_1)}\,\frac{h}{2^n}
      \frac{2^n b}{\sqrt{\lambda(\zeta_1)\lambda(\zeta_2)}}}
      _{a} .
\end{aligned}
\]

\medskip
\noindent\textbf{4. Symbol bounds in the rescaled coordinates.}

For each block \(B\), we use the factorization of \(S_q\) or \(R_q\) from
Step~3 to estimate the localized symbol \(\left.a\right|_B\). Write
\(\partial^\gamma\) for differentiation in the rescaled input coordinates
defined below. For each symbol \(a\) in Step~3, we have
\[
 \|\partial^\gamma(\left.a\right|_B)\|_{L^\infty_{\zeta_1,\zeta_2}}
 \lesssim_\gamma \frac{2^{\frac{m-n}{2}}}{1+2^{2(m-j)}} .
\]
In Case II(c)(ii) we obtain the stronger bound
\[
 \|\partial^\gamma(\left.a\right|_B)\|_{L^\infty_{\zeta_1,\zeta_2}}
 \lesssim_\gamma 2^{-2n},
\]
with only boundedly many such blocks for each \(n\).

We first estimate the denominator and its derivatives on each angular
layer. We have
\begin{equation}\label{equ:radiation_angular_denominator}
 \begin{aligned}
 -\frac{\tau\kappa}{2b}
 &=\lambda(\zeta_1)\lambda(\zeta_2)-\tau\kappa\,\zeta_1\cdot\zeta_2+\tau\kappa\\
 &=\lambda(\zeta_1)\lambda(\zeta_2)-|\zeta_1||\zeta_2|+\tau\kappa+\frac{1}{2}|\zeta_1||\zeta_2|s^2.
 \end{aligned}
\end{equation}
Rationalizing the radial term gives
\[
 \lambda(\zeta_1)\lambda(\zeta_2)-|\zeta_1||\zeta_2| + \tau\kappa
 =\frac{2(|\zeta_1|^2+|\zeta_2|^2+2)}
       {\lambda(\zeta_1)\lambda(\zeta_2)+|\zeta_1||\zeta_2|} + \tau\kappa
 \sim 2^{n-m}\qquad(m\geq1).
\]

Besides, we have
\[
 \begin{aligned}
  s^2 &\sim 2^{-2j} &&(0\leq j<m),\qquad
  0\leq s^2 &\lesssim 2^{-2m} &&(j=m).
 \end{aligned}
\]
Combining \eqref{equ:radiation_angular_denominator} with these bounds gives
\begin{equation}\label{equ:radiation_angular_size}
 |b|^{-1}\sim
2^{n-m}+2^{n+m-2j}
 = 2^{n-m}\bigl(1+2^{2(m-j)}\bigr).
\end{equation}

To estimate the symbol derivatives, we divide the longitudinal
and transverse components of each input frequency by the corresponding
sector widths $2^{n_i}$ and $2^{n_i-j}$, see~\cite{gustafson_nakanishi_tsai}. The resulting
coordinates range over a bounded set:
\[
 i=1,2:\quad
 \bigl(2^{-n_i}\zeta_i\cdot\theta_{jk_i},\ 2^{j-n_i}\zeta_i\cdot\theta_{jk_i}^\perp\bigr).
\]
Figure~\ref{fig:radiation-sector-rescale} shows this change of
coordinates for one input.

\begin{figure}[!htbp]
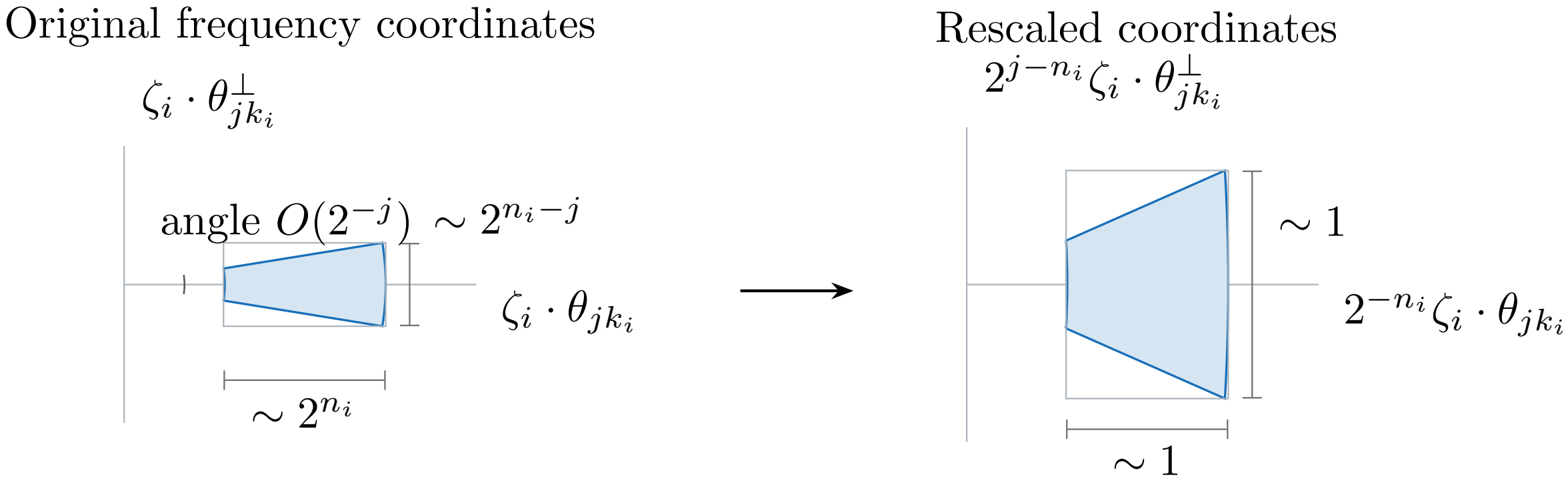

 \centering
 \resizebox{.96\linewidth}{!}{\RescalingFigure}
 \caption{A sector at radial scale \(2^{n_i}\) and angular scale \(2^{-j}\).
Dividing the longitudinal and transverse components by \(2^{n_i}\)
and \(2^{n_i-j}\), respectively, gives a region of bounded size
in both coordinates. The drawing uses schematic axis scales.}
 \label{fig:radiation-sector-rescale}
\end{figure}

The symbol derivatives are taken in the four coordinates obtained from the two
inputs.
\[
 \partial^\gamma:=
 \prod_{i=1}^2
 \bigl(2^{n_i}\theta_{jk_i}\cdot\nabla_{\zeta_i}\bigr)^{\gamma_{2i-1}}
 \bigl(2^{n_i-j}\theta_{jk_i}^\perp\cdot\nabla_{\zeta_i}\bigr)^{\gamma_{2i}},
 \qquad \gamma\in\bbN_0^4.
\]
The change of variables makes the rescaled support bounded. Its Jacobian is
\[
\begin{gathered}
 \left|\det\frac{\partial(2^{-n_i}\zeta_i\cdot\theta_{jk_i},\
                         2^{j-n_i}\zeta_i\cdot\theta_{jk_i}^\perp)}
                        {\partial(\xi_i,p_i)}\right|=2^{j-2n_i},\\
 |\zeta_i\cdot\theta_{jk_i}|\lesssim2^{n_i},\qquad
 |\zeta_i\cdot\theta_{jk_i}^\perp|\lesssim 2^{n_i-j}.
\end{gathered}
\]

Define
\[
 u_i:=2^{-n_i}\zeta_i\cdot\theta_{jk_i},\qquad
 v_i:=2^{j-n_i}\zeta_i\cdot\theta_{jk_i}^{\perp},
 \qquad i=1,2.
\]
Here \(u_i\) measures the component of \(\zeta_i\) along the sector axis
\(\theta_{jk_i}\) in units of \(2^{n_i}\), and \(v_i\) measures the transverse
component in units of \(2^{n_i-j}\). Each input frequency therefore decomposes as
\[
 \zeta_i=2^{n_i}u_i\theta_{jk_i}+2^{n_i-j}v_i\theta_{jk_i}^{\perp}.
\]
On a fixed block, the chain rule gives
\[
 \begin{aligned}
  \partial_{u_i}
    &=2^{n_i}\theta_{jk_i}\cdot\nabla_{\zeta_i},&
  \partial_{v_i}
    &=2^{n_i-j}\theta_{jk_i}^{\perp}\cdot\nabla_{\zeta_i}.
 \end{aligned}
\]
Thus the scaled symbol derivative is
\[
 \partial^\gamma
 =\partial_{u_1}^{\gamma_1}\partial_{v_1}^{\gamma_2}
  \partial_{u_2}^{\gamma_3}\partial_{v_2}^{\gamma_4}.
\]
When \(m\ge1\) and \(j\ge2\), the block support gives \(u_i\sim1\)
and \(|v_i|\lesssim1\). In these coordinates,
\[
 \frac{\zeta_i}{|\zeta_i|}
 =\frac{\theta_{jk_i}+2^{-j}\left(\frac{v_i}{u_i}\right)\theta_{jk_i}^{\perp}}
        {\bigl(1+2^{-2j}\left(\frac{v_i}{u_i}\right)^2\bigr)^{\frac{1}{2}}} .
\]
The factor \(2^{-j}\) in this formula controls the derivatives of
the angular cutoffs and of the squared chord distance \(s^2\). Indeed,
\[
 \partial_{u_i}\!\left(2^{-j}\frac{v_i}{u_i}\right)
    =-2^{-j}\frac{v_i}{u_i^2},
 \qquad
 \partial_{v_i}\!\left(2^{-j}\frac{v_i}{u_i}\right)
    =\frac{2^{-j}}{u_i}.
\]
Higher derivatives of the ratio retain the factor \(2^{-j}\) because
\(u_i\) is bounded away from zero and \(v_i\) is bounded. Since the unit
direction is a smooth function of this ratio, the chain rule gives
\[
 \left|\partial^\gamma\!\left(\frac{\zeta_i}{|\zeta_i|}\right)\right|
 \lesssim_\gamma 2^{-j}\qquad (|\gamma|\ge1).
\]
For \(m\ge1\) and \(j=0,1\), both coordinate scales are comparable to the
radial scale, and smoothness on the normalized annuli gives the same bound.

On the \(j\)-th layer, the difference of the signed unit directions
also has size \(O(2^{-j})\) at order zero. Thus
\[
 |\partial^\gamma s^2|\lesssim_\gamma 2^{-2j}
 \qquad(m\ge1,\ 0\leq j\leq m).
\]
In the same coordinates, \(2^{-n_i}|\zeta_i|\) and
\(2^{-n_i}\lambda(\zeta_i)\) are smooth with uniformly bounded derivatives
on positive annuli. Hence we have
\[
\begin{aligned}
 &\big|\partial^\gamma(2^{-n_i}|\zeta_i|)\big|
  +\big|\partial^\gamma(2^{-n_i}\lambda(\zeta_i))\big|
 \lesssim_\gamma1 &&(m\ge1),\\
 &\left|\partial^\gamma
   \frac{2(|\zeta_1|^2+|\zeta_2|^2+2)}
         {\lambda(\zeta_1)\lambda(\zeta_2)+|\zeta_1||\zeta_2|}\right|
 \lesssim_\gamma \frac{2^{2n}+2^{2m}+1}{2^{n+m}}
 \lesssim2^{n-m} &&(m\ge1),\\
 &\big|\partial^\gamma\big(|\zeta_1||\zeta_2|s^2\big)\big|
 \lesssim_\gamma 2^{n+m-2j} &&(m\ge1).
\end{aligned}
\]
Combining these bounds, we obtain
\[
\begin{aligned}
 &|\partial^\gamma(b^{-1})|
 \lesssim_\gamma 2^{n-m}\bigl(1+2^{2(m-j)}\bigr) &&(m\ge1).
\end{aligned}
\]
When \(m=0\), the angular derivatives are not applied, and we simply have
\[
 \bigl|\partial^\gamma(b^{-1})\bigr|\lesssim_\gamma 2^n,
 \qquad |b|^{-1}\sim 2^n.
\]

Differentiating \(b^{-1}b=1\) gives
\[
 \partial^\gamma b
 =-b\sum_{0<\beta\leq\gamma}\binom{\gamma}{\beta}
       \partial^\beta(b^{-1})\,\partial^{\gamma-\beta}b,
 \qquad |\gamma|\geq1.
\]
The bounds for \(b^{-1}\) and induction on \(|\gamma|\) then give
\[
 \bigl|\partial^\gamma b\bigr|
 \lesssim_\gamma \frac{2^{m-n}}{1+2^{2(m-j)}}.
\]

\smallskip
\noindent\emph{Input symbols for the cases in Step 3.}
When a derivative falls on the cutoff functions, the
\(O(2^{-j})\) bound for the differentiated direction compensates for
the factor \(2^j\). The chain rule thus gives uniform cutoff derivatives
\[
 \bigl|\partial^\gamma\chi_{jk_i}(\zeta_i)\bigr|
 +\bigl|\partial^\gamma[\psi_{j,m}(s)]\bigr|
 \lesssim_\gamma 1,\qquad i=1,2.
\]
On the support of \(\left.1\right|_B\), the rescaled radial bounds give
\[
 \left|\partial^\gamma\bigl(\lambda(\zeta_i)^d\bigr)\right|
 \lesssim_{\gamma,d}2^{d n_i},
 \qquad i=1,2.
\]
As a result, by writing
\[
\begin{aligned}
 &\partial^\gamma\left(
       \left.\frac{2^n b}{\sqrt{\lambda(\zeta_1)\lambda(\zeta_2)}}\right|_B
       \right)=2^n\sum_{\beta\leq\gamma}\binom{\gamma}{\beta}
  (\partial^\beta b)\,
  \partial^{\gamma-\beta}\left(
       \frac{\left.1\right|_B}{\sqrt{\lambda(\zeta_1)\lambda(\zeta_2)}}\right),
\end{aligned}
\]
we have
\[
\begin{aligned}
 \left\|\partial^\gamma\left(
     \left.\frac{2^n b}{\sqrt{\lambda(\zeta_1)\lambda(\zeta_2)}}\right|_B
     \right)\right\|_{L^\infty_{\zeta_1,\zeta_2}}
 &\lesssim_\gamma
 2^n\frac{2^{m-n}}{1+2^{2(m-j)}}\,2^{-\frac{n+m}{2}}=\frac{2^{\frac{m-n}{2}}}{1+2^{2(m-j)}} .
\end{aligned}
\]
We now specify \(a\) in the kernel for each case. In every line the
symbol to be Fourier inverted is \(\left.a\right|_B=a\left.1\right|_B\).

\smallskip
\noindent\emph{Case I(a). Balanced interaction at separated scales.}
\[
 a=\frac{q}{2^n}
       \frac{2^n b}{\sqrt{\lambda(\zeta_1)\lambda(\zeta_2)}} .
\]
The radial sizes and the rescaled input coordinates give
\[
 \left|\partial^\gamma\left(\frac{q}{2^n}\right)\right|
 \lesssim_\gamma1,
 \qquad
 \|\partial^\gamma(\left.a\right|_B)\|_{L^\infty_{\zeta_1,\zeta_2}}
 \lesssim_\gamma\frac{2^{\frac{m-n}{2}}}{1+2^{2(m-j)}}.
\]

\smallskip
\noindent\emph{Case I(b). Higher-frequency forcing at separated scales.}
Here \(n_1=n\), with
\[
 a=\frac{q}{2^n}\frac{2^n}{\lambda(\zeta_1)}
      \frac{2^n b}{\sqrt{\lambda(\zeta_1)\lambda(\zeta_2)}}.
\]
Since \(\lambda(\zeta_1)\sim 2^n\) on the block, the rescaled radial
bounds and the product estimate in Case I(a) give
\[
 \left|\partial^\gamma\frac{2^n}{\lambda(\zeta_1)}\right|
 \lesssim_\gamma1,
 \qquad
 \|\partial^\gamma(\left.a\right|_B)\|_{L^\infty_{\zeta_1,\zeta_2}}
 \lesssim_\gamma\frac{2^{\frac{m-n}{2}}}{1+2^{2(m-j)}}.
\]

\smallskip
\noindent\emph{Case I(c). Lower-frequency forcing at separated scales.}
Here \(n_1=m\), and
\[
 a=\frac{q}{2^n}\frac{2^m}{\lambda(\zeta_1)}
      \frac{2^n b}{\sqrt{\lambda(\zeta_1)\lambda(\zeta_2)}}.
\]
The estimate for \(\frac{q}{2^n}\) holds as in Case I(a), and
\(\lambda(\zeta_1)\sim 2^m\) on this block. Applying the rescaled
radial bounds and the product rule gives
\[
 \left|\partial^\gamma\frac{2^m}{\lambda(\zeta_1)}\right|
 \lesssim_\gamma1,
 \qquad
 \|\partial^\gamma(\left.a\right|_B)\|_{L^\infty_{\zeta_1,\zeta_2}}
 \lesssim_\gamma\frac{2^{\frac{m-n}{2}}}{1+2^{2(m-j)}}.
\]

\smallskip
\noindent\emph{Case II(a). Output factors.}
The factor \(2^{-\ell}q\) acts on the output. The two input symbols are
\[
\begin{aligned}
 a&=\frac{2^n b}{\sqrt{\lambda(\zeta_1)\lambda(\zeta_2)}}
 &&\text{for the balanced estimate},\\
 a&=\frac{2^n}{\lambda(\zeta_1)}
      \frac{2^n b}{\sqrt{\lambda(\zeta_1)\lambda(\zeta_2)}}
 &&\text{for forcing with }n-n_1\leq3.
\end{aligned}
\]
In the forcing symbol,
\[
 \left|\partial^\gamma\frac{2^n}{\lambda(\zeta_1)}\right|
 \lesssim_\gamma 2^{n-n_1}\lesssim_\gamma1 .
\]
Thus for either symbol,
\[
 \|\partial^\gamma(\left.a\right|_B)\|_{L^\infty_{\zeta_1,\zeta_2}}
 \lesssim_\gamma\frac{2^{\frac{m-n}{2}}}{1+2^{2(m-j)}} .
\]

\smallskip
\noindent\emph{Case II(b). Opposite signs.}
For the balanced estimate their symbols are
\[
\begin{aligned}
 a&=\frac{\tau(\xi_1-\xi_2)}{\lambda(\zeta_1)+\lambda(\zeta_2)}
      \frac{2^n b}{\sqrt{\lambda(\zeta_1)\lambda(\zeta_2)}}
 &&\text{for the normal term},\\
 a&=\frac{\tau(p_1-p_2)}{\lambda(\zeta_1)+\lambda(\zeta_2)}
      \frac{2^n b}{\sqrt{\lambda(\zeta_1)\lambda(\zeta_2)}}
 &&\text{for the tangential term}.
\end{aligned}
\]
For forcing with \(n-n_1\leq3\), the two symbols include the same
normalized inverse dispersion factor as in Case II(a):
\[
\begin{aligned}
 a&=\frac{2^n}{\lambda(\zeta_1)}
    \frac{\tau(\xi_1-\xi_2)}{\lambda(\zeta_1)+\lambda(\zeta_2)}
    \frac{2^n b}{\sqrt{\lambda(\zeta_1)\lambda(\zeta_2)}}
 &&\text{for the normal term},\\
 a&=\frac{2^n}{\lambda(\zeta_1)}
    \frac{\tau(p_1-p_2)}{\lambda(\zeta_1)+\lambda(\zeta_2)}
    \frac{2^n b}{\sqrt{\lambda(\zeta_1)\lambda(\zeta_2)}}
 &&\text{for the tangential term}.
\end{aligned}
\]
Since
\[
\begin{aligned}
 &\left|\partial^\gamma
   \frac{\tau(\xi_1-\xi_2)}{\lambda(\zeta_1)+\lambda(\zeta_2)}\right|
 +\left|\partial^\gamma
   \frac{\tau(p_1-p_2)}{\lambda(\zeta_1)+\lambda(\zeta_2)}\right|
 \lesssim_\gamma1,
\end{aligned}
\]
we have
\[
 \|\partial^\gamma(\left.a\right|_B)\|_{L^\infty_{\zeta_1,\zeta_2}}
 \lesssim_\gamma\frac{2^{\frac{m-n}{2}}}{1+2^{2(m-j)}}
 \qquad\text{for each of the two terms}.
\]

\smallskip
\noindent\emph{Case II(c)(i). Equal signs on the narrow layers.}
Here \(j\geq2\). The symbols are
\[
\begin{aligned}
 a&=\frac{h}{2^n}\frac{2^n b}{\sqrt{\lambda(\zeta_1)\lambda(\zeta_2)}}
 &&\text{for the balanced estimate},\\
 a&=\frac{2^n}{\lambda(\zeta_1)}\frac{h}{2^n}
     \frac{2^n b}{\sqrt{\lambda(\zeta_1)\lambda(\zeta_2)}}
 &&\text{for forcing with }n-n_1\leq3.
\end{aligned}
\]
Since \(\lvert\partial^\gamma h\rvert\lesssim_\gamma2^n\), the factor
\(\frac{h}{2^n}\) has uniformly bounded rescaled derivatives. Hence
\[
 \|\partial^\gamma(\left.a\right|_B)\|_{L^\infty_{\zeta_1,\zeta_2}}
 \lesssim_\gamma\frac{2^{\frac{m-n}{2}}}{1+2^{2(m-j)}} .
\]

\smallskip
\noindent\emph{Case II(c)(ii). Equal signs on the broad layers.}
Here \(j\in\{0,1\}\). Use the whole block and normalize \(h\) at scale \(2^n\). The symbols are
\[
\begin{aligned}
 a&=\frac{h}{2^n}\frac{2^n b}{\sqrt{\lambda(\zeta_1)\lambda(\zeta_2)}}
 &&\text{for the balanced estimate},\\
 a&=\frac{2^n}{\lambda(\zeta_1)}\frac{h}{2^n}
     \frac{2^n b}{\sqrt{\lambda(\zeta_1)\lambda(\zeta_2)}}
 &&\text{for the forcing estimate}.
\end{aligned}
\]
Both \(\frac{h}{2^n}\) and \(\frac{2^n}{\lambda(\zeta_1)}\) have bounded rescaled
derivatives, so we have the improved estimate
\[
 \|\partial^\gamma(\left.a\right|_B)\|_{L^\infty_{\zeta_1,\zeta_2}}
 \lesssim_\gamma\frac{2^{\frac{m-n}{2}}}{1+2^{2(m-j)}}
 \leq 2^{-2(m-j)}\lesssim 2^{-2n},
\]
and the number of Case II(c)(ii) blocks at each \(n\)
is uniformly $\mathcal{O}(1)$.

\medskip
\noindent\textbf{5. Kernel bounds for the localized symbols.}

We use the symbol bounds of Step~4 to estimate the inverse
Fourier kernel by integration by parts in the rescaled coordinates. See~\cite[Lemma~6.1 and Remark~6.2]{germain_pusateri}. Let
\[
\begin{aligned}
 K(z,z')&:=\frac{1}{(2\pi)^4}
    \iint e^{\ii(z\cdot\zeta_1+z'\cdot\zeta_2)}
        \left.a\right|_B(\zeta_1,\zeta_2)\ud\zeta_1\ud\zeta_2.
\end{aligned}
\]
By definition, we have
\[
\begin{aligned}
 T_{\left.a\right|_B}(f,g)
 &=\iint K(z,z') f_B(\,\cdot-z)g_B(\,\cdot-z')\ud z\ud z'.
\end{aligned}
\]

For each input \(i=1,2\), recall
\[
 u_i=2^{-n_i}\zeta_i\cdot\theta_{jk_i},
 \qquad
 v_i=2^{j-n_i}\zeta_i\cdot\theta_{jk_i}^{\perp}.
\]
Since \(\theta_{jk_i}\) and \(\theta_{jk_i}^{\perp}\) are orthonormal,
the inverse map and the measure are
\[
\begin{aligned}
 \zeta_i(u_i,v_i)
 &=2^{n_i}u_i\theta_{jk_i}
   +2^{n_i-j}v_i\theta_{jk_i}^{\perp},\\
 \ud\zeta_i&=2^{2n_i-j}\ud u_i\,\ud v_i.
\end{aligned}
\]
The two changes of variables give
\[
\begin{aligned}
 K(z,z')
 &=\frac{2^{2n_1+2n_2-2j}}{(2\pi)^4}
 \int_{\bbR^4}e^{\ii(z\cdot\zeta_1(u_1,v_1)+z'\cdot\zeta_2(u_2,v_2))}
 \\[-2pt]
 &\qquad{}\times
 \left.a\right|_B\bigl(\zeta_1(u_1,v_1),\zeta_2(u_2,v_2)\bigr)
 \ud u_1\,\ud v_1\,\ud u_2\,\ud v_2 .
\end{aligned}
\]
The support bounds from Step 4 give \(|u_i|+|v_i|\lesssim1\)
for \(i=1,2\), so the transformed symbol is supported in a set of
uniformly bounded volume. Substituting the inverse maps gives the
phase in the four rescaled coordinates:
\[
\begin{aligned}
 z\cdot\zeta_1+z'\cdot\zeta_2
 &= 2^{n_1}(z\cdot\theta_{jk_1})u_1
   +2^{n_1-j}(z\cdot\theta_{jk_1}^{\perp})v_1\\
 &\quad+2^{n_2}(z'\cdot\theta_{jk_2})u_2
   +2^{n_2-j}(z'\cdot\theta_{jk_2}^{\perp})v_2 .
\end{aligned}
\]
In particular, each phase coefficient is independent of the integration
variables. Start by integrating in \(u_1\), with \(v_1,u_2,v_2\) fixed.
Applying \(1-\partial_{u_1}^2\) to the exponential multiplies it by
\(1+2^{2n_1}(z\cdot\theta_{jk_1})^2\). Integration by parts gives
\[
 \begin{aligned}
 &\bigl(1+2^{2n_1}(z\cdot\theta_{jk_1})^2\bigr)
   \int_{\bbR} e^{\ii(z\cdot\zeta_1+z'\cdot\zeta_2)}
        \left.a\right|_B(\zeta_1,\zeta_2)\ud u_1\\
 &\qquad=
   \int_{\bbR} e^{\ii(z\cdot\zeta_1+z'\cdot\zeta_2)}
        \bigl[(1-\partial_{u_1}^2)\left.a\right|_B\bigr](\zeta_1,\zeta_2)\ud u_1 .
 \end{aligned}
\]

Repeating this integration
by parts in \(v_1,u_2,v_2\) gives
\[
\begin{aligned}
 |K(z,z')|&\,(1+2^{2n_1}(z\cdot\theta_{jk_1})^2)
               (1+2^{2(n_1-j)}(z\cdot\theta_{jk_1}^\perp)^2)\\
 &\quad{}\times(1+2^{2n_2}(z'\cdot\theta_{jk_2})^2)
               (1+2^{2(n_2-j)}(z'\cdot\theta_{jk_2}^\perp)^2)\\
 &\lesssim 2^{2n_1+2n_2-2j}\max_{|\gamma|\le8}
            \|\partial^\gamma(\left.a\right|_B)\|_{L^\infty_{\zeta_1,\zeta_2}}
 \lesssim 2^{2n_1+2n_2-2j}\frac{2^{\frac{m-n}{2}}}{1+2^{2(m-j)}}.
\end{aligned}
\]
Consequently, the kernel satisfies
\begin{equation}\label{equ:radiation_angular_kernel}
 |K(z,z')|\lesssim \frac{2^{\frac{m-n}{2}}}{1+2^{2(m-j)}}
             k_{n_1,j,\theta_{jk_1}}(z)
             k_{n_2,j,\theta_{jk_2}}(z'),
\end{equation}
where
\[
 k_{n,j,\theta}(z)
 :=\frac{2^n}{1+2^{2n}(z\cdot\theta)^2}
   \frac{2^{n-j}}{1+2^{2(n-j)}(z\cdot\theta^\perp)^2}.
\]
By rescaling we have
\[
 \|k_{n,j,\theta}\|_{L^1_z}
 =\left(\int_\bbR\frac{\ud s}{1+s^2}\right)
  \left(\int_\bbR\frac{\ud t}{1+t^2}\right)
 =\pi^2.
\]

For Case II(c)(ii), the same integration by parts with the stronger
derivative bound from Step 4 replaces the coefficient in
\eqref{equ:radiation_angular_kernel} by \(2^{-2n}\).

\medskip
\noindent\textbf{6. Block estimates and summation by case.}

For each symbol \(a\) from Step 3, by \eqref{equ:radiation_angular_kernel},
\begin{equation}\label{eq:radiation_block_pointwise_bound}
 |T_{\left.a\right|_B}(f_B,g_B)|
 \lesssim \frac{2^{\frac{m-n}{2}}}{1+2^{2(m-j)}}
   (k_{n_1,j,\theta_{jk_1}}*|f_B|)
   (k_{n_2,j,\theta_{jk_2}}*|g_B|).
\end{equation}
Applying Young's and H\"older's inequalities to
\eqref{eq:radiation_block_pointwise_bound} and using the kernel bounds
in~\cite[Lemma~5.2]{ionescu_pusateri} and
\cite[Lemma~A.1]{deng_ionescu_pausader_pusateri}, we obtain
\begin{equation}\label{eq:radiation_block_norm_bounds}
 \|T_{\left.a\right|_B}(f_B,g_B)\|_{L^r_{x,y}}
 \lesssim \frac{2^{\frac{m-n}{2}}}{1+2^{2(m-j)}}
           \|f_B\|_{L^{r_1}_{x,y}}\|g_B\|_{L^{r_2}_{x,y}},
 \qquad (r_1,r_2,r)=(4,4,2),\ (2,4,\frac{4}{3}).
\end{equation}

The cutoff derivative argument of Step~4 also applies to the enlarged angular cutoffs.
In particular,
\begin{equation}\label{equ:radiation_enlarged_cutoff_derivatives}
 \bigl|\partial^\gamma\widetilde\chi_{jk_i}(\zeta_i)\bigr|
 \lesssim_\gamma 1,\qquad
 \zeta_i\in\operatorname{supp}\widetilde P_{n_i},\quad m\ge1,\quad i=1,2.
\end{equation}
When \(m=0\) the projections
are radial. Integration by parts gives uniform \(L^1_{x,y}\) kernel bounds, hence
\[
 \|f_B\|_{L^p_{x,y}}\lesssim\|f\|_{L^p_{x,y}},\qquad
 \|g_B\|_{L^p_{x,y}}\lesssim\|g\|_{L^p_{x,y}},\qquad 1\leq p\leq\infty .
\]

\smallskip
\noindent\emph{Cases I(a), I(b), and II(c)(i). Output at the high input scale.}
Set
\[
 d=n-m,\qquad r=m-j,\qquad \text{then}\qquad m=n-d,\qquad j=n-d-r.
\]
In these new indices, the sum over
\(B=(n_1,n_2,j,\theta_{jk_1},\theta_{jk_2})\) becomes
\[
 \begin{aligned}
 \sum_B T_{\left.S_q\right|_B}(f,g)
 &=\sum_{d,r\geq0}\sum_{n\geq d+r}
   \sum_{\substack{k_1,k_2\\
          |\theta_{jk_1}-\tau\kappa\theta_{jk_2}|\lesssim2^{-j}}}
   T_{\left.S_q\right|_B}(f,g),\\
 \sum_B J^{\frac{1}{2}}T_{\left.R_q\right|_B}(f,g)
 &=\sum_{d,r\geq0}\sum_{n\geq d+r}
   \sum_{\substack{k_1,k_2\\
          |\theta_{jk_1}-\tau\kappa\theta_{jk_2}|\lesssim2^{-j}}}
   J^{\frac{1}{2}}T_{\left.R_q\right|_B}(f,g).
 \end{aligned}
\]

Take \(\theta\) to be the center direction of the higher-frequency
input sector
\[
 \theta=
 \begin{cases}
  \theta_{jk_1}, & n_1\ge n_2,\\
  \theta_{jk_2}, & n_1<n_2.
 \end{cases}
\]
Let \(k\) be the index with \(\theta=\theta_{jk}\) and set
\(\zeta=\zeta_1+\zeta_2\). In these cases, $|\zeta| \sim 2^n$ and 
\[
 \left|\frac{\zeta}{|\zeta|}-\theta\right|\lesssim 2^{-j}.
\]
For \(m=j=0\), \(\widetilde\chi_{0k}\) is identically one away from
the origin. Thus we have
\[
 \widetilde P_n(\zeta)\,\widetilde\chi_{jk}(\zeta)=1
 \qquad\text{for }\;
 \zeta\in\supp\widehat{T_{\left.a\right|_B}(f_B,g_B)} .
\]
A similar argument gives
\[
 \big\|\calF^{-1}\big[\widetilde P_n\widetilde\chi_{jk}\big]\big\|_{L^1_{x,y}}
 \lesssim1 .
\]

At fixed \(\zeta\), radial support permits only \(O(1)\) values of
\(n\). For each such \(n\), the cutoff
\(\widetilde\chi_{jk}(\zeta)\ne0\) requires
\(\bigl|\frac{\zeta}{|\zeta|}-\theta_{jk}\bigr|\lesssim2^{-j}\). Besides, $1|_B\ne 0$ implies $|\theta_{jk_1}-\tau\kappa\theta_{jk_2}|\lesssim2^{-j}$, so there are also only $\mathcal{O}(1)$ values  of $k_1$ and $k_2$. Therefore
\[
 M:=\sup_\zeta\#\big\{(n,k_1,k_2):|\theta_{jk_1}-\tau\kappa\theta_{jk_2}|\lesssim2^{-j},\
       (\widetilde P_n\widetilde\chi_{jk})(\zeta)\ne0\big\}
 \lesssim1
\]
in each such group.

The symbols from Step~3 give \(S_q=a\) in the balanced estimate and
\(R_q=2^{-n}a\) in the forcing estimate. For the forcing output,
\(2^{-\frac{n}{2}}J^{\frac{1}{2}}\widetilde P_n(D)\) has a uniform
\(L^1_{x,y}\) kernel bound by radial rescaling on the same annulus.
Applying \eqref{eq:radiation_block_norm_bounds} gives
\begin{equation}\label{eq:radiation_high_single_block}
\begin{aligned}
 \|T_{\left.S_q\right|_B}(f,g)\|_{L^2_{x,y}}
 &\lesssim \frac{2^{-\frac{d}{2}}}{1+2^{2r}}\|f_B\|_{L^4_{x,y}}\|g_B\|_{L^4_{x,y}},\\
 \|J^{\frac{1}{2}}T_{\left.R_q\right|_B}(f,g)\|_{L^{\frac{4}{3}}_{x,y}}
 &\lesssim \frac{2^{-\frac{d}{2}}2^{-\frac{n}{2}}}{1+2^{2r}}\|f_B\|_{L^2_{x,y}}\|g_B\|_{L^4_{x,y}}.
\end{aligned}
\end{equation}

By Plancherel and Cauchy--Schwarz, the overlap estimate \(M\lesssim1\)
and \eqref{eq:radiation_high_single_block} give
\begin{equation}\label{eq:radiation_high_balanced_square_sum}
 \begin{aligned}
 \left\|\sum_{n,k_1,k_2}T_{\left.S_q\right|_B}(f,g)\right\|_{L^2_{x,y}}
 &=\left\|\sum_{n,k_1,k_2}\widetilde P_n(D)\widetilde\chi_{jk}(D)
      T_{\left.S_q\right|_B}(f,g)\right\|_{L^2_{x,y}}\\
 &\lesssim M^{\frac{1}{2}}
 \left(\sum_{n,k_1,k_2}
      \bigl\|T_{\left.S_q\right|_B}(f,g)\bigr\|_{L^2_{x,y}}^2\right)^{\frac{1}{2}}\\
 &\lesssim \frac{2^{-\frac{d}{2}}}{1+2^{2r}}
     \left(\sum_{\substack{n,k_1,k_2\\|\theta_{jk_1}-\tau\kappa\theta_{jk_2}|\lesssim2^{-j}}}
       \|f_B\|_{L^4_{x,y}}^2\|g_B\|_{L^4_{x,y}}^2\right)^{\frac{1}{2}}.
 \end{aligned}
\end{equation}

For each \(n_i\geq1\), the radial cutoff satisfies
\[
 \widetilde P_{n_i}(\zeta)\ne0
 \quad\Longrightarrow\quad
 |\zeta|\sim 2^{n_i}.
\]
Thus a fixed input \(\zeta\) allows \(O(1)\) values of \(n\). Besides, for each such \(n\), \(j=n-d-r\) is
fixed. At \(\zeta\ne0\), the angular cutoff from Step 3 satisfies
\[
 \widetilde\chi_{jk_i}(\zeta)\ne0
 \quad\Longrightarrow\quad
 \left|\frac{\zeta}{|\zeta|}-\theta_{jk_i}\right|\lesssim2^{-j},
\]
which
leaves only \(O(1)\) choices of \(k_i\) for each \(n\). The condition
\(|\theta_{jk_1}-\tau\kappa\theta_{jk_2}|\lesssim2^{-j}\) then leaves
\(O(1)\) choices for both $k_1$ and $k_2$. As a consequence, we have
\[
 \sum_{\substack{n,k_1,k_2\\|\theta_{jk_1}-\tau\kappa\theta_{jk_2}|\lesssim2^{-j}}}
 |\widehat f_B(\zeta)|^2\lesssim|\widehat f(\zeta)|^2,\qquad
 \sum_{\substack{n,k_1,k_2\\|\theta_{jk_1}-\tau\kappa\theta_{jk_2}|\lesssim2^{-j}}}
 |\widehat g_B(\zeta)|^2\lesssim|\widehat g(\zeta)|^2 .
\]
Integrating in \(\zeta\) and using Plancherel gives the first
line below. The uniform \(L^1_{x,y}\) kernel bounds give the second
line by Young's inequality.
\[
 \begin{gathered}
 \left(\sum_{\substack{n,k_1,k_2\\|\theta_{jk_1}-\tau\kappa\theta_{jk_2}|\lesssim2^{-j}}}
        \|f_B\|_{L^2_{x,y}}^2\right)^{\frac{1}{2}}\lesssim\|f\|_{L^2_{x,y}},\qquad
 \left(\sum_{\substack{n,k_1,k_2\\|\theta_{jk_1}-\tau\kappa\theta_{jk_2}|\lesssim2^{-j}}}
        \|g_B\|_{L^2_{x,y}}^2\right)^{\frac{1}{2}}\lesssim\|g\|_{L^2_{x,y}},\\
 \sup_{\substack{n,k_1,k_2\\|\theta_{jk_1}-\tau\kappa\theta_{jk_2}|\lesssim2^{-j}}}
        \|f_B\|_{L^\infty_{x,y}}\lesssim\|f\|_{L^\infty_{x,y}},\qquad
 \sup_{\substack{n,k_1,k_2\\|\theta_{jk_1}-\tau\kappa\theta_{jk_2}|\lesssim2^{-j}}}
        \|g_B\|_{L^\infty_{x,y}}\lesssim\|g\|_{L^\infty_{x,y}}.
 \end{gathered}
\]
Interpolation with
\(\frac{1}{4}=\frac{1}{2}\cdot\frac{1}{2}+\frac{1}{2}\cdot \frac{1}{\infty}\) gives
\[
 \left(\sum_{\substack{n,k_1,k_2\\|\theta_{jk_1}-\tau\kappa\theta_{jk_2}|\lesssim2^{-j}}}
        \|f_B\|_{L^4_{x,y}}^4\right)^{\frac{1}{4}}\lesssim\|f\|_{L^4_{x,y}},\qquad
 \left(\sum_{\substack{n,k_1,k_2\\|\theta_{jk_1}-\tau\kappa\theta_{jk_2}|\lesssim2^{-j}}}
        \|g_B\|_{L^4_{x,y}}^4\right)^{\frac{1}{4}}\lesssim\|g\|_{L^4_{x,y}}.
\]
By Cauchy--Schwarz we have
\begin{equation}\label{equ:radiation_angular_input_projection}
 \begin{aligned}
 &\left(\sum_{\substack{n,k_1,k_2\\|\theta_{jk_1}-\tau\kappa\theta_{jk_2}|\lesssim2^{-j}}}
                      \|f_B\|_{L^4_{x,y}}^2\|g_B\|_{L^4_{x,y}}^2\right)^{\frac{1}{2}}\\
 &\quad\leq
 \left(\sum_{\substack{n,k_1,k_2\\|\theta_{jk_1}-\tau\kappa\theta_{jk_2}|\lesssim2^{-j}}}
        \|f_B\|_{L^4_{x,y}}^4\right)^{\frac{1}{4}}
 \left(\sum_{\substack{n,k_1,k_2\\|\theta_{jk_1}-\tau\kappa\theta_{jk_2}|\lesssim2^{-j}}}
        \|g_B\|_{L^4_{x,y}}^4\right)^{\frac{1}{4}}
 \lesssim\|f\|_{L^4_{x,y}}\|g\|_{L^4_{x,y}},\\[4pt]
 &\left(\sum_{\substack{n,k_1,k_2\\|\theta_{jk_1}-\tau\kappa\theta_{jk_2}|\lesssim2^{-j}}}
                  (\|f_B\|_{L^2_{x,y}}\|g_B\|_{L^4_{x,y}})^{\frac{4}{3}}\right)^{\frac{3}{4}}\\
 &\quad\leq
 \left(\sum_{\substack{n,k_1,k_2\\|\theta_{jk_1}-\tau\kappa\theta_{jk_2}|\lesssim2^{-j}}}
        \|f_B\|_{L^2_{x,y}}^2\right)^{\frac{1}{2}}
 \left(\sum_{\substack{n,k_1,k_2\\|\theta_{jk_1}-\tau\kappa\theta_{jk_2}|\lesssim2^{-j}}}
        \|g_B\|_{L^4_{x,y}}^4\right)^{\frac{1}{4}}
 \lesssim\|f\|_{L^2_{x,y}}\|g\|_{L^4_{x,y}}.
 \end{aligned}
\end{equation}
Inserting this in \eqref{eq:radiation_high_balanced_square_sum} gives
\[
 \left\|\sum_{n,k_1,k_2}T_{\left.S_q\right|_B}(f,g)\right\|_{L^2_{x,y}}
 \lesssim \frac{2^{-\frac{d}{2}}}{1+2^{2r}}\,\|f\|_{L^4_{x,y}}\|g\|_{L^4_{x,y}}.
\]

For the forcing sum, the estimate is completely similar. We have
\[
 \begin{aligned}
 \left\|\sum_{n,k_1,k_2}J^{\frac{1}{2}}T_{\left.R_q\right|_B}(f,g)\right\|_{L^{\frac{4}{3}}_{x,y}}
 &=\left\|\sum_{n,k_1,k_2}\widetilde P_n(D)\widetilde\chi_{jk}(D)
      J^{\frac{1}{2}}T_{\left.R_q\right|_B}(f,g)\right\|_{L^{\frac{4}{3}}_{x,y}}\\
 &\lesssim M^{\frac{1}{4}}
 \left(\sum_{n,k_1,k_2}
      \bigl\|J^{\frac{1}{2}}T_{\left.R_q\right|_B}(f,g)\bigr\|_{L^{\frac{4}{3}}_{x,y}}^{\frac{4}{3}}
       \right)^{\frac{3}{4}}\\
 &\lesssim \frac{2^{-\frac{d}{2}}}{1+2^{2r}}
     \left(\sum_{\substack{n,k_1,k_2\\|\theta_{jk_1}-\tau\kappa\theta_{jk_2}|\lesssim2^{-j}}}
       (\|f_B\|_{L^2_{x,y}}\|g_B\|_{L^4_{x,y}})^{\frac{4}{3}}\right)^{\frac{3}{4}}\\
 &\lesssim \frac{2^{-\frac{d}{2}}}{1+2^{2r}}\,\|f\|_{L^2_{x,y}}\|g\|_{L^4_{x,y}} .
 \end{aligned}
\]
The first inequality follows by interpolation
between the \(\ell^1_{n,k_1,k_2}(L^1_{x,y})\) summation bound of size \(O(1)\)
and the \(\ell^2_{n,k_1,k_2}(L^2_{x,y})\) bound of size \(O(M^{\frac{1}{2}})\).
Finally, we have 
\[
 \begin{aligned}
 \left\|\sum_{d,r\geq0}\sum_{n,k_1,k_2}
       T_{\left.S_q\right|_B}(f,g)\right\|_{L^2_{x,y}}
 &\leq \sum_{d,r\geq0}
       \left\|\sum_{n,k_1,k_2}T_{\left.S_q\right|_B}(f,g)\right\|_{L^2_{x,y}}\\
 &\lesssim \|f\|_{L^4_{x,y}}\|g\|_{L^4_{x,y}}
       \sum_{d,r\geq0}\frac{2^{-\frac{d}{2}}}{1+2^{2r}}
 \lesssim \|f\|_{L^4_{x,y}}\|g\|_{L^4_{x,y}}
 \end{aligned}
\]
for the balanced term, and
\[
 \begin{aligned}
 \left\|\sum_{d,r\geq0}\sum_{n,k_1,k_2}
       J^{\frac{1}{2}}T_{\left.R_q\right|_B}(f,g)\right\|_{L^{\frac{4}{3}}_{x,y}}
 &\leq \sum_{d,r\geq0}
       \left\|\sum_{n,k_1,k_2}
       J^{\frac{1}{2}}T_{\left.R_q\right|_B}(f,g)\right\|_{L^{\frac{4}{3}}_{x,y}}\\
 &\lesssim \|f\|_{L^2_{x,y}}\|g\|_{L^4_{x,y}}
       \sum_{d,r\geq0}\frac{2^{-\frac{d}{2}}}{1+2^{2r}}
 \lesssim \|f\|_{L^2_{x,y}}\|g\|_{L^4_{x,y}}
 \end{aligned}
\]
for the forcing term.

\smallskip
\noindent\emph{Cases II(a) and II(b). Output may be below the input scale.}
We define, with \(\nu\in\{0,\frac{1}{2}\}\),
\[
 Q_\ell(\zeta)=2^{-\ell\nu}\jap{\zeta}^\nu
 \begin{cases}
  2^{-\ell}q,&\text{in II(a), with }q=1,\xi,p,\\
  2^{-\ell}\xi\ \text{or}\ 2^{-\ell}p,
   &\text{in II(b), for the corresponding component}.
 \end{cases}
\]
Then both cases have the following forms:
\[
 \begin{aligned}
 P_\ell T_{\left.S_q\right|_B}(f,g)
 &=2^{\ell-n}Q_\ell(D)P_\ell T_{\left.a\right|_B}(f_B,g_B),\\
 J^{\frac{1}{2}}P_\ell T_{\left.R_q\right|_B}(f,g)
 &=2^{\ell-n}2^{\frac{\ell}{2}-n}Q_\ell(D)P_\ell
    T_{\left.a\right|_B}(f_B,g_B).
 \end{aligned}
\]
It is easy to see
\[
 \begin{aligned}
 \sup_{\eta}\left|\partial_\eta^\alpha\!
   \left[Q_\ell(2^\ell\eta)P_\ell(2^\ell\eta)\right]\right|
 &\lesssim_\alpha 1,\qquad
 \left\|\calF^{-1}\!
     \left[Q_\ell(\zeta)P_\ell(\zeta)\right]\right\|_{L^1_{x,y}}
 \lesssim 1 .
 \end{aligned}
\]
Hence
\[
 \begin{aligned}
 \bigl\|P_\ell T_{\left.S_q\right|_B}(f,g)\bigr\|_{L^2_{x,y}}
 &\lesssim 2^{\ell-n}\|T_{\left.a\right|_B}(f_B,g_B)\|_{L^2_{x,y}},\\
 \bigl\|J^{\frac{1}{2}}P_\ell T_{\left.R_q\right|_B}(f,g)\bigr\|_{L^{\frac{4}{3}}_{x,y}}
 &\lesssim 2^{\ell-n}2^{\frac{\ell}{2}-n}
             \|T_{\left.a\right|_B}(f_B,g_B)\|_{L^{\frac{4}{3}}_{x,y}}.
 \end{aligned}
\]
Applying \eqref{eq:radiation_block_norm_bounds} gives
\begin{equation}\label{eq:radiation_projected_single_block}
 \begin{aligned}
 \bigl\|P_\ell T_{\left.S_q\right|_B}(f,g)\bigr\|_{L^2_{x,y}}
 &\lesssim \frac{2^{\frac{m-n}{2}}2^{\ell-n}}{1+2^{2(m-j)}}
       \|f_B\|_{L^4_{x,y}}\|g_B\|_{L^4_{x,y}},\\
 \bigl\|J^{\frac{1}{2}}P_\ell T_{\left.R_q\right|_B}(f,g)\bigr\|_{L^{\frac{4}{3}}_{x,y}}
 &\lesssim \frac{2^{\frac{m-n}{2}}2^{\ell-n}2^{\frac{\ell}{2}-n}}{1+2^{2(m-j)}}
       \|f_B\|_{L^2_{x,y}}\|g_B\|_{L^4_{x,y}} .
 \end{aligned}
\end{equation}

We use the change of indices
\[
 \begin{gathered}
 d=n-m,\qquad e=\ell-n,\qquad r=m-j,\\
 \text{hence}\quad m=n-d,\qquad \ell=n+e,\qquad j=n-d-r.
 \end{gathered}
\]
In these cases, we have \(0\le d\le 3\), \(n\geq d+r\) and \(-n\le e\le 3\). The sum over the blocks $B$ becomes
\[
 \begin{aligned}
 \sum_{\ell\geq0}\sum_B P_\ell T_{\left.S_q\right|_B}(f,g)
 &= \sum_{d=0}^{3}\sum_{e\leq3}\sum_{r\geq0}
    \sum_{\substack{n\geq d+r\\n+e\geq0}}
    \sum_{\substack{k_1,k_2\\
       |\theta_{jk_1}-\tau\kappa\theta_{jk_2}|\lesssim2^{-j}}}
    P_{n+e}T_{\left.S_q\right|_B}(f,g),\\
 \sum_{\ell\geq0}\sum_B J^{\frac{1}{2}}P_\ell T_{\left.R_q\right|_B}(f,g)
 &= \sum_{d=0}^{3}\sum_{e\leq3}\sum_{r\geq0}
    \sum_{\substack{n\geq d+r\\n+e\geq0}}
    \sum_{\substack{k_1,k_2\\
       |\theta_{jk_1}-\tau\kappa\theta_{jk_2}|\lesssim2^{-j}}}
    J^{\frac{1}{2}}P_{n+e}T_{\left.R_q\right|_B}(f,g).
 \end{aligned}
\]
At fixed \(d,e,r\), the input cutoffs give
\(|\zeta\cdot\theta^\perp|\lesssim 2^{d+r}\) for the output
\(\zeta=\zeta_1+\zeta_2\). Hence we introduce the strip cutoff
\[
 A_B(\zeta):=\widetilde P_{n+e}(\zeta)
       \varphi(C^{-1}2^{-d-r}\zeta\cdot\theta^\perp),
\]
which equals one on the support of each output for some \(C\) sufficiently large. By a similar argument, \(\|\calF^{-1}A_B\|_{L^1_{x,y}}\lesssim1\).

At fixed \(d,e,r,\zeta\), only \(O(1)\) values of \(n\) contribute.
Besides,
\[
 \begin{aligned}
 \#\{k:\ |\zeta\cdot\theta_{jk}^\perp|\lesssim 2^{d+r}\}
 \lesssim \frac{2^{d+r}}{2^\ell\cdot 2^{-j}}
 = 2^{-e}.
 \end{aligned}
\]
Hence we have
\[
 M=\sup_\zeta \#\{(n,k_1,k_2):|\theta_{jk_1}-\tau\kappa\theta_{jk_2}|\lesssim2^{-j},\ A_B(\zeta)\ne0\}\lesssim 2^{-e}.
\]
Hence by  
\eqref{eq:radiation_projected_single_block} and
\eqref{equ:radiation_angular_input_projection}, we have
\begin{equation}\label{equ:radiation_angular_balanced_sum}
 \begin{aligned}
 \left\|\sum_{n,k_1,k_2} P_{n+e} T_{\left.S_q\right|_B}(f,g)\right\|_{L^2_{x,y}}
 &=\left\|\sum_{n,k_1,k_2}A_B(D)P_{n+e}T_{\left.S_q\right|_B}(f,g)\right\|_{L^2_{x,y}}\\
 &\lesssim M^{\frac{1}{2}}\left(\sum_{n,k_1,k_2}
    \bigl\|P_{n+e}T_{\left.S_q\right|_B}(f,g)\bigr\|_{L^2_{x,y}}^2\right)^{\frac{1}{2}}\\
 &\lesssim \frac{2^{-\frac{d}{2}}2^{\frac{e}{2}}}{1+2^{2r}}
        \left(\sum_{\substack{n,k_1,k_2\\|\theta_{jk_1}-\tau\kappa\theta_{jk_2}|\lesssim2^{-j}}}
       \|f_B\|_{L^4_{x,y}}^2\|g_B\|_{L^4_{x,y}}^2\right)^{\frac{1}{2}}\\
 &\lesssim \frac{2^{-\frac{d}{2}}2^{\frac{e}{2}}}{1+2^{2r}}
        \|f\|_{L^4_{x,y}}\|g\|_{L^4_{x,y}} .
 \end{aligned}
\end{equation}
Similarly, using interpolation,
\eqref{eq:radiation_projected_single_block}, and
\eqref{equ:radiation_angular_input_projection}, we have
\[
 \begin{aligned}
 \left\|\sum_{n,k_1,k_2} J^{\frac{1}{2}}P_{n+e} T_{\left.R_q\right|_B}(f,g)\right\|_{L^{\frac{4}{3}}_{x,y}}
 &=\left\|\sum_{n,k_1,k_2}A_B(D)J^{\frac{1}{2}}P_{n+e}T_{\left.R_q\right|_B}(f,g)\right\|_{L^{\frac{4}{3}}_{x,y}}\\
 &\lesssim M^{\frac{1}{4}}
 \left(\sum_{n,k_1,k_2}
    \bigl\|J^{\frac{1}{2}}P_{n+e}T_{\left.R_q\right|_B}(f,g)\bigr\|_{L^{\frac{4}{3}}_{x,y}}^{\frac{4}{3}}
 \right)^{\frac{3}{4}}\\
 &\lesssim 2^{-\frac{e}{4}}\,\frac{2^{-\frac{d}{2}}2^{2e}}{1+2^{2r}}
       \left(\sum_{\substack{n,k_1,k_2\\|\theta_{jk_1}-\tau\kappa\theta_{jk_2}|\lesssim2^{-j}}}
       (\|f_B\|_{L^2_{x,y}}\|g_B\|_{L^4_{x,y}})^{\frac{4}{3}}\right)^{\frac{3}{4}}\\
 &\lesssim \frac{2^{-\frac{d}{2}}2^{\frac{7e}{4}}}{1+2^{2r}}
        \|f\|_{L^2_{x,y}}\|g\|_{L^4_{x,y}} .
 \end{aligned}
\]
Summing these together, we have
\[
 \begin{aligned}
 &\left\|\sum_{d=0}^{3}\sum_{e\leq3}\sum_{r\geq0}\sum_{n,k_1,k_2}
       P_{n+e}T_{\left.S_q\right|_B}(f,g)\right\|_{L^2_{x,y}}\\
 &\quad\leq \sum_{d=0}^{3}\sum_{e\leq3}\sum_{r\geq0}
       \left\|\sum_{n,k_1,k_2}
       P_{n+e}T_{\left.S_q\right|_B}(f,g)\right\|_{L^2_{x,y}}\\
 &\quad\lesssim \|f\|_{L^4_{x,y}}\|g\|_{L^4_{x,y}}
       \sum_{d=0}^{3}\sum_{e\leq3}\sum_{r\geq0}
       \frac{2^{-\frac{d}{2}}2^{\frac{e}{2}}}{1+2^{2r}}
 \lesssim \|f\|_{L^4_{x,y}}\|g\|_{L^4_{x,y}} .
 \end{aligned}
\]
And
\[
 \begin{aligned}
 &\left\|\sum_{d=0}^{3}\sum_{e\leq3}\sum_{r\geq0}\sum_{n,k_1,k_2}
       J^{\frac{1}{2}}P_{n+e}T_{\left.R_q\right|_B}(f,g)\right\|_{L^{\frac{4}{3}}_{x,y}}\\
 &\quad\leq \sum_{d=0}^{3}\sum_{e\leq3}\sum_{r\geq0}
       \left\|\sum_{n,k_1,k_2}
       J^{\frac{1}{2}}P_{n+e}T_{\left.R_q\right|_B}(f,g)\right\|_{L^{\frac{4}{3}}_{x,y}}\\
 &\quad\lesssim \|f\|_{L^2_{x,y}}\|g\|_{L^4_{x,y}}
       \sum_{d=0}^{3}\sum_{e\leq3}\sum_{r\geq0}
       \frac{2^{-\frac{d}{2}}2^{\frac{7e}{4}}}{1+2^{2r}}
 \lesssim \|f\|_{L^2_{x,y}}\|g\|_{L^4_{x,y}} .
 \end{aligned}
\]

\medskip
\noindent\emph{Case I(c). Lower-frequency forcing with separated inputs.}
Here \(n_1=m\), \(n_2=n\), and \(n\geq m+4\). Set
\[
 r=m-j,\qquad j=m-r,\qquad 0\leq r\leq m.
\]
For \(B=(m,n,j,\theta_{jk_1},\theta_{jk_2})\), the forcing sum is
\[
 \sum_B J^{\frac{1}{2}}T_{\left.R_q\right|_B}(f,g)
 =
 \sum_{m\geq0}\sum_{r=0}^{m}
 \sum_{\substack{k_1,k_2\\
       |\theta_{jk_1}-\tau\kappa\theta_{jk_2}|\lesssim2^{-j}}}
 \sum_{n\geq m+4}J^{\frac{1}{2}}T_{\left.R_q\right|_B}(f,g).
\]
By Step~3, the sector-pair condition includes every contributing block.
For \(m=0\), the only pair is \(k_1=k_2=0\) with \(j=0\).

On a block, the radial supports give \(|\zeta_1|\leq\frac{|\zeta_2|}{4}\).
For \(\zeta=\zeta_1+\zeta_2\), this implies
\(|\zeta|\sim 2^{n}\). Besides, we also have
\[
 \begin{aligned}
 \left|\frac{\zeta}{|\zeta|}-\theta_{jk_2}\right|
 \lesssim 2^{-j}.
 \end{aligned}
\]
Thus the radial and angular cutoffs satisfy
\[
 \widetilde P_n(\zeta)=\widetilde\chi_{jk_2}(\zeta)=1
 \qquad\text{for }\;
 \zeta\in\supp\widehat{J^{\frac{1}{2}}T_{\left.R_q\right|_B}(f,g)}.
\]
For \(m=j=0\), the angular cutoff is identically one.

For the single-block estimate, write \(R_q=2^{-m}a\) as in Step~3 and set
\[
 a'(\zeta_1,\zeta_2)
 =2^{-\frac{n}{2}}\jap{\zeta_1+\zeta_2}^{\frac{1}{2}}a(\zeta_1,\zeta_2),
 \qquad
 J^{\frac{1}{2}}T_{\left.R_q\right|_B}(f,g)
 =2^{\frac{n}{2}-m}T_{\left.a'\right|_B}(f_B,g_B).
\]
On the output annulus,
\(\bigl|\partial_\zeta^\alpha(2^{-\frac{n}{2}}\jap{\zeta}^{\frac{1}{2}})\bigr|
\lesssim_\alpha 2^{-n|\alpha|}\).
Each scaled input derivative from Step~4 costs at most \(2^n\),
so the product rule gives
\[
 \|\partial^\gamma(\left.a'\right|_B)\|_{L^\infty_{\zeta_1,\zeta_2}}
 \lesssim_\gamma \frac{2^{\frac{m-n}{2}}}{1+2^{2r}}.
\]
The pointwise estimate \eqref{eq:radiation_block_pointwise_bound}
therefore applies to \(a'\). With
\(2^{\frac{n}{2}-m}2^{\frac{m-n}{2}}=2^{-\frac{m}{2}}\), it gives
\begin{equation}\label{equ:radiation_angular_low_forcing_gain}
 |J^{\frac{1}{2}}T_{\left.R_q\right|_B}(f,g)|
 \lesssim \frac{2^{-\frac{m}{2}}}{1+2^{2r}}\,
        (k_{m,j,\theta_{jk_1}}*|f_B|)
        (k_{n,j,\theta_{jk_2}}*|g_B|).
\end{equation}

For fixed \(m,r,k_1,k_2\), the input \(f_B\) and the kernel
\(k_{m,j,\theta_{jk_1}}\) are independent of \(n\), and
\(g_B=\widetilde P_n(D)\widetilde\chi_{jk_2}(D)g\).
Since \(\widetilde P_n=1\) on the block output support, the Littlewood--Paley
theory  \cite[Remark~6.1.3, (6.1.21)]{grafakos} gives
\begin{equation}\label{equ:radiation_angular_low_forcing_pair}
 \begin{aligned}
 \left\|\sum_{n\geq m+4}J^{\frac{1}{2}}T_{\left.R_q\right|_B}(f,g)\right\|_{L^{\frac{4}{3}}_{x,y}}
 &=\left\|\sum_{n\geq m+4}\widetilde P_n(D)
          J^{\frac{1}{2}}T_{\left.R_q\right|_B}(f,g)\right\|_{L^{\frac{4}{3}}_{x,y}}\\
 &\lesssim
 \left\|\left(\sum_{n\geq m+4}
     |J^{\frac{1}{2}}T_{\left.R_q\right|_B}(f,g)|^2\right)^{\frac{1}{2}}\right\|_{L^{\frac{4}{3}}_{x,y}}.
 \end{aligned}
\end{equation}
By \eqref{equ:radiation_angular_low_forcing_gain} and
H\"older with \(\frac{3}{4}=\frac{1}{2}+\frac{1}{4}\), the right-hand side is bounded by
\[
 \frac{2^{-\frac{m}{2}}}{1+2^{2r}}\,
 \|k_{m,j,\theta_{jk_1}}*|f_B|\|_{L^2_{x,y}}
 \left\|\left(\sum_{n\geq m+4}
        (k_{n,j,\theta_{jk_2}}*|g_B|)^2\right)^{\frac{1}{2}}\right\|_{L^4_{x,y}} .
\]
Let \(M_\theta\) be the one-dimensional centered maximal operator along
\(\theta\). The definition of $k_{n,j,\theta_{jk_2}}$ following
\eqref{equ:radiation_angular_kernel} gives
\[
 k_{n,j,\theta_{jk_2}}*|g_B|
 \leq \pi^2 M_{\theta_{jk_2}}M_{\theta_{jk_2}^{\perp}}|g_B|.
\]
By the Fefferman--Stein vector-valued maximal inequality on $L^4_{x,y}(\ell^2_n)$ (see \cite{fefferman_stein} and
\cite[Section~3.2]{muscalu_schlag}) and Littlewood--Paley
theory, we have
\[
 \begin{aligned}
 &\left\|\left(\sum_{n\geq m+4}
     (k_{n,j,\theta_{jk_2}}*|g_B|)^2\right)^{\frac{1}{2}}\right\|_{L^4_{x,y}}\lesssim \left\|\left(\sum_{n\geq m+4}|g_B|^2\right)^{\frac{1}{2}}\right\|_{L^4_{x,y}}\\
 &\quad=\left\|\left(\sum_{n\geq m+4}
       |\widetilde P_n(D)\widetilde\chi_{jk_2}(D)g|^2\right)^{\frac{1}{2}}\right\|_{L^4_{x,y}}\lesssim \|\widetilde\chi_{jk_2}(D)g\|_{L^4_{x,y}} .
 \end{aligned}
\]
Together with \eqref{equ:radiation_angular_low_forcing_pair} and
Young's inequality, this gives
\begin{equation}\label{equ:radiation_angular_low_forcing_sector}
 \left\|\sum_{n\geq m+4}J^{\frac{1}{2}}T_{\left.R_q\right|_B}(f,g)\right\|_{L^{\frac{4}{3}}_{x,y}}
 \lesssim \frac{2^{-\frac{m}{2}}}{1+2^{2r}}\,
          \|f_B\|_{L^2_{x,y}}\|\widetilde\chi_{jk_2}(D)g\|_{L^4_{x,y}} .
\end{equation}
For fixed \(m,r\), we next sum over \(k_1\) and \(k_2\).
By 
\eqref{equ:radiation_enlarged_cutoff_derivatives} and Mikhlin's theorem
in the rescaled coordinates,
\(\|\widetilde\chi_{jk}(D)\|_{L^p_{x,y}\to L^p_{x,y}}\lesssim_p 1\) for \(1<p<\infty\),
uniformly in \(j,k\).
Since \(\widetilde\chi_{jk_2}=1\) on the output support and only $\mathcal{O}(1)$ values of $k_1$ contribute for each $k_2$, we have
\[
 \begin{aligned}
 &\left\|\sum_{k_1,k_2}\widetilde\chi_{jk_2}(D)
       \sum_{n\geq m+4}J^{\frac{1}{2}}T_{\left.R_q\right|_B}(f,g)\right\|_{L^2_{x,y}}\lesssim
 \left(\sum_{k_1,k_2}
       \left\|\sum_{n\geq m+4}J^{\frac{1}{2}}T_{\left.R_q\right|_B}(f,g)\right\|_{L^2_{x,y}}^2
 \right)^{\frac{1}{2}}.
 \end{aligned}
\]
We also have
\[
 \begin{aligned}
 &\left\|\sum_{k_1,k_2}\widetilde\chi_{jk_2}(D)
       \sum_{n\geq m+4}J^{\frac{1}{2}}T_{\left.R_q\right|_B}(f,g)\right\|_{L^{\frac{6}{5}}_{x,y}}\lesssim\sum_{k_1,k_2}
     \left\|\sum_{n\geq m+4}J^{\frac{1}{2}}T_{\left.R_q\right|_B}(f,g)\right\|_{L^{\frac{6}{5}}_{x,y}}\\
 &\quad\lesssim 2^{\frac{j}{6}}
 \left(\sum_{k_1,k_2}
       \left\|\sum_{n\geq m+4}J^{\frac{1}{2}}T_{\left.R_q\right|_B}(f,g)\right\|_{L^{\frac{6}{5}}_{x,y}}^{\frac{6}{5}}
 \right)^{\frac{5}{6}}.
 \end{aligned}
\]
Interpolating and then applying
\eqref{equ:radiation_angular_low_forcing_sector}, we obtain
\[
 \begin{aligned}
 &\left\|\sum_{k_1,k_2}\sum_{n\geq m+4}
       J^{\frac{1}{2}}T_{\left.R_q\right|_B}(f,g)\right\|_{L^{\frac{4}{3}}_{x,y}}\quad=\left\|\sum_{k_1,k_2}\widetilde\chi_{jk_2}(D)
       \sum_{n\geq m+4}J^{\frac{1}{2}}T_{\left.R_q\right|_B}(f,g)\right\|_{L^{\frac{4}{3}}_{x,y}}\\
 &\quad\lesssim 2^{\frac{j}{8}}
 \left(\sum_{\substack{k_1,k_2\\
          |\theta_{jk_1}-\tau\kappa\theta_{jk_2}|\lesssim2^{-j}}}
       \left\|\sum_{n\geq m+4}
             J^{\frac{1}{2}}T_{\left.R_q\right|_B}(f,g)\right\|_{L^{\frac{4}{3}}_{x,y}}^{\frac{4}{3}}
       \right)^{\frac{3}{4}}\\
 &\quad\lesssim \frac{2^{-\frac{m}{2}+\frac{j}{8}}}{1+2^{2r}}
 \left(\sum_{\substack{k_1,k_2\\
          |\theta_{jk_1}-\tau\kappa\theta_{jk_2}|\lesssim2^{-j}}}
       (\|f_B\|_{L^2_{x,y}}\|\widetilde\chi_{jk_2}(D)g\|_{L^4_{x,y}})^{\frac{4}{3}}
       \right)^{\frac{3}{4}}.
 \end{aligned}
\]

For the sum in the last line, Plancherel with bounded overlap
and the uniform \(L^6_{x,y}\) bound give
\[
 \left(\sum_{k_2}\|\widetilde\chi_{jk_2}(D)g\|_{L^2_{x,y}}^2\right)^{\frac{1}{2}}
 \lesssim\|g\|_{L^2_{x,y}},\qquad
 \left(\sum_{k_2}\|\widetilde\chi_{jk_2}(D)g\|_{L^6_{x,y}}^6\right)^{\frac{1}{6}}
 \lesssim 2^{\frac{j}{6}}\|g\|_{L^6_{x,y}} .
\]
Interpolation then gives
\begin{equation}\label{equ:radiation_angular_conic_sum}
 \left(\sum_{k_2}\|\widetilde\chi_{jk_2}(D)g\|_{L^4_{x,y}}^4\right)^{\frac{1}{4}}
 \lesssim 2^{\frac{j}{8}}\|g\|_{L^4_{x,y}} .
\end{equation}
Hence
\[
 \begin{aligned}
 &\left(\sum_{\substack{k_1,k_2\\
          |\theta_{jk_1}-\tau\kappa\theta_{jk_2}|\lesssim2^{-j}}}
          (\|f_B\|_{L^2_{x,y}}\|\widetilde\chi_{jk_2}(D)g\|_{L^4_{x,y}})^{\frac{4}{3}}
        \right)^{\frac{3}{4}}\\
 &\quad\lesssim
 \left(\sum_{k_1}\|\widetilde P_m(D)\widetilde\chi_{jk_1}(D)f\|_{L^2_{x,y}}^2
       \right)^{\frac{1}{2}}
 \left(\sum_{k_2}\|\widetilde\chi_{jk_2}(D)g\|_{L^4_{x,y}}^4\right)^{\frac{1}{4}}\\
 &\quad\lesssim 2^{\frac{j}{8}}\|f\|_{L^2_{x,y}}\|g\|_{L^4_{x,y}} .
 \end{aligned}
\]

Combining these bounds, we obtain
\[
 \left\|\sum_{k_1,k_2}\sum_{n\geq m+4}
       J^{\frac{1}{2}}T_{\left.R_q\right|_B}(f,g)\right\|_{L^{\frac{4}{3}}_{x,y}}
 \lesssim \frac{2^{-\frac{m}{2}+\frac{j}{4}}}{1+2^{2r}}\|f\|_{L^2_{x,y}}\|g\|_{L^4_{x,y}} .
\]
Finally, \(j=m-r\) gives \(2^{-\frac{m}{2}+\frac{j}{4}}=2^{-\frac{m}{4}-\frac{r}{4}}\).
Summation over \(m,r\) gives
\[
 \begin{aligned}
 &\left\|\sum_{m\geq0}\sum_{r=0}^{m}\sum_{k_1,k_2}\sum_{n\geq m+4}
        J^{\frac{1}{2}}T_{\left.R_q\right|_B}(f,g)\right\|_{L^{\frac{4}{3}}_{x,y}}\leq \sum_{m\geq0}\sum_{r=0}^{m}
       \left\|\sum_{k_1,k_2}\sum_{n\geq m+4}
             J^{\frac{1}{2}}T_{\left.R_q\right|_B}(f,g)\right\|_{L^{\frac{4}{3}}_{x,y}}\\
 &\quad\lesssim \|f\|_{L^2_{x,y}}\|g\|_{L^4_{x,y}}
       \sum_{m\geq0}\sum_{r=0}^{m}\frac{2^{-\frac{m}{4}-\frac{r}{4}}}{1+2^{2r}}
 \lesssim \|f\|_{L^2_{x,y}}\|g\|_{L^4_{x,y}} .
 \end{aligned}
\]

\medskip
\noindent\emph{Case II(c)(ii). Equal signs on broad angular layers.}
With the improved kernel bound for this case, the argument for
\eqref{eq:radiation_block_norm_bounds} gives the same norm bounds
with \(2^{-2n}\) in place of \(\frac{2^{\frac{m-n}{2}}}{1+2^{2(m-j)}}\). Hence
\[
 \begin{aligned}
 \|T_{\left.S_h\right|_B}(f_B,g_B)\|_{L^2_{x,y}}
 &\lesssim 2^{-2n}\|f_B\|_{L^4_{x,y}}\|g_B\|_{L^4_{x,y}},\\
 \|J^{\frac{1}{2}}P_\ell T_{\left.R_h\right|_B}(f_B,g_B)\|_{L^{\frac{4}{3}}_{x,y}}
 &\lesssim 2^{-2n}2^{-n}2^{\frac{\ell}{2}}\|f_B\|_{L^2_{x,y}}\|g_B\|_{L^4_{x,y}}.
 \end{aligned}
\]
Here \(R_h|_B=2^{-n}a|_B\) with \(a\) as in II(c)(ii), and
\(\|\calF^{-1}[\jap{\zeta}^{\frac{1}{2}}P_\ell]\|_{L^1_{x,y}}\lesssim2^{\frac{\ell}{2}}\).

In this case, for each fixed $n$ there are only \(O(1)\) blocks, so the block
bounds above give
\[
 \begin{aligned}
 \sum_B\|T_{\left.S_h\right|_B}(f_B,g_B)\|_{L^2_{x,y}}
 &\lesssim\|f\|_{L^4_{x,y}}\|g\|_{L^4_{x,y}}\sum_{n\geq0}2^{-2n}
 \lesssim\|f\|_{L^4_{x,y}}\|g\|_{L^4_{x,y}},\\
 \sum_B\|J^{\frac{1}{2}}T_{\left.R_h\right|_B}(f_B,g_B)\|_{L^{\frac{4}{3}}_{x,y}}
 &\lesssim\|f\|_{L^2_{x,y}}\|g\|_{L^4_{x,y}}
       \sum_{n\geq0}2^{-3n}
              \sum_{\ell\le n+3}2^{\frac{\ell}{2}}
 \lesssim\|f\|_{L^2_{x,y}}\|g\|_{L^4_{x,y}}.
 \end{aligned}
\]

\medskip
\noindent\emph{Summary.}
Adding the estimates for each case gives
\[
 \|T_{S_q}(f,g)\|_{L^2_{x,y}}\lesssim\|f\|_{L^4_{x,y}}\|g\|_{L^4_{x,y}},\qquad
 \|J^{\frac{1}{2}}T_{R_q}(f,g)\|_{L^{\frac{4}{3}}_{x,y}}\lesssim\|f\|_{L^2_{x,y}}\|g\|_{L^4_{x,y}}.
\]
This proves \eqref{equ:radiation_angular_endpoints} and hence
parts~(i) and~(ii) of Lemma~\ref{lem:radiation_bilinear}.
\end{proof}

\pdfbookmark[3]{The localized commutator estimate}{radiation-bilinear-local}
\begin{proof}[Proof of Lemma~\ref{lem:radiation_bilinear}(iii)]
In this part, \(\partial^\gamma\) denotes
differentiation in $\xi_1$ and $\xi_2$. We write
\[
 \partial^\gamma=\partial_{\xi_1}^{\gamma_1}
                       \partial_{\xi_2}^{\gamma_2}.
\]
By \eqref{equ:radiation_angular_denominator} and
\(\lambda(\zeta_i)^2-|\zeta_i|^2=2\),
\[
 \begin{aligned}
 -\frac{\tau\kappa}{2b}
 =\frac{\lambda(\zeta_1)}{\lambda(\zeta_2)}
   +\frac{\lambda(\zeta_2)}{\lambda(\zeta_1)}+\tau\kappa+\frac{\lambda(\zeta_1)\lambda(\zeta_2)}{2}
     \left|\frac{\zeta_1}{\lambda(\zeta_1)}
              -\tau\kappa\frac{\zeta_2}{\lambda(\zeta_2)}\right|^2.
 \end{aligned}
\]
In addition, for \(i\ne k\) in \(\{1,2\}\), we have
\[
 \begin{aligned}
 -\frac{\tau\kappa}{2}\partial_{\xi_i}(b^{-1})
 &=\lambda(\zeta_k)
    \left(\frac{\xi_i}{\lambda(\zeta_i)}
          -\tau\kappa\frac{\xi_k}{\lambda(\zeta_k)}\right),\\
 |\partial_{\xi_i}(b^{-1})|
 &\lesssim\left(\frac{\lambda(\zeta_k)}{\lambda(\zeta_i)}\right)^{\frac{1}{2}}
    |b|^{-\frac{1}{2}}\lesssim |b|^{-1}.
 \end{aligned}
\]
By induction we have \(|\partial^\gamma(b^{-1})|\lesssim_\gamma |b|^{-1}\) for
\(|\gamma|\geq1\), and 
\(|\partial^\gamma b|\lesssim_\gamma |b|\).

The formula for \(\partial_{\xi_k}(b^{-1})\) also gives
\[
 \jap{\xi_i}\lesssim 1+\frac{\lambda(\zeta_i)}{\lambda(\zeta_k)}|\xi_k|
                         +|\partial_{\xi_k}(b^{-1})|
 \lesssim |b|^{-1}\jap{\xi_k},\qquad i\ne k.
\]
For \(q=1\) and \(q=\xi_1+\xi_2\), the product rule therefore gives
\begin{equation}\label{equ:radiation_local_symbol}
 |\partial^\gamma(qb)|
 \lesssim_\gamma |b|\bigl(\jap{\xi_1}+\jap{\xi_2}\bigr)
 \lesssim \min(\jap{\xi_1},\jap{\xi_2})
 \leq \jap{\xi_1}^{\frac{1}{2}}\jap{\xi_2}^{\frac{1}{2}}.
\end{equation}

Set \(f_0=\rho f\) and \(g_0=\rho g\).
Since \(\rho^{-1}=(1+x^2)^2\), we have
\[
 f=(1+2x^2+x^4)f_0,\qquad g=(1+2x^2+x^4)g_0.
\]
From \(\widehat{xf_0}=\ii\partial_{\xi_1}\widehat f_0\), integration
by parts in \(\xi_1\) gives
\[
 T_{qb}(xf_0,g_0)=xT_{qb}(f_0,g_0)
                   -\ii T_{\partial_{\xi_1}(qb)}(f_0,g_0).
\]
Iterating these identities, each term of \(cT_{qb}(f,g)\) is a constant
multiple of
\[
 c(x)x^{m_1+m_2-j_1-j_2}
 T_{\partial_{\xi_1}^{j_1}\partial_{\xi_2}^{j_2}(qb)}(f_0,g_0),
 \qquad 0\leq j_i\leq m_i,\qquad m_i\in\{0,2,4\}.
\]
By \eqref{equ:radiation_local_symbol}
and Plancherel, and using \(H^{\frac{1}{2}}_{x,y}\hookrightarrow L^4_{x,y}\), we have
\[
 \begin{aligned}
 \|cT_{qb}(f,g)\|_{L^2_{x,y}}
 &\lesssim_c \sum_{j_1,j_2=0}^{4}
        \|T_{\partial_{\xi_1}^{j_1}\partial_{\xi_2}^{j_2}(qb)}(f_0,g_0)\|_{L^2_{x,y}}\\
 &\lesssim_c \|(\jap{\xi}^{\frac{1}{2}}|\widehat f_0|)*
                    (\jap{\xi}^{\frac{1}{2}}|\widehat g_0|)\|_{L^2_{\xi,p}}\\
 &\lesssim_c \|J_x^{\frac{1}{2}}(\rho f)\|_{H^{\frac{1}{2}}_{x,y}}
             \|J_x^{\frac{1}{2}}(\rho g)\|_{H^{\frac{1}{2}}_{x,y}}.
 \end{aligned}
\]
This gives \eqref{equ:radiation_bilinear_local}.

It is easy to see from Lemmas~\ref{lem:prelim_weights}
and~\ref{lem:prelim_spectral}(v), together with \eqref{equ:radiation_local_symbol}, that
the same estimates hold with \(M_j(D_x)\) or \(\overline{M_j}(D_x)\)
applied to either input or to the output.
\end{proof}

\section{Scattering of the radiation and decay of the internal mode in \texorpdfstring{$L^2_y$}{L2}} \label{sec:asymptotic}

We now study the asymptotic behavior of the two components
in \eqref{equ:intro_decomposition} using the global spacetime
bounds of Proposition~\ref{prop:global_spacetime}.
For the radiation, it remains to show that the quadratic
normal form correction tends to zero in the energy norm.
For the internal half Klein--Gordon wave  $f$, we combine the $L^4_{t,y}$
bound with an exterior energy estimate to prove decay
in $L^2_y$.

\subsection{Scattering of the radiation}
\label{subsec:asymptotic_scattering}

To prove that the normal form correction tends to zero in
the energy norm, we use the bilinear estimate
\eqref{equ:radiation_B_balanced_energy} together with the
following consequence of the free Strichartz estimate
\eqref{equ:prelim_free_strichartz} and the uniform continuity of the free flow.
\begin{lemma}\label{lem:asymptotic_linear_decay}
If $\Lambda g\in L^2_{x,y}$, then for $\sigma\in\{\pm1\}$,
\begin{equation}\label{equ:asymptotic_linear_decay}
    \lim_{t\to\infty}\|J^{\frac{1}{2}}e^{\ii\sigma t\Lambda}g\|_{L^4_{x,y}}=0.
\end{equation}
\end{lemma}
\begin{proof}
Set $w(t)=J^{\frac{1}{2}}e^{\ii\sigma t\Lambda}g$. By
\eqref{equ:prelim_free_strichartz}, we have
\[
    \|w\|_{L^4_{t,x,y}}\lesssim\|\Lambda g\|_{L^2_{x,y}}.
\]
By Sobolev embedding and unitarity,
\[
    \sup_t\|w(t+h)-w(t)\|_{L^4_{x,y}}
    \lesssim
    \|(e^{\ii\sigma h\Lambda}-1)g\|_{H^1_{x,y}}
    \longrightarrow0
    \qquad(h\to0),
\]
where the convergence follows from dominated convergence
on the Fourier side. Thus, given $\eps>0$, we may choose $h_0>0$ such that
\[
    \|w(t)-w(s)\|_{L^4_{x,y}}\leq\eps
    \qquad\text{for all }t\in\bbR,\ s\in[t,t+h_0].
\]
By the triangle inequality, averaging in $s$ over
$[t,t+h_0]$, and applying H\"older's inequality, we obtain
\[
    \begin{aligned}
    \|w(t)\|_{L^4_{x,y}}
    &\leq\eps+\frac{1}{h_0}
        \int_t^{t+h_0}\|w(s)\|_{L^4_{x,y}}\ud s\leq\eps+h_0^{-\frac{1}{4}}
        \left(\int_t^{t+h_0}\|w(s)\|_{L^4_{x,y}}^4\ud s
        \right)^{\frac{1}{4}}.
    \end{aligned}
\]
Since $h_0$ is independent of $t$ and $w\in L^4_{t,x,y}$,
letting $t\to\infty$ gives
\[
    \limsup_{t\to\infty}\|w(t)\|_{L^4_{x,y}}\leq\eps.
\]
The conclusion follows by letting $\eps\to0$.
\end{proof}

By this decay, the correction $\calB$ vanishes in energy along the
limiting free wave.

\begin{proposition} \label{prop:asymptotic_scattering}
    Let $u$ be the small odd energy solution of
    Proposition~\ref{prop:global_spacetime}. There exist profiles $U_{\sigma,+}$ with
    $\Lambda U_{\sigma,+}\in L^2_{x,y}$ and
    $U_{-,+}=\overline{U_{+,+}}$ such that
    \begin{equation} \label{equ:asymptotic_raw_scatter}
        \lim_{t\to\infty}
        \bigl\|\Lambda
        \bigl(U_\sigma(t)-e^{\ii\sigma t\Lambda}U_{\sigma,+}\bigr)
        \bigr\|_{L^2_{x,y}}=0.
    \end{equation}
    Consequently, there exists a real solution $v_+$ of the
    linearized equation in the continuous spectral subspace of $L$
    in the normal variable, with $\Pc v_+=v_+$, such that
    $E_0(v-v_+,\pt v-\pt v_+)\to0$ as $t\to\infty$.
\end{proposition}
\begin{proof}
    \emph{Scattering of the corrected radiation.} 
    In equation~\eqref{equ:radiation_nf_evolution}, $F_1+3\Qloc$, $F_2$, and
    $F_3+\calC_\sigma$ belong to the three source spaces of
    Proposition~\ref{prop:bootstrap_linear} on $[1,\infty)$. This follows
    from \eqref{equ:radiation_Q_Y}, \eqref{equ:radiation_C_R},
    \eqref{equ:radiation_P_total} and \eqref{equ:radiation_F_source}
    with the global bounds of Proposition~\ref{prop:global_spacetime}.
    For $t_2\ge t_1\ge T\ge1$, Duhamel's formula for the corrected radiation
    equation yields
    \[
       \big[\Lambda e^{-\ii\sigma t\Lambda}U_\sigma^\nf(t)\big]_{t_1}^{t_2}
       =-\frac{\ii\sigma}{2}\int_{t_1}^{t_2}e^{-\ii\sigma s\Lambda}
             (F_1+3\Qloc+F_2+F_3+\calC_\sigma)(s)\ud s .
    \]
    Apply unitarity to $F_1+3\Qloc$ and the two estimates in
    \eqref{equ:prelim_dual} to $F_2$ and $F_3+\calC_\sigma$ on
    $[t_1,t_2]$. With $I_T=[T,\infty)$ this gives
    \begin{align*}
       \big\|[\Lambda e^{-\ii\sigma t\Lambda}U_\sigma^\nf(t)]_{t_1}^{t_2}
         \big\|_{L^2_{x,y}}
       &\lesssim \|F_1+3\Qloc\|_{L^1_t(I_T;L^2_{x,y})}
               +\|\rho^{-1}J_y^{\frac{1}{2}}F_2\|_{L^2_{t,x,y}(I_T\times\bbR^2)}\\
       &\quad+\|J^{\frac{1}{2}}(F_3+\calC_\sigma)\|_{L^{\frac{4}{3}}_{t,x,y}(I_T\times\bbR^2)}
       \longrightarrow0 \qquad(T\to\infty).
    \end{align*}
    Absolute continuity of the three integrals gives a limit
    $U_{\sigma,+}=\lim_{t\to\infty}e^{-\ii\sigma t\Lambda}
    U_\sigma^\nf(t)$ in $H^1_{x,y}$. By unitarity,
    \[
       \|\Lambda(U_\sigma^\nf(t)-e^{\ii\sigma t\Lambda}U_{\sigma,+})\|_{L^2_{x,y}}
       =\|\Lambda(e^{-\ii\sigma t\Lambda}U_\sigma^\nf(t)-U_{\sigma,+})\|_{L^2_{x,y}}
       \longrightarrow0.
    \]

    \medskip
    \noindent\emph{Recovery of the radiation.}
    Put $\ell_\sigma(t)=e^{\ii\sigma t\Lambda}U_{\sigma,+}$ and $\ell=(\ell_+,\ell_-)$. By Lemma~\ref{lem:asymptotic_linear_decay} and the balanced estimate \eqref{equ:radiation_B_balanced_energy}, we have
    \begin{equation}\label{equ:asymptotic_correction_decay}
        \|\Lambda\calB_\sigma(\ell(t),\ell(t))\|_{L^2_{x,y}}
        \lesssim\|J^{\frac{1}{2}}\ell(t)\|_{L^4_{x,y}}^2
        \longrightarrow0.
    \end{equation}
By unitarity, the convergence of the corrected profiles and
\eqref{equ:radiation_B_energy_product}, we have
\[
    \begin{aligned}
    \|\Lambda\ell(t)\|_{L^2_{x,y}}
    &=\lim_{s\to\infty}\|\Lambda U^\nf(s)\|_{L^2_{x,y}}\leq\sup_{s\geq1}
    \left(\|\Lambda U(s)\|_{L^2_{x,y}}
    +C\|\Lambda U(s)\|_{L^2_{x,y}}^2\right)
    \lesssim\eps_0.
    \end{aligned}
\]
Since $U^\nf=U+\calB(U,U)$, writing
\[
    \calB(U,U)-\calB(\ell,\ell)
    =\calB(U-\ell,U)+\calB(\ell,U-\ell)
\]
and using \eqref{equ:radiation_B_energy_product} again, we obtain
\begin{align*}
    \|\Lambda(U-\ell)\|_{L^2_{x,y}}
    &\leq \|\Lambda(U^\nf-\ell)\|_{L^2_{x,y}}
    +\|\Lambda\calB(\ell,\ell)\|_{L^2_{x,y}}+C\eps_0\|\Lambda(U-\ell)\|_{L^2_{x,y}}.
\end{align*}
For $\eps_0$ sufficiently small, we absorb the last term
into the left-hand side and obtain
\[
    \|\Lambda(U-\ell)\|_{L^2_{x,y}}
    \leq 2\|\Lambda(U^\nf-\ell)\|_{L^2_{x,y}}
    +2\|\Lambda\calB(\ell,\ell)\|_{L^2_{x,y}}
    \longrightarrow0
\]
as $t\to\infty$, by the scattering of $U^\nf$ and
\eqref{equ:asymptotic_correction_decay}.
This proves \eqref{equ:asymptotic_raw_scatter}. Conjugation symmetry is preserved,
    so $U_{-,+}=\overline{U_{+,+}}$. The profiles are odd in $x$
    because the odd subspace is closed in $H^1_{x,y}$. By the
    intertwining identities $BW=W\Lambda$ and $\Pc W=W$ on the odd
    subspace, the real function $v_+=W(\ell_++\ell_-)$ satisfies
    $\partial_t^2v_++B^2v_+=0$ and $\Pc v_+=v_+$. In the original
    energy variables we have
    \begin{align*}
        v-v_+&=W[(U_+-\ell_+)+(U_--\ell_-)],\\
        \pt v-\pt v_+
        &=\ii W\Lambda[(U_+-\ell_+)-(U_--\ell_-)],\\
        E_0(v-v_+,\pt v-\pt v_+)
        &\lesssim\sum_{\sigma=\pm}
        \|\Lambda(U_\sigma-\ell_\sigma)\|_{L^2_{x,y}}
        \longrightarrow0
    \end{align*}
as desired.    
\end{proof}

\subsection{Decay of the internal mode in \texorpdfstring{$L^2_y$}{L2}}
\label{subsec:asymptotic_mass}

We adapt Matsumura's argument~\cite[Section~1.1, proof of Theorem~1]{matsumura}
to data without compact support. The key is to show that the $L^2_y$ mass
of $f$ outside $|y|\le R+t-1$ is uniformly small for large $R$.

\begin{proposition} \label{prop:asymptotic_mass}
    For the solution of Proposition~\ref{prop:global_spacetime}, the
    internal half Klein--Gordon wave $f$ and the Cauchy data $(a,\pt a)$ satisfy
    \begin{equation} \label{equ:asymptotic_f_subenergy}
        \begin{gathered}
        \lim_{t\to\infty}\|f(t)\|_{L^2_y}=0,\\
        \lim_{t\to\infty}\bigl(\|a(t)\|_{H^{1-\delta}_y}
          +\|\pt a(t)\|_{H^{-\delta}_y}\bigr)=0
          \qquad(0<\delta<1).
        \end{gathered}
    \end{equation}
\end{proposition}

\begin{proof}
\noindent\emph{Step 1. Convergence of the $L^2_y$ norm.}
On $[1,\infty)$, the bounds \eqref{equ:bootstrap_internal_radiation_sizes}
and \eqref{equ:bootstrap_global_spacetime}, together with
Corollary~\ref{cor:internal_reconstruction} and Lemma~\ref{lem:internal_forcing}, give
\[
 f,z\in L^4_{t,y}\cap L^\infty_tH^1_y,\qquad
 N_z\in L^{\frac{4}{3}}_{t,y},\qquad H_z\in L^1_tH^1_y.
\]
By \eqref{equ:internal_Fz}, $\pt z\in L^2_{\mathrm{loc}}([1,\infty);L^2_y)$,
so $\|z(t)\|_{L^2_y}^2$ is locally absolutely continuous.
Pairing \eqref{equ:internal_z_forcing} with $z$ and taking real parts,
we obtain
\[
 \int_1^\infty\left|\frac{\ud}{\ud t}\|z(t)\|_{L^2_y}^2\right|\ud t
 \lesssim \|z\|_{L^4_{t,y}}\|N_z\|_{L^{\frac{4}{3}}_{t,y}}
       +\|z\|_{L^\infty_tL^2_y}\|H_z\|_{L^1_tL^2_y}<\infty.
\]
Thus $\|z(t)\|_{L^2_y}$ has a limit.

To transfer this limit to $f$, observe that
$N_a\in L^\infty_tL^2_y$. Hence $\pt f\in L^\infty_tL^2_y$ by
\eqref{equ:prelim_f_equation}. Interpolating the resulting Lipschitz
bound in $L^2_y$ with the uniform $H^1_y$ bound shows that $f$ is
uniformly continuous in $L^4_y$. Since $f\in L^4_{t,y}$, we have
$\|f(t)\|_{L^4_y}\to0$, and \eqref{equ:internal_scalar_Q} gives
\[
 \|f(t)-z(t)\|_{L^2_y}\lesssim\|f(t)\|_{L^4_y}^2\longrightarrow0.
\]

\medskip
\noindent\emph{Step 2. Exterior estimate.}
Write $D_R(t)=\{y:|y|>R+t-1\}$. Choose a smooth cutoff $\chi_R(y)$
equal to zero on $|y|\le R-1$ and to one on $|y|\ge R$, with
$0\le\chi_R\le1$ and $|\chi_R'|\lesssim1$. The truncated data
$(\chi_R u(1),\chi_R\pt u(1))$ remain odd in $x$ and satisfy
\[
 \eta(R):=E_0(\chi_Ru(1),\chi_R\pt u(1))\longrightarrow0
 \qquad(R\to\infty).
\]
For large $R$, Proposition~\ref{prop:prelim_energy} gives a solution
$u_R$ with these data and $\sup_{t\ge1}E_0(u_R(t),\pt u_R(t))\lesssim\eta(R)$.
By finite propagation speed, $u_R=u$ for $y\in D_R(t)$.
Indeed, for smooth data the difference solves a linear wave equation
with a bounded potential on each finite time interval and has zero
Cauchy data on $|y|>R$. Approximating the original data by smooth odd
data and applying the same cutoff, we obtain the assertion by continuous
dependence in the energy space. Projecting onto $Y$ yields
\begin{equation}\label{equ:asymptotic_a_tail}
 \|a(t)\|_{L^2(D_R(t))}+\|\pt a(t)\|_{L^2(D_R(t))}
 \lesssim\eta(R).
\end{equation}

To pass to $f$, let $\calK_\mu$ be the convolution kernel of
$\omega(D_y)^{-1}$. It is the integral in $x$ of the kernel of
$(\mu^2-\Delta_{x,y})^{-1/2}$, since this integration sets the
$x$-frequency to zero. By scaling the kernel formula in the proof of
Lemma~\ref{lem:prelim_weights}, we obtain, for $X=(x,y)$ and $r\ge0$,
\[
 \|\calK_\mu\|_{L^1(|y|>r)}
 =\int_{|y|>r}\int_\bbR\frac{e^{-\mu|X|}}{2\pi|X|}\ud x\ud y
 \le\int_{|X|>r}\frac{e^{-\mu|X|}}{2\pi|X|}\ud X
 =\mu^{-1}e^{-\mu r}.
\]
If $y\in D_{2R}(t)$ and $|s|\le R$, then $y-s\in D_R(t)$.
We split the convolution $\calK_\mu*\pt a$ at $|s|=R$. By Young's
inequality, \eqref{equ:prelim_f}, \eqref{equ:prelim_low_energy}, and
\eqref{equ:asymptotic_a_tail}, we obtain
\begin{equation}\label{equ:asymptotic_f_tail}
 \sup_{t\ge1}\|f(t)\|_{L^2(D_{2R}(t))}
 \lesssim_\mu \eta(R)+\eps_0 e^{-\mu R}\longrightarrow0
 \qquad(R\to\infty).
\end{equation}

\medskip
\noindent\emph{Step 3. Vanishing of the limit.}
If $\lim_{t\to\infty}\|f(t)\|_{L^2_y}>0$, then by
\eqref{equ:asymptotic_f_tail} we can fix $R$ so large that, for all
sufficiently large $t$,
\[
 0<c\le\int_{|y|\le 2R+t-1}|f(t,y)|^2\ud y
 \le [2(2R+t-1)]^{\frac{1}{2}}\|f(t)\|_{L^4_y}^2.
\]
Squaring gives $\|f(t)\|_{L^4_y}^4\ge c^2[2(2R+t-1)]^{-1}$, contradicting
$f\in L^4_{t,y}$. Thus $\|f(t)\|_{L^2_y}\to0$. By
\eqref{equ:prelim_f} and interpolation, for $0<\delta<1$,
\[
 \|a(t)\|_{H^{1-\delta}_y}+\|\pt a(t)\|_{H^{-\delta}_y}
 \lesssim_\mu\|f(t)\|_{H^{1-\delta}_y}
 \lesssim\eps_0^{1-\delta}\|f(t)\|_{L^2_y}^{\delta}\longrightarrow0.
\]
\end{proof}

By Proposition~\ref{prop:asymptotic_mass}, for each fixed $K$,
\[
 \int_{|p|\le K}\omega(p)^2|\widehat f(t,p)|^2\ud p
 \le(\mu^2+K^2)\|f(t)\|_{L^2_y}^2\longrightarrow0.
\]
Sections~\ref{sec:filtered} and~\ref{sec:energy_decay} control the high-frequency tail uniformly at large times.

\section{Frequency-localized estimates for the internal mode}
\label{sec:filtered}

In estimating the energy at high frequencies, we will use the
spacetime bound for $z^2$ in a stronger form. We need the
$L^2_tH^{\frac{1}{2}}_y$ bound to hold also for products with Fourier
multipliers on the individual factors, uniformly over the class
of multipliers specified below. To this end, we first derive an
$L^4_tB^{\frac{1}{4}}_{4,4}$ bound for $z$ from the estimate for $z^2$ and
Proposition~\ref{prop:internal_offdiag}.

Let $z=f-Q_2(f)$ be the corrected internal half-wave for the solution
in Proposition~\ref{prop:global_spacetime}. We first work on
$I=[1,T]$. By \eqref{equ:internal_L4_comparison},
\eqref{equ:internal_reconstruction}, and \eqref{equ:bootstrap_global_spacetime},
\begin{equation}\label{eq:zbase}
 \begin{aligned}
 \|z^2\|_{L^2_t(I;H^{\frac{1}{2}}_y)}
 &\lesssim \|f^2\|_{L^2_t(I;H^{\frac{1}{2}}_y)}
             +\eps_0\|f\|_{L^4_{t,y}(I\times\bbR)}^2
 \lesssim\eps_0,\\
 \|z\|_{L^\infty_t(I;H^1_y)}&\lesssim\eps_0.
 \end{aligned}
\end{equation}
The global bound \eqref{equ:bootstrap_global_spacetime} also gives
\[
 \|f\|_{L^4_{t,y}(I\times\bbR)}^2
 +\|\rho v\|_{L^2_t(I;L^2_xH^{\frac{1}{2}}_y)}
 +\|v\|_{L^4_t(I;W^{\frac{1}{2},4}_{x,y})}\lesssim\eps_0,
\]
where we used \eqref{equ:bootstrap_internal_radiation_sizes} for the
two radiation norms. For the forcing terms in
\eqref{equ:internal_z_forcing}, we use
\eqref{equ:internal_radiation_remainder}, \eqref{equ:internal_Hz}, and
\eqref{equ:internal_Nz} to obtain
\begin{equation}\label{eq:zforcing}
 \begin{aligned}
 \|N_z\|_{L^{\frac{4}{3}}_{t,y}(I\times\bbR)}
     \|z\|_{L^4_{t,y}(I\times\bbR)}
 &\lesssim \|f\|_{L^4_{t,y}(I\times\bbR)}^4+
     \|f\|_{L^4_{t,y}(I\times\bbR)}^2
     \|\rho v\|_{L^2_t(I;L^2_xH^{\frac{1}{2}}_y)}
 \lesssim\eps_0^2,\\
 \|H_z\|_{L^1_t(I;H^1_y)}
 &\lesssim (1+\eps_0)\eps_0^2+\eps_0^3
 \lesssim\eps_0^2.
 \end{aligned}
\end{equation}
In the first line we used $\|z\|_{L^4_{t,y}}\lesssim\|f\|_{L^4_{t,y}}$
from \eqref{equ:internal_L4_comparison}. The constants are independent
of $T$. Restriction and monotone convergence extend these bounds to
every interval $I\subset[1,\infty)$.

Let $\mathcal M$ be the class of smooth, possibly complex-valued symbols
satisfying
\begin{equation}
 \max_{0\le j\le32}\sup_{p\in\mathbb R}
       \langle p\rangle^j|m^{(j)}(p)|\le C,
 \label{eq:mclass}
\end{equation}
where $C$ is a fixed constant. If $\frac{m}{C}\in\mathcal M$ for some $C>0$, the same estimates
apply to $m$ by rescaling. 
We use the symbol $m_d$ and the decomposition into $b_d$ and $b_o$ from
Subsection~\ref{subsec:internal_square_decomposition}.

\subsection{Besov estimates for the internal wave}
\label{subsec:filtered_besov}

Let $P_0$ be the low-frequency projection and $P_n$, $n\ge1$,
the dyadic blocks supported where $|p|\sim2^n$. Our inhomogeneous Besov norm is
\begin{equation}
 \|u\|_{B^{\frac{1}{4}}_{4,4}(\bbR_y)}^4
 :=\|P_0u\|_{L^4_y}^4+
       \sum_{n\ge1}2^n\|P_n u\|_{L^4_y}^4.
 \label{eq:besov_norm}
\end{equation}
The multiplier $m(D_y)$ commutes with the dyadic projections and is
uniformly bounded on $L^4_y$ by \eqref{eq:mclass}. Thus
\begin{equation}\label{eq:filtered_Besov_multiplier}
 \|m(D_y)u\|_{L^4_t(I;B^{\frac{1}{4}}_{4,4}(\bbR_y))}
 \lesssim\|u\|_{L^4_t(I;B^{\frac{1}{4}}_{4,4}(\bbR_y))}
 \qquad(m\in\mathcal M).
\end{equation}

\begin{proposition}\label{prop:besov}
The corrected internal half-wave satisfies
\begin{equation}
 \|z\|_{L^4_t(I;B^{\frac{1}{4}}_{4,4}(\bbR_y))}\lesssim\eps_0^{\frac{1}{2}}.
 \label{eq:besov_z}
\end{equation}
\end{proposition}

\begin{proof}

\emph{Step 1. A fractional coercivity estimate.}
We prove that, for  $u\in H^1_y$,
\[
    \|u\|_{\dot B^{\frac{1}{4}}_{4,4}(\bbR_y)}^4
    \lesssim
    \Re\int_\bbR (|D_y|u)\bar u|u|^2\ud y.
\]

Let $\dot P_j$ be the homogeneous Littlewood--Paley
projections with convolution kernels
$\kappa_j(s)=2^j\kappa(2^js)$, where $\kappa$ is a
Schwartz function with zero integral.
Writing $\delta_s u(y)=u(y-s)-u(y)$, we have
\[
    \dot P_j u(y)=\int_\bbR\kappa_j(s)\delta_s u(y)\ud s.
\]
By H\"older's inequality and
$\|\kappa_j\|_{L^1_y}=\|\kappa\|_{L^1_y}$,
\[
    \|\dot P_j u\|_{L^4_y}^4
    \lesssim\int_\bbR|\kappa_j(s)|
        \|\delta_s u\|_{L^4_y}^4\ud s.
\]
Since
\[
    \sum_{j\in\bbZ}2^j|\kappa_j(s)|
    \lesssim
    \sum_{j\in\bbZ}\frac{2^{2j}}{(1+2^j|s|)^3}
    \lesssim |s|^{-2},
\]
where we split the sum at $2^j|s|=1$, it follows that
\[
    \begin{aligned}
    \|u\|_{\dot B^{\frac{1}{4}}_{4,4}(\bbR_y)}^4
    &=\sum_{j\in\bbZ}2^j\|\dot P_j u\|_{L^4_y}^4\lesssim\int_\bbR
        \frac{\|\delta_s u\|_{L^4_y}^4}{s^2}\ud s.
    \end{aligned}
\]

We next use Plancherel's theorem to express the last
integral in terms of $|D_y|$.
For $p\neq0$, a change of variables and Plancherel's
theorem give
\[
    \begin{aligned}
    \int_\bbR\frac{|1-e^{-\ii ps}|^2}{s^2}\ud s
    &=|p|\int_\bbR
        \left|\frac{1-e^{-\ii r}}{\ii r}\right|^2\ud r=|p|\int_\bbR
        \left|\int_0^1e^{-\ii rx}\ud x\right|^2\ud r=2\pi|p|.
    \end{aligned}
\]
The identity also holds at $p=0$.
Thus, for $u,w\in H^1_y$, using
$\widehat{\delta_s u}(p)=(e^{-\ii ps}-1)\widehat u(p)$,
we obtain
\[
    \begin{aligned}
    \int_\bbR (|D_y|u)\bar w\ud y
    &=\int_\bbR|p|\widehat u(p)
        \overline{\widehat w(p)}\ud p\\
    &=\frac{1}{2\pi}\int_\bbR\frac{1}{s^2}
        \int_\bbR |1-e^{-\ii ps}|^2
        \widehat u(p)\overline{\widehat w(p)}
        \ud p\ud s\\
    &=\frac{1}{2\pi}\int_\bbR\frac{1}{s^2}
        \int_\bbR\delta_s u(y)
        \overline{\delta_s w(y)}\ud y\ud s.
    \end{aligned}
\]
The interchange of integrals is justified by
\[
    \begin{aligned}
    &\int_\bbR\int_\bbR
      \frac{|1-e^{-\ii ps}|^2}{s^2}
      |\widehat u(p)||\widehat w(p)|\ud p\ud s=2\pi\int_\bbR
        |p||\widehat u(p)||\widehat w(p)|\ud p\leq 2\pi
        \|u\|_{\dot H^{\frac{1}{2}}_y}
        \|w\|_{\dot H^{\frac{1}{2}}_y}.
    \end{aligned}
\]

Since $u|u|^2\in H^1_y$, we may take $w=u|u|^2$
in the preceding identity. For any $a,b\in\bbC$,
\[
    \begin{aligned}
    \Re\bigl[(a-b)\overline{a|a|^2-b|b|^2}\bigr]
    &=\frac{1}{2}(|a|^2+|b|^2)|a-b|^2+\frac{1}{2}(|a|^2-|b|^2)^2\geq\frac{1}{4}|a-b|^4.
    \end{aligned}
\]
Applying this inequality with $a=u(y-s)$ and $b=u(y)$,
we deduce that
\[
    \begin{aligned}
    \Re\int_\bbR (|D_y|u)\bar u|u|^2\ud y
    &=\frac{1}{2\pi}\int_\bbR\frac{1}{s^2}
        \int_\bbR\Re\bigl[
        \delta_s u\,\overline{\delta_s(u|u|^2)}
        \bigr]\ud y\ud s\geq\frac{1}{8\pi}\int_\bbR
        \frac{\|\delta_s u\|_{L^4_y}^4}{s^2}\ud s\gtrsim\|u\|_{\dot B^{\frac{1}{4}}_{4,4}(\bbR_y)}^4.
    \end{aligned}
\]
\medskip
\noindent\emph{Step 2. Squares with one-sided Fourier support.}
Suppose that $h\in H^1_y$ has Fourier support in one closed half-line.
For two frequencies in this half-line, we have
$|k+\ell|=|k|+|\ell|$. The Fourier product formula consequently gives
$|D_y|(h^2)=2h|D_y|h$ in $L^2_y$, and hence
\[
 \begin{aligned}
 \Re\int_\bbR(|D_y|h)\bar h|h|^2\ud y
 &=\frac{1}{2}\Re\int_\bbR|D_y|(h^2)\overline{h^2}\ud y
 =\frac{1}{2}\|h^2\|_{\dot H^{\frac{1}{2}}_y}^2.
 \end{aligned}
\]
Combining this identity with Step~1 and including the low-frequency
term $\|h\|_{L^4_y}^4=\|h^2\|_{L^2_y}^2$, we obtain
\[
\|h\|_{B^{\frac{1}{4}}_{4,4}(\bbR_y)}^4
 \lesssim \|h\|_{L^4_y}^4+\|h\|_{\dot B^{\frac{1}{4}}_{4,4}(\bbR_y)}^4
 \lesssim \|h^2\|_{H^{\frac{1}{2}}_y}^2.
\]
On a bounded interval $I$, let $P_+$ and $P_-$ denote the
projections onto positive and negative spatial frequencies,
\[
 P_+=\mathbf1_{(0,\infty)}(D_y),\qquad
 P_-=\mathbf1_{(-\infty,0)}(D_y),\qquad S=P_+-P_- .
\]
These projections are bounded on $H^1_y$ by Plancherel's theorem and
on $L^4_y$ by the Hilbert transform estimate. Apply the one-sided bound
to $P_+z$ and $P_-z$ at each time, use the triangle inequality,
and integrate the resulting fourth-power bound in time. This gives
\begin{equation}
 \begin{aligned}
 \|z\|_{L^4_t(I;B^{\frac{1}{4}}_{4,4}(\bbR_y))}^2
 &\lesssim\left(
       \|(P_+z)^2\|_{L^2_t(I;H^{\frac{1}{2}}_y)}^2+
       \|(P_-z)^2\|_{L^2_t(I;H^{\frac{1}{2}}_y)}^2
       \right)^{\frac{1}{2}}\\
 &=\|z^2-2(P_+z)(P_-z)\|_{L^2_t(I;H^{\frac{1}{2}}_y)}\\
 &\le\|z^2\|_{L^2_t(I;H^{\frac{1}{2}}_y)}
       +2\|(P_+z)(P_-z)\|_{L^2_t(I;H^{\frac{1}{2}}_y)}.
 \end{aligned}
 \label{eq:besov_cross_reduction}
\end{equation}
In the middle equality we used that $(P_+z)^2$ and $(P_-z)^2$ have
disjoint Fourier supports.

\medskip
\noindent\emph{Step 3. Opposite-sign frequency interactions.}
Symmetry of $m_d$ and the identities $z\pm Sz=2P_\pm z$ give
\[
 b_o(z)-b_o(Sz)=T_{1-m_d}(z+Sz,z-Sz)
               =4T_{1-m_d}(P_+z,P_-z).
\]
Since $T_1(u,v)=uv$, it follows that
\[
 (P_+z)(P_-z)
 =T_{m_d}(P_+z,P_-z)
       +\frac{1}{4}\bigl(b_o(z)-b_o(Sz)\bigr).
\]
On the support of $m_d$ with $k\ge0\ge\ell$, the cutoff property
following \eqref{equ:internal_pair_identity} gives
\[
 |k|+|\ell|=|k-\ell|\le2c_2\langle k+\ell\rangle
 \le2c_2(1+|k|+|\ell|).
\]
Since $c_2<\frac{1}{4}$, both input frequencies are bounded. After inserting
smooth compactly supported cutoffs on the inputs, the symbol
$\langle k+\ell\rangle^{\frac{1}{2}}m_d(k,\ell)$ has an integrable kernel.
The $L^4_y$ bounds for $P_\pm$ therefore give
\[
 \|T_{m_d}(P_+z,P_-z)\|_{L^2_tH^{\frac{1}{2}}_y}
 \lesssim\|z\|_{L^4_{t,y}(I\times\mathbb R)}^2
 =\|z^2\|_{L^2_{t,y}(I\times\mathbb R)}
 \le\|z^2\|_{L^2_tH^{\frac{1}{2}}_y}.
\]
For the two off-diagonal terms, $S$ commutes with the linear flow, and
\[
 (\partial_t-\ii\omega(D_y))Sz
 =\omega(D_y)^{-1}SN_z+SH_z.
\]
On bounded $I$, \eqref{equ:internal_Nz} implies
$N_z\in L^1_t(I;L^{\frac{4}{3}}_y)$. The operator $S$ is bounded on
$H^1_y$, $L^4_y$, and $L^{\frac{4}{3}}_y$, so Proposition~\ref{prop:internal_offdiag}
applies to both $z$ and $Sz$. In \eqref{equ:internal_offdiag}, the
supremum of the $H^1_y$ norm is $O(\eps_0)$ by \eqref{eq:zbase}, and
H\"older's inequality and \eqref{eq:zforcing} bound the forcing integral
and the $L^1_tH^1_y$ norm by $C\eps_0^2$. Consequently,
\[
 \|b_o(z)\|_{L^2_tH^{\frac{1}{2}}_y}+\|b_o(Sz)\|_{L^2_tH^{\frac{1}{2}}_y}
 \lesssim(\eps_0^4+\eps_0^2\eps_0^2+\eps_0^3\eps_0^2)^{\frac{1}{2}}
 \lesssim\eps_0^2.
\]
Therefore 
\[
 \|(P_+z)(P_-z)\|_{L^2_tH^{\frac{1}{2}}_y}
 \lesssim\|z^2\|_{L^2_tH^{\frac{1}{2}}_y}+\eps_0^2\lesssim\eps_0.
\]
Substitution into \eqref{eq:besov_cross_reduction} proves
\eqref{eq:besov_z} on bounded intervals. Monotone convergence gives
the same estimate on unbounded intervals.
\end{proof}

\subsection{Bilinear estimates with Fourier multipliers}
\label{subsec:filtered_squares}

For the near-diagonal part, large output frequencies
correspond to inputs of comparable dyadic scales.
We distribute the half derivative equally between the
two factors and use the Besov estimate \eqref{eq:besov_z}.
For the off-diagonal part, we apply
Proposition~\ref{prop:internal_offdiag} to $m(D_y)z$,
using the fact that $m(D_y)$ commutes with
$\pt-\ii\omega(D_y)$.

\begin{proposition}\label{prop:filtered}
The corrected internal half-wave satisfies
\begin{equation}
 \sup_{m\in\mathcal M}
       \|(m(D_y)z)^2\|_{L^2_t(I;H^{\frac{1}{2}}_y)}
 \lesssim \eps_0.
 \label{eq:filtered}
\end{equation}
The same bound holds for the product $(m_1(D_y)z)(m_2(D_y)z)$, with
$m_1,m_2\in\mathcal M$ and with either or both factors conjugated.
\end{proposition}

\begin{proof}
\emph{The off-diagonal term.}
Fix a bounded interval $I$ and $m\in\mathcal M$. Applying $m(D_y)$
to \eqref{equ:internal_z_forcing}, we obtain
\[
 (\partial_t-\ii\omega(D_y))m(D_y)z
 =\omega(D_y)^{-1}m(D_y)N_z+m(D_y)H_z.
\]
The uniform multiplier bounds on $H^1_y$, $L^{\frac{4}{3}}_y$, and $L^4_y$
carry \eqref{eq:zbase} and \eqref{eq:zforcing} over to the inputs of
\eqref{equ:internal_offdiag}. Proposition~\ref{prop:internal_offdiag}
therefore gives
\[
 \|b_o(m(D_y)z)\|_{L^2_tH^{\frac{1}{2}}_y}\lesssim\eps_0^2.
\]

\medskip
\noindent\emph{The near-diagonal term.}
Write $b_d(m(D_y)z)=T_a(z,z)$, where $a(k,\ell)=m_d(k,\ell)m(k)m(\ell)$.
Since
\[
 T_a(f,g)=T_{m_d}\bigl(m(D_y)f,m(D_y)g\bigr)
\]
and $m(D_y)$ is uniformly bounded on $L_y^4$, it suffices to prove the
$L_y^4\times L_y^4\to L_y^2$ bound for $T_{m_d}$.

Write $p=k+\ell$, $r=\frac{k-\ell}{2}$, and $m_d(k,\ell)=\theta(\Psi(p,r))$, where
$\Psi(p,r)=\Omega_2(p)(h(p,r)-\Omega_2(p))$ by
\eqref{equ:internal_filter}. Changing variables in the Taylor formula
following \eqref{equ:internal_pair_identity} gives
\[
 \Psi(p,r)=\Omega_2(p)r^2\int_0^1(1-s)
 \left[\omega''\!\left(\frac{p}{2}+sr\right)
       +\omega''\!\left(\frac{p}{2}-sr\right)\right]\ud s.
\]
On the support of $m_d$, $|r|\le c_2\langle p\rangle$ with $c_2<\frac{1}{4}$,
so $\langle \frac{p}{2}\pm sr\rangle\sim\langle p\rangle$ for $0\le s\le1$.
Since $|\Omega_2^{(j)}(p)|\lesssim_j\langle p\rangle^{1-j}$ and
$|\omega^{(j+2)}(q)|\lesssim_j\langle q\rangle^{-3-j}$, the product rule
gives $|\partial_p^\alpha\partial_r^\beta\Psi|\lesssim_{\alpha,\beta}
\langle p\rangle^{-\alpha-\beta}$ there. The chain rule and
$\langle p\rangle\sim 1+|k|+|\ell|$ on this support give
\[
 |\partial_k^\alpha\partial_\ell^\beta m_d(k,\ell)|
 \lesssim_{\alpha,\beta}(1+|k|+|\ell|)^{-\alpha-\beta}.
\]
By the Coifman--Meyer theorem, $T_{m_d}$ is bounded from
$L^4_y\times L^4_y$ to $L^2_y$, and the same bound follows
for $T_a$.

For $|p|$ sufficiently large on the support of $m_d$, the relations
$k=\frac{p}{2}+r$ and $\ell=\frac{p}{2}-r$ give
\[
 \operatorname{sgn}k=\operatorname{sgn}\ell=\operatorname{sgn}p,
 \qquad |k|\sim|\ell|\sim|p|.
\]
Choose a fixed $n_0$ so that this holds on the output blocks
$P_n$ for $n\ge n_0$. The comparability of $|k|,|\ell|,|p|$ gives
a fixed integer $C$ such that
\[
 P_n b_d(m(D_y)z)
 =\sum_{\substack{|i-n|\le C\\|j-n|\le C}}
       P_n T_{a}(P_i z,P_j z),\qquad n\ge n_0.
\]
By the bilinear estimate for $T_a$ and H\"older's inequality in time,
\[
 \|P_nT_a(P_i z,P_j z)\|_{L^2_{t,y}}
 \lesssim\|P_i z\|_{L^4_{t,y}}\|P_j z\|_{L^4_{t,y}}.
\]
Since $2^i\sim2^j\sim2^n$ in the sum, the inequality
$2A^2B^2\le A^4+B^4$ and the finite overlap of the index sets give
\[
  \sum_{n\ge n_0}2^n\|P_n b_d(m(D_y)z)\|_{L^2_{t,y}}^2
   \lesssim\sum_{i\ge0}2^i\|P_i z\|_{L^4_{t,y}}^4 .
\]
Let $P_{\rm low}$ be a smooth output cutoff covering the blocks below
$n_0$. On its support the $H^{\frac{1}{2}}_y$ norm is bounded by a fixed
multiple of the $L^2_y$ norm, so the bound for $T_a$ yields
\[
 \|P_{\rm low}b_d(m(D_y)z)\|_{L^2_tH^{\frac{1}{2}}_y}
 \lesssim\|z\|_{L^4_{t,y}}^2.
\]
Littlewood--Paley orthogonality and \eqref{eq:besov_norm} now yield
\[
  \|b_d(m(D_y)z)\|_{L^2_tH^{\frac{1}{2}}_y}
   \lesssim\|z\|_{L^4_t B^{\frac{1}{4}}_{4,4}(\bbR_y)}^2
             +\|z^2\|_{L^2_{t,y}}
   \lesssim\eps_0
\]
by \eqref{eq:besov_z} and \eqref{eq:zbase}. Adding the off-diagonal
bound proves \eqref{eq:filtered} on bounded intervals, and monotone
convergence gives the bound on unbounded intervals.

For $u=m_1(D_y)z$ and $v=m_2(D_y)z$, the polarization identities
\[
 4uv=(u+v)^2-(u-v)^2,\qquad
 4u\bar v=\sum_{r=0}^3\ii^r|u+\ii^r v|^2
\]
reduce the mixed products to squares of waves with symbols in
$2\mathcal M$. Since $|w|^2=|w^2|$, the difference characterization of
$H^{\frac{1}{2}}_y$ gives
\[
    \||w|^2\|_{H^{\frac{1}{2}}_y}
    \lesssim\|w^2\|_{H^{\frac{1}{2}}_y}.
\]
The remaining sign choices follow by complex conjugation.
\end{proof}

\subsection{Spacetime estimates for the quadratic normal form}
\label{subsec:filtered_normal_form}

On dyadic input scales $2^i$ and $2^j$, the symbol
$n_{\sigma\tau}$ is bounded by $C2^{-|i-j|}$.
This decay allows us to control the $L^2_tH^{\frac{1}{2}}_y$
norm of the quadratic normal form by the Besov norms
of its inputs. We will use this estimate in
\eqref{eq:eightone} and \eqref{eq:filteredQ} of
Section~\ref{sec:energy_decay}.

\begin{lemma}\label{lem:Qspace}
For $g,h\in B^{\frac{1}{4}}_{4,4}(\bbR_y)$, $\sigma,\tau\in\{1,-1\}$,
and $m_1,m_2\in\mathcal M$, we have
\begin{equation}
\|T_{n_{\sigma\tau}}(m_1(D_y)g,m_2(D_y)h)\|_{H^{\frac{1}{2}}_y}
 \lesssim\|g\|_{B^{\frac{1}{4}}_{4,4}(\bbR_y)}\|h\|_{B^{\frac{1}{4}}_{4,4}(\bbR_y)}.
 \label{eq:Qbilinear}
\end{equation}
Moreover, for $z=f-Q_2(f)$ and sufficiently small $\eps_0$,
\begin{equation}
 \begin{aligned}
 &\|Q_2(f)\|_{L^2_t(I;H^{\frac{1}{2}}_y)}
  +\sup_{m\in\mathcal M}\|Q_2(m(D_y)z)\|_{L^2_t(I;H^{\frac{1}{2}}_y)}\\
 &\qquad\lesssim\|z\|_{L^4_t(I;B^{\frac{1}{4}}_{4,4}(\bbR_y))}^2
 \lesssim \eps_0.
 \end{aligned}
 \label{eq:Qall}
\end{equation}
\end{lemma}

\begin{proof}
Let $P_i$, $i\ge0$, be the inhomogeneous dyadic projections in
\eqref{eq:besov_norm}, chosen with real, even symbols.

With $p=k+\ell$, factor $\frac{\omega(k)\omega(\ell)}{R}$ out of
\eqref{equ:internal_cm_n} to write
\[
 n_{\sigma\tau}(k,\ell)
 =-\frac{\alpha\omega(k)\omega(\ell)}{2\mu^2R}
 \left[
  2\sigma\tau+\frac{2k\ell-\mu^2}{\omega(k)\omega(\ell)}
  +\frac{\sigma(2p\ell+\mu^2)}{\omega(p)\omega(\ell)}
  +\frac{\tau(2pk+\mu^2)}{\omega(p)\omega(k)}
 \right].
\]
Each summand in brackets is a linear combination of products of
$1$, $\omega(s)^{-1}$, and $s\omega(s)^{-1}$ evaluated at $k,\ell,p$.
By \eqref{equ:internal_cm_operator_factorization}, these factors act
as bounded input multipliers on $L^4_y$ and output multipliers on
$L^2_y$. They preserve dyadic input supports and commute with the
output projection. It thus suffices to estimate
$T_{\frac{\omega(k)\omega(\ell)}{R}}$. For $i\ge j$,
\[
 T_{\frac{\omega(k)\omega(\ell)}{R}}(P_i g,P_j h)
 =
 T_{\frac{\mu^2+k^2}{R}}
   \bigl(\omega(D_y)^{-1}P_i g,\omega(D_y)P_j h\bigr).
\]
Applying \eqref{equ:internal_cm_core_holder} with $P=\mu^2+k^2$ and
$(p_1,p_2,q)=(4,4,2)$ gives
\[
 \|T_{\frac{\omega(k)\omega(\ell)}{R}}(P_i g,P_j h)\|_{L^2_y}
 \lesssim\|\omega(D_y)^{-1}P_i g\|_{L^4_y}
          \|\omega(D_y)P_j h\|_{L^4_y}
 \lesssim 2^{j-i}\|P_i g\|_{L^4_y}\|P_j h\|_{L^4_y}.
\]
Here $\omega(D_y)^{\pm1}$ on the $i$th block has $L^4_y$ operator
bound $C2^{\pm i}$ by rescaling the localized symbol, including
the low block with $i=0$. For $j>i$ we use $P=\mu^2+\ell^2$ and
place $\omega(D_y)^{-1}$ on the second input. Since the output is
supported at frequencies at most $C2^{\max(i,j)}$, we obtain
\begin{equation}\label{eq:Qblock}
 \begin{aligned}
 \|P_qT_{n_{\sigma\tau}}(P_i g,P_j h)\|_{L_y^2}
 &\lesssim 2^{-|i-j|}\|P_i g\|_{L_y^4}\|P_j h\|_{L_y^4},\\
 P_qT_{n_{\sigma\tau}}(P_i g,P_j h)&=0
 \qquad(q>\max(i,j)+C).
 \end{aligned}
\end{equation}

For the contribution with $0\le i\le j$, Littlewood--Paley theory,
\eqref{eq:Qblock}, and weighted Cauchy--Schwarz give
\begin{equation}\label{eq:Qspace_pointwise}
\begin{aligned}
 &\left\|\sum_{0\le i\le j}T_{n_{\sigma\tau}}(P_i g,P_j h)\right\|_{H_y^{\frac{1}{2}}}^2
 \sim \sum_{q\ge0}2^q
    \left\|\sum_{0\le i\le j,\ q\le j+C}
    P_qT_{n_{\sigma\tau}}(P_i g,P_j h)\right\|_{L_y^2}^2\\
 &\quad\lesssim \sum_{q\ge0}2^q
    \left(\sum_{0\le i\le j,\ q\le j+C}
    2^{-(j-i)}\|P_i g\|_{L_y^4}\|P_j h\|_{L_y^4}\right)^2\\
 &\quad\lesssim \sum_{q\ge0}2^q
   \left(\sum_{0\le i\le j,\ q\le j+C}
     2^{-(j-i)}\,2^{-\frac{j-q}{2}}\right)
   \left(\sum_{0\le i\le j,\ q\le j+C}
     2^{-(j-i)}\,2^{\frac{j-q}{2}}\,
     \|P_i g\|_{L_y^4}^2\|P_j h\|_{L_y^4}^2\right)\\
 &\quad\lesssim \sum_{0\le i\le j}
   2^{-\frac{j-i}{2}}\,2^{\frac{i+j}{2}}\|P_i g\|_{L_y^4}^2\|P_j h\|_{L_y^4}^2\\
 &\quad\lesssim
   \left(\sum_{i\ge0}2^i\|P_i g\|_{L_y^4}^4\right)^{\frac{1}{2}}
   \left(\sum_{j\ge0}2^j\|P_j h\|_{L_y^4}^4\right)^{\frac{1}{2}}.
\end{aligned}
\end{equation}
For the last inequality, convolution by $2^{-\frac{|i-j|}{2}}$ is bounded
on $\ell^2$, and the two sequences are
$(2^{\frac{i}{2}}\|P_i g\|_{L^4_y}^2)_i$ and
$(2^{\frac{j}{2}}\|P_j h\|_{L^4_y}^2)_j$. Exchanging the inputs gives the same
bound for $j<i$. Applying the uniform $L_y^4$ bounds for $m_1(D_y)$
and $m_2(D_y)$ on each dyadic block yields \eqref{eq:Qbilinear}.

To recover the bound for $Q_2(f)$, Bernstein's inequality gives
\[
 \|u\|_{B^{\frac{1}{4}}_{4,4}}^4
 \lesssim\sum_{i\ge0}\bigl(2^i\|P_i u\|_{L^2_y}^2\bigr)^2
 \le\left(\sum_{i\ge0}2^i\|P_i u\|_{L^2_y}^2\right)^2
 \lesssim\|u\|_{H^{\frac{1}{2}}_y}^4 .
\]
The dyadic projections have real, even symbols, so conjugation
preserves the Besov norm. Summing \eqref{eq:Qbilinear} over the
sign pairs in \eqref{equ:internal_Q2_definition} gives
\[
 \|Q_2(f(t))\|_{B^{\frac{1}{4}}_{4,4}}
 \lesssim\|f(t)\|_{B^{\frac{1}{4}}_{4,4}}^2
 \lesssim\|f(t)\|_{H^1_y}\|f(t)\|_{B^{\frac{1}{4}}_{4,4}}.
\]
The energy bound \eqref{equ:prelim_low_energy} makes the coefficient
of $\|f(t)\|_{B^{\frac{1}{4}}_{4,4}}$ at most $\frac{1}{2}$ for sufficiently small
$\eps_0$. Hence $f=z+Q_2(f)$ implies
$\|f(t)\|_{B^{\frac{1}{4}}_{4,4}}\le2\|z(t)\|_{B^{\frac{1}{4}}_{4,4}}$.
Applying \eqref{eq:Qbilinear} at each time to the terms in
$Q_2(f)$ and $Q_2(m(D_y)z)$, and using \eqref{eq:filtered_Besov_multiplier}
for the filtered factors, gives
\[
 \|Q_2(f)\|_{L^2_t(I;H^{\frac{1}{2}}_y)}
 +\sup_{m\in\mathcal M}\|Q_2(m(D_y)z)\|_{L^2_t(I;H^{\frac{1}{2}}_y)}
 \lesssim\|z\|_{L^4_t(I;B^{\frac{1}{4}}_{4,4})}^2 .
\]
This proves \eqref{eq:Qall} by \eqref{eq:besov_z}.
\end{proof}

\subsection{Bilinear expressions with one derivative}

We prove the following bilinear estimate, which will be used to
obtain the weighted bound \eqref{eq:filteredcurrent} in the proof of
Proposition~\ref{prop:energy_uniform_tails}.

\begin{proposition}\label{prop:current}
With $z_+=z$, $z_-=\bar z$, and
$h_{\sigma\tau}(k,\ell)=\sigma\omega(k)+\tau\omega(\ell)$, we have
\begin{equation}
 \sup_{m_1,m_2\in\mathcal M}
 \|\omega(D_y)^{-1}T_{h_{\sigma\tau}}(m_1(D_y)z_\sigma,m_2(D_y)z_\tau)
       \|_{L^2_t(I;H^{\frac{1}{2}}_y)}
 \lesssim \eps_0.
 \label{eq:current}
\end{equation}
\end{proposition}

\begin{proof}
\allowdisplaybreaks[2]
We first take $I=[t_0,t_1]$ bounded and $m_1=m_2=1$.
With $(N_+,H_+)=(N_z,H_z)$ and
$(N_-,H_-)=(\overline{N_z},\overline{H_z})$, the forced equations are
\[
 (\partial_t-\ii\nu\omega(D_y))z_\nu
 =\omega(D_y)^{-1}N_\nu+H_\nu,\qquad \nu=\pm1.
\]
Proposition~\ref{prop:prelim_energy} and the $H^1_y$ bound
\eqref{equ:internal_multiplier_H1} for the correction give
$z_\nu\in C(I;H^1_y)$. By \eqref{equ:internal_Fz}, the profile
$e^{-\ii\nu t\omega(D_y)}z_\nu$ has time derivative in
$L^2_t(I;H^1_y)$, hence is absolutely continuous with values in
$H^1_y$. In particular, \eqref{equ:internal_z_forcing} and
\eqref{equ:internal_Hz} give
$\omega(D_y)^{-1}N_\nu\in L^1_t(I;H^1_y)$ on bounded intervals.
We first estimate the blocks with a low input or with two
copropagating high inputs by Proposition~\ref{prop:filtered}.
For the remaining blocks, the proof is similar to the proof of
Proposition~\ref{prop:internal_offdiag}.

\medskip
\noindent\emph{Step 1. Frequency decomposition.}
Choose fixed real smooth cutoffs $\chi_a$, $a\in\{-1,0,1\}$, with
$\chi_{\pm1}=\chi_\pm$ and
\begin{gather*}
 0\leq\chi_a\leq1,\qquad \chi_0+\chi_++\chi_-=1,\qquad
 \chi_a(-s)=\chi_{-a}(s),\\
 \supp\chi_0\subset[-2,2],\qquad
 \chi_0=1\quad\text{on }[-1,1],\qquad
 \supp\chi_\pm\subset\{s:\pm s\geq1\}.
\end{gather*}
For each pair $(a,b)$, set
\[
 C_{ab}(k,\ell)
 :=\frac{h_{\sigma\tau}(k,\ell)}{\omega(k+\ell)}\,\chi_a(k)\chi_b(\ell).
\]
The partition of unity gives
\[
 \omega(D_y)^{-1}T_{h_{\sigma\tau}}
       (z_\sigma,z_\tau)
 =\sum_{a,b\in\{-1,0,1\}}T_{C_{ab}}(z_\sigma,z_\tau).
\]

\medskip
\noindent\emph{Step 2. Pairs with a low input or with copropagating high inputs.}
Suppose that $ab=0$ or $\sigma a=\tau b$. Let $v_0$ be the common
propagation sign of the high inputs, with $v_0=0$ if $a=b=0$.
Thus $v_0=\sigma a$ when $a\ne0$ and $v_0=\tau b$ when $b\ne0$.
Writing $p=k+\ell$, we have
\begin{align*}
 C_{ab}(k,\ell)
 &=v_0\frac{p}{\omega(p)}\,\chi_a(k)\chi_b(\ell)+\frac{\sigma\omega(k)-v_0k}{\omega(p)}\,\chi_a(k)\chi_b(\ell)
       +\frac{\tau\omega(\ell)-v_0\ell}{\omega(p)}\,\chi_a(k)\chi_b(\ell).
\end{align*}
For $a=\pm1$, the high-input remainder satisfies
\[
 (\omega(s)-as)\chi_a(s)
 =\frac{\mu^2\chi_a(s)}{\omega(s)+as}\in\mathcal M.
\]
The low-input symbol $\omega\chi_0$ also belongs to $\mathcal M$ by
compact support. The output multipliers in the decomposition are
bounded on $H^{\frac{1}{2}}_y$. Hence Proposition~\ref{prop:filtered} gives
\[
 \sum_{\substack{a,b\in\{-1,0,1\}\\ab=0\ \text{or}\ \sigma a=\tau b}}
       \|T_{C_{ab}}(z_\sigma,z_\tau)\|_{L^2_t(I;H^{\frac{1}{2}}_y)}\lesssim \eps_0.
\]

\medskip
\noindent\emph{Step 3. Profiles and the four-factor expansion.}
The argument for the remaining blocks closely follows the proof of
Proposition~\ref{prop:internal_offdiag} in
Section~\ref{subsubsec:internal_offdiag_proof}.
Fix $a,b=\pm1$ with $v_0=\sigma a=-\tau b$.
At fixed $p$, write $\ell=p-k$ and set
\[
 h(p,k)=\sigma\omega(k)+\tau\omega(p-k),\qquad
 \beta(p,k)=C_{ab}(k,p-k).
\]
The support of $\beta(p,\cdot)$ lies in $\{k:ak\geq1,\ b(p-k)\geq1\}$,
inside the interval
\[
 \mathcal I_p:=\{k:ak>\frac{1}{2},\ b(p-k)>\frac{1}{2}\}.
\]
On this interval,
\[
 \partial_k h(p,k)
 =v_0\left(\frac{|k|}{\omega(k)}+\frac{|\ell|}{\omega(\ell)}\right),
 \qquad v_0\partial_k h(p,k)\geq\omega(\frac{1}{2})^{-1}>0.
\]
Thus $k\mapsto h(p,k)$ is strictly monotone on $\mathcal I_p$. Define
\[
 \Phi(t,p,k):=e^{-\ii th(p,k)}
                    \widehat z_\sigma(t,k)\widehat z_\tau(t,\ell).
\]
The Fourier transform of the block is
\[
 \widehat{T_{C_{ab}}(z_\sigma,z_\tau)}(t,p)
 =\frac{1}{\sqrt{2\pi}}\int_{\mathcal I_p}
       \beta(p,k)e^{\ii th(p,k)}\Phi(t,p,k)\ud k .
\]
Introducing $k'\in\mathcal I_p$ and $\ell'=p-k'$, set
$\Delta(p,k,k'):=h(p,k)-h(p,k')$.
Since $\omega(p)\sim\langle p\rangle$, the square of the target norm
is equivalent to
\begin{align*}
 \mathcal I_{ab}
 &:=2\pi\int_I\|\omega(D_y)^{\frac{1}{2}}T_{C_{ab}}(z_\sigma,z_\tau)(t)\|_{L^2_y}^2\ud t\\
 &=\int_I\iiint_{k,k'\in\mathcal I_p}\omega(p)\overline{\beta(p,k)}\beta(p,k')
       e^{-\ii t\Delta}\overline{\Phi(t,p,k)}\Phi(t,p,k')
       \ud p\ud k\ud k'\ud t .
\end{align*}

\medskip
\noindent\emph{Step 4. Integration by parts in time.}
The forced equations give
\[
 \partial_t\bigl(\widehat z_\sigma(t,k)\widehat z_\tau(t,\ell)\bigr)
 =\ii h(p,k)\widehat z_\sigma(t,k)\widehat z_\tau(t,\ell)
    +\widehat{\mathcal R}(t,k,\ell),
\]
where $\mathcal R=\mathcal R_N+\mathcal R_H$ and the forcing products
are given by their Fourier transforms in $(y_1,y_2)$,
\begin{align*}
 \widehat{\mathcal R_N}(t,k,\ell)
 &:=\frac{\widehat N_\sigma(t,k)}{\omega(k)}\,\widehat z_\tau(t,\ell)
     +\widehat z_\sigma(t,k)\,\frac{\widehat N_\tau(t,\ell)}{\omega(\ell)},\\
 \widehat{\mathcal R_H}(t,k,\ell)
 &:=\widehat H_\sigma(t,k)\widehat z_\tau(t,\ell)
     +\widehat z_\sigma(t,k)\widehat H_\tau(t,\ell).
\end{align*}
Differentiating the definition of $\Phi$ therefore gives
\[
 \partial_t\Phi(t,p,k)=e^{-\ii th(p,k)}\widehat{\mathcal R}(t,k,\ell).
\]
We first use smooth frequency truncations on the inputs and restrict
the integral to $|\Delta|>\delta$. On this set, use
$e^{-\ii t\Delta}=\partial_t\left(\frac{\ii e^{-\ii t\Delta}}{\Delta}\right)$ to obtain
\begin{align*}
 &\int_{t_0}^{t_1} e^{-\ii t\Delta}
               \overline{\Phi(t,p,k)}\Phi(t,p,k')\ud t
 =\left[\frac{\ii e^{-\ii t\Delta}}{\Delta}
             \overline{\Phi(t,p,k)}\Phi(t,p,k')\right]_{t_0}^{t_1}\\
 &\quad-\int_{t_0}^{t_1}\frac{\ii e^{-\ii t\Delta}}{\Delta}
       \left(\overline{\partial_t\Phi(t,p,k)}\Phi(t,p,k')
             +\overline{\Phi(t,p,k)}\partial_t\Phi(t,p,k')\right)\ud t .
\end{align*}
For functions $U(y_1,y_2),V(y_1,y_2)$, let $\widehat U,\widehat V$
be their Fourier transforms in both variables. Define
\[
 \mathfrak Q_{ab}(U,V)
 :=\ii\pv\iiint_{k,k'\in\mathcal I_p}
    \frac{\omega(p)\overline{\beta(p,k)}\beta(p,k')\,
          \overline{\widehat U(k,\ell)}\,\widehat V(k',\ell')}
         {h(p,k)-h(p,k')}\ud p\ud k\ud k'.
\]
The principal value is the limit as $\delta\downarrow0$ with
$|\Delta|>\delta$. Interchanging $k$ and $k'$ gives
$\mathfrak Q_{ab}(V,U)=\overline{\mathfrak Q_{ab}(U,V)}$.
Substituting $\Phi$ and $\partial_t\Phi$ into the integration by parts,
we obtain
\begin{equation}\label{eq:current_time_ibp}
 \begin{aligned}
  \mathcal I_{ab}
  &=\Bigl[\mathfrak Q_{ab}\bigl(
     z_\sigma(t,y_1)z_\tau(t,y_2),z_\sigma(t,y_1)z_\tau(t,y_2)
     \bigr)\Bigr]_{t_0}^{t_1}\\
  &\quad-2\Re\int_I
     \mathfrak Q_{ab}\bigl(\mathcal R_N(t),z_\sigma(t,y_1)z_\tau(t,y_2)\bigr)\ud t\\
  &\quad-2\Re\int_I
     \mathfrak Q_{ab}\bigl(\mathcal R_H(t),z_\sigma(t,y_1)z_\tau(t,y_2)\bigr)\ud t.
 \end{aligned}
\end{equation}
The limit in the boundary and forcing terms follows from the
uniform $L^2$ bound for the truncated Hilbert transform in Step~5.
The local $L^1_tH^1_y$ bounds on the forcing factors justify that
limit under the time integral.
The input norms for the endpoint and $H_z$ terms satisfy
\begin{align*}
 \|z_\sigma(t,y_1)z_\tau(t,y_2)\|_{H^1_{y_1}(H^1_{y_2})}
 &=\|z(t)\|_{H^1_y}^2\lesssim\eps_0^2,\\
 \|\mathcal R_H(t)\|_{H^1_{y_1}(H^1_{y_2})}
 &\lesssim\eps_0\|H_z(t)\|_{H^1_y}.
\end{align*}
For the $N_z$ term, the two products in $\mathcal R_N$ give
\[
 \|\mathcal R_N(t)\|_{W^{1,\frac{4}{3}}_{y_1}(H^1_{y_2})
                      +W^{1,\frac{4}{3}}_{y_2}(H^1_{y_1})}
 \lesssim\eps_0\|N_z(t)\|_{L^{\frac{4}{3}}_y}.
\]
The other input satisfies
\[
 \|z_\sigma(t,y_1)z_\tau(t,y_2)\|_{L^4_{y_1}(H^1_{y_2})}
 =\|z(t)\|_{L^4_y}\|z(t)\|_{H^1_y}
 \lesssim\eps_0\|z(t)\|_{L^4_y},
\]
with the same bound upon interchanging $y_1,y_2$.
Hence, by \eqref{eq:current_time_ibp}, it suffices to prove
\begin{equation}\label{eq:current_form_energy}
 |\mathfrak Q_{ab}(U,V)|
 \lesssim\|U\|_{H^1_{y_1}(H^1_{y_2})}\|V\|_{H^1_{y_1}(H^1_{y_2})},
\end{equation}
and
\begin{equation}\label{eq:current_form_mixed}
 |\mathfrak Q_{ab}(U,V)|
 \lesssim\|U\|_{W^{1,\frac{4}{3}}_{y_1}(H^1_{y_2})}
          \|V\|_{L^4_{y_1}(H^1_{y_2})},
\end{equation}
and the same estimate with $y_1,y_2$ interchanged.

\medskip
\noindent\emph{Step 5. Proof of \eqref{eq:current_form_energy}.}
For fixed $p$, set $s=h(p,k)$ on $\mathcal I_p$ and define
\[
 \widetilde U(p,s)
 :=\frac{\omega(p)^{\frac{1}{2}}\beta(p,k)\widehat U(k,p-k)}
          {|\partial_k h(p,k)|},
\]
extended by zero outside $h(p,\mathcal I_p)$. Define $\widetilde V$
in the same way. On the support of $\beta$,
\[
 \frac{\omega(p)|\beta(p,k)|^2}{|\partial_k h(p,k)|}
 \lesssim\frac{(\omega(k)+\omega(\ell))^2}{\omega(p)}
 \lesssim\omega(k)^2\omega(\ell)^2.
\]
Changing variables from $(p,s)$ to $(p,k)$ and then to $(k,\ell)$ gives
\begin{align*}
 \|\widetilde U\|_{L^2_{p,s}}^2
 &=\iint_{k\in\mathcal I_p}
      \frac{\omega(p)|\beta(p,k)|^2}{|\partial_k h(p,k)|}
           |\widehat U(k,p-k)|^2\ud k\ud p\\
 &\lesssim\iint\omega(k)^2\omega(\ell)^2|\widehat U(k,\ell)|^2\ud k\ud\ell
 \lesssim\|U\|_{H^1_{y_1}(H^1_{y_2})}^2.
\end{align*}
The same bound applies to $\widetilde V$.
The phase truncation $|h(p,k)-h(p,k')|>\delta$ becomes $|s-s'|>\delta$.
With $\mathcal H$ the Hilbert transform in $s$, this gives
\[
 \mathfrak Q_{ab}(U,V)
 =\ii\pi\iint\overline{\widetilde U(p,s)}(\mathcal H\widetilde V)(p,s)\ud s\ud p.
\]
By Cauchy--Schwarz and the $L^2_s$ boundedness of $\mathcal H$,
\[
 |\mathfrak Q_{ab}(U,V)|
 \lesssim\|\widetilde U\|_{L^2_{p,s}}\|\widetilde V\|_{L^2_{p,s}}
 \lesssim\|U\|_{H^1_{y_1}(H^1_{y_2})}\|V\|_{H^1_{y_1}(H^1_{y_2})}.
\]
This proves \eqref{eq:current_form_energy}.

\medskip
\noindent\emph{Step 6. The mixed bounds.}

\smallskip
\noindent\emph{(a) The principal value in the input frequency.}
For $k,k'\in\mathcal I_p$ with $k\ne k'$, define
\[
 A_h(p,k,k')
 :=\frac{h(p,k)-h(p,k')}{k-k'}
 =\int_0^1\partial_k h\bigl(p,k'+\theta(k-k')\bigr)\ud\theta.
\]
The derivative estimate of Step~3 gives
\[
 v_0 A_h(p,k,k')\geq\frac{1}{\omega(\frac{1}{2})}.
\]

To put the derivatives into the input norms, set
\[
 c(p,k,k')=
 \frac{\omega(p)\overline{\beta(p,k)}\beta(p,k')}
      {A_h(p,k,k')\omega(k)\omega(\ell)\omega(\ell')}
 \quad(k,k'\in\mathcal I_p).
\]
We extend this to zero smoothly outside the boundary of $\mathcal I_p$. Then
\begin{align*}
 \mathfrak Q_{ab}(U,V)
 &=\ii\pv\iiint \frac{c(p,k,k')}{k-k'}\,
       \overline{\omega(k)\omega(\ell)\widehat U(k,\ell)}\,
       \omega(\ell')\widehat V(k',\ell')\ud p\ud k\ud k'.
\end{align*}
For smooth compactly supported Fourier inputs, the phase truncation
excludes an interval about $k'=k$ whose two half-lengths are
$\frac{\delta}{|\partial_k h(p,k)|}+O(\delta^2)$. The derivative lower bound
on $\mathcal I_p$ implies that replacing this interval by a symmetric
one changes the truncated integral by $O(\delta)$ on compact
frequency supports. We can thus take the principal value in $k-k'$.

\smallskip
\noindent\emph{(b) Expansion of the symbol $c$.}
For $a=\pm1$, set $\theta_a(s)=\frac{\mu}{\omega(s)+as}$.
On $as\geq1$ we have $0<\theta_a(s)\leq\rho_*:=\frac{\mu}{\omega(1)+1}<1$.
Since
\[
 2\omega(s)=\mu(\theta_a(s)^{-1}+\theta_a(s)),\qquad
 2as=\mu(\theta_a(s)^{-1}-\theta_a(s)),
\]
adding at $s,s'$ and cancelling $\theta_a(s)+\theta_a(s')$ gives
\[
 \frac{a(s+s')}{\omega(s)+\omega(s')}
 =\frac{1-\theta_a(s)\theta_a(s')}{1+\theta_a(s)\theta_a(s')}.
\]
For $k\ne k'$, rationalizing the two difference quotients and using
$\ell-\ell'=-(k-k')$ gives
\begin{align*}
 A_h(p,k,k')
 &=\sigma\frac{k+k'}{\omega(k)+\omega(k')}
       -\tau\frac{\ell+\ell'}{\omega(\ell)+\omega(\ell')}\\
 &=v_0\left[
    \frac{1-\theta_a(k)\theta_a(k')}{1+\theta_a(k)\theta_a(k')}
   +\frac{1-\theta_b(\ell)\theta_b(\ell')}{1+\theta_b(\ell)\theta_b(\ell')}
            \right]\\
 &=2v_0
   \frac{1-\theta_a(k)\theta_a(k')\theta_b(\ell)\theta_b(\ell')}
        {[1+\theta_a(k)\theta_a(k')][1+\theta_b(\ell)\theta_b(\ell')]} .
\end{align*}
Hence
\begin{equation}\label{eq:current_secant}
 \begin{aligned}
  \frac{1}{A_h(p,k,k')}
  &=\frac{v_0}{2}\bigl[
       1+\theta_a(k)\theta_a(k')+\theta_b(\ell)\theta_b(\ell')
       +\theta_a(k)\theta_a(k')\theta_b(\ell)\theta_b(\ell')
     \bigr]\\
  &\qquad\cdot\sum_{j\geq0}
       \theta_a(k)^j\theta_b(\ell)^j\theta_a(k')^j\theta_b(\ell')^j.
 \end{aligned}
\end{equation}
For each $j\geq0$, set
\[
 X_j(k,\ell):=\chi_a(k)\chi_b(\ell)\theta_a(k)^j\theta_b(\ell)^j.
\]
The four products in \eqref{eq:current_secant} give the choices
\[
 X_j(k,\ell),\qquad
 \theta_a(k)X_j(k,\ell),\qquad
 \theta_b(\ell)X_j(k,\ell),\qquad
 \theta_a(k)\theta_b(\ell)X_j(k,\ell)
\]
for the multiplier $X(k,\ell)$, with the same choice for $X(k',\ell')$.
To separate the remaining factors, use
\begin{align*}
 \frac{h(p,k)}{\omega(k)\omega(\ell)}
 &=\frac{\sigma}{\omega(\ell)}+\frac{\tau}{\omega(k)},\\
 \frac{h(p,k')}{\omega(p)\omega(\ell')}
 &=\frac{v_0p}{\omega(p)}\frac{1}{\omega(\ell')}
     +\frac{B(k',\ell')}{\omega(p)},
\end{align*}
where
\[
 B(k,\ell):=\frac{-2v_0\ell+\sigma[\omega(k)-ak]
                              +\tau[\omega(\ell)-b\ell]}{\omega(\ell)}.
\]
Using \eqref{eq:current_secant}, the definition of $\beta$, and these
two identities, the contribution of each $X$ to $c(p,k,k')$ is
\begin{align*}
 &\frac{v_0}{2}\frac{h(p,k)h(p,k')}{\omega(p)\omega(k)\omega(\ell)\omega(\ell')}
      \overline{X(k,\ell)}X(k',\ell')\\
 &\quad=\frac{v_0}{2}
     \left(\frac{\sigma}{\omega(\ell)}+\frac{\tau}{\omega(k)}\right)
     \overline{X(k,\ell)}
     \left[\frac{v_0p}{\omega(p)}\frac{X(k',\ell')}{\omega(\ell')}
              +\frac{B(k',\ell')X(k',\ell')}{\omega(p)}\right].
\end{align*}
The two terms have the form
$\frac{v_0}{2}q(p)\overline{b_1(k,\ell)}b_2(k',\ell')$, where
\[
 b_1(k,\ell)=\left(\frac{\sigma}{\omega(\ell)}
                     +\frac{\tau}{\omega(k)}\right)X(k,\ell).
\]
The choices of $q$ and $b_2$ are
\begin{align*}
 q(p)&=\frac{v_0p}{\omega(p)} \quad\text{or}\quad \frac{1}{\omega(p)},\\
 b_2(k,\ell)&=\frac{X(k,\ell)}{\omega(\ell)} \quad\text{or}\quad B(k,\ell)X(k,\ell),
\end{align*}
with the choices paired in the order listed.

\smallskip
\noindent\emph{(c) Fourier inversion and mixed-norm bounds.}
Fix one of these products and set
\begin{align*}
 \widehat G(k,\ell)
 &=b_1(k,\ell)\omega(k)\omega(\ell)\widehat U(k,\ell),\qquad
 \widehat H(k',\ell')
 =b_2(k',\ell')\omega(\ell')\widehat V(k',\ell').
\end{align*}
Since $q$ is real and $k-k'=-(\ell-\ell')$, the Fourier inversion
in Step~4(c) of Section~\ref{subsubsec:internal_offdiag_proof}, applied
to $q(D_{y_1}+D_{y_2})G$ and $H$, gives
\begin{align*}
 &\pv\iiint\frac{q(p)}{k-k'}
            \overline{\widehat G(k,\ell)}\widehat H(k',\ell')
            \ud p\ud k\ud k'\\
 &\quad=\ii\pi\iint\sgn(y_1-y_2)
       \overline{[q(D_{y_1}+D_{y_2})G](y_1,y_2)}\,H(y_1,y_2)
       \ud y_1\ud y_2.
\end{align*}
By Cauchy--Schwarz in $y_2$ and H\"older's inequality in $y_1$,
\begin{align*}
 &\left|\iint\sgn(y_1-y_2)
       \overline{[q(D_{y_1}+D_{y_2})G](y_1,y_2)}\,H(y_1,y_2)
       \ud y_1\ud y_2\right|\\
 &\qquad\leq \|q(D_{y_1}+D_{y_2})G\|_{L^{\frac{4}{3}}_{y_1}(L^2_{y_2})}
          \|H\|_{L^4_{y_1}(L^2_{y_2})}.
\end{align*}
The change of variables $y_2=y_1+w$ preserves the
$L^{\frac{4}{3}}_{y_1}(L^2_{y_2})$ norm and sends
$q(D_{y_1}+D_{y_2})$ to $q(D_{y_1})$ acting on
$L^{\frac{4}{3}}_{y_1}(L^2_w)$. Since the two symbols $q$ satisfy
$|q(p)|+\langle p\rangle|q'(p)|\lesssim1$, the one-dimensional
Hilbert-space-valued Mikhlin theorem
\cite[Corollary~4.4 and Remark~4.5]{girardi_weis} gives
\[
 \|q(D_{y_1}+D_{y_2})G\|_{L^{\frac{4}{3}}_{y_1}(L^2_{y_2})}
 \lesssim\|G\|_{L^{\frac{4}{3}}_{y_1}(L^2_{y_2})}.
\]

For the two input multipliers, we differentiate in $k$ with $\ell$
fixed. We claim that for $\gamma\in\{0,1\}$,
\[
 \sup_{\ell}|\partial_k^\gamma b_i(k,\ell)|
 \lesssim\langle k\rangle^{-\gamma}(1+j)\rho_*^{2j},
 \qquad i=1,2.
\]
Indeed, $\theta_a'(s)=-\frac{a\theta_a(s)}{\omega(s)}$, so the cutoff bounds
give, for $n\geq0$,
\[
 |\chi_a(s)\theta_a(s)^n|
 +\langle s\rangle
       \left|\partial_s[\chi_a(s)\theta_a(s)^n]\right|
 \lesssim (1+n)\rho_*^n\qquad(a=\pm1).
\]
Hence
\[
 |X(k,\ell)|\lesssim\rho_*^{2j},\qquad
 |\partial_k X(k,\ell)|\lesssim
                \langle k\rangle^{-1}(1+j)\rho_*^{2j}.
\]
On $ak,b\ell\geq1$, we have
\[
 |B(k,\ell)|\lesssim1,\qquad
 |\partial_k B(k,\ell)|
 =\frac{\mu\theta_a(k)}{\omega(k)\omega(\ell)}
 \lesssim\langle k\rangle^{-1}.
\]
Also, $\frac{\sigma}{\omega(\ell)}+\frac{\tau}{\omega(k)}$ is bounded and its
$k$ derivative is $-\frac{\tau k}{\omega(k)^3}$. These estimates give the
stated bounds for $b_1$ and $b_2$.

Using Plancherel in $y_2$ and the same Mikhlin theorem in $y_1$ we
obtain
\begin{align*}
 \|G\|_{L^{\frac{4}{3}}_{y_1}(L^2_{y_2})}
 &\lesssim(1+j)\rho_*^{2j}\,
   \|\omega(D_{y_1})\omega(D_{y_2})U\|_{L^{\frac{4}{3}}_{y_1}(L^2_{y_2})}\\
 &\lesssim(1+j)\rho_*^{2j}\|U\|_{W^{1,\frac{4}{3}}_{y_1}(H^1_{y_2})},\\
 \|H\|_{L^4_{y_1}(L^2_{y_2})}
 &\lesssim(1+j)\rho_*^{2j}\|\omega(D_{y_2})V\|_{L^4_{y_1}(L^2_{y_2})}\\
 &\lesssim(1+j)\rho_*^{2j}\|V\|_{L^4_{y_1}(H^1_{y_2})}.
\end{align*}
The geometric expansion and its first derivatives converge uniformly
on compact subsets of the cutoff support, which permits termwise
pairing with the principal value for smooth compactly supported
Fourier inputs. Summing the bounds for the separated terms, we obtain
\begin{align*}
 |\mathfrak Q_{ab}(U,V)|
 &\lesssim\sum_{j\geq0}(1+j)^2\rho_*^{4j}
    \|U\|_{W^{1,\frac{4}{3}}_{y_1}(H^1_{y_2})}\|V\|_{L^4_{y_1}(H^1_{y_2})}\\
 &\lesssim\|U\|_{W^{1,\frac{4}{3}}_{y_1}(H^1_{y_2})}\|V\|_{L^4_{y_1}(H^1_{y_2})}.
\end{align*}
By density this proves \eqref{eq:current_form_mixed}. On inputs that also
lie in the spaces of \eqref{eq:current_form_energy}, approximation in
both norms identifies the two extensions of $\mathfrak Q_{ab}$.

\smallskip
\noindent\emph{(d) The estimate with the variables interchanged.}
At fixed $p$, exchange the variables within each pair by
$(k,\ell)\mapsto(\ell,k)$ and $(k',\ell')\mapsto(\ell',k')$.
With $(\sigma,a)$ and $(\tau,b)$ also interchanged, this preserves the
phase and the symbol in the integral and exchanges $y_1,y_2$ in the
inputs. Applying \eqref{eq:current_form_mixed} gives
\[
 |\mathfrak Q_{ab}(U,V)|
 \lesssim\|U\|_{W^{1,\frac{4}{3}}_{y_2}(H^1_{y_1})}\|V\|_{L^4_{y_2}(H^1_{y_1})}.
\]

Using the input bounds of Step~4, we apply \eqref{eq:current_form_energy}
to the endpoint and $H_z$ terms and the two versions of
\eqref{eq:current_form_mixed} to the summands of $\mathcal R_N$.
Inserting these bounds into \eqref{eq:current_time_ibp} and using
\eqref{eq:zforcing}, we obtain
\begin{align*}
 \|T_{C_{ab}}(z_\sigma,z_\tau)\|_{L^2_t(I;H^{\frac{1}{2}}_y)}^2
 &\lesssim\eps_0^4+\eps_0^3\|H_z\|_{L^1_t(I;H^1_y)}
   +\eps_0^2\|N_z\|_{L^{\frac{4}{3}}_{t,y}}\|z\|_{L^4_{t,y}}\lesssim\eps_0^4 .
\end{align*}
The energy estimate in Step~5 and the local $L^1_tH^1_y$ bounds on
the forcing factors allow the smooth frequency truncations to be
removed by convergence in $H^1_y$ at each time and dominated
convergence in the time integral. This gives the block bound for
the energy solution.

For general $m_1,m_2$, replace the two inputs by
$m_1(D_y)z_\sigma$ and $m_2(D_y)z_\tau$, with the same multipliers on
their respective forcing terms. In Step~2 the composed input symbols
belong to a fixed multiple of $\mathcal M$. In Steps~3--6 the phases
and form estimates are unchanged, and the bounds on $H^1_y$, $L^4_y$,
and $L^{\frac{4}{3}}_y$ give the same estimates for the filtered inputs.
Summing over the pairs $(a,b)$ gives \eqref{eq:current} uniformly in
$m_1,m_2$ on bounded intervals. Monotone convergence extends it to
unbounded intervals.
\end{proof}

\section{Decay of the internal energy}
\label{sec:energy_decay}

It remains to prove the decay of the internal energy.
By Proposition~\ref{prop:asymptotic_mass} and
\eqref{equ:internal_scalar_Q}, we have $\|z(t)\|_{L^2_y}\to0$.
To obtain decay in $H^1_y$, we need to rule out the accumulation
of energy at arbitrarily high tangential frequencies.
Using the bilinear estimates of Section~\ref{sec:filtered},
we show that the total variation of the high-frequency energy
on $[T,\infty)$ tends to zero as $T\to\infty$, uniformly in
the frequency cutoff.

\subsection{Energy at high tangential frequencies}

For $K\ge2\mu$, we define
\begin{equation}
 \pi_K(p)=\frac{K^2}{K^2+p^2},\qquad
 w_K(p)=1-\pi_K(p),\qquad m_K(p)=\frac{K\omega(p)}{K^2+p^2}.
 \label{eq:filters}
\end{equation}

We measure the energy at frequencies $|p|\ge K$ by the quantity
\begin{equation}
 E_K^z(t)=2\|w_K(D_y)^{\frac{1}{2}}\omega(D_y)z(t)\|_{L^2_y}^2.
 \label{equ:energy_normal_form_energy}
\end{equation}
Since $2w_K(p)\ge1$ on $|p|\ge K$, we have
$\int_{|p|\ge K}\omega(p)^2|\widehat z(t,p)|^2\ud p\le E_K^z(t)$.

\begin{proposition}\label{prop:energy_uniform_tails}
For the small odd energy solution in Proposition~\ref{prop:global_spacetime},
the energies \eqref{equ:energy_normal_form_energy} satisfy
\begin{equation}
 \lim_{T\to\infty}\sup_{K\ge2\mu}
          \int_T^\infty|(E_K^z)'(s)|\ud s=0.
 \label{equ:energy_uniform_tail}
\end{equation}
Moreover, for every fixed $T$, we have $E_K^z(T)\to0$ as $K\to\infty$.
\end{proposition}
The first term in \eqref{eq:energyidentity} pairs
\[
    (z+\bar z)\ii\omega(D_y)w_K(D_y)(z-\bar z)
\]
with $\beta a^2+2\langle G,v\rangle_x$. Since the latter is
controlled in $L^2_tH^{\frac{1}{2}}_y$, we need to estimate this product
in $L^2_tH^{-\frac{1}{2}}_y$, uniformly in $K$.

We first combine the terms in which the derivative falls on
different factors. Expanding the product and averaging with
the expression obtained by interchanging the two inputs gives
\[
    \begin{aligned}
    (z+\bar z)\ii\omega(D_y)w_K(D_y)(z-\bar z)
    &=\ii\sum_{\sigma,\tau}
        \tau z_\sigma\,\omega(D_y)w_K(D_y)z_\tau=\frac{\ii}{2}\sum_{\sigma,\tau}
        T_{S_K^{\sigma\tau}}(z_\sigma,z_\tau),
    \end{aligned}
\]
where
\[
    S_K^{\sigma\tau}(k,\ell)
    :=\sigma\omega(k)w_K(k)+\tau\omega(\ell)w_K(\ell).
\]
Without the weight $w_K$, the two mixed-sign terms are
\[
    \ii\bar z\,\omega(D_y)z-\ii z\,\omega(D_y)\bar z
    =\ii T_{h_{+-}}(z,\bar z).
\]
Their combined symbol satisfies
\[
    h_{+-}(k,\ell)
    =\omega(k)-\omega(\ell)
    =\frac{(k+\ell)(k-\ell)}{\omega(k)+\omega(\ell)},
    \qquad
    |h_{+-}(k,\ell)|\leq |k+\ell|.
\]
Thus, when $|k|\sim|\ell|\gg 1+|k+\ell|$, the two derivative
multipliers are large individually, but their difference is
controlled by the output frequency. This is the cancellation
used in Step~2 of the proof of Proposition~\ref{prop:current}.
For the same input frequencies and equal half-wave signs,
the group velocities are separated, and the corresponding
terms are estimated in Steps~3--6 of that proof.

For the weighted product, the choice \eqref{eq:filters} gives
the exact factorization
\begin{equation}\label{eq:rational}
    S_K^{\sigma\tau}(k,\ell)
    =h_{\sigma\tau}(k,\ell)
      \left[
        1-\left(1-\frac{\mu^2}{K^2}\right)\pi_K(k)\pi_K(\ell)
        -\sigma\tau m_K(k)m_K(\ell)
      \right].
\end{equation}
To verify this identity, we use
$\omega(p)^2=\mu^2+p^2$ to compute
\[
    \begin{aligned}
    &\sigma\omega(k)\pi_K(k)+\tau\omega(\ell)\pi_K(\ell)=
    \frac{K^2h_{\sigma\tau}(k,\ell)
      \bigl(K^2-\mu^2+\sigma\tau\omega(k)\omega(\ell)\bigr)}
      {(K^2+k^2)(K^2+\ell^2)}\\
    &\quad=
    h_{\sigma\tau}(k,\ell)
    \left[
      \left(1-\frac{\mu^2}{K^2}\right)\pi_K(k)\pi_K(\ell)
      +\sigma\tau m_K(k)m_K(\ell)
    \right].
    \end{aligned}
\]
Subtracting from $h_{\sigma\tau}$ proves \eqref{eq:rational},
including when $h_{\sigma\tau}=0$.

By \eqref{eq:rational}, the weighted product is a sum of terms
of the form
\[
    T_{h_{\sigma\tau}}
      \bigl(m_1(D_y)z_\sigma,m_2(D_y)z_\tau\bigr),
    \qquad m_1,m_2\in\{1,\pi_K,m_K\},
\]
with coefficients bounded independently of $K$.
The multiplier bounds below allow us to apply \eqref{eq:current} to
each term. Since $\omega(p)\sim\langle p\rangle$, this gives the uniform
$L^2_tH^{-\frac{1}{2}}_y$ estimate recorded in
\eqref{eq:filteredcurrent}.

We next check that $1,\pi_K,m_K$ belong to a fixed multiple
of $\mathcal M$, uniformly in $K\geq2\mu$. Differentiating
$(K^2+p^2)^{-1}$ and using
$|\partial_p^a\omega(p)|\lesssim_a\jap{p}^{1-a}$ and
$\jap{p}\lesssim K+|p|$, we obtain, for $j\geq0$,
\[
    \begin{aligned}
        \jap{p}^j|\partial_p^j\pi_K(p)|
        &\lesssim_j \frac{K^2}{(K+|p|)^2},\\
        \jap{p}^j|\partial_p^jm_K(p)|
        &\lesssim_j \sum_{a+b=j}
        \frac{K\jap{p}^{1+b}}{(K+|p|)^{2+b}}
        \lesssim_j \frac{K}{K+|p|}.
    \end{aligned}
\]
Both bounds are uniform in $p\in\bbR$ and $K\geq2\mu$.
\subsection{The corrected equation and the differentiated energy}

Write the expansion \eqref{equ:internal_source_expansion} in the form
\[
 N_a-\alpha a^2=(\beta a^2+2\langle G,v\rangle_x)a+R_a,\qquad
 R_a=-3a^2\langle Y^3,v\rangle_x-\calR_v.
\]
We expand the equation for $z$ so that each contribution to its energy
variation pairs a quadratic expression in $z$ with $a^2$ or
$\langle G,v\rangle_x$, up to a remainder in $L^1_tH^1_y$.
\begin{lemma}\label{lem:zequation}
With the symbols $t_{\sigma\tau}^{(j)}$ of \eqref{equ:internal_t_symbols},
we have
\begin{align}
 (\partial_t-\ii\omega(D_y))z
 &=\frac{1}{2\ii}\omega(D_y)^{-1}
          \bigl[(\beta a^2+2\langle G,v\rangle_x)(z+\bar z)\bigr]\notag\\
 &\quad-\frac{\alpha}{2\ii}\omega(D_y)^{-1}\sum_{\sigma,\tau}
  \left[\sigma T_{t_{\sigma\tau}^{(1)}}(a^2,z_\tau)
       +\tau T_{t_{\sigma\tau}^{(2)}}(z_\sigma,a^2)\right]+R_z.
 \label{eq:zequation}
\end{align}
The remainder $R_z$ satisfies
\begin{align}
 2\ii\omega(D_y)R_z
 &=R_a+(a-z-\bar z)(\beta a^2+2\langle G,v\rangle_x)\notag\\
 &\quad-\sum_{\sigma,\tau}\sigma
   \left[T_{t_{\sigma\tau}^{(1)}}(N_a,f_\tau)
                   -\alpha T_{t_{\sigma\tau}^{(1)}}(a^2,z_\tau)\right]\notag\\
 &\quad-\sum_{\sigma,\tau}\tau
   \left[T_{t_{\sigma\tau}^{(2)}}(f_\sigma,N_a)
                   -\alpha T_{t_{\sigma\tau}^{(2)}}(z_\sigma,a^2)\right],
 \label{eq:Rz}
\end{align}
and, on each interval $I$,
\begin{align}
 \|R_z\|_{L^1_tH^1_y}
 &\lesssim (1+\|f\|_{L^\infty_t H^1_y})\|R_a\|_{L^1_tL^2_y}\notag\\
 &\quad+ \left(\|Q_2(f)\|_{L^2_tL^4_y}+\|f\|_{L^4_tL^8_y}^2\right)
       \left(\|a^2\|_{L^2_tL^4_y}+\|\langle G,v\rangle_x\|_{L^2_tL^4_y}\right).
 \label{eq:Rbound}
\end{align}
In particular, $R_z\in L^1_tH^1_y$ and its norm on $[T,\infty)$ tends to zero.
\end{lemma}

\begin{proof}
\medskip
\noindent\emph{Step 1. Derivation of the equation.}
By \eqref{equ:prelim_f_equation}, we have
$\Theta_\sigma=\frac{\sigma}{2\ii}\omega(D_y)^{-1}N_a$.
The definitions in \eqref{equ:internal_t_symbols} therefore yield
\[
\begin{aligned}
 2\ii\omega(D_y)T_{n_{\sigma\tau}}(\Theta_\sigma,f_\tau)
 &=\sigma\omega(D_y)
   T_{n_{\sigma\tau}}(\omega(D_y)^{-1}N_a,f_\tau)
  =\sigma T_{t_{\sigma\tau}^{(1)}}(N_a,f_\tau),\\
 2\ii\omega(D_y)T_{n_{\sigma\tau}}(f_\sigma,\Theta_\tau)
 &=\tau\omega(D_y)
   T_{n_{\sigma\tau}}(f_\sigma,\omega(D_y)^{-1}N_a)
  =\tau T_{t_{\sigma\tau}^{(2)}}(f_\sigma,N_a).
\end{aligned}
\]
Hence \eqref{equ:internal_z_exact} becomes
\[
\begin{aligned}
 2\ii\omega(D_y)(\partial_t-\ii\omega(D_y))z
 &=N_a-\alpha a^2-\sum_{\sigma,\tau}
  \left[\sigma T_{t_{\sigma\tau}^{(1)}}(N_a,f_\tau)
       +\tau T_{t_{\sigma\tau}^{(2)}}(f_\sigma,N_a)\right].
\end{aligned}
\]
By \eqref{equ:prelim_a} and $a=f+\bar f$, we have
\[
\begin{aligned}
 N_a-\alpha a^2
 &=(\beta a^2+2\langle G,v\rangle_x)a+R_a\\
 &=(\beta a^2+2\langle G,v\rangle_x)(z+\bar z)
   +R_a+(a-z-\bar z)(\beta a^2+2\langle G,v\rangle_x).
\end{aligned}
\]
In the two bilinear terms containing $N_a$, we separate the
contributions involving $\alpha a^2$ and $z_\sigma$ by means of the
identities
\[
\begin{aligned}
 T_{t_{\sigma\tau}^{(1)}}(N_a,f_\tau)
 &=\alpha T_{t_{\sigma\tau}^{(1)}}(a^2,z_\tau)
   +\alpha T_{t_{\sigma\tau}^{(1)}}(a^2,f_\tau-z_\tau)
   +T_{t_{\sigma\tau}^{(1)}}(N_a-\alpha a^2,f_\tau),\\
 T_{t_{\sigma\tau}^{(2)}}(f_\sigma,N_a)
 &=\alpha T_{t_{\sigma\tau}^{(2)}}(z_\sigma,a^2)
   +\alpha T_{t_{\sigma\tau}^{(2)}}(f_\sigma-z_\sigma,a^2)
   +T_{t_{\sigma\tau}^{(2)}}(f_\sigma,N_a-\alpha a^2).
\end{aligned}
\]
Substituting these decompositions and applying
$(2\ii)^{-1}\omega(D_y)^{-1}$, we obtain \eqref{eq:zequation} with
$R_z$ given by \eqref{eq:Rz}.

\medskip
\noindent\emph{Step 2. Bound for the remainder.}
The global bounds in \eqref{equ:bootstrap_global_spacetime} and the
normal form bound \eqref{eq:Qall}, together with the Sobolev embedding
$H^{\frac{1}{2}}_y\hookrightarrow L^4_y$, yield
\begin{equation}
 f\in L^4_tL^8_y,\qquad a^2,Q_2(f),\langle G,v\rangle_x\in L^2_tL^4_y,
 \qquad R_a\in L^1_tL^2_y.
 \label{eq:eightone}
\end{equation}
Indeed, we have $\|f\|_{L^4_tL^8_y}^2\lesssim \|f^2\|_{L^2_tH^{\frac{1}{2}}_y}$.
Moreover, for $\gamma\in\{G,Y^3\}$, commutation with $J_y^{\frac{1}{2}}$ and
the Cauchy--Schwarz inequality in $x$ give, on every interval $I$,
\begin{equation}\label{eq:energy_localized_projection}
 \|\langle\gamma,v\rangle_x\|_{L^2_t(I;H^{\frac{1}{2}}_y)}
 \le\left\|\frac{\gamma}{\rho}\right\|_{L^2_x}
       \|\rho v\|_{L^2_t(I;L^2_xH^{\frac{1}{2}}_y)}.
\end{equation}
From the definition of $R_a$, H\"older's inequality, and the embedding
$H^{\frac{1}{2}}_y\hookrightarrow L^4_y$, we infer that
\begin{align*}
 \|R_a\|_{L^1_tL^2_y}
 &\le3\|a^2\|_{L^2_tL^4_y}
       \|\langle Y^3,v\rangle_x\|_{L^2_tL^4_y}
       +\|\calR_v\|_{L^1_tL^2_y}\\
 &\lesssim\|a^2\|_{L^2_tH^{\frac{1}{2}}_y}
       \|\rho v\|_{L^2_tL^2_xH^{\frac{1}{2}}_y}
       +\|\calR_v\|_{L^1_tL^2_y}.
\end{align*}
The last term is controlled by \eqref{equ:internal_radiation_remainder}.
The corresponding norms on $[T,\infty)$ tend to zero as $T\to\infty$.

In \eqref{eq:Rz} we have $a-z-\bar z=Q_2(f)+\overline{Q_2(f)}$.
Hence
\begin{align*}
 &\|(a-z-\bar z)(\beta a^2+2\langle G,v\rangle_x)\|_{L^1_tL^2_y}\lesssim\|Q_2(f)\|_{L^2_tL^4_y}
       \bigl(\|a^2\|_{L^2_tL^4_y}
                   +\|\langle G,v\rangle_x\|_{L^2_tL^4_y}\bigr).
\end{align*}
For either symbol $b=t_{\sigma\tau}^{(j)}$, the estimates
\eqref{equ:internal_multiplier_holder} and
\eqref{equ:internal_multiplier_energy_input} imply, also with the
inputs exchanged,
\begin{align*}
 \|T_b(a^2,f_\nu-z_\nu)\|_{L^1_tL^2_y}
 &\lesssim\|a^2\|_{L^2_tL^4_y}\|Q_2(f)\|_{L^2_tL^4_y},\\
 \|T_b(a(\beta a^2+2\langle G,v\rangle_x),f_\nu)\|_{L^1_tL^2_y}
 &\lesssim
 \|a(\beta a^2+2\langle G,v\rangle_x)\|_{L^{\frac{4}{3}}_tL^{\frac{8}{3}}_y}
             \|f\|_{L^4_tL^8_y}\\
 &\lesssim\|f\|_{L^4_tL^8_y}^2
       \bigl(\|a^2\|_{L^2_tL^4_y}
                   +\|\langle G,v\rangle_x\|_{L^2_tL^4_y}\bigr),\\
 \|T_b(R_a,f_\nu)\|_{L^1_tL^2_y}
 &\lesssim\|R_a\|_{L^1_tL^2_y}\|f\|_{L^\infty_tH^1_y}.
\end{align*}
In the second estimate $|a|\le2|f|$. To bound the first input in
$L^{\frac{4}{3}}_tL^{\frac{8}{3}}_y$, the exponents satisfy $\frac{1}{4}+\frac{1}{2}=\frac{3}{4}$ in time and
$\frac{1}{8}+\frac{1}{4}=\frac{3}{8}$ in space. Pairing it with $f_\nu\in L^4_tL^8_y$
then uses $\frac{3}{4}+\frac{1}{4}=1$ and $\frac{3}{8}+\frac{1}{8}=\frac{1}{2}$.
Substituting these bounds into \eqref{eq:Rz} and using the boundedness
of $\omega(D_y)^{-1}:L^2_y\to H^1_y$, we obtain \eqref{eq:Rbound}.
\end{proof}

We use the complex pairing $\langle u,v\rangle=\int\bar u v\ud y$.
The inner products in the first two terms below extend to the
$H^{-\frac{1}{2}}_y,H^{\frac{1}{2}}_y$ duality pairing used to estimate the time integral.

\begin{lemma}\label{lem:energyidentity}
For every $K\ge2\mu$, $E_K^z$ is locally absolutely continuous and,
for almost every $t$, satisfies
\begin{align}
 (E_K^z)'&=
 \left\langle(z+\bar z)\ii\omega(D_y)w_K(D_y)(z-\bar z),
                         \beta a^2+2\langle G,v\rangle_x\right\rangle\notag\\
 &\quad+2\alpha\operatorname{Im}\left\langle
 \omega(D_y)\left[Q_2(z)-\left(1-\frac{\mu^2}{K^2}\right)Q_2(\pi_K(D_y)z)
                       +Q_2(\ii m_K(D_y)z)\right],a^2\right\rangle\notag\\
 &\quad+4\operatorname{Re}\langle w_K(D_y)\omega(D_y)z,\omega(D_y)R_z\rangle.
 \label{eq:energyidentity}
\end{align}
\end{lemma}

\begin{proof}
\allowdisplaybreaks[4]
On each finite interval $I$, the estimate \eqref{equ:internal_Fz} shows
that $(\partial_t-\ii\omega(D_y))z$ belongs to $L^2_t(I;H^1_y)$.
Hence the profile $e^{-\ii t\omega(D_y)}z(t)$ is absolutely continuous
in $H^1_y$, with derivative $e^{-\ii t\omega(D_y)}(\partial_t-\ii\omega(D_y))z$.
The multiplier $w_K(D_y)^{\frac{1}{2}}\omega(D_y)$ maps $H^1_y$ to $L^2_y$
and commutes with the free evolution. Its application to this profile
has squared $L^2_y$ norm $\frac{E_K^z}{2}$. Differentiating and using \eqref{eq:zequation}, we obtain
\begin{align*}
 (E_K^z)'
 &=4\operatorname{Re}\left\langle w_K(D_y)\omega(D_y)z,
   \omega(D_y)(\partial_t-\ii\omega(D_y))z\right\rangle\\
 &=2\operatorname{Im}\left\langle w_K(D_y)\omega(D_y)z,
   (\beta a^2+2\langle G,v\rangle_x)(z+\bar z)\right\rangle\\
 &\quad-2\alpha\operatorname{Im}\sum_{\sigma,\tau}
  \left\langle w_K(D_y)\omega(D_y)z,
   \sigma T_{t_{\sigma\tau}^{(1)}}(a^2,z_\tau)
    +\tau T_{t_{\sigma\tau}^{(2)}}(z_\sigma,a^2)\right\rangle\\
 &\quad+4\operatorname{Re}\left\langle
     w_K(D_y)\omega(D_y)z,\omega(D_y)R_z\right\rangle.
\end{align*}
For the first term, since $\beta a^2+2\langle G,v\rangle_x$
and $z+\bar z$ are real, we have
\begin{align*}
 &2\operatorname{Im}\left\langle w_K(D_y)\omega(D_y)z,
       (\beta a^2+2\langle G,v\rangle_x)(z+\bar z)\right\rangle\\
 &\quad=\frac{1}{\ii}\int_{\mathbb R}
     (\beta a^2+2\langle G,v\rangle_x)(z+\bar z)
       \omega(D_y)w_K(D_y)(\bar z-z)\ud y\\
 &\quad=\left\langle(z+\bar z)\ii\omega(D_y)w_K(D_y)(z-\bar z),
                 \beta a^2+2\langle G,v\rangle_x\right\rangle.
\end{align*}
Here $\omega w_K$ is real and even, so that
$\ii\omega(D_y)w_K(D_y)(z-\bar z)$ is real.

\noindent\emph{The normal form terms.}
We move $a^2$ to the other side of the pairing so that the two
inputs of the bilinear operator are internal half Klein--Gordon waves.
By the definitions of $t^{(1)}_{\sigma\tau}$ and $n_{\sigma\tau}$,
using
\[
    \Phi_{\sigma\tau}(q-r,r)=-\sigma\Phi_{\sigma,-\sigma\tau}(q,-r),
\]
we have
\[
    t^{(1)}_{\sigma\tau}(q-r,r)
    =-\sigma n_{\sigma,-\sigma\tau}(q,-r).
\]
By Plancherel's theorem,
\begin{align*}
 \left\langle w_K(D_y)\omega(D_y)z,
             T_{t_{\sigma\tau}^{(1)}}(a^2,z_\tau)\right\rangle=\frac{1}{\sqrt{2\pi}}\iint_{\bbR^2}
   \omega(q)w_K(q)t_{\sigma\tau}^{(1)}(q-r,r)
   \overline{\widehat z(q)}\,\widehat{a^2}(q-r)
   \widehat z_\tau(r)\ud q\ud r.
\end{align*}
Using the reality of $a^2$, the relation
$\widehat z_\tau(-r)=\overline{\widehat z_{-\tau}(r)}$, and the
invariance of $n_{\sigma\tau}$ under $(k,\ell)\mapsto(-k,-\ell)$,
we obtain
\begin{align*}
 \left\langle w_K(D_y)\omega(D_y)z,
          T_{t_{+\tau}^{(1)}}(a^2,z_\tau)\right\rangle
 &=-\overline{\left\langle a^2,
    T_{\omega(k)w_K(k)n_{+,-\tau}(k,\ell)}
          (z_+,z_{-\tau})\right\rangle},\\
 \left\langle w_K(D_y)\omega(D_y)z,
          T_{t_{-\tau}^{(1)}}(a^2,z_\tau)\right\rangle
 &=\left\langle a^2,
    T_{\omega(k)w_K(k)n_{-,\tau}(k,\ell)}
          (z_-,z_\tau)\right\rangle.
\end{align*}
In the first identity we conjugate the integral and take
$(k,\ell)=(q,-r)$; in the second we take $(k,\ell)=(-q,r)$.
Since $t^{(2)}_{\sigma\tau}(k,\ell)=t^{(1)}_{\tau\sigma}(\ell,k)$,
we combine the terms in which the forcing enters the two inputs.
Using $n_{\sigma\tau}(k,\ell)=n_{\tau\sigma}(\ell,k)$ to symmetrize
the resulting expression, we obtain
\begin{align*}
 &-2\alpha\operatorname{Im}\sum_{\sigma,\tau}
  \left\langle w_K(D_y)\omega(D_y)z,
   \sigma T_{t_{\sigma\tau}^{(1)}}(a^2,z_\tau)
    +\tau T_{t_{\sigma\tau}^{(2)}}(z_\sigma,a^2)\right\rangle\\
 &\quad=-4\alpha\operatorname{Im}\sum_{\sigma,\tau}\sigma
     \left\langle w_K(D_y)\omega(D_y)z,
                  T_{t_{\sigma\tau}^{(1)}}(a^2,z_\tau)\right\rangle\\
 &\quad=-4\alpha\operatorname{Im}\sum_{\sigma,\tau}\sigma
     \left\langle a^2,
      T_{\omega(k)w_K(k)n_{\sigma\tau}(k,\ell)}
          (z_\sigma,z_\tau)\right\rangle\\
 &\quad=-2\alpha\operatorname{Im}\sum_{\sigma,\tau}
     \left\langle a^2,
      T_{S_K^{\sigma\tau}n_{\sigma\tau}}(z_\sigma,z_\tau)\right\rangle.
\end{align*}

In view of \eqref{eq:rational}, we now consider the symbol
$h_{\sigma\tau}n_{\sigma\tau}$. By \eqref{equ:internal_symbols},
\[
    \begin{aligned}
    h_{\sigma\tau}n_{\sigma\tau}
    =\bigl(\Phi_{\sigma\tau}+\omega(k+\ell)\bigr)n_{\sigma\tau}=\omega(k+\ell)n_{\sigma\tau}-\frac{\alpha}{2\omega(k+\ell)}.
    \end{aligned}
\]
Hence, for $g_+=g$ and $g_-=\bar g$, we have
\[
    \sum_{\sigma,\tau}T_{h_{\sigma\tau}n_{\sigma\tau}}(g_\sigma,g_\tau)
    =\omega(D_y)Q_2(g)-\frac{\alpha}{2}\omega(D_y)^{-1}(g+\bar g)^2.
\]
In fact, for $Z(s)=e^{\ii s\omega(D_y)}g$, multiplying the last
identity by $\ii$ gives the equation for
$\partial_s Q_2(Z(s))|_{s=0}$ obtained from
\eqref{equ:internal_proof_nf_derivative} with zero forcing.
The quadratic term in this equation is purely imaginary, or,
equivalently, $\omega(D_y)^{-1}(g+\bar g)^2$ is real. Since $a^2$
is also real, it follows that
\[
    \operatorname{Im}\sum_{\sigma,\tau}
    \left\langle a^2,T_{h_{\sigma\tau}n_{\sigma\tau}}(g_\sigma,g_\tau)
    \right\rangle
    =\operatorname{Im}\left\langle a^2,\omega(D_y)Q_2(g)\right\rangle.
\]
By \eqref{eq:rational} and the identity
$(\ii m_K(D_y)z)_\sigma=\ii\sigma m_K(D_y)z_\sigma$, we apply
the last equality with $g=z$, $\pi_K(D_y)z$, and $\ii m_K(D_y)z$:
\begin{align*}
 &\operatorname{Im}\sum_{\sigma,\tau}
     \left\langle a^2,
          T_{S_K^{\sigma\tau}n_{\sigma\tau}}(z_\sigma,z_\tau)\right\rangle\\
 &\quad=\operatorname{Im}\left\langle a^2,\omega(D_y)
    \left[Q_2(z)-\left(1-\frac{\mu^2}{K^2}\right)Q_2(\pi_K(D_y)z)
           +Q_2(\ii m_K(D_y)z)\right]\right\rangle.
\end{align*}
Interchanging the two arguments of the pairing gives the second term
in \eqref{eq:energyidentity}. The Fourier computations above extend
from Schwartz functions to $H^1_y$ by \eqref{equ:internal_scalar_Q}
and \eqref{equ:internal_multiplier_energy_input}.
\end{proof}

\subsection{Uniform control of the variation of the energy}

\begin{proof}[Proof of Proposition~\ref{prop:energy_uniform_tails}]
We write $I_T=[T,\infty)$. For the first term in
\eqref{eq:energyidentity}, we use \eqref{eq:rational} to write
\[
\begin{aligned}
 T_{S_K^{\sigma\tau}}(z_\sigma,z_\tau)
 &=T_{h_{\sigma\tau}}(z_\sigma,z_\tau)
     -\left(1-\frac{\mu^2}{K^2}\right)
        T_{h_{\sigma\tau}}(\pi_K(D_y)z_\sigma,\pi_K(D_y)z_\tau)\\
 &\quad-\sigma\tau T_{h_{\sigma\tau}}(m_K(D_y)z_\sigma,m_K(D_y)z_\tau).
\end{aligned}
\]
Since $1,\pi_K,m_K$ belong to a fixed multiple of $\mathcal M$,
\eqref{eq:current} and $\omega(p)\sim\langle p\rangle$ bound the three
terms in $L^2_t(I_T;H^{-\frac{1}{2}}_y)$ by $C\eps_0$ uniformly in $K$.
Summing over the four sign pairs in the symmetrized product, we obtain
\begin{equation}\label{eq:filteredcurrent}
  \sup_{K\ge2\mu}
  \|(z+\bar z)\ii\omega(D_y)w_K(D_y)(z-\bar z)\|_{L^2_t(I_T;H^{-\frac{1}{2}}_y)}
   \lesssim \eps_0.
\end{equation}
For the quadratic terms in the second line of
\eqref{eq:energyidentity}, we apply \eqref{eq:Qall} with
$m\in\{1,\pi_K,\ii m_K\}$, whose symbols satisfy \eqref{eq:mclass}
up to a fixed factor. Thus
\begin{equation}\label{eq:filteredQ}
 \sup_{K\ge2\mu}\sum_{m\in\{1,\pi_K,\ii m_K\}}
       \|Q_2(m(D_y)z)\|_{L^2_t(I_T;H^{\frac{1}{2}}_y)}
       \lesssim \eps_0.
\end{equation}
It follows that $\omega(D_y)Q_2(m(D_y)z)$ is also bounded in
$L^2_t(I_T;H^{-\frac{1}{2}}_y)$, uniformly in $K$.

Write $C=\beta a^2+2\langle G,v\rangle_x$ in the first term of
\eqref{eq:energyidentity}. By Sobolev duality and Cauchy--Schwarz in
time,
\begin{align*}
 &\int_{I_T}\bigl|\langle
 (z+\bar z)\ii\omega(D_y)w_K(D_y)(z-\bar z),C\rangle\bigr|\ud t\\
 &\qquad\le\|(z+\bar z)\ii\omega(D_y)w_K(D_y)(z-\bar z)\|_{L^2_t(I_T;H^{-\frac{1}{2}}_y)}
             \|C\|_{L^2_t(I_T;H^{\frac{1}{2}}_y)} .
\end{align*}
For each $m\in\{1,\pi_K,\ii m_K\}$, Sobolev duality and
the Cauchy--Schwarz inequality in time give
\[
    \begin{aligned}
    &\int_{I_T}
    |\langle\omega(D_y)Q_2(m(D_y)z),a^2\rangle|\ud t\lesssim_\mu
    \|Q_2(m(D_y)z)\|_{L^2_t(I_T;H^{\frac{1}{2}}_y)}
    \|a^2\|_{L^2_t(I_T;H^{\frac{1}{2}}_y)}.
    \end{aligned}
\]
Finally, since $0\leq w_K\leq1$, the last term in
\eqref{eq:energyidentity} is bounded by
\[
    4|\Re\langle w_K(D_y)\omega(D_y)z,\omega(D_y)R_z\rangle|
    \lesssim_\mu \|z\|_{H^1_y}\|R_z\|_{H^1_y}.
\]
Combining the preceding estimates with
\eqref{eq:filteredcurrent} and \eqref{eq:filteredQ}, we obtain
\begin{align*}
    \sup_{K\geq2\mu}\int_T^\infty |(E_K^z)'(s)|\ud s
    &\lesssim \eps_0
    \left(
        \|a^2\|_{L^2_t(I_T;H^{\frac{1}{2}}_y)}
        +\|\langle G,v\rangle_x\|_{L^2_t(I_T;H^{\frac{1}{2}}_y)}
    \right)\\
    &\quad+\|z\|_{L^\infty_tH^1_y}
        \|R_z\|_{L^1_t(I_T;H^1_y)}.
\end{align*}
By Proposition~\ref{prop:global_spacetime} and
\eqref{eq:energy_localized_projection}, we have
$a^2,\langle G,v\rangle_x\in L^2_t([1,\infty);H^{\frac{1}{2}}_y)$.
Moreover, $R_z\in L^1_t([1,\infty);H^1_y)$ by
Lemma~\ref{lem:zequation}, and $\|z\|_{L^\infty_tH^1_y}\lesssim\eps_0$
by \eqref{eq:zbase}. The three time-tail norms therefore tend to zero
as $T\to\infty$,
which proves \eqref{equ:energy_uniform_tail}.

Finally, for each fixed $T$, we have $z(T)\in H^1_y$.
Since $0\leq w_K(p)\leq1$ and $w_K(p)\to0$ pointwise as
$K\to\infty$, dominated convergence in
\eqref{equ:energy_normal_form_energy} gives $E_K^z(T)\to0$.
\end{proof}

\subsection{Decay in the energy norm}

\begin{proposition}\label{prop:energy_internal_decay}
Under the hypotheses of Proposition~\ref{prop:global_spacetime}, the
internal amplitude satisfies
\begin{equation}
 \lim_{t\to\infty}\left(\|a(t)\|_{H^1_y}+\|\partial_ta(t)\|_{L^2_y}\right)=0.
 \label{eq:internaldecay}
\end{equation}
\end{proposition}

\begin{proof}
Proposition~\ref{prop:asymptotic_mass} gives
$\|f(t)\|_{L^2_y}\to0$. By \eqref{equ:internal_scalar_Q} and the
uniform $H^1_y$ bound,
\[
 \|Q_2(f(t))\|_{L^2_y}\lesssim\|f(t)\|_{L^4_y}^2
 \le\|f(t)\|_{L^\infty_y}\|f(t)\|_{L^2_y}\to0 .
\]
Hence
$\|z(t)\|_{L^2_y}\to0$. For $t\ge T$ and $K\ge2\mu$, the fundamental
theorem of calculus gives
\[
 \begin{split}
 2\|\omega(D_y)z(t)\|_{L^2_y}^2
 &=E_K^z(t)+2\int\omega(p)^2\pi_K(p)|\widehat z(t,p)|^2\ud p\\
 &\le E_K^z(T)+\sup_{L\ge2\mu}\int_T^\infty|(E_L^z)'(s)|\ud s
                  +2K^2\|z(t)\|_{L^2_y}^2.
 \end{split}
\]
Indeed, $\omega(p)^2\pi_K(p)=\frac{K^2(\mu^2+p^2)}{K^2+p^2}\le K^2$.
For fixed $T$ and $K$ the last term tends to zero, giving
\[
 2\limsup_{t\to\infty}\|\omega(D_y)z(t)\|_{L^2_y}^2
 \le E_K^z(T)+\sup_{L\ge2\mu}\int_T^\infty |(E_L^z)'(s)|\ud s .
\]
Equivalently, given $\eta>0$, first choose
$T$ so that the variation term is at most $\eta$, by
\eqref{equ:energy_uniform_tail}. For this fixed $T$, choose $K\ge2\mu$
so that $E_K^z(T)\le\eta$. Finally choose $t_\eta\ge T$ so that
$2K^2\|z(t)\|_{L^2_y}^2\le\eta$ for all $t\ge t_\eta$. Since $\eta>0$ is arbitrary, the preceding estimate implies
that $\|\omega(D_y)z(t)\|_{L^2_y}\to0$, and hence
$\|z(t)\|_{H^1_y}\to0$. By \eqref{equ:internal_scalar_Q}
and \eqref{equ:prelim_low_energy}, we have
\[
    \|f(t)-z(t)\|_{H^1_y}
    =\|Q_2(f(t))\|_{H^1_y}
    \lesssim\eps_0\|f(t)\|_{H^1_y}.
\]
Taking $\eps_0$ sufficiently small, we deduce that
\[
    \|f(t)\|_{H^1_y}\leq2\|z(t)\|_{H^1_y}\to0.
\]
Finally, by the definition of $f$ and the fact that $a$ is
real-valued,
\[
    \|\omega(D_y)a(t)\|_{L^2_y}^2
    +\|\pt a(t)\|_{L^2_y}^2
    =4\|\omega(D_y)f(t)\|_{L^2_y}^2
    \longrightarrow0,
\]
which proves \eqref{eq:internaldecay}.
\end{proof}

\section{Proof of Theorem~\ref{thm:main}}
\label{sec:completion}

\begin{proof}
Let $u$ be the global energy solution constructed in
Proposition~\ref{prop:prelim_energy}. The uniform energy
bound \eqref{equ:intro_theorem_bounds} follows from that
proposition, while the spacetime bounds
\eqref{equ:bootstrap_global_spacetime} are established in
Proposition~\ref{prop:global_spacetime}.

By Proposition~\ref{prop:energy_internal_decay}, we have
$E_a(t)\to0$ as $t\to\infty$, which gives
\eqref{equ:intro_main_internal}. Since $\|Y\|_{L_x^2}=1$,
we have
\[
 \begin{aligned}
 \|aY\|_{H^1_{x,y}}^2
 =\|a\|_{H_y^1}^2
   +\|Y'\|_{L_x^2}^2\|a\|_{L_y^2}^2, \qquad
 \|\pt(aY)\|_{L^2_{x,y}}
 =\|\pt a\|_{L_y^2}.
 \end{aligned}
\]
In particular,
\[
 E_0(aY,\pt a\,Y)\lesssim E_a(t)^{\frac{1}{2}}
 \longrightarrow0.
\]

Let $v_+$ be the real solution of the linearized equation
in the continuous spectral subspace of $L$ constructed in
Proposition~\ref{prop:asymptotic_scattering}. In the notation
of that proposition,
\[
 v_+(t)=W\sum_{\sigma=\pm}
             e^{\ii\sigma t\Lambda}U_{\sigma,+}.
\]
Using the intertwining identity $BW=W\Lambda$ and the
isometry property of $W$ in \eqref{equ:prelim_W_properties},
together with \eqref{equ:prelim_proof_E2_equivalence},
we obtain
\[
 \sup_{t\geq1}E_0(v_+(t),\pt v_+(t))
 \lesssim
 \sum_{\sigma=\pm}\|\Lambda U_{\sigma,+}\|_{L^2_{x,y}}
 <\infty.
\]
It follows from the decomposition $u=aY+v$ that
\[
 \begin{aligned}
 E_0(u-v_+,\pt u-\pt v_+)
 &\leq E_0(aY,\pt a\,Y)
       +E_0(v-v_+,\pt v-\pt v_+)\longrightarrow0,
 \end{aligned}
\]
where the convergence of the second term follows from
Proposition~\ref{prop:asymptotic_scattering}.
This proves \eqref{equ:intro_main_scattering} and
completes the proof of the theorem.
\end{proof}

We next establish the consequences of
Theorem~\ref{thm:main} stated in the introduction.

\medskip
\noindent\emph{Decay in a strip.}
Fix $R>0$ and set $S_R=(-R,R)\times\bbR$.
In view of \eqref{equ:intro_main_scattering}, it suffices
to prove that
\[
 \|v_+(t)\|_{H^1(S_R)}
 +\|\pt v_+(t)\|_{L^2(S_R)}
 \longrightarrow0.
\]
We use the distorted Fourier transform in $x$  and the flat  Fourier
transform in $y$. First consider a half-wave $v_\sigma$
with amplitude $g_\sigma\in C_c^\infty((0,\infty)\times\bbR)$.
Its Fourier transform in $y$ is given by
\[
 V_\sigma(t,x,q)
 =\int_0^\infty e^{\ii\sigma t\Omega(\xi,q)}
       e_o(x,\xi)g_\sigma(\xi,q)\ud\xi,
 \qquad
 \Omega(\xi,q)=(2+\xi^2+q^2)^{\frac{1}{2}}.
\]
On the support of $g_\sigma$, the derivative
$\partial_\xi\Omega=\frac{\xi}{\Omega}$ is bounded below by a
positive constant. Integrating by parts in $\xi$, we obtain
\[
 V_\sigma(t,x,q)
 =-\frac{1}{\ii\sigma t}
 \int_0^\infty e^{\ii\sigma t\Omega(\xi,q)}
 \partial_\xi\left(
 \frac{e_o(x,\xi)g_\sigma(\xi,q)}
      {\partial_\xi\Omega(\xi,q)}
 \right)\ud\xi.
\]
 To estimate $\px V_\sigma$, $qV_\sigma$,
and $\pt V_\sigma$, we apply the same argument with
$e_o$ replaced by $\px e_o$, $qe_o$, and
$\ii\sigma\Omega e_o$, respectively.
By the explicit formula \eqref{equ:prelim_eo} and the
compact support of $g_\sigma$, we have
\[
 \sup_{|x|\leq R,\,q\in\bbR}
 \left(
 |V_\sigma|+|\px V_\sigma|
 +|qV_\sigma|+|\pt V_\sigma|
 \right)
 \lesssim_{R,g_\sigma}t^{-1}.
\]
Since all these functions are supported in a fixed compact
set in $q$, Plancherel's theorem in $y$ and integration
over $|x|<R$ yield
\begin{equation}\label{equ:decayvsigma}
    \|v_\sigma(t)\|_{H^1(S_R)}
 +\|\pt v_\sigma(t)\|_{L^2(S_R)}
 \lesssim_{R,g_\sigma}t^{-1}.
\end{equation}
We extend this decay result to general energy data by
density. Let $g_\sigma$, $\sigma=\pm$, be the distorted
Fourier amplitudes of $v_+$. By
Lemma~\ref{lem:prelim_distorted} and
\eqref{equ:prelim_proof_E2_equivalence}, we have
$\Omega g_\sigma\in L^2_{\xi,q}$.
We may therefore choose
$g_{\sigma,j}\in C_c^\infty((0,\infty)\times\bbR)$,
preserving the reality condition, such that
\[
 \lim_{j\to\infty}
 \|\Omega(g_{\sigma,j}-g_\sigma)\|_{L^2_{\xi,q}}=0.
\]
Let $v_{+,j}$ be the solutions of the linearized equation
with amplitudes $g_{\sigma,j}$. Conservation of the
linear energy and \eqref{equ:prelim_proof_E2_equivalence}
give
\[
 \begin{aligned}
 &\sup_{t\geq1}
 E_0(v_+(t)-v_{+,j}(t),\pt v_+(t)-\pt v_{+,j}(t))\\
 &\qquad\lesssim
 \sum_{\sigma=\pm}
 \|\Omega(g_\sigma-g_{\sigma,j})\|_{L^2_{\xi,q}}
 \longrightarrow0
 \qquad (j\to\infty).
 \end{aligned}
\]
On the other hand, for each fixed $j$, \eqref{equ:decayvsigma} is satisfied. 
Combining these two estimates, we obtain
\[
 \begin{aligned}
 \limsup_{t\to\infty}
 \left(
 \|v_+(t)\|_{H^1(S_R)}
 +\|\pt v_+(t)\|_{L^2(S_R)}
 \right)\lesssim
 \sum_{\sigma=\pm}
 \|\Omega(g_\sigma-g_{\sigma,j})\|_{L^2_{\xi,q}}.
 \end{aligned}
\]
Letting $j\to\infty$ and using
\eqref{equ:intro_main_scattering}, we conclude \eqref{equ:intro_strip}.

\medskip
\noindent\emph{Energy of the scattering state.}
By \eqref{equ:bootstrap_global_spacetime} and
\eqref{equ:bootstrap_internal_radiation_sizes}, we have
\[
 \begin{aligned}
 \int_1^\infty\|u(t)\|_{L^4_{x,y}}^4\ud t
 &\lesssim
 \|Y\|_{L_x^4}^4\|a\|_{L^4_{t,y}}^4
 +\|v\|_{L^4_{t,x,y}}^4<\infty.
 \end{aligned}
\]
In particular, there exists a sequence $t_j\to\infty$
such that $\|u(t_j)\|_{L^4_{x,y}}\to0$. Using the
definition of the relative energy, H\"older's inequality,
and the uniform energy bound
\eqref{equ:intro_theorem_bounds}, we obtain
\[
 \begin{aligned}
 &|\mathscr E(u(t_j),\pt u(t_j))
       -Q(u(t_j),\pt u(t_j))|\\
 &\qquad\leq
 \|H\|_{L^\infty_x}\|u(t_j)\|_{L^2_{x,y}}
                     \|u(t_j)\|_{L^4_{x,y}}^2
 +\frac{1}{4}\|u(t_j)\|_{L^4_{x,y}}^4\\
 &\qquad\lesssim
 \eps_0\|u(t_j)\|_{L^4_{x,y}}^2
 +\|u(t_j)\|_{L^4_{x,y}}^4
 \longrightarrow0.
 \end{aligned}
\]
On the other hand, since $3H^2-1$ is bounded,
polarization of the quadratic energy gives
\[
 \begin{aligned}
 &|Q(u(t),\pt u(t))-Q(v_+(t),\pt v_+(t))|\\
 &\qquad\lesssim
 \bigl(E_0(u,\pt u)+E_0(v_+,\pt v_+)\bigr)
 E_0(u-v_+,\pt u-\pt v_+)
 \longrightarrow0
 \end{aligned}
\]
by \eqref{equ:intro_main_scattering} and the uniform
energy bounds for $u$ and $v_+$.

By conservation of the nonlinear relative energy and
the linear energy of $v_+$, the preceding estimates
imply that, for every $t\geq1$,
\[
 \begin{aligned}
 \mathscr E(u(1),\pt u(1))
 &=\lim_{j\to\infty}\mathscr E(u(t_j),\pt u(t_j))=\lim_{j\to\infty}Q(u(t_j),\pt u(t_j))=Q(v_+(t),\pt v_+(t)).
 \end{aligned}
\]
This proves \eqref{equ:intro_radiated_energy}.

\medskip
\noindent\emph{Transfer of energy from the internal mode
to radiation.}
Consider the initial data
\[
 (u,\pt u)(1)=(0,\delta Yh),
 \qquad \|h\|_{L_y^2}=1,
\]
where $h$ is real-valued and $0<\delta\leq\delta_0$.
For these data, $v(1)=\pt v(1)=0$, and the entire
initial relative energy is carried by the internal mode:
\[
 \mathscr E(0,\delta Yh)
 =\frac{1}{2}\|\delta Yh\|_{L^2_{x,y}}^2
 =\frac{1}{2}\delta^2.
\]
By Duhamel's formula and the linear energy estimate
for the radiation equation, we have
\[
 \begin{aligned}
 Q(v(t),\pt v(t))^{\frac{1}{2}}
 &\lesssim
 \int_1^t
 \|\Pc(-3Hu(s)^2-u(s)^3)\|_{L^2_{x,y}}\ud s\lesssim
 \int_1^t
 \left(
 \|u(s)\|_{L^4_{x,y}}^2
 +\|u(s)\|_{L^6_{x,y}}^3
 \right)\ud s\\
 &\lesssim (t-1)\delta^2,
 \end{aligned}
\]
where in the last inequality we used the uniform energy
bound \eqref{equ:intro_theorem_bounds} and the Sobolev
embedding $H^1_{x,y}\hookrightarrow L^4_{x,y}\cap L^6_{x,y}$.
It follows that
\[
 \sup_{1\leq t\leq T}Q(v(t),\pt v(t))
 \lesssim (T-1)^2\delta^4.
\]
On the other hand, by
Proposition~\ref{prop:asymptotic_scattering}
and \eqref{equ:intro_radiated_energy},
\[
 \begin{aligned}
 \lim_{t\to\infty}Q(v(t),\pt v(t))
 =Q(v_+(1),\pt v_+(1))=\mathscr E(0,\delta Yh)
 =\frac{1}{2}\delta^2.
 \end{aligned}
\]
This proves \eqref{equ:intro_transfer_scales}.

\appendix

\section{The formal damping law for a localized internal wave}
\label{app:profile}

In this appendix, we compute the resonant cubic interaction
responsible for the logarithmic damping law described in the introduction
under \emph{the reduced damping equations}.  The calculation is formal here as we do not estimate
the remainders.

\subsection{The resonant cubic coefficient}

With $f$ and $z$ as in \eqref{equ:prelim_f} and
\eqref{equ:internal_z_definition}, respectively, we set
\begin{equation}\label{equ:overview_f}
    A(t,p)=e^{-\ii t\omega(p)}\widehat z(t,p).
\end{equation}
For the computation below, we allow $n\geq1$ tangential variables
and write $\omega(p)=(\mu^2+|p|^2)^{\frac{1}{2}}$, $p\in\bbR^n$.
The problem considered in this paper corresponds to $n=1$.

Consider first the radiation generated by the quadratic source
$Gf^2$. For two input frequencies $k,\ell$, set
\[
    \tau=\omega(k)+\omega(\ell),\qquad q=k+\ell.
\]
Introducing the factor $e^{\eta t}$, $\eta>0$, in the source
$e^{\ii(\tau t+q\cdot y)}G(x)$ and taking the inhomogeneous evolution,
we obtain, upon letting $\eta\downarrow0$, the outgoing resolvent
matrix element
\[
    \begin{aligned}
        m(k,\ell)
        &:=\lim_{\eta\downarrow0}
        \jap{G,\bigl(L+|q|^2+(\eta+\ii\tau)^2\bigr)^{-1}G}_x=\jap{G,\bigl(L-(\tau^2-|q|^2)+\ii0\bigr)^{-1}G}_x.
    \end{aligned}
\]
By the Cauchy--Schwarz inequality,
\[
    \tau^2-|q|^2
    =2\mu^2+2\bigl(\omega(k)\omega(\ell)-k\cdot\ell\bigr)
    \geq4\mu^2=6.
\]
Using the spectral representation of
Lemma~\ref{lem:prelim_distorted}, we see that $m$ is smooth.

On the frequency diagonal $k=\ell=p$, the shell identity
\eqref{equ:overview_shell} and the nonzero coupling coefficient
\eqref{equ:prelim_Gcoupling} give
\[
    \Im m(p,p)
    =-\pi\jap{G,\delta(L-6)G}_x
    =-\frac{\pi}{4}|\widetilde G(2)|^2<0.
\]

The radiation generated by $Gf^2$ contributes to the cubic
internal-mode equation through $2\bar f\jap{G,v}_x$.
Replacing $f$ by $z$ at this order, we obtain, for a fixed
profile $A_*\in C_c^\infty(\bbR^n)$, the contribution
\[
    \begin{aligned}
        \mathcal I_n(t,p)
        :=\frac{1}{(2\pi)^n\ii\omega(p)}
        \iint_{\bbR^{2n}}&
        e^{\ii t\Phi(k,\ell;p)}m(k,\ell) A_*(k)A_*(\ell)
        \overline{A_*(k+\ell-p)}\ud k\ud\ell,
    \end{aligned}
\]
where
\[
    \Phi(k,\ell;p)
    =\omega(k)+\omega(\ell)-\omega(k+\ell-p)-\omega(p).
\]
The stationarity condition
\[
    \nabla\omega(k)=\nabla\omega(\ell)
                  =\nabla\omega(k+\ell-p)
\]
and the strict convexity of $\omega$ imply that $(p,p)$ is
the unique stationary point. At this point,
\[
    \Phi(p,p;p)=0,\qquad
    D^2_{k,\ell}\Phi(p,p;p)
    =\begin{pmatrix}
        0&-D^2\omega(p)\\
        -D^2\omega(p)&0
    \end{pmatrix}.
\]
From
\[
    \bigl|\det D^2_{k,\ell}\Phi(p,p;p)\bigr|^{\frac{1}{2}}
    =\det D^2\omega(p) \qquad
    D^2\omega(p)=\frac{1}{\omega(p)}
        \left(I-\frac{p\otimes p}{\omega(p)^2}\right),
\]
we obtain
\[
    \det D^2\omega(p)=\frac{\mu^2}{\omega(p)^{n+2}}.
\]
By stationary phase in $(k,\ell)\in\bbR^{2n}$, we therefore
have
\[
    \begin{aligned}
        \mathcal I_n(t,p)
        &=\frac{m(p,p)}
               {\ii t^n\omega(p)\det D^2\omega(p)}
          |A_*(p)|^2A_*(p)+O_{p,A_*}(t^{-n-1})\\
        &=\frac{\omega(p)^{n+1}}{\ii\mu^2t^n}
          \jap{G,(L-6+\ii0)^{-1}G}_x
          |A_*(p)|^2A_*(p)+O_{p,A_*}(t^{-n-1}).
    \end{aligned}
\]
In particular, the real part of the resonant cubic coefficient
is $-t^{-n}\gamma_n(p)$, where
\[
    \gamma_n(p)
    :=\frac{\pi\omega(p)^{n+1}}{\mu^2}
      \jap{G,\delta(L-6)G}_x>0.
\]
The sign of the coefficient is determined by the Fermi golden
rule, while the factor $t^{-n}$ arises from stationary phase
in the tangential frequency variables.

It remains to check that the other resonant cubic terms
do not contribute to the damping of the internal wave.
To compute their coefficients on the frequency diagonal,
we consider a plane wave
\[
    a_1=Ce^{\ii\theta}+\bar C e^{-\ii\theta},
    \qquad \theta=p\cdot y+t\omega(p),
    \qquad C\in\mathbb C.
\]
The quadratic correction $a_2$ solves
\[
    (\pt^2-\Delta_y+\mu^2)a_2=\alpha a_1^2.
\]
Since
\[
    a_1^2=2|C|^2+C^2e^{2\ii\theta}
          +\bar C^2e^{-2\ii\theta}
\]
and
\[
    (\pt^2-\Delta_y+\mu^2)e^{\ii j\theta}
    =\mu^2(1-j^2)e^{\ii j\theta},
\]
we take
\[
    a_2=\frac{2\alpha}{\mu^2}|C|^2
    -\frac{\alpha}{3\mu^2}
    \bigl(C^2e^{2\ii\theta}+\bar C^2e^{-2\ii\theta}\bigr).
\]
Substituting $a_1+a_2$ into $\alpha a^2+\beta a^3$,
we obtain the cubic terms $\beta a_1^3+2\alpha a_1a_2$,
whose coefficient of $e^{\ii\theta}$ is
\[
    \left(3\beta+\frac{10\alpha^2}{3\mu^2}\right)|C|^2C.
\]

We next consider the contribution of the nonoscillatory
part of the quadratic radiation source $Ga_1^2$.
The corresponding correction $v_{2,0}$ satisfies
\[
    Lv_{2,0}=2|C|^2G,
    \qquad v_{2,0}=2|C|^2L^{-1}G,
\]
where $L^{-1}$ is taken on $\Ran\Pc$.
The coefficient of $e^{\ii\theta}$ in the coupling term
$2a_1\jap{G,v_{2,0}}_x$ is therefore
\[
    4\jap{G,L^{-1}G}_x|C|^2C.
\]

Both coefficients are real, as is the principal value
part of $m(p,p)$. Since the stationary phase factor computed
above is real, multiplication by the  factor
$\frac{1}{2\ii\omega(p)}$ gives a purely imaginary coefficient
of $|A|^2A$ in the reduced profile equation.
Thus these terms contribute to the nonlinear phase
but not to the decay of the amplitude.
The damping coefficient is determined solely by
the imaginary part of $m(p,p)$.

Specializing to $n=1$ and collecting the resonant terms,
we arrive at the formal profile equation
\begin{equation}\label{equ:overview_profile_ode}
    \begin{aligned}
        \pt A(t,p)
        &=-\frac{\gamma(p)+\ii\nu(p)}{t}
          |A(t,p)|^2A(t,p)+\mathcal R(t,p),\\
        \gamma(p)
        &=\frac{\pi\omega(p)^2}{\mu^2}
          \jap{G,\delta(L-4\mu^2)G}_x>0,
        \qquad \nu(p)\in\bbR.
    \end{aligned}
\end{equation}
Here $\mathcal R$ denotes the error terms not accounted for by
the preceding calculation.

\subsection{The reduced dynamics}

Let $A_{\mathrm{red}}$ solve the reduced equation obtained by
setting $\mathcal R=0$ in \eqref{equ:overview_profile_ode},
with initial profile $A_{\mathrm{in}}$ at time $1$.
Taking the real part after multiplication by
$\overline{A_{\mathrm{red}}}$, we obtain
\begin{equation}\label{equ:overview_profile_law}
    \begin{aligned}
        \pt|A_{\mathrm{red}}(t,p)|^2
        &=-\frac{2\gamma(p)}{t}|A_{\mathrm{red}}(t,p)|^4,\qquad
        |A_{\mathrm{red}}(t,p)|^2
        =\frac{|A_{\mathrm{in}}(p)|^2}
        {1+2\gamma(p)|A_{\mathrm{in}}(p)|^2\log t}.
    \end{aligned}
\end{equation}
For $|A_{\mathrm{in}}(p)|\sim\varepsilon$ at a fixed frequency,
the damping becomes significant on the time scale
$\log t\sim\varepsilon^{-2}$.

Along the ray $y=-t\omega'(p)$, the phase in the Fourier
inversion formula for $z$ has a unique stationary point
at $p$. The leading term given by stationary phase is
\[
    \frac{e^{\ii t(\omega(p)-p\omega'(p))+\frac{\ii\pi}{4}}}
         {\sqrt{t\omega''(p)}}A(t,p).
\]
Substituting the reduced profile into this expression and
recalling that $a=2\Re(z+Q_2(f))$, we obtain the formal
envelope \eqref{equ:intro_log_envelope}. In particular,
for $A_{\mathrm{in}}(p)\neq0$, the envelope is of order
$(t\log t)^{-\frac{1}{2}}$.

We next consider the decay of the internal energy predicted
by the reduced equation. By \eqref{equ:intro_branch_energy}
and \eqref{equ:prelim_f}, we have
$E_a(t)=2\|\omega(D_y)f(t)\|_{L_y^2}^2$.
The corresponding energy at quadratic order for the reduced
profile is
\[
    E_{\mathrm{red}}(t)
    :=2\int_\bbR\omega(p)^2|A_{\mathrm{red}}(t,p)|^2\ud p.
\]
If $|A_{\mathrm{in}}(p)|\leq C_0\varepsilon$ on a bounded
interval $J$, then \eqref{equ:overview_profile_law} gives
\[
    2\int_J\omega(p)^2|A_{\mathrm{red}}(t,p)|^2\ud p
    \lesssim_{J,C_0}
    \frac{\varepsilon^2}{1+\varepsilon^2\log t}.
\]
More precisely, since
\[
    2(\log t)\omega(p)^2|A_{\mathrm{red}}(t,p)|^2
    \nearrow
    \frac{\omega(p)^2}{\gamma(p)}
    \mathbf1_{\{A_{\mathrm{in}}(p)\neq0\}},
\]
and
\[
    \frac{\omega(p)^2}{\gamma(p)}
    =\frac{4\mu^2}{\pi|\widetilde G(2)|^2},
\]
we obtain
\[
    \lim_{t\to\infty}2\log t
       \int_J\omega(p)^2|A_{\mathrm{red}}(t,p)|^2\ud p
    =\frac{4\mu^2}{\pi|\widetilde G(2)|^2}
       |\{p\in J:A_{\mathrm{in}}(p)\neq0\}|.
\]
This identity also holds for $J=\bbR$, with the right-hand
side possibly infinite. Thus the total reduced energy need
not decay at the rate $(\log t)^{-1}$.

On the other hand, \eqref{equ:overview_profile_law} gives
\[
    |A_{\mathrm{red}}(t,p)|\leq|A_{\mathrm{in}}(p)|,
    \qquad
    \lim_{t\to\infty}A_{\mathrm{red}}(t,p)=0
\]
for almost every $p$. Hence, if
$\omega A_{\mathrm{in}}\in L_p^2$, dominated convergence
yields $E_{\mathrm{red}}(t)\to0$.

To justify the logarithmic damping law for the nonlinear
solution, one needs additional control of $\mathcal R$ in
\eqref{equ:overview_profile_ode}. Indeed, at a fixed frequency
where $A(s,p)\neq0$ for $s\geq t_0$, integration gives
\[
    \begin{aligned}
        |A(t,p)|^{-2}
        &=|A(t_0,p)|^{-2}+2\gamma(p)\log\left(\frac{t}{t_0}\right)-2\int_{t_0}^t
        \frac{\Re(\overline{A(s,p)}\mathcal R(s,p))}
             {|A(s,p)|^4}\ud s.
    \end{aligned}
\]
The asymptotic law
$|A(t,p)|\sim(2\gamma(p)\log t)^{-\frac{1}{2}}$ therefore requires
the last integral to be $o(\log t)$. Pointwise asymptotics
for $a$ would further require control of the stationary
phase error in Fourier inversion and of the quadratic
correction $Q_2(f)$. We leave the justification of these
pointwise asymptotics for the nonlinear solution to future work.

\subsection{Dependence on the tangential dimension}\label{subsec:app_tangential_dimension}

For the kink on the line, the internal-mode amplitude depends
only on time. Writing the leading oscillation as
\[
    a_1(t)=c(t)e^{\ii\mu t}+\bar c(t)e^{-\ii\mu t},
\]
we obtain, upon freezing $c$, the outgoing response to the
quadratic source $Gc^2e^{2\ii\mu t}$:
\[
    v_{++}(t)=c^2e^{2\ii\mu t}(L-6+\ii0)^{-1}G.
\]
The interaction of $v_{++}$ with the negative half-wave in
the coupling term $2a_1\jap{G,v}_x$ gives the resonant forcing
\[
    2|c|^2c\,e^{\ii\mu t}
    \jap{G,(L-6+\ii0)^{-1}G}_x.
\]
Passing to the half Klein--Gordon wave profile, we obtain the resonant
cubic contribution
\[
    \frac{1}{\ii\mu}
    \jap{G,(L-6+\ii0)^{-1}G}_x|c|^2c
\]
to the equation for $c$. Unlike in the planar setting, no
stationary phase factor arises in this calculation.
Taking the real part of the cubic coefficient as above,
we obtain the reduced equation
\[
    \frac{\ud}{\ud t}|c|^2=-2\gamma_{\mathrm{osc}}|c|^4,
    \qquad
    \gamma_{\mathrm{osc}}
    =\frac{\pi}{\mu}\jap{G,\delta(L-6)G}_x>0.
\]
Consequently, for $c(1)\neq0$,
\[
    |c(t)|^2
    =\frac{|c(1)|^2}
           {1+2\gamma_{\mathrm{osc}}|c(1)|^2(t-1)},
    \qquad
    |c(t)|\sim(2\gamma_{\mathrm{osc}}t)^{-\frac{1}{2}}.
\]

For a planar kink in $\bbR^{1+n}$, the computation of
the resonant coefficient above gives instead
\[
    \pt|A_{\mathrm{red}}(t,p)|^2
    =-\frac{2\gamma_n(p)}{t^n}|A_{\mathrm{red}}(t,p)|^4.
\]
Integrating this equation yields
\[
    |A_{\mathrm{red}}(t,p)|^2
    =\frac{|A_{\mathrm{in}}(p)|^2}
    {1+2\gamma_n(p)|A_{\mathrm{in}}(p)|^2
        \displaystyle\int_1^t s^{-n}\ud s}.
\]
For $n=1$, the time integral diverges logarithmically,
whereas for $n\geq2$ it converges to $(n-1)^{-1}$.
In the latter case,
\[
    \lim_{t\to\infty}|A_{\mathrm{red}}(t,p)|^2
    =\frac{|A_{\mathrm{in}}(p)|^2}
           {1+\frac{2\gamma_n(p)}{n-1}|A_{\mathrm{in}}(p)|^2},
\]
which is strictly positive whenever $A_{\mathrm{in}}(p)\neq0$.

Thus, at the level of the reduced equation, two space
dimensions are critical for the damping of the internal
wave through its coupling to radiation at the resonant normal frequency $\xi=2$. In higher dimensions,
the coefficient of the resonant cubic term is integrable
in time, and this mechanism alone does not lead to complete
decay of the internal energy.

\raggedbottom


\begin{thebibliography}{99}
\hypersetup{allcolors=black}

\bibitem{amp}
M.~A.~Alejo, C.~Mu\~noz, and J.~M.~Palacios, \emph{On asymptotic stability of the sine-Gordon kink in the energy space},
Comm. Math. Phys. \textbf{402} (2023), 581--636.

\bibitem{barashenkov_oxtoby}
I.~V.~Barashenkov and O.~F.~Oxtoby, \emph{Wobbling kinks in $\phi^4$ theory},
Phys. Rev. E \textbf{80} (2009), Art.~026608.


\bibitem{bejenaru_herr}
I.~Bejenaru and S.~Herr,
\emph{On global well-posedness and scattering for the massive Dirac--Klein--Gordon system},
J. Eur. Math. Soc. \textbf{19} (2017), no.~8, 2445--2467.


\bibitem{blanco_action}
J.~J.~Blanco-Pillado, A.~Garc\'ia Mart\'in-Caro, D.~Jim\'enez-Aguilar, and J.~M.~Queiruga, \emph{Effective actions for domain wall dynamics},
Phys. Rev. D \textbf{111} (2025), Art.~056007.

\bibitem{blanco_strings}
J.~J.~Blanco-Pillado, D.~Jim\'enez-Aguilar, J.~M.~Queiruga, and J.~Urrestilla, \emph{The dynamics of domain wall strings},
J. Cosmol. Astropart. Phys. \textbf{05} (2023), Art.~011.

\bibitem{braden_wall}
J.~Braden, J.~R.~Bond, and L.~Mersini-Houghton, \emph{Cosmic bubble and domain wall instabilities I: parametric amplification of linear fluctuations},
J. Cosmol. Astropart. Phys. \textbf{03} (2015), Art.~007.


\bibitem{candy_herr}
T.~Candy and S.~Herr,
\emph{Transference of bilinear restriction estimates to quadratic variation norms and the Dirac--Klein--Gordon system},
Analysis \& PDE \textbf{11} (2018), no.~5, 1171--1240.



\bibitem{chen_nls}
G.~Chen, \emph{Long-time dynamics of small solutions to 1D cubic nonlinear Schr\"odinger equations with a trapping potential},
Comm. Math. Phys. \textbf{407} (2026), no.~6, Art.~127.

\bibitem{cdkp}
G.~Chen, G.~Y.~Diebou, A.~Kairzhan, and F.~Pusateri, \emph{Global dynamics for the 1D quartic Klein--Gordon equation with an internal mode},
preprint, arXiv:2610.06456 (2026).

\bibitem{cly}
G.~Chen, Y.~Li, and Z.~Yang, \emph{Asymptotic stability of moving kinks with an internal mode},
preprint, arXiv:2611.13279 (2026).

\bibitem{cll}
G.~Chen, J.~Liu, and B.~Lu, \emph{Long-time asymptotics and stability for the sine-Gordon equation},
preprint, arXiv:2009.04260v2 (2022).

\bibitem{cl}
G.~Chen and J.~L\"uhrmann, \emph{Asymptotic stability of the sine-Gordon kink},
preprint, arXiv:2411.07004 (2024).

\bibitem{chen_pusateri_nongeneric}
G.~Chen and F.~Pusateri, \emph{On the 1D cubic NLS with a non-generic potential},
Comm. Math. Phys. \textbf{405} (2024), no.~2, Art.~35, 59 pp.

\bibitem{CY_moving}G.~Chen and Z.~Yang, \emph{Asymptotic stability and displacement memory of planar kinks}, in preparation.

\bibitem{ck}
M.~Christ and A.~Kiselev, \emph{Maximal functions associated to filtrations},
J. Funct. Anal. \textbf{179} (2001), 409--425.

\bibitem{cuccagna}
S.~Cuccagna, \emph{On asymptotic stability in 3D of kinks for the $\phi^4$ model},
Trans. Amer. Math. Soc. \textbf{360} (2008), no.~5, 2581--2614.

\bibitem{cuccagna_maeda}
S.~Cuccagna and M.~Maeda, \emph{Asymptotic stability of kink with internal modes under odd perturbation},
NoDEA Nonlinear Differential Equations Appl. \textbf{30} (2023), no.~1, Art.~1, 47 pp.

\bibitem{cuccagna_maeda_scrobogna}
S.~Cuccagna, M.~Maeda, and S.~Scrobogna, \emph{Small energy stabilization for 1D nonlinear Klein--Gordon equations},
J. Differential Equations \textbf{350} (2023), 52--88.

\bibitem{dancona}
P.~D'Ancona, \emph{Kato smoothing and Strichartz estimates for wave equations with magnetic potentials},
Comm. Math. Phys. \textbf{335} (2015), 1--16.

\bibitem{dancona_fanelli}
P.~D'Ancona and L.~Fanelli, \emph{Strichartz and smoothing estimates for dispersive equations with magnetic potentials},
Comm. Partial Differential Equations \textbf{33} (2008), no.~6, 1082--1112.


\bibitem{deng_ionescu_pausader_pusateri}
Y.~Deng, A.~D.~Ionescu, B.~Pausader, and F.~Pusateri,
\emph{Global solutions of the gravity-capillary water-wave system in three dimensions},
Acta Math. \textbf{219} (2017), no.~2, 213--402.


\bibitem{dm}
J.-M.~Delort and N.~Masmoudi, \emph{Long-time dispersive estimates for perturbations of a kink solution of one-dimensional cubic wave equations},
Mem. Eur. Math. Soc., vol.~1, EMS Press, Berlin, 2022.

\bibitem{fefferman_stein}
C.~Fefferman and E.~M.~Stein, \emph{Some maximal inequalities},
Amer. J. Math. \textbf{93} (1971), no.~1, 107--115.

\bibitem{germain2024review}
P.~Germain, \emph{A review on asymptotic stability of solitary waves in nonlinear dispersive problems in dimension one},
Journ\'ees \'Equations aux D\'eriv\'ees Partielles (2024), Exp.~No.~VI, 1--22.

\bibitem{germain_pusateri}
P.~Germain and F.~Pusateri, \emph{Quadratic Klein--Gordon equations with a potential in one dimension},
Forum Math. Pi \textbf{10} (2022), Art.~e17, 172 pp.

\bibitem{girardi_weis}
M.~Girardi and L.~Weis, \emph{Operator-valued Fourier multiplier theorems on $L^p(X)$ and geometry of Banach spaces},
J. Funct. Anal. \textbf{204} (2003), 320--354.

\bibitem{grafakos}
L.~Grafakos, \emph{Classical Fourier Analysis},
3rd ed., Graduate Texts in Mathematics, vol.~249, Springer, New York, 2014.

\bibitem{guo_stokes}
H.~Guo, H.~Liu, and J.~Evslin, \emph{(Anti-)Stokes scattering on the domain wall string},
J. High Energy Phys. \textbf{02} (2025), Art.~039.

\bibitem{gustafson_nakanishi_tsai}
S.~Gustafson, K.~Nakanishi, and T.-P.~Tsai,
\emph{Scattering theory for the Gross--Pitaevskii equation in three dimensions},
Commun. Contemp. Math. \textbf{11} (2009), no.~4, 657--707.
arXiv:0803.3208.


\bibitem{hayashi_naumkin}
N.~Hayashi and P.~I.~Naumkin, \emph{Quadratic nonlinear Klein--Gordon equation in one dimension},
J. Math. Phys. \textbf{53} (2012), Art.~103711.

\bibitem{hpw}
D.~B.~Henry, J.~F.~Perez, and W.~F.~Wreszinski, \emph{Stability theory for solitary-wave solutions of scalar field equations},
Comm. Math. Phys. \textbf{85} (1982), no.~3, 351--361.

\bibitem{hormander}
L.~H\"ormander, \emph{Estimates for translation invariant operators in $L^p$ spaces},
Acta Math. \textbf{104} (1960), 93--140.

\bibitem{ifrim_tataru_I}
M.~Ifrim and D.~Tataru, \emph{Global solutions for 1D cubic defocusing dispersive equations: Part I},
Forum Math. Pi \textbf{11} (2023), Art.~e31, 46 pp.

\bibitem{ifrim_tataru_IV}
M.~Ifrim and D.~Tataru, \emph{Global solutions for 1D cubic defocusing dispersive equations, Part IV: general dispersion relations},
preprint, arXiv:2410.10052 (2024).


\bibitem{ionescu_pusateri}
A.~D.~Ionescu and F.~Pusateri,
\emph{Global solutions for the gravity water waves system in 2D},
Invent. Math. \textbf{199} (2015), no.~3, 653--804.


\bibitem{kairzhan_pusateri}
A.~Kairzhan and F.~Pusateri, \emph{Asymptotic stability near the soliton for quartic Klein--Gordon equation in 1D},
Pure Appl. Anal. \textbf{5} (2023), no.~4, 795--832.


\bibitem{kato_ponce}
T.~Kato and G.~Ponce, \emph{Commutator estimates and the Euler and Navier--Stokes equations},
Comm. Pure Appl. Math. \textbf{41} (1988), no.~7, 891--907.

\bibitem{kpv}
C.~E.~Kenig, G.~Ponce, and L.~Vega, \emph{Well-posedness and scattering results for the generalized Korteweg--de Vries equation via the contraction principle},
Comm. Pure Appl. Math. \textbf{46} (1993), no.~4, 527--620.

\bibitem{kevrekidis_planar}
P.~G.~Kevrekidis, I.~Danaila, J.-G.~Caputo, and R.~Carretero-Gonz\'alez, \emph{Planar and radial kinks in nonlinear Klein--Gordon models: Existence, stability, and dynamics},
Phys. Rev. E \textbf{98} (2018), Art.~052217.

\bibitem{klainerman}
S.~Klainerman, \emph{Global existence of small amplitude solutions to nonlinear Klein--Gordon equations in four space-time dimensions},
Comm. Pure Appl. Math. \textbf{38} (1985), no.~5, 631--641.

\bibitem{koch_yu}
H.~Koch and D.~Yu, \emph{Asymptotic stability of the sine-Gordon kinks under perturbations in weighted Sobolev norms},
Comm. Partial Differential Equations \textbf{51} (2026), nos.~2--3, 131--192.

\bibitem{kopylova_komech}
E.~Kopylova and A.~I.~Komech, \emph{On asymptotic stability of kink for relativistic Ginzburg--Landau equations},
Arch. Ration. Mech. Anal. \textbf{202} (2011), no.~1, 213--245.

\bibitem{kopylova_komech_moving}
E.~Kopylova and A.~I.~Komech, \emph{On asymptotic stability of moving kink for relativistic Ginzburg--Landau equation},
Comm. Math. Phys. \textbf{302} (2011), no.~1, 225--252.

\bibitem{km}
M.~Kowalczyk and Y.~Martel, \emph{Kink dynamics under odd perturbations for $(1+1)$-scalar field models with one internal mode},
Math. Res. Lett. \textbf{31} (2024), no.~3, 795--832.

\bibitem{kowalczyk-martel26}
M.~Kowalczyk and Y.~Martel,
\emph{Asymptotic stability of moving kinks in the bag model},
in preparation, 2026.

\bibitem{kmm}
M.~Kowalczyk, Y.~Martel, and C.~Mu\~noz, \emph{Kink dynamics in the $\phi^4$ model: asymptotic stability for odd perturbations in the energy space},
J. Amer. Math. Soc. \textbf{30} (2017), 769--798.

\bibitem{kowalczyk2017asymptotic}
M.~Kowalczyk, Y.~Martel, and C.~Mu\~noz, \emph{On asymptotic stability of nonlinear waves},
S\'eminaire Laurent Schwartz---EDP et applications (2016--2017), Exp.~No.~XVIII, 1--27.

\bibitem{kmmvdb}
M.~Kowalczyk, Y.~Martel, C.~Mu\~noz, and H.~Van Den Bosch, \emph{A sufficient condition for asymptotic stability of kinks in general $(1+1)$-scalar field models},
Ann. PDE \textbf{7} (2021), no.~1, Art.~10, 98 pp.

\bibitem{leger_pusateri}
T.~L\'eger and F.~Pusateri, \emph{Internal modes and radiation damping for quadratic Klein--Gordon in 3D},
Mem. Amer. Math. Soc. \textbf{318} (2026), no.~1615, v+145 pp.

\bibitem{li}
D.~Li, \emph{On Kato--Ponce and fractional Leibniz},
Rev. Mat. Iberoam. \textbf{35} (2019), no.~1, 23--100.

\bibitem{llss}
H.~Lindblad, J.~L\"uhrmann, W.~Schlag, and A.~Soffer, \emph{On modified scattering for 1D quadratic Klein--Gordon equations with non-generic potentials},
Int. Math. Res. Not. \textbf{2023} (2023), no.~6, 5118--5208.

\bibitem{lls}
H.~Lindblad, J.~L\"uhrmann, and A.~Soffer, \emph{Asymptotics for 1D Klein--Gordon equations with variable coefficient quadratic nonlinearities},
Arch. Ration. Mech. Anal. \textbf{241} (2021), no.~3, 1459--1527.

\bibitem{lindblad_soffer}
H.~Lindblad and A.~Soffer, \emph{A remark on asymptotic completeness for the critical nonlinear Klein--Gordon equation},
Lett. Math. Phys. \textbf{73} (2005), 249--258.

\bibitem{lppss_vortex}
J.~L\"uhrmann, J.~M.~Palacios, F.~Pusateri, W.~Schlag, and S.~Shahshahani, \emph{Asymptotic stability of the degree-one vortex in the abelian Yang--Mills--Higgs model},
preprint, arXiv:2608.10610 (2026).

\bibitem{lppss_linear}
J.~L\"uhrmann, J.~M.~Palacios, F.~Pusateri, W.~Schlag, and S.~Shahshahani, \emph{Asymptotic stability of the degree-one vortex in the abelian Yang--Mills--Higgs model: Linear Theory},
preprint, arXiv:2608.10609 (2026).

\bibitem{lppss_spectral}
J.~L\"uhrmann, J.~M.~Palacios, F.~Pusateri, W.~Schlag, and S.~Shahshahani, \emph{Asymptotic stability of the degree-one vortex in the abelian Yang--Mills--Higgs model: Spectral Theory and Numerics},
preprint, arXiv:2608.10608 (2026).

\bibitem{ls}
J.~L\"uhrmann and W.~Schlag, \emph{Asymptotic stability of the sine-Gordon kink under odd perturbations},
Duke Math. J. \textbf{172} (2023), no.~14, 2715--2820.

\bibitem{ls_cubic}
J.~L\"uhrmann and W.~Schlag, \emph{On codimension one stability of the soliton for the 1D focusing cubic Klein--Gordon equation},
Comm. Amer. Math. Soc. \textbf{4} (2024), 230--356.

\bibitem{manton_merabet}
N.~S.~Manton and H.~Merabet, \emph{$\phi^4$ kinks---gradient flow and dynamics},
Nonlinearity \textbf{10} (1997), no.~1, 3--18.

\bibitem{martel2024asymptotic}
Y.~Martel, \emph{Asymptotic stability of small solitons for one-dimensional nonlinear Schr\"odinger equations},
S\'eminaire Laurent Schwartz---EDP et applications (2023--2024), Exp.~No.~X, 1--22.

\bibitem{martel_cubic_quintic}
Y.~Martel, \emph{Asymptotic stability of small standing solitary waves of the one-dimensional cubic--quintic Schr\"odinger equation},
Invent. Math. \textbf{237} (2024), no.~3, 1253--1328.

\bibitem{matsumura}
A.~Matsumura, \emph{On the asymptotic behavior of solutions of semi-linear wave equations},
Publ. Res. Inst. Math. Sci. \textbf{12} (1976), no.~1, 169--189.

\bibitem{miyachi_tomita}
A.~Miyachi and N.~Tomita, \emph{Minimal smoothness conditions for bilinear Fourier multipliers},
Rev. Mat. Iberoam. \textbf{29} (2013), no.~2, 495--530.

\bibitem{mizumachi}
T.~Mizumachi, \emph{Asymptotic stability of small solitons for 2D nonlinear Schr\"odinger equations with potential},
J. Math. Kyoto Univ. \textbf{47} (2007), no.~3, 599--620.

\bibitem{muscalu_schlag}
C.~Muscalu and W.~Schlag,
\emph{Classical and multilinear harmonic analysis. Vol.~II},
Cambridge Studies in Advanced Mathematics, vol.~138,
Cambridge University Press, Cambridge, 2013.

\bibitem{naibo_thomson}
V.~Naibo and A.~Thomson, \emph{Coifman--Meyer multipliers: Leibniz-type rules and applications to scattering of solutions to PDEs},
Trans. Amer. Math. Soc. \textbf{372} (2019), no.~8, 5453--5481.

\bibitem{pelka}
R.~Pe{\l}ka, \emph{Backreaction of excitations on a domain wall},
Acta Phys. Polon. B \textbf{28} (1997), no.~9, 1981--1995.


\bibitem{schottdorf}
T.~Schottdorf, \emph{Global existence without decay for quadratic Klein--Gordon equations},
preprint, arXiv:1209.1518v2 (2012).

\bibitem{segur_wobbling}
H.~Segur, \emph{Wobbling kinks in $\phi^4$ and sine-Gordon theory},
J. Math. Phys. \textbf{24} (1983), no.~6, 1439--1443.

\bibitem{shatah}
J.~Shatah, \emph{Normal forms and quadratic nonlinear Klein--Gordon equations},
Comm. Pure Appl. Math. \textbf{38} (1985), 685--696.

\bibitem{sigal}
I.~M.~Sigal, \emph{Non-linear wave and Schr\"odinger equations. I. Instability of periodic and quasiperiodic solutions},
Comm. Math. Phys. \textbf{153} (1993), no.~2, 297--320.

\bibitem{slusarczyk}
M.~\'Slusarczyk, \emph{Dynamics of a planar domain wall with oscillating thickness in $\lambda\Phi^4$ model},
Acta Phys. Polon. B \textbf{31} (2000), no.~3, 617--635.

\bibitem{snelson}
S.~Snelson, \emph{Asymptotic stability for odd perturbations of the stationary kink in the variable-speed $\phi^4$ model},
Trans. Amer. Math. Soc. \textbf{370} (2018), no.~10, 7437--7460.

\bibitem{sw}
A.~Soffer and M.~I.~Weinstein, \emph{Resonances, radiation damping and instability in Hamiltonian nonlinear wave equations},
Invent. Math. \textbf{136} (1999), 9--74.

\bibitem{strichartz}
R.~S.~Strichartz, \emph{Restrictions of Fourier transforms to quadratic surfaces and decay of solutions of wave equations},
Duke Math. J. \textbf{44} (1977), no.~3, 705--714.

\bibitem{tao2006nonlinear}
T.~Tao, \emph{Nonlinear dispersive equations: local and global analysis},
CBMS Regional Conference Series in Mathematics, vol.~106, American Mathematical Society, Providence, RI, 2006.

\bibitem{tao2009solitons}
T.~Tao, \emph{Why are solitons stable?},
Bull. Amer. Math. Soc. (N.S.) \textbf{46} (2009), no.~1, 1--33.

\bibitem{vachaspati_waves}
Vachaspati and T.~Vachaspati, \emph{Travelling waves on domain walls and cosmic strings},
Phys. Lett. B \textbf{238} (1990), no.~1, 41--44.

\bibitem{vachaspati_book}
T.~Vachaspati, \emph{Kinks and Domain Walls: An Introduction to Classical and Quantum Solitons},
open-access reissue, Cambridge University Press, Cambridge, 2022.

\bibitem{vilenkin_shellard}
A.~Vilenkin and E.~P.~S.~Shellard, \emph{Cosmic Strings and Other Topological Defects},
Cambridge Monographs on Mathematical Physics, Cambridge University Press, Cambridge, 1994.

\end{thebibliography}
\end{document}